\documentclass[11pt,reqno,a4paper]{amsart}
\usepackage[margin=27mm,top=28mm,bottom=29mm,headheight=14pt]{geometry}
\usepackage{amsmath,amssymb,mathtools,booktabs,xcolor,tikz}
\usepackage[T1]{fontenc}
\usepackage{lmodern}
\definecolor{deep}{HTML}{172E43}
\definecolor{accent}{HTML}{00665D}
\usepackage[unicode,colorlinks=true,linkcolor=blue,citecolor=blue,urlcolor=accent,
 pdftitle={Ramanujan surfaces of large genus},
 pdfsubject={Small eigenvalues of Weil--Petersson random surfaces. Research draft.}]{hyperref}
\makeatletter
\renewcommand{\eqref}[1]{\hyperref[#1]{\textup{\tagform@{\ref*{#1}}}}}
\makeatother
\allowdisplaybreaks[2]
\hypersetup{bookmarksdepth=2}
\numberwithin{equation}{section}
\newtheorem{thm}{Theorem}[section]
\newtheorem{lem}[thm]{Lemma}
\newtheorem{prop}[thm]{Proposition}
\newtheorem{cor}[thm]{Corollary}
\theoremstyle{definition}

\theoremstyle{remark}
\newtheorem{rem}[thm]{Remark}
\newcommand{\dd}{\,\mathrm d}
\newcommand{\dWP}{\dd\mathrm{Vol}^{\mathrm{WP}}}
\newcommand{\E}{\mathbb E}
\newcommand{\PP}{\mathbb P}
\newcommand{\R}{\mathbb R}
\newcommand{\C}{\mathbb C}
\newcommand{\HH}{\mathbb H}
\newcommand{\Z}{\mathbb Z}
\newcommand{\Id}{\mathrm{Id}}

\newcommand{\Tr}{\operatorname{Tr}}
\renewcommand{\Re}{\mathop{\mathrm{Re}}\nolimits}
\renewcommand{\Im}{\mathop{\mathrm{Im}}\nolimits}
\newcommand{\1}{\mathbf 1}
\newcommand{\Act}{\mathcal A}

\newcommand{\vol}{\operatorname{Vol}}
\newcommand{\rk}{\operatorname{rk}}
\newcommand{\sys}{\operatorname{sys}}
\newcommand{\shc}{\operatorname{sinhc}}

\newcommand{\calJ}{\mathcal J}
\newcommand{\calK}{\mathcal K}
\newcommand{\step}[1]{\par\smallskip\noindent\textit{#1.}\enspace}
\newcommand{\rs}[1]{Section~\ref{sec:#1}}

\newcommand{\abs}[1]{\left\lvert#1\right\rvert}
\newcommand{\paren}[1]{\left(#1\right)}
\newcommand{\bracket}[1]{\left[#1\right]}
\newcommand{\braces}[1]{\left\{#1\right\}}
\newcommand{\norm}[1]{\left\lVert#1\right\rVert}

\title{Ramanujan hyperbolic surfaces of large genus}

\author[Y. He]{Yuxin He}
\address{School of Mathematical Sciences, Tel Aviv University,
  Tel Aviv, Israel}
\email[(Y. He)]{yuxinh@tauex.tau.ac.il}

\author[T. Sun]{Tianyi Sun}
\address{Qiuzhen College, Tsinghua University,
  Beijing, China}
\email[(T. Sun)]{sunty22@mails.tsinghua.edu.cn}

\author[Y. Wu]{Yunhui Wu}
\address{Tsinghua University \& BIMSA, Beijing, China}
\email[(Y. Wu)]{\detokenize{yunhui_wu@mail.tsinghua.edu.cn}}

\hypersetup{pdfauthor={Yuxin He, Tianyi Sun, Yunhui Wu}}
\date{\today}

\begin{document}
\begin{abstract}
Let $X$ be a closed hyperbolic surface of genus $g$ sampled from
the Weil--Petersson probability measure. We prove that the expected
number of Laplace eigenvalues of $X$ in $(0,1/4]$, counted with
multiplicity, tends to $5/36+\sqrt3/(18\pi)$ as $g\to\infty$.
It follows that, for every sufficiently large $g$, more than $83\%$
of these surfaces have first positive eigenvalue greater than $1/4$. We apply the Selberg trace formula at the spectral
scale $g^{-2/3}$. A uniform bound for a signed sum over closed
geodesics reduces the calculation to simple geodesics and closed
walks traversing each edge of a trivalent graph twice. 
\end{abstract}

\maketitle

\section{Introduction}\label{sec:start}

For $g\ge2$ let $\mathcal M_g$ be the moduli space of closed,
connected, oriented hyperbolic surfaces of genus $g$ and curvature $-1$. Let $\PP_g^{\mathrm{WP}}$ be the
Weil--Petersson probability measure on $\mathcal M_g$ and let
$\E_g^{\mathrm{WP}}$ be the corresponding expectation. For $X\in\mathcal M_g$, write the
eigenvalues of the nonnegative Laplacian on $X$, counted with multiplicity, as
\[
 0=\lambda_0\paren{X}<\lambda_1\paren{X}\le\lambda_2\paren{X}\le\cdots .
\]
The spectrum of the hyperbolic plane begins at $\frac{1}{4}$. We call $X$
\emph{Ramanujan} if $\lambda_1\paren{X}\ge\frac{1}{4}$. Our aim is to prove
that closed Ramanujan surfaces exist in every sufficiently large
genus. We do so by computing the expected number of eigenvalues
in $\left(0,\frac{1}{4}\right]$. Let
\[
 N_X\paren{0}=\#\braces{j\ge1:\lambda_j\paren{X}\le\frac{1}{4}}.
\]

\begin{thm}\label{thm:main}
For a Weil--Petersson random surface $X$ of genus $g$, the expected
number of eigenvalues in $\left(0,\frac{1}{4}\right]$, counted with multiplicity, satisfies
\[
 \lim_{g\to\infty}\E_g^{\mathrm{WP}} \left(N_X\paren{0}\right)=\frac{5}{36}+\frac{\sqrt{3}}{18\pi}.
\]
\end{thm}
As a direct consequence,  we have
\begin{cor}\label{cor:ram}
For Weil--Petersson random surfaces of genus $g$,
\[
 \liminf_{g\to\infty}\PP_g^{\mathrm{WP}}\braces{\lambda_1\paren{X}>\frac{1}{4}}
 \ge \frac{31}{36}-\frac{\sqrt{3}}{18\pi}>0.83048.
\]
In particular, for every sufficiently large integer $g$ there is a
closed Ramanujan surface of genus $g$ with $\lambda_1>\frac{1}{4}$.
\end{cor}
\begin{proof}
By the definition of $N_X\paren{0}$ and Markov's inequality,
\[
 \PP_g^{\mathrm{WP}}\braces{\lambda_1\paren{X}\le\frac{1}{4}}
 =\PP_g^{\mathrm{WP}}\braces{N_X\paren{0}\ge1}
 \le \E_g^{\mathrm{WP}} \left(N_X\paren{0}\right).
\]
Taking the upper limit and applying Theorem~\ref{thm:main}
gives the claimed lower bound.
\end{proof}

\begin{rem}
The zeros of the Selberg zeta function $Z_X$ in the strip $0<\Re s<1$
are precisely the solutions of $s(1-s)=\lambda_j(X)$ for $j\ge1$
\cite[Theorem~14.1]{marklof}. Thus the Ramanujan condition is the
analogue of the Riemann hypothesis for $Z_X$, namely that all these
zeros lie on the line $\Re s=\frac12$. By Corollary~\ref{cor:ram},
for all sufficiently large $g$, more than $83\%$ of the surfaces
in $\mathcal M_g$ satisfy this analogue and have $Z_X(\frac12)\ne0$.
\end{rem}

\subsection{The scale of the spectral window}
For Weil--Petersson random surfaces, Mirzakhani~\cite{mirgrowth} proved
a lower bound of approximately $0.00247$ for $\lambda_1$ that holds
with probability tending to one as $g\to\nobreak\infty$.
Wu and Xue~\cite{wxtrace} and, independently, Lipnowski and Wright~\cite{lw}
improved this bound to $\frac{3}{16}-\varepsilon$ for any fixed $\varepsilon>0$.
Anantharaman and Monk~\mbox{\cite{amI,am}} raised it to $\frac14-\varepsilon$.
By adapting the polynomial method, Hide, Macera and Thomas~\cite{problem}
gave a different proof with $\varepsilon=Cg^{-c}$ for some $C,c>0$.

Shen and Wu~\cite{shenwubelyi} proved a nearly optimal spectral gap
for the Brooks--Makover model. For random covers of a fixed closed
orientable hyperbolic surface, Magee, Puder and van Handel~\cite[Theorem~1.2]{mpvh}
proved the corresponding bound for the new spectrum.

These estimates still allow eigenvalues arbitrarily close to $\frac14$ from below.
To obtain a lower bound for $\PP_g^{\mathrm{WP}}\braces{\lambda_1\paren{X}> \frac{1}{4}}$,
we count eigenvalues in $\left(0,\frac{1}{4}\right]$. We choose the scale on which the
identity term in the Selberg trace formula has order one. Set
\begin{equation}\label{eq:scale}
 L^3=\pi^2\paren{g-1},\qquad \tau_j=L^2\paren{\frac{1}{4}-\lambda_j\paren{X}},\qquad
 N_X\paren{t}=\#\braces{j\ge1:\tau_j\ge t}.
\end{equation}
In the spectral parameter $v$ defined by $\lambda=\frac{1}{4}+v^2$, the
identity term in \eqref{eq:trace} is an integral over $\R$. Substituting
$v=u/L$ gives
\begin{equation}\label{eq:identity-density}
 \paren{g-1}v\tanh\paren{\pi v}\dd v
 =\frac{g-1}{L^2}u\tanh\paren{\frac{\pi u}{L}}\dd u
 \longrightarrow \frac{u^2}{\pi}\dd u,
\end{equation}
with locally uniform convergence of the densities as $g\to\infty$.
Thus the identity term has order one in a window of width $L^{-2}$
about $\frac{1}{4}$. By Gauss--Bonnet,
$L^2=\paren{\frac{\pi}{4}}^{\frac{2}{3}}\vol\paren{X}^{\frac{2}{3}}$.

\subsection{Comparison with random matrices}
Let $F_1$ be the distribution function of the Tracy--Widom law of
parameter~$1$. For suitable models of random surfaces, Hide, Macera
and Thomas~\cite[p.~3]{problem} predict that $c \tau_1$ converges to
this law for some $c>0$.
For the Weil--Petersson model this would give
\[
 \lim_{g\to\infty}\PP_g^{\mathrm{WP}}\braces{\lambda_1(X)>\frac14}
 =F_1(0)\simeq0.831908
\]
by continuity at zero. See \cite[Remark~2]{st} for the numerical value.

For a uniformly random $d$-regular graph on $N$ vertices, write
$d=\mu_1\ge\cdots\ge\mu_N$ for the adjacency eigenvalues.
For fixed $d\ge3$, Huang, McKenzie and Yau~\cite[Theorems~1.1 and~1.2]{hmy}
proved eigenvalue rigidity and showed that for each fixed $k$,
\[
 \left((A_dN)^{2/3}\paren{\frac{\mu_{j+1}}{\sqrt{d-1}}-2}\right)_{j=1}^k
 \xrightarrow{\mathrm{law}}(\tau_j^{\mathrm{GOE}})_{j=1}^k,
 \qquad A_d=\frac{d(d-1)}{(d-2)^2},
\]
where $\tau_1^{\mathrm{GOE}}>\tau_2^{\mathrm{GOE}}>\cdots$ are the limiting
edge points of the Gaussian orthogonal ensemble (GOE).
The same holds with $\mu_{j+1}$ replaced by $-\mu_{N+1-j}$.
The two extremes are asymptotically independent. Thus, as $N\to\infty$
\cite[Corollary~1.3 and Remarks~3.10 and~3.12]{hmy},
\[
 \PP\braces{\mu_2\le2\sqrt{d-1}}\longrightarrow F_1(0),\qquad
 \PP\braces{\text{the graph is Ramanujan}}\longrightarrow F_1(0)^2\simeq0.6921.
\]
The first limit corresponds to the prediction for surfaces.
The Ramanujan condition for graphs involves both edges.

Let $N_{\mathrm{GOE}}=\#\braces{j:\tau_j^{\mathrm{GOE}}\ge0}$.
Its mean agrees exactly with the limit in Theorem~\ref{thm:main}.
Setting $y=x$ in the upper left entry of the limiting matrix kernel
in \cite[p.~2205]{twedge} gives the one-point correlation function
of the GOE edge process,
\[
 \rho_1(x)=\int_x^\infty\operatorname{Ai}(t)^2\dd t
 +\frac12\operatorname{Ai}(x)\paren{1-\int_x^\infty\operatorname{Ai}(t)\dd t},
\]
where $\operatorname{Ai}$ is the Airy function.
Set $A=\int_0^\infty\operatorname{Ai}(t)\dd t$. Interchanging the integrals gives
\[
 \E N_{\mathrm{GOE}}=\int_0^\infty\rho_1(x)\dd x
 =\int_0^\infty t\operatorname{Ai}(t)^2\dd t+\frac A2-\frac{A^2}{4}.
\]
Using $A=1/3$ and $\int_0^\infty t\operatorname{Ai}(t)^2\dd t=\sqrt3/(18\pi)$
\cite[(9.10.11), (9.11.15)]{dlmf} gives
\begin{equation}\label{eq:goeconstant}
 \lim_{g\to\infty}\E_g^{\mathrm{WP}}N_X(0)
 =\E N_{\mathrm{GOE}}=\int_0^\infty\rho_1(x)\dd x
 =\frac5{36}+\frac{\sqrt3}{18\pi}.
\end{equation}

For any nonnegative integer-valued random variable $N$ of finite mean,
\[
 \PP\braces{N=0}=1-\E N+\E\paren{N-1}_+.
\]
Take $N=N_{\mathrm{GOE}}$. Using $\PP\braces{N_{\mathrm{GOE}}=0}=F_1(0)$
and \eqref{eq:goeconstant} gives the gap between the prediction and
the lower bound in Corollary~\ref{cor:ram},
\[
 F_1(0)-\paren{\frac{31}{36}-\frac{\sqrt3}{18\pi}}
 =\E\paren{N_{\mathrm{GOE}}-1}_+\simeq0.001426.
\]
In proving the lower bound we dropped the corresponding term
$\E_g^{\mathrm{WP}}\paren{N_X(0)-1}_+$, the expected number of
eigenvalues in $(0,\frac14]$ after the first.

\subsection{Outline of the proof}\label{sec:idea}
We approximate $\1_{[0,\infty)}$ from above and below by entire test functions.
For a fixed test function $Q$ as in \rs{test-functions}, set
$H(v)=Q(-v^2)$, $h_g(v)=H(Lv)$ and $f=\widehat H$.
The main step, proved in Proposition~\ref{prop:first}, is the formula
\begin{equation}\label{eq:J}
 \begin{aligned}
 \lim_{g\to\infty}\E_g^{\mathrm{WP}}\sum_{j\ge1}Q\paren{\tau_j}
    &=\calJ\paren{Q},\\
 \calJ\paren{Q}&=\frac{1}{\pi}\int_\R v^2H\paren{v}\dd v+\frac{Q\paren{0}}{4}
     +\sum_{m\ge1}\frac{T_m}{32^m\Gamma\paren{3m}}
                          \int_0^\infty y^{3m}f\paren{y}\dd y .
 \end{aligned}
\end{equation}
The identity term in the Selberg trace formula \eqref{eq:trace} gives
the first term of $\calJ\paren{Q}$ by \eqref{eq:identity-density}.
For simple nonseparating geodesics we separate the terms by $k$ in
\eqref{eq:nonsep-integral} in the proof of Lemma~\ref{lem:simple}.
The term with $k=1$ cancels $-h_g(i/2)$ from the constant
eigenfunction up to $O_Q\paren{L^{-1}}$. The term with $k=2$ tends to
$Q\paren{0}/4$, and the terms with $k\ge3$ contribute $O_Q\paren{L^{-1}}$ in total.

\step{The graph contribution}
Among the remaining primitive geodesics $\eta$, we keep those admitting
a complementary subsurface $B$ with geodesic boundary and $\abs{\chi\paren{B}}>2g-2-R$,
where $R=o(g)$ is as in \eqref{eq:cutoff-R}. By Lemma~\ref{lem:cut}, the omitted
geodesics and their iterations contribute $O_{Q,D}\paren{g^{-D}}$
on average for every fixed $D>0$.
For large $g$ such a $B$ is unique. Set $S=\overline{X\setminus B}$
and $m=\abs{\chi\paren{S}}=2g-2-\abs{\chi\paren{B}}<R$.
For nonsimple $\eta$ with support $Y$ as in \rs{filled}, we have $\partial S\subseteq\partial Y$.
For simple separating $\eta$, we have $\partial S=\eta$.
In either case we say that $\eta$ \emph{hits} every boundary component of $S$.

Write $G$ for the genus of $B$ and $\mathbf x=(x_1,\ldots,x_b)$ for
the boundary lengths of $S$. Integration over the twists along $\partial S$
gives the factor $\prod_f x_f$ in \eqref{eq:wpavg}. By \eqref{eq:upperV},
\begin{equation}\label{eq:boundary-weight}
 \frac{V_{G,b}\paren{\mathbf x}}{V_g}\prod_{f=1}^b x_f
 \le \frac{V_{G,b}}{V_g}\prod_{f=1}^b 2\sinh\paren{\frac{x_f}{2}}
 \le \frac{V_{G,b}}{V_g}e^{\frac{\ell\paren{\partial S}}{2}}.
\end{equation}
For fixed $m$, \eqref{eq:ratio} gives $V_{G,b}/V_g\sim(8L^3)^{-m}$.
Each shear varying on the scale $L$ contributes a factor of $L$
to the integral. Thus $3m$ such shears would offset $L^{-3m}$.

A simple orthogeodesic on $S$ is an embedded geodesic segment
perpendicular to $\partial S$ at both ends. We call these arcs \emph{cuts}.
Consider the cuts $\alpha_i$ whose doubles have \emph{wide} collars,
that is, $\frac{1}{10}$-thin collars of half-width $w_i\ge4$.
These collars are disjoint. Since the double of
$S$ has genus $m+1$, there are at most $3m$ such cuts.
In the region \eqref{eq:cone} there are exactly $3m$ such cuts.
Their shears satisfy $z_i\ge2U$ with $U$ as in \eqref{eq:shear-cutoff}.
Set $u_i=2z_i/L$ in \eqref{eq:shear-volume} in Theorem~\ref{thm:density}
and use \eqref{eq:ratio} to obtain
\begin{equation}\label{eq:graph-scale}
 2^m\frac{V_{G,b}}{V_g}\prod_{i=1}^{3m}\dd z_i
 =2^m\paren{\frac{L}{2}}^{3m}\frac{V_{G,b}}{V_g}\prod_{i=1}^{3m}\dd u_i,
 \qquad
 2^m\paren{\frac{L}{2}}^{3m}\frac{V_{G,b}}{V_g}\longrightarrow 32^{-m}.
\end{equation}

Thus every fixed $m$ can contribute at order one.

Each wide collar meets $\partial S$ in two segments of length $2w_i$,
so $\ell\paren{\partial S}=4\sum_i w_i+O\paren{m}$ by \eqref{eq:mirror}.
Let $n_i$ count the crossings of $\alpha_i$ by $\gamma=\eta^k$.
Each passage through the collar has length at least $2w_i$, so
$\ell\paren{\gamma}\ge2\sum_i n_iw_i$.
Combining \eqref{eq:boundary-weight} with the exponential decay
in \eqref{eq:wg} gives
\[
 e^{\frac{\ell\paren{\partial S}-\ell\paren{\gamma}}2}
 \le e^{Cm}\prod_i e^{\paren{2-n_i}w_i}.
\]
Each factor decays for $n_i\ge3$, equals one for $n_i=2$ and grows for $n_i\le1$.

Suppose $\gamma$ crosses each of the $3m$ cuts in \eqref{eq:cone} twice.
Then $\gamma$ is primitive by Lemma~\ref{lem:double-crossing}.
The cuts divide $S$ into $2m$ right-angled hexagons. On the dual
trivalent ribbon graph $\Gamma$, $\gamma$ traces an oriented
reduced cyclic walk traversing each edge twice, possibly in the same
direction. Let $\mathcal T\paren{\Gamma}$ be the set of these walks
as in \eqref{eq:walks}. Their total weight is
\[
 T_m=\sum_\Gamma\frac{\abs{\mathcal T\paren{\Gamma}}}{\abs{\operatorname{Aut}\Gamma}},
\]
where the sum runs over isomorphism classes of connected trivalent
ribbon graphs with $2m$ vertices. Automorphisms preserve the cyclic
orders at the vertices.

All these walks give the same leading term. Indeed, in the region \eqref{eq:cone}
we have $\ell\paren{\partial S}=Ly$ for $y=\sum_i u_i$, and
\eqref{eq:tlength} in Lemma~\ref{lem:graphs} gives
$0\le\ell\paren{\gamma}-Ly\le12m e^{-2U}=o_m(1)$.
Taking $t=\ell(\gamma)$ in \eqref{eq:wg} gives, for fixed positive $u_i$,
\[
 e^{Ly/2}w_g(t)=\frac{t}{L}f(t/L)\frac{e^{-(t-Ly)/2}}{1-e^{-t}}
 \longrightarrow yf(y).
\]
With the factor $32^{-m}$ from \eqref{eq:graph-scale} and the total weight
$T_m$, integration over the simplices of constant $y$ gives the term
with fixed $m$ in \eqref{eq:J},
\[
 \frac{T_m}{32^m}\int_{\R_+^{3m}} y f\paren{y}\prod_{i=1}^{3m}\dd u_i
 =\frac{T_m}{32^m\Gamma\paren{3m}}\int_0^\infty y^{3m} f\paren{y}\dd y.
\]

\step{The signed remainder}
The difficulty is to show that all other terms together contribute $o_Q(1)$. The factor $L^{-1}f\paren{t/L}$ in \eqref{eq:wg}
samples lengths of order $L\asymp g^{1/3}$. For comparison, the mean
separating systole is asymptotic to $2\log g$ \cite[Theorem~1]{pwx},
and the nonsimple systole is typically close to $\log g-\log\log g$
\cite[Theorem~1.1]{hswx}. At scale $L$, the factors $e^{2w_i}$ and
$e^{w_i}$ for zero and one crossing can be exponentially large.
We must therefore retain the signs of the length weights.

Part~II compares the signed sums over two families. In \eqref{eq:hits}
we require a geodesic to hit every boundary component, and in \eqref{eq:dt}
we require it to cross each of the $3m$ cuts twice.
Theorem~\ref{thm:comparison} gives uniform bounds for $1\le m<R$,
which we sum over all types in Corollary~\ref{prop:mainest}.
To see the saving for a fixed type, take $M=m+1$. After integration
over moduli and boundary lengths with weight $\prod_f2\sinh\paren{x_f/2}$,
the difference is $O_{Q,m}\paren{L^{3m-1/2+o(1)}}$.
In \eqref{eq:rem-order} with $s=0$, multiplying by the volume ratio
in \eqref{eq:ratio} gives a contribution of $O_{Q,m}\paren{L^{-1/2+o(1)}}$.

\begin{enumerate}
\item To sum over entire fundamental groups, we first allow geodesics
to miss boundary components. After integration over moduli, the
dependence on a missed boundary length $x$ is polynomial.
The transform in $x$ against $e^{\xi x/2}$ has only negative powers of $\xi$,
whereas the contribution from geodesics hitting that boundary is
holomorphic at zero. Laurent projection thus recovers the required sum
by taking the regular part in each variable (Proposition~\ref{prop:project}).

\item For each $\gamma$ we choose cuts with wide collars, each crossed
at most twice. The choice stays fixed as we integrate over the shear
increments $X_i$. For a cut joining boundaries $f,f'$, put
$\theta_i=(\xi_f+\xi_{f'})/2$. Let $z$ be the Laplace variable dual
to length. The term with $n_i$ crossings depends on $X_i$ through
$e^{-(n_i z-\theta_i)X_i}$ times a holomorphic function of $e^{-X_i}$.
Integration by parts gives one factor $(n_i z-\theta_i)^{-1}$ per cut,
even when the cut is crossed twice.

\item Between successive crossings we sum over the fundamental group
of the connected component entered. For disks and annuli we estimate
the sum directly. For the other components we use the resolvent on the
corresponding complete surface, restricted to narrow layers along the
cuts. For fixed $m$, each visit to a component with nontrivial
fundamental group can cost a factor of order $L$. Exponential decay
across the intervening collars offsets the cost of repeated visits.
\end{enumerate}

Expanding $\prod_f2\sinh\paren{x_f/2}$ into exponentials gives a
sign $\sigma_f=\pm1$ at each boundary. For $\xi_f$ near $\sigma_f$
and $\Re z$ near $\frac12$, the factor $(n_i z-\theta_i)^{-1}$ can
be large only if
$n_i=\sigma_f+\sigma_{f'}$. In the proof of Proposition~\ref{prop:raw}
we show that a contribution of order $L^{3m}$ requires all $3m$
shear directions and this equality at every cut.
In a hexagon let $a_j$ count turns about boundary side $j$
and let $s_j$ be its sign. Counting crossings of each intervening cut
gives $a_j+a_k=s_j+s_k$ for $1\le j<k\le3$. Hence $a_j=s_j$.
Since $a_j\ge0$, every sign is $+1$ and every cut is crossed twice.
This recovers precisely the walks counted by $T_m$.

Applying Corollary~\ref{prop:mainest} to \eqref{eq:rem-order} gives
\eqref{eq:rem-orders-bound} in the proof of Proposition~\ref{prop:rem}. The leading order
contributes at most $L^{-1/2+o_Q(1)}$ to the remainder and all positive
orders together contribute at most $L^{-1+o_Q(1)}$.

\step{From walks to the spectral count}
We record each walk around a polygon. Gluing the two sides for each
edge gives a map with one face on an orientable or nonorientable
surface. Formally substituting $Q(x)=e^{zx}$ on the right of
\eqref{eq:J} gives the series $D(z)$ in \eqref{eq:Dseries}, which
we sum using known counts of rooted maps.

For $\Re z>0$ the exponential is unbounded on the positive half-line
and hence lies outside our test class. We first let $g\to\infty$
with the upper and lower test functions fixed. Only then do we use
Laplace inversion to express both bounds in terms of $D(z)$.

At zero the lower test function equals zero and the upper one equals one.
By the Gaussian decay of $D$ in \eqref{eq:gaussD} of Proposition~\ref{lem:sumD}
and the dominated convergence theorem, both bounds tend to the same
integral as we remove the smoothing. This allows us to include
eigenvalues equal to $\frac14$.
Taking $t=0$ in Theorem~\ref{lem:limitcount} gives, for every $a>0$,
\[
 \lim_{g\to\infty}\E_g^{\mathrm{WP}} N_X\paren{0}
 =\frac{1}{2\pi i}\int_{\Re z=a}D\paren{z}\frac{\dd z}{z}.
\]
Evaluating this integral gives Theorem~\ref{thm:main}.

\subsection{Organization of the paper}
\rs{pre} reviews the trace formula, volume estimates and shears.
In Part~I we extract the ribbon graph sum from the smoothed first
moment in \rs{physical}, evaluate it via one-face maps in \rs{maps}
and remove the smoothing in \rs{positive}.

Part~II bounds the signed length sums used in Proposition~\ref{prop:rem}.
In \rs{laurent} Laurent projection selects geodesics hitting every
boundary component. In \rs{shear} we separate the shear increments
from the initial surfaces and prove weighted moment bounds. We derive
a trace formula for prescribed crossings in \rs{crossings}, bound the
crossing operators in \rs{operators} and control repeated visits in \rs{signed}.

\subsection{Notation}
The positive constants $c$ and $C$ may vary from line to line and may
depend on the fixed test function $Q$. For $B\ge0$, we write
$A\ll B$ if $\abs{A}\le CB$. Subscripts indicate the allowed
dependence of the implied constant. In particular,
\[
 A\ll_Q B\quad\Longleftrightarrow\quad
 A=O_Q\paren{B}\quad\Longleftrightarrow\quad \abs{A}\le C_Q B
\]
for some $C_Q>0$ depending only on $Q$.

We interpret inequalities between a vector and a scalar componentwise.
For instance, for $\boldsymbol\xi=(\xi_1,\ldots,\xi_b)\in\mathbb C^b$
and $a\in\R$, we write $\Re\boldsymbol\xi<a$ if $\Re\xi_f<a$ for every $f$.

\subsection*{Acknowledgements}
We would like to thank Will~Hide,
Davide~Macera, Yang~Shen, Joe~Thomas, Yuhao~Xue, Haohao~Zhang, and Xuwen Zhu for our past collaborations
and discussions on spectral gaps, which have been invaluable to us.
T.~Sun and Y.~Wu are partially supported by the National Key R~\&~D Program of China
(2025YFA1017500) and NSFC grants No.~12361141813 and 12425107.
Y.~He is supported by the ISF-NSFC joint research program
(Grant No.~3109/23) and the European Research Council (ERC) under the
European Union's Horizon 2020 research and innovation programme
(grant~agreement~No.~850956).

\subsection*{Use of AI tools}
We used OpenAI Codex to help draft and revise
the manuscript, prepare figures, and check parts of the proofs.
ChatGPT provided nontrivial assistance in
developing the proofs in Part~II.
All arguments have been verified by us, and we take full responsibility for the content of this paper.

\begingroup
\linespread{0.93}
\small
\tableofcontents
\endgroup

\section{Preliminaries}\label{sec:pre}
We first introduce the test functions for counting eigenvalues near
$\frac{1}{4}$ and estimate their Fourier transforms. The Selberg trace formula
expresses the smoothed count as a sum over closed geodesics and an
integral. We use Laplace inversion to represent the weight of each
geodesic. We then prove uniform estimates for Weil--Petersson volumes.
Finally, we describe how orthogeodesics, shear coordinates and ribbon
graphs enter the calculation.

\subsection{Test functions and Fourier estimates}\label{sec:test-functions}
We normalize the Fourier transform and its inverse by
\[
 \widehat H\paren{t}=\frac{1}{2\pi}\int_\R H\paren{v}e^{-ivt}\dd v,\qquad
 \check f\paren{v}=\int_\R f\paren{t}e^{ivt}\dd t.
\]
Our test functions are finite real linear combinations of entire
functions $Q$ that are nonnegative on $\R$ and satisfy, for some
constants $c,C>0$,
\begin{equation}\label{eq:test}
 Q\paren{-\infty}=0,\qquad
 \abs{Q'\paren{X+iY}}\le C\exp\braces{-c\abs{X}^{\frac{4}{3}}+C\abs{Y}^{\frac{4}{3}}},\quad X,Y\in\R.
\end{equation}
Integrating $Q'$ from $-\infty$ to $X$ and then vertically to $X+iY$ gives
\begin{subequations}
\begin{align}
 \sup_{X\in\R}\abs{Q\paren{X+iY}}&\le C'\exp\paren{C'\abs{Y}^{\frac{4}{3}}},\qquad Y\in\R,\label{eq:Qglobal}\\
 \abs{Q\paren{X+iY}}&\le C'\exp\braces{-c'\abs{X}^{\frac{4}{3}}+C'\abs{Y}^{\frac{4}{3}}},
 \qquad X\le0,\quad Y\in\R.\label{eq:negative}
\end{align}
\end{subequations}
By \eqref{eq:test}, \eqref{eq:Qglobal} and the product rule, this class is closed under multiplication.

For the approximation of the step function in \rs{positive}, set
\begin{equation}\label{eq:step-kernel}
 V\paren{t}=\frac{1}{2\pi}\int_\R e^{-u^4-iut}\dd u,\qquad
 K\paren{t}=\frac{V\paren{t}^2}{\int_\R V\paren{y}^2\dd y},\qquad K_s\paren{t}=sK\paren{st}\quad(s>0).
\end{equation}
Since $u\mapsto e^{-u^4}$ is real and even, its Fourier
transform $V$ is real and even on $\R$. Thus $K$ is an even
probability density. Let $F_K\paren{x}=\int_{-\infty}^x K\paren{y}\dd y$.

To verify \eqref{eq:test} for $K$ and $F_K$, let $z=x+iy$ and
$b=\delta\operatorname{sgn}\paren{x}\abs{x}^{\frac{1}{3}}$. In the integral for $V\paren{z}$
we shift the contour to $\R-ib$. The integrand is entire and decays
rapidly in every fixed horizontal strip. Using
$\Re\paren{\paren{u-ib}^4}\ge \frac{u^4}{2}-Cb^4$ and $\abs{uy}\le \frac{u^4}{4}+C\abs{y}^{\frac{4}{3}}$, we obtain
\[
 \begin{aligned}
 \Re\paren{-\paren{u-ib}^4-i\paren{u-ib}z}
   &=-\Re\paren{\paren{u-ib}^4}+uy-bx\\
   &\le -\frac{u^4}{4}-\paren{\delta-C\delta^4}\abs{x}^{\frac{4}{3}}+C\abs{y}^{\frac{4}{3}}.
 \end{aligned}
\]
Choose $\delta>0$ so small that $C\delta^4\le\frac{\delta}{2}$.
Differentiating $V$ under the integral provides only the factor
$\paren{-i\paren{u-ib}}^j$. Applying the product rule to $K$ in
\eqref{eq:step-kernel} gives, for each fixed $j\ge0$,
\begin{equation}\label{eq:kernel-decay}
 \abs{V^{(j)}(x+iy)}+\abs{K^{(j)}(x+iy)}
 \le C_j\exp\braces{-c_j\abs{x}^{\frac{4}{3}}+C_j\abs{y}^{\frac{4}{3}}}.
\end{equation}
Since $F_K$
extends to an entire function with $F_K'=K$, both $K$ and $F_K$
are nonnegative test functions. For fixed $s>0$ and $h\in\R$, the
same holds for $K_s\paren{x-h}$ and $F_K\paren{s\paren{x-h}}$.

For a fixed test function $Q$, set $H\paren{v}=Q\paren{-v^2}$ and $f=\widehat H$.
With $L$ as in \eqref{eq:scale}, the Laplace integral \eqref{eq:euler}
for the geodesic weight $w_g$ uses the derivative
\begin{equation}\label{eq:mg-def}
 M_g\paren{h}=\frac{\mathrm d}{\mathrm d h}Q\paren{L^2h^2}=2L^2h\,Q'\paren{L^2h^2}.
\end{equation}

\begin{lem}\label{lem:source}
\begin{samepage}
Let $\alpha=\frac{8}{3}$ and $p=\frac{8}{5}$. There are constants $c,C>0$
and, for each integer $j\ge0$, constants $c_j,C_j>0$ such that for all
$x,y,t\in\R$,
\begin{subequations}
\setlength{\belowdisplayskip}{0pt}
\setlength{\belowdisplayshortskip}{0pt}
\begin{align}
 \abs{H\paren{x+iy}}&\le C\exp\paren{C\abs{y}^\alpha-c\abs{x}^\alpha},\label{eq:H}\\
 \abs{f^{\paren{j}}\paren{t}}&\le C_j e^{-c_j\abs{t}^p},\label{eq:fdecay}
\end{align}
\end{subequations}
\begin{subequations}
\setlength{\abovedisplayskip}{\jot}
\setlength{\abovedisplayshortskip}{\jot}
\begin{align}
 \abs{M_g\paren{x+iy}}&\le CL\exp\braces{C\paren{1+L\abs{x}}^\alpha-c\paren{L\abs{y}}^\alpha},\label{eq:mg-y}\\
 \abs{M_g\paren{x+iy}}&\le CL\exp\braces{C\paren{1+L\abs{y}}^\alpha-c\paren{L\abs{x}}^\alpha}.\label{eq:mg-x}
\end{align}
\end{subequations}
\end{samepage}
\end{lem}
\begin{proof}
Let $A\ge2$. For $\abs{x}\ge A\abs{y}$, \eqref{eq:negative} gives
\[
 \abs{H\paren{x+iy}}=\abs{Q\paren{y^2-x^2-2ixy}}
 \le C\exp\braces{-c\paren{x^2-y^2}^{\frac{4}{3}}+C\abs{2xy}^{\frac{4}{3}}}.
\]
Since $x^2-y^2\ge \frac{3x^2}{4}$ and $\abs{2xy}\le \frac{2x^2}{A}$, we obtain
$\abs{H\paren{x+iy}}\le Ce^{-c_A\abs{x}^\alpha}$, where
$c_A=c\paren{\frac{3}{4}}^{\frac{4}{3}}-C\paren{\frac{2}{A}}^{\frac{4}{3}}$. Fix $A$ large enough that $c_A>0$.
For $\abs{x}<A\abs{y}$, \eqref{eq:Qglobal} with $Y=-2xy$ gives
$\abs{H\paren{x+iy}}\le C\exp\paren{C_A\abs{y}^\alpha}$, which yields \eqref{eq:H}
after increasing $C_A$.

In particular, $H$ decays rapidly in every fixed horizontal strip.
We may therefore differentiate the Fourier integral $j$ times
and shift the contour to $\R-is\operatorname{sgn}\paren{t}$ for any $s\ge0$.
On this line $\abs{e^{-ivt}}=e^{-s\abs{t}}$, so
\[
 \abs{f^{\paren{j}}\paren{t}}\le C e^{Cs^\alpha-s\abs{t}}
 \int_\R \paren{\abs{u}+s}^j e^{-c\abs{u}^\alpha}\dd u
 \le C_j\paren{1+s}^j e^{Cs^\alpha-s\abs{t}}.
\]
Take $s=\delta \abs{t}^{\frac{1}{\alpha-1}}$ with $\delta>0$ so small that
$C\delta^\alpha\le\frac{\delta}{2}$. Since $p=\frac{\alpha}{\alpha-1}$, we have
$Cs^\alpha-s\abs{t}\le-\frac{\delta\abs{t}^p}{2}$. Absorbing $\paren{1+s}^j$ into the
exponential decay term gives \eqref{eq:fdecay}.

Finally, let $u=Lx$ and $v=Ly$. Use \eqref{eq:test} with $X=u^2-v^2$
and $Y=2uv$ in \eqref{eq:mg-def} to obtain
\begin{subequations}
\begin{equation}\label{eq:mg-raw}
 \abs{M_g\paren{x+iy}}\le CL\sqrt{u^2+v^2}
 \exp\braces{-c\abs{u^2-v^2}^{\frac{4}{3}}+C\abs{2uv}^{\frac{4}{3}}}.
\end{equation}
The bound \eqref{eq:mg-raw} is symmetric in $u$ and $v$. To prove \eqref{eq:mg-y},
we use $v^2\le \abs{u^2-v^2}+u^2$ and Young's inequality to obtain
\[
 \abs{u^2-v^2}^{\frac{4}{3}}\ge 2^{-\frac{1}{3}}\abs{v}^\alpha-\abs{u}^\alpha,
 \qquad
 \abs{2uv}^{\frac{4}{3}}\le\varepsilon \abs{v}^\alpha+C_\varepsilon \abs{u}^\alpha
\]
for every $\varepsilon>0$. Hence
\begin{equation}\label{eq:mg-exponent}
 -c\abs{u^2-v^2}^{\frac{4}{3}}+C\abs{2uv}^{\frac{4}{3}}
 \le \paren{c+CC_\varepsilon}\abs{u}^\alpha
     +\paren{C\varepsilon-2^{-\frac{1}{3}}c}\abs{v}^\alpha.
\end{equation}
\end{subequations}
Choose $\varepsilon>0$ so that $C\varepsilon<2^{-1/3}c$.
Use \eqref{eq:mg-exponent} in \eqref{eq:mg-raw} and absorb $\sqrt{u^2+v^2}$
into the exponential. Taking $u=Lx$ and $v=Ly$ gives \eqref{eq:mg-y}.
Interchanging $u$ and $v$ gives \eqref{eq:mg-x}.
\end{proof}

\begin{rem}\label{rem:exponents}
The factor $e^{-u^4}$ in \eqref{eq:step-kernel} gives the power $\frac{4}{3}$
in \eqref{eq:test}. The substitution $v\mapsto -v^2$ doubles this power
to $\alpha=\frac{8}{3}$, and shifting the contour in the Fourier integral
gives the conjugate exponent $p=\frac{\alpha}{\alpha-1}=\frac{8}{5}$.
For $1<\alpha<3$ (equivalently, $p>\frac{3}{2}$), we have
$\log\paren{g/R}\asymp\log g$ for the cutoff $R$ in \eqref{eq:cutoff-R}.
The decay from $3/\alpha-1>0$ allows us to sum over the expansion order $s$
in Lemma~\ref{lem:simple} and over $m$ and $s$ in Corollary~\ref{prop:mainest}.
\end{rem}

\subsection{The trace formula}\label{sec:trace}
Write $\lambda_j=\frac{1}{4}+r_j^2$ and set $h_g\paren{v}=H\paren{Lv}$.
By \eqref{eq:scale},
$h_g(r_j)=H(Lr_j)=Q(-L^2r_j^2)=Q(L^2(\tfrac14-\lambda_j))=Q(\tau_j)$.
The Fourier transform of $h_g$ is
\begin{equation}\label{eq:scaled-fourier}
 f_g\paren{t}=\widehat h_g\paren{t}
 =\frac{1}{2\pi}\int_\R H\paren{Lv}e^{-ivt}\dd v
 =\frac{1}{L}f\paren{\frac{t}{L}}.
\end{equation}

Let $\mathcal P\paren{X}$ be the set of oriented primitive closed geodesics
on $X$, including its boundary geodesics when $X$ has geodesic
boundary. For $\eta\in\mathcal P\paren{X}$ and $k\ge1$, let
$\gamma=\eta^k$ be the $k$-th iteration of $\eta$, so that
$\ell\paren{\gamma}=k\ell_\eta$.

For $t>0$ set
\begin{subequations}
\begin{equation}\label{eq:wg}
 w_g\paren{t}=\frac{t f_g\paren{t}}{2\sinh\paren{\frac{t}{2}}}
       =\frac{t}{2L\sinh\paren{\frac{t}{2}}}f\paren{\frac{t}{L}}.
\end{equation}
For $\ell=\ell_\eta$ the weight of $\eta^k$ in the trace formula is
\begin{equation}\label{eq:iterate-weight}
 \frac{w_g(k\ell)}{k}=\frac{\ell f_g(k\ell)}{2\sinh(k\ell/2)}.
\end{equation}
\end{subequations}
The function $h_g$ is even and entire. By \eqref{eq:H} in Lemma~\ref{lem:source},
it decays rapidly in every fixed horizontal strip, so the Selberg
trace formula~\cite{selberg} applies. Moving the contribution
$h_g\paren{\frac{i}{2}}$ of the constant eigenfunction to the right-hand side gives
\begin{equation}\label{eq:trace}
 \sum_{j\ge1}h_g\paren{r_j}
 =\paren{g-1}\int_\R v\tanh\paren{\pi v} h_g\paren{v}\dd v-h_g\paren{\frac{i}{2}}
  +\sum_{\eta\in\mathcal P\paren{X}}\sum_{k\ge1}\frac{w_g\paren{k\ell_\eta}}{k}.
\end{equation}

To average the trace formula over $\mathcal M_g$, we use two estimates
for a compact hyperbolic surface $Y$ with or without geodesic boundary.
For an absolute constant $C$,
\begin{subequations}
\begin{equation}\label{eq:primitive-count}
 \#\braces{\eta\in\mathcal P\paren{Y}:\ell_\eta\le T}
 \le C\abs{\chi\paren{Y}}e^T,\qquad T\ge0.
\end{equation}
By Buser~\cite[Theorem~4.2.2]{buser}, every nonsimple $\eta\in\mathcal P\paren{Y}$ satisfies
\begin{equation}\label{eq:nonsimple-length}
 \ell_\eta\ge 4\operatorname{arcsinh}\paren{1}.
\end{equation}
\end{subequations}
To prove \eqref{eq:primitive-count}, first suppose $Y$ is closed of genus $g$.
Buser~\cite[Lemma~6.6.4]{buser} gives the bound for
$2\operatorname{arcsinh}\paren{1}<\ell_\eta\le T$. By \eqref{eq:nonsimple-length}
and the collar lemma~\cite[Theorem~4.1.6]{buser}, at most $6g-6$ oriented
primitive closed geodesics have length at most $2\operatorname{arcsinh}\paren{1}$.
If $\partial Y\ne\varnothing$, we apply the closed case to the double
of $Y$, which has genus $1-\chi\paren{Y}$. Every primitive closed
geodesic on $Y$ remains primitive in the double.

Consider the double sum on the right-hand side of \eqref{eq:trace}.
For fixed $g$, applying \eqref{eq:fdecay} in Lemma~\ref{lem:source}
to $f(t/L)$ in \eqref{eq:wg} gives, since $p>1$,
\begin{subequations}
\begin{equation}\label{eq:weight-fixed}
 \abs{w_g(t)}\le \frac{C_Q}{L}e^{-c_Q(t/L)^p}
 \le C_{Q,g}e^{-3t},\qquad t>0 .
\end{equation}
For $\ell_\eta\ge1$, \eqref{eq:weight-fixed} and \eqref{eq:primitive-count} give
\[
 \sup_{X\in\mathcal M_g}
 \sum_{\substack{\eta\in\mathcal P\paren{X}\\\ell_\eta\ge1}}
 \sum_{k\ge1}\frac{\abs{w_g\paren{k\ell_\eta}}}{k}<\infty.
\]
For $\ell=\ell_\eta<1$, $\eta$ is simple by \eqref{eq:nonsimple-length}.
Using $\norm{f_g}_\infty\ll_Q L^{-1}$ from \eqref{eq:scaled-fourier}
in \eqref{eq:iterate-weight} and splitting at $k\ell=1$ gives
\begin{equation}\label{eq:short-iterate-weight}
 \sum_{k\ge1}\frac{\abs{w_g(k\ell)}}{k}
 \ll_Q\frac1L\paren{\sum_{k\le1/\ell}\frac1k
             +\ell\sum_{k>1/\ell}e^{-k\ell/2}}
 \ll\frac{1+\abs{\log\ell}}{L}.
\end{equation}
\end{subequations}
By Mirzakhani's integration formula \cite[Theorem~7.1]{mir}, we integrate
\eqref{eq:short-iterate-weight} against a bounded multiple of $\ell\dd\ell$.
Since $\ell(1+|\log\ell|)$ is integrable at zero, combining the two ranges gives
\[
 \E_g^{\mathrm{WP}}\bracket{
 \sum_{\eta\in\mathcal P\paren{X}}\sum_{k\ge1}
 \frac{\abs{w_g\paren{k\ell_\eta}}}{k}}<\infty.
\]
If $Q\ge0$ on $\R$, then $h_g\paren{r_j}=Q\paren{\tau_j}\ge0$, so
the trace formula gives $\E_g^{\mathrm{WP}}\sum_{j\ge1}\abs{h_g\paren{r_j}}<\infty$.
For general $Q$, this follows by the triangle inequality.
In the identity term of \eqref{eq:trace}, substitute $v=u/L$.
Since $\abs{\tanh x}\le\abs x$, the integrand is bounded in absolute
value by $\frac{u^2}{\pi}\abs{H\paren{u}}$. Now \eqref{eq:identity-density}
and dominated convergence give the term
$\frac{1}{\pi}\int_\R u^2 H\paren{u}\dd u$ in \eqref{eq:J}.

We now express the geodesic weight $w_g$ in terms of $M_g$.
By \eqref{eq:fdecay} in Lemma~\ref{lem:source}, Fourier inversion gives, for $h\in\mathbb C$,
\begin{equation}\label{eq:q-transform}
 Q\paren{L^2h^2}=h_g\paren{-ih}=\check f_g\paren{-ih}
 =\int_\R f_g\paren{t}e^{ht}\dd t.
\end{equation}
Differentiate \eqref{eq:q-transform} in $h$ to recover the factor $t$
in \eqref{eq:wg}. By \eqref{eq:mg-def},
\begin{equation}\label{eq:mg-transform}
 M_g\paren{h}=\int_\R t f_g\paren{t}e^{ht}\dd t.
\end{equation}
Applying bilateral Laplace inversion to \eqref{eq:mg-transform} gives
\begin{equation}\label{eq:laplace-inv}
 t f_g\paren{t}=\frac{1}{2\pi i}\int_{\Re h=\frac{5}{2}}
 M_g\paren{h}e^{-ht}\dd h,\qquad t\in\R.
\end{equation}
We orient all vertical lines upwards. Take $t=0$ in \eqref{eq:laplace-inv} to get
\begin{equation}\label{eq:sub}
 \int_{\Re h=\frac{5}{2}} M_g\paren{h}\dd h=0.
\end{equation}
For $t>0$, substitute \eqref{eq:laplace-inv} into \eqref{eq:wg} and set
$z=h+\frac{1}{2}$. Since $2\sinh\paren{\frac{t}{2}}=e^{t/2}\paren{1-e^{-t}}$,
\[
 w_g\paren{t}=\frac{1}{2\pi i}\int_{\Re z=3} M_g\paren{z-\frac{1}{2}}
 \frac{e^{-zt}}{1-e^{-t}}\dd z.
\]
By \eqref{eq:sub} we may subtract $e^{-3t}$ in the numerator to obtain
\begin{equation}\label{eq:euler}
 w_g\paren{t}=\frac{1}{2\pi i}\int_{\Re z=3} M_g\paren{z-\frac{1}{2}}
 \frac{e^{-zt}-e^{-3t}}{1-e^{-t}}\dd z.
\end{equation}
For fixed $z$, the quotient tends to $3-z$ as $t\to0$.
This allows us to integrate over the length of a short
boundary geodesic even when the measure is $\dd\ell$.

\subsection{Weil--Petersson volumes}\label{sec:wp}
In Sections~\ref{sec:nonsep} and~\ref{sec:dt} we integrate a Weil--Petersson (WP) volume
with one factor of length for each boundary component. We expand this
weight with bounds uniform in the number of boundary components and
the order of truncation.

\step{Volume polynomials and intersection numbers}
For $2g-2+n>0$, let $\mathcal M_{g,n}\paren{\mathbf x}$ be the moduli space
of hyperbolic surfaces of genus $g$ with $n$ labeled geodesic boundaries
of lengths $x_1,\ldots,x_n$, where $x_i=0$ denotes a cusp.
We use the WP form $\omega_{\mathrm{WP}}=\sum_\delta\dd\ell_\delta\wedge\dd\tau_\delta$
in Fenchel--Nielsen coordinates \cite[Theorem~1.4]{mondello}.
For fixed boundary lengths $\mathbf x$, the WP volume form and the total volume are
\[
 \dWP_{g,n,\mathbf x}(S)
 =\frac{\wedge^{3g-3+n}\omega_{\mathrm{WP}}}{(3g-3+n)!},
 \qquad
 V_{g,n}\paren{\mathbf x}
 =\int_{\mathcal M_{g,n}\paren{\mathbf x}}\dWP_{g,n,\mathbf x}(S).
\]
When the lengths vary we use
$\dWP_{g,n}(\mathbf x,S)=\dWP_{g,n,\mathbf x}(S)\dd\mathbf x$ with
$\dd\mathbf x=\prod_{f=1}^n\dd x_f$ as in \cite[Lemma~5.6]{amI}.
We write $V_{g,n}=V_{g,n}\paren{\mathbf0}$ and $V_g=V_{g,0}$.
For $n\ge1$, Mirzakhani \cite[Theorem~1.1]{mir} proved that
$V_{g,n}\paren{\mathbf x}$ is a polynomial of total degree $3g-3+n$
in $x_1^2,\ldots,x_n^2$. In the orbifold normalization, the initial
volumes are $V_{0,3}\paren{x,y,z}=1$ and
$V_{1,1}\paren{x}=\frac{4\pi^2+x^2}{48}$.

For $\mathbf d=\paren{d_1,\ldots,d_n}\in\Z_{\ge0}^n$, let
$\abs{\mathbf d}=\sum_{i=1}^n d_i$ and $d_0=3g-3+n-\abs{\mathbf d}$.
On the moduli space $\overline{\mathcal M}_{g,n}$ of stable curves
write $\psi_i$ for the first Chern class of the cotangent line at
the $i$-th marking. Set
\[
 A_{g,n}(\mathbf d)=\bracket{\tau_{d_1}\cdots\tau_{d_n}}_{g,n}
 =\frac{\prod_{i=1}^n 2^{2d_i}\paren{2d_i+1}!!}{d_0!}
       \int_{\overline{\mathcal M}_{g,n}}\psi_1^{d_1}\cdots\psi_n^{d_n}\,
                                      \omega_{\mathrm{WP}}^{d_0},
\]
taking this number to be zero for unstable types or if any of
$g,d_0,\ldots,d_n$ is negative. For stable types,
$\bracket{\tau_0^n}_{g,n}=V_{g,n}$. Mirzakhani's volume formula
\cite{mir,mirvol} is
\begin{subequations}
\begin{equation}\label{eq:vol}
 \frac{V_{g,n}\paren{\mathbf x}}{V_{g,n}}
     =\sum_{\mathbf d\ge0} c_{g,n}\paren{\mathbf d}
               \prod_{i=1}^n\frac{\paren{\frac{x_i}{2}}^{2d_i}}{\paren{2d_i+1}!},\qquad
          c_{g,n}\paren{\mathbf d}=\frac{A_{g,n}(\mathbf d)}{V_{g,n}}.
\end{equation}

For $P$ of at most polynomial growth on $\Z_{\ge0}^b$, set
\begin{equation}\label{eq:Wgen}
 W[P](\mathbf x)=\sum_{\mathbf d\ge0} P(\mathbf d)
   \prod_{f=1}^b\frac{x_f(x_f/2)^{2d_f}}{(2d_f+1)!},
 \qquad W[1](\mathbf x)=\prod_{f=1}^b 2\sinh(x_f/2).
\end{equation}
\end{subequations}
For $b=n$ and $P=c_{g,n}$, \eqref{eq:Wgen} multiplies the volume
ratio in \eqref{eq:vol} by $\prod_{i=1}^n x_i$.

\step{Volume estimates}
There is an absolute constant $C>1$ such that, for $q=2g-2+n>0$,
\begin{equation}\label{eq:zero}
 C^{-n-1}U_q\le V_{g,n}\le C U_q,\qquad
 U_q=\frac{\paren{4\pi^2}^{q-1}\paren{q-1}!}{\sqrt q}.
\end{equation}
For $n=o\paren{\sqrt g}$, Mirzakhani and Zograf \cite[Theorem~1.8]{mz}
proved that, as $g\to\infty$,
\begin{equation}\label{eq:fewmarks}
 V_{g,n}=\frac{c_{\mathrm{WP}}}{\sqrt{g}}\,\paren{4\pi^2}^{2g-3+n}\paren{2g-3+n}!
       \paren{1+O\paren{\frac{1+n^2}{g}}},
\end{equation}
where $c_{\mathrm{WP}}>0$ is a universal constant.
Combining Mirzakhani's inequalities \cite[Lemma~3.2, (3.8)--(3.9)]{mirgrowth}
with \eqref{eq:fewmarks} for fixed $n$ gives \eqref{eq:zero}.

Let $\shc\paren{t}=\frac{\sinh t}{t}$ for $t\ne0$ and $\shc\paren{0}=1$.
For $g\ge1$, Nie, Wu and Xue \cite[Lemma~22]{nwx} proved that
for some $c\paren{n}>0$ and all boundary lengths,
\begin{equation}\label{eq:upperV}
 \paren{1-\frac{c\paren{n}}{g}\sum_{i=1}^n x_i^2}
 \prod_{i=1}^n \shc\paren{\frac{x_i}{2}}
 \le \frac{V_{g,n}\paren{\mathbf x}}{V_{g,n}}
 \le \prod_{i=1}^n \shc\paren{\frac{x_i}{2}}.
\end{equation}
The upper bound also holds for $g=0$.
For $n=o\paren{\sqrt g}$, He, Wu and Xue \cite[Lemma~4.10]{hwx} show that
one may take $c\paren{n}=Cn$ with $C$ absolute.
We extend this linear dependence on $n$ to arbitrary $n$ in
\eqref{eq:volerror} of Corollary~\ref{cor:fixedb}.

\step{Mirzakhani's recursion formula}
Let $a_{-1}=0$, $a_0=\frac{1}{2}$ and
$a_\ell=\paren{1-2^{1-2\ell}}\zeta\paren{2\ell}$ for $\ell\ge1$.
Mirzakhani and Zograf \cite[Lemma~2.1(i)--(ii)]{mz} show that
$a_\ell\to1$ and $a_\ell-a_{\ell-1}\asymp 4^{-\ell}$.

We recover $A_{g,n}(\mathbf d)$ from $A_{g,n}(\mathbf0)=V_{g,n}$
by taking successive differences in the degrees. By symmetry it
suffices to take the difference in the first coordinate.
For $n\ge1$, $2g-2+n\ge2$ and $\mathbf d\in\Z_{\ge0}^n$,
we apply Mirzakhani's recursion \cite[(3.2)--(3.4)]{mirgrowth} at $d_1$
and $d_1+1$. Replacing $\ell$ by $\ell-1$ in the second formula and
subtracting it from the first gives
\begin{align}
 &A_{g,n}(\mathbf d)-A_{g,n}(\mathbf d+\mathbf e_1)\notag\\*
 ={}& 8\sum_{j=2}^n\paren{2d_j+1}\sum_{\ell=0}^{d_0}\paren{a_\ell-a_{\ell-1}}
   \bracket{\tau_{d_1+d_j+\ell-1}\prod\nolimits_{i\ne1,j}\tau_{d_i}}_{g,n-1}\notag\\*
 &\quad +16\sum_{\ell=0}^{d_0}\paren{a_\ell-a_{\ell-1}}
   \sum_{k_1+k_2=d_1+\ell-2}
   \bracket{\tau_{k_1}\tau_{k_2}\prod\nolimits_{i=2}^n\tau_{d_i}}_{g-1,n+1}
   \label{eq:diff}\\*
 &\quad +16\sum_{\substack{g_1+g_2=g\\I\sqcup J=\braces{2,\ldots,n}}}
       \sum_{\ell=0}^{d_0}\paren{a_\ell-a_{\ell-1}}
       \sum_{k_1+k_2=d_1+\ell-2}
       \bracket{\tau_{k_1}\prod\nolimits_{i\in I}\tau_{d_i}}_{g_1,\abs{I}+1}
       \bracket{\tau_{k_2}\prod\nolimits_{i\in J}\tau_{d_i}}_{g_2,\abs{J}+1}.\notag
\end{align}
Here $\mathbf e_i$ is the $i$-th coordinate vector, $k_1,k_2\ge0$
and the partitions $\paren{I,J}$ are ordered. We call the three
sums the merger, nonseparating and separating terms, respectively.
All terms are nonnegative, so $A_{g,n}$ is nonincreasing in each coordinate.
Together with the two initial volumes this gives
\begin{equation}\label{eq:intersection-bound}
 0\le A_{g,n}(\mathbf d)\le A_{g,n}(\mathbf0)=V_{g,n}
 \qquad(2g-2+n>0).
\end{equation}

\step{Truncating the volume expansion}
Mirzakhani and Zograf \cite[Theorem~4.1]{mz} obtained asymptotic
expansions for volume ratios. 
He, Hide, Macera, Thomas, Wu and Zhang \cite[Corollary~2.7]{six}
give related expansions for volume ratios, allowing both cusps and
geodesic boundaries in the numerator and only cusps in the denominator.
We allow the number of boundary components $n$ and the truncation
order $R$ to grow simultaneously. We group the terms of the recursion
by the total decrease $s$ in $2g-2+n$ along the branch we expand.
At order $s$ we keep the volume ratios
\[
 \frac{V_{g',n'}}{V_{g,n}},\qquad 2g'-2+n'=2g-2+n-s,
\]
in $F_{g,n,s}$. Thus the coefficients may depend on $g$, but the
bounds are uniform in $g$.

\pagebreak[2]
\begin{samepage}
\begin{prop}
Fix a rule for ordering the markings independently of their degrees.\label{prop:wp}
There are functions $F_{g,n,s}$, with $F_{g,n,0}=1$, such that for
each $\sigma>0$ the following bounds hold with $C=C_\sigma$ for
$n\ge1$, integers $1\le R\le\frac{2g-2+n}{8}$ and $\mathbf d\in\Z_{\ge0}^n$.
\begin{subequations}
\begin{align}
 \abs{F_{g,n,s}\paren{\mathbf d}}&\le C^{n+s+1}\paren{n+s}^s e^{\sigma\abs{\mathbf d}},\qquad 0\le s<R,
 \label{eq:wpcoeff}\\
 \abs{c_{g,n}\paren{\mathbf d}-\sum_{0\le s<R}
 \frac{F_{g,n,s}\paren{\mathbf d}}{\paren{2g-2+n}^s}}
     &\le C^{n+R+1}\paren{\frac{n+R}{2g-2+n}}^R e^{\sigma\abs{\mathbf d}}.
 \label{eq:external}
\end{align}
\end{subequations}
\end{prop}
\end{samepage}

\step{Expansion by successive differences}
Use the order in Proposition~\ref{prop:wp} on each component and put
\[
 \mathbf d^{(i,x)}=(d_1,\ldots,d_{i-1},x,0,\ldots,0).
\]
Increasing one coordinate at a time gives
\begin{equation}\label{eq:degree-path}
 V_{g,n}-A_{g,n}(\mathbf d)
 =\sum_{i=1}^n\sum_{x=0}^{d_i-1}
 \big(A_{g,n}(\mathbf d^{(i,x)})
     -A_{g,n}(\mathbf d^{(i,x)}+\mathbf e_i)\big).
\end{equation}
In each difference apply \eqref{eq:diff} with marking $i$ first.
The path from $\mathbf0$ to $\mathbf d$ visits each total degree
$0\le t<\abs{\mathbf d}$ once before an increment.

At a factor of type $(g',n')$ write $H=2g'-2+n'$ and let $q$ be
the decrease in $H$ on the component we continue to expand. For the
merger and nonseparating terms the new types are $(g',n'-1)$ and
$(g'-1,n'+1)$, respectively, so $q=1$ in both cases.
In a separating term continue on the component with larger absolute
Euler characteristic, taking the first in case of a tie. Keep the
intersection number on the other component unchanged. If this
component has genus $g_0$, $s_0$ old markings and one node, then
\[
 H_{\rm small}=2g_0-2+(s_0+1)=q-1,\qquad
 H_{\rm large}=H-q,\qquad q=2g_0+s_0,\qquad
 2\le q\le\frac{H+1}{2}.
\]

To define $\mathcal L_q f$ for a family $f_{g',n'}(\mathbf d)$,
first extend the sums in \eqref{eq:diff} to all $\ell\ge0$.
Indeed, at total degree $t$ the new degrees sum to $t+\ell-1$
in a merger and to $t+\ell-2$ in the other two cases. The dimensions
drop by one and two, respectively, counting both components in the
separating case. Thus all terms with $\ell>3g'-3+n'-t$ vanish
before the replacement.
Now sum the terms of decrease $q$ along the path, replacing the
intersection number on the selected component by $f$ at its new
type and degrees. Omit unstable types and negative indices, but
impose no dimension cutoff on $f$. For example, merging markings
of degrees $x,y$ with the other degrees $\mathbf z$ fixed contributes
to $\mathcal L_1 f$ the sum
\[
 8(2y+1)\sum_{\substack{\ell\ge0\\ x+y+\ell\ge1}}
 (a_\ell-a_{\ell-1}) f_{g',n'-1}(x+y+\ell-1,\mathbf z),
\]
where $x$ is the coordinate being increased. Regard $V_{g',n'}$
as a constant function of the degrees. Substituting \eqref{eq:diff}
into \eqref{eq:degree-path} at type $(g',n')$ and grouping by $q$ gives
\begin{equation}\label{eq:wp-iteration}
 A_{g',n'}(\mathbf d)=V_{g',n'}-\sum_{q\ge1}
    (\mathcal L_q A)_{g',n'}(\mathbf d)
 \qquad(n'\ge1,\ H\ge2).
\end{equation}

Write $H_0=2g-2+n$. After a total decrease $j$ we have $H=H_0-j$
and $n'\le n+j$. To estimate the iterates of \eqref{eq:wp-iteration},
fix $0<\sigma<\log4$ and $1\le s\le R\le H_0/8$. Put
\[
 \sigma_j=\sigma\paren{1-\frac{j}{2s}},\qquad
 \norm f_j=\sup_{g',n',\mathbf d}
   \abs{f_{g',n'}(\mathbf d)}e^{-\sigma_j|\mathbf d|},
 \qquad 0\le j\le s,
\]
where the supremum runs over the types reached at $H=H_0-j$
and all nonnegative degrees. For the coefficient of order $s<R$ we
stop at total decrease $s$. For the error we take $s=R$ and sum
over all last steps with $j+q\ge R$.

\begin{lem}\label{lem:wp-step}
For $0\le j<s$, let $h=s-j$ and $H=H_0-j$.
For any family $f$ with finite norms,
\begin{subequations}
\begin{align}
 \norm{\mathcal L_q f}_j
 &\le\bracket{C_\sigma(n+s)}^q\norm f_{j+q},
 \qquad 1\le q\le h,\label{eq:recurbound}\\
 \norm{\sum_{q\ge h}\mathcal L_q A}_j
 &\le C_\sigma^{n+s+1}U_H\paren{\frac{n+s}{H}}^h.
 \label{eq:wp-terminal}
\end{align}
\end{subequations}
\end{lem}
\begin{proof}
For $q=1$ in \eqref{eq:recurbound}, the merger coefficients $2y+1$ at degree $t$ sum to at
most $2t+n'$ and there are at most $t+\ell+1$ pairs $(k_1,k_2)$
in the nonseparating term. The new degree is at most $t+\ell$.
Since $\sum_{\ell\ge0}(1+\ell)(a_\ell-a_{\ell-1})e^{\sigma\ell}<\infty$,
summing first in $\ell$ gives
\begin{align*}
 e^{-\sigma_j|\mathbf d|}\abs{(\mathcal L_1 f)_{g',n'}(\mathbf d)}
 &\le C_\sigma\norm f_{j+1}e^{-\sigma_j|\mathbf d|}
       \sum_{0\le t<|\mathbf d|}(t+n'+1)e^{\sigma_{j+1}t}\\
 &\le C'_\sigma\norm f_{j+1}(|\mathbf d|+n'+1)
                   e^{-\frac{\sigma|\mathbf d|}{2s}}
 \le C''_\sigma(n+s)\norm f_{j+1}.
\end{align*}

For $2\le q\le h$ there are at most $2q+1$ choices for the degree at the
node on the smaller component, since it is at most $3g_0+s_0-2$.
The degree at the other node is then determined.
By \eqref{eq:intersection-bound} and \eqref{eq:zero}
the intersection number on the smaller component is at most
$V_{g_0,s_0+1}\le C U_{q-1}\le C^q(q-2)!$. For the sum over $\ell$
use $\sum_{\ell\ge0}(a_\ell-a_{\ell-1})e^{\sigma\ell}<\infty$.
Along the path \eqref{eq:degree-path} we have
\[
 e^{-\sigma_j|\mathbf d|}\sum_{0\le t<|\mathbf d|}
 e^{\sigma_{j+q}t}\le\frac{1}{e^{\sigma/2}-1}.
\]
For fixed $q$ the choice of $s_0$ determines $g_0$. Since $n',q\le n+s$,
\[
 (q-2)!\binom{n'-1}{s_0}
 \le (n')^{s_0}q^{(q-2-s_0)_+}\le(n+s)^q
 \qquad(0\le s_0\le q).
\]
Counting the labels and the two possible orders of the components gives
\[
 \norm{\mathcal L_q f}_j
 \le C_\sigma^q(2q+1)(q-2)!
    \sum_{s_0=0}^q\binom{n+j-1}{s_0}\norm f_{j+q}
 \le \bracket{C'_\sigma(n+s)}^q\norm f_{j+q}.
\]
This proves \eqref{eq:recurbound}.

In \eqref{eq:wp-terminal} the term with $q=1$ occurs only if $h=1$.
Then $j+1=s$ and we use $\norm A_s\le C U_{H-1}$ in \eqref{eq:recurbound}.
For $q\ge2$ bound the two intersection numbers by $C U_{q-1}$ and
$C U_{H-q}$ using \eqref{eq:intersection-bound} and \eqref{eq:zero}.
Including the choice of which
component to expand, there are at most $2^{n'}\le2^{n+j}$ assignments
of the old markings. These determine $g_0=(q-s_0)/2$.
The node degree on the smaller component is at most $3g_0+s_0-2\le2q$. Using
\[
 \sup_{\mathbf d}|\mathbf d|e^{-\sigma_j|\mathbf d|}\le C_\sigma,
 \qquad \sum_{\ell\ge0}(a_\ell-a_{\ell-1})=1
\]
in the sums along the path and over $\ell$ gives
\begin{equation}\label{eq:last-step}
 \norm{\sum_{q\ge h}\mathcal L_q A}_j
 \le C_\sigma\1_{\{h=1\}}(n+s)U_{H-1}
   + C_\sigma 2^{n+j}
       \sum_{q=\max(2,h)}^{\lfloor(H+1)/2\rfloor}(2q+1)U_{q-1}U_{H-q}.
\end{equation}
For the separating sum in \eqref{eq:last-step} we use
\[
 \frac{U_{q-1}U_{H-q}}{U_H}
 =\frac{1}{(4\pi^2)^2}\sqrt{\frac{H}{(q-1)(H-q)}}\,
          \frac{1}{q(q-1)\binom{H-1}{q}} .
\]
In this range $H-q\asymp H$ and $\min(q,H-1-q)\ge h$ since
$h=s-j\le H/8\le(H-3)/2$. Hence
\[
 \sum_{q=\max(2,h)}^{\lfloor(H+1)/2\rfloor}
     (2q+1)\frac{U_{q-1}U_{H-q}}{U_H}
 \le C\binom{H-1}{h}^{-1}\sum_{q\ge2}q^{-3/2}
 \le C'\paren{\frac hH}^h,
\]
where we used $\binom{H-1}{h}\ge((H-1)/h)^h$.
Thus the second term in \eqref{eq:last-step} is at most
$C'_\sigma 2^{n+j}U_H(h/H)^h$. For the first term use
$U_{H-1}/U_H\ll H^{-1}$ when $h=1$ to obtain \eqref{eq:wp-terminal}.
\end{proof}

\begin{proof}[Proof of Proposition~\ref{prop:wp}]
It suffices to consider $0<\sigma<\log4$.
For a sequence $\mathbf q=(q_1,\ldots,q_l)$ of positive decreases put
\[
 |\mathbf q|=\sum_{i=1}^l q_i,\qquad
 \mathcal L_{\mathbf q}=\mathcal L_{q_1}\cdots\mathcal L_{q_l},
 \qquad \mathcal L_{\varnothing}=\Id .
\]
Iterate \eqref{eq:wp-iteration} until the total decrease reaches or
exceeds $R$. A tie can occur only at the last step since
$j+(H+1)/2>R$. Lemma~\ref{lem:wp-step} ensures absolute convergence.
Group the volume terms by $s=|\mathbf q|$ to define $F_{g,n,s}$.
In the remaining terms the last decrease $q$ satisfies
$|\mathbf q|<R\le|\mathbf q|+q$. Thus
\begin{subequations}
\begin{align}
 \frac{V_{g,n}}{H_0^s}F_{g,n,s}(\mathbf d)
 &=\sum_{|\mathbf q|=s}(-1)^l
    (\mathcal L_{\mathbf q}V)_{g,n}(\mathbf d),
          \qquad 0\le s<R,\label{eq:path-coeff}\\
 A_{g,n}(\mathbf d)-\sum_{s<R}\frac{V_{g,n}}{H_0^s}F_{g,n,s}(\mathbf d)
 &=\sum_{\substack{|\mathbf q|<R\\ q\ge R-|\mathbf q|}}
 (-1)^{l+1}(\mathcal L_{\mathbf q}\mathcal L_q A)_{g,n}(\mathbf d).
 \label{eq:path}
\end{align}
\end{subequations}
The empty sequence gives $F_{g,n,0}=1$. For $R\ge3$ the sequences
$(1,1)$ and $(2)$ give
\[
 \frac{V_{g,n}}{H_0^2}F_{g,n,2}(\mathbf d)
 =\big((\mathcal L_1^2-\mathcal L_2)V\big)_{g,n}(\mathbf d).
\]

\step{The terms with $1\le s<R$}
By \eqref{eq:zero} and $s\le H_0/8$,
\begin{subequations}
\begin{equation}\label{eq:path-volume}
 \frac{\norm V_s}{V_{g,n}}\le C^{n+2}\frac{U_{H_0-s}}{U_{H_0}}
 =C^{n+2}\sqrt{\frac{H_0}{H_0-s}}\prod_{i=1}^s\frac{1}{4\pi^2(H_0-i)}
 \le\frac{(C')^{n+s+1}}{H_0^s}.
\end{equation}
For each composition $\mathbf q$ of $s$, iterating \eqref{eq:recurbound}
in Lemma~\ref{lem:wp-step} gives
\begin{equation}\label{eq:path-operators}
 \norm{\mathcal L_{\mathbf q}V}_0
 \le\prod_{i=1}^l\bracket{C_\sigma(n+s)}^{q_i}\norm V_s
 =\bracket{C_\sigma(n+s)}^s\norm V_s .
\end{equation}
\end{subequations}
Use \eqref{eq:path-operators} and \eqref{eq:path-volume} in \eqref{eq:path-coeff}.
There are $2^{s-1}$ compositions, so
\[
 e^{-\sigma|\mathbf d|}\abs{F_{g,n,s}(\mathbf d)}
 \le\frac{H_0^s}{V_{g,n}}\,2^{s-1}
      \bracket{C_\sigma(n+s)}^s\norm V_s
 \le (C'_\sigma)^{n+s+1}(n+s)^s .
\]
This proves \eqref{eq:wpcoeff}.

\step{The truncation error}
For each $\mathbf q$ in \eqref{eq:path} put $j=|\mathbf q|$,
$H=H_0-j$ and $h=R-j$. With $s=R$, use \eqref{eq:recurbound} and
\eqref{eq:wp-terminal} in Lemma~\ref{lem:wp-step} for the first $l$ steps
and the last step, respectively.
Since $H\ge7H_0/8$ and $U_H/V_{g,n}\le C^{n+1}(C/H_0)^j$
as in \eqref{eq:path-volume}, we obtain
\[
 \begin{aligned}
 \frac{1}{V_{g,n}}\norm{\mathcal L_{\mathbf q}
          \sum_{q\ge h}\mathcal L_q A}_0
 &\le \frac{\bracket{C_\sigma(n+R)}^j}{V_{g,n}}
       \norm{\sum_{q\ge h}\mathcal L_q A}_j\\
 &\le (C'_\sigma)^{n+R+1}
    \underbrace{\paren{\frac{n+R}{H_0}}^j}_{\text{preceding steps}}
    \underbrace{\paren{\frac{n+R}{H_0}}^{R-j}}_{\text{last step}} .
 \end{aligned}
\]
Divide \eqref{eq:path} by $V_{g,n}$ and use $A_{g,n}/V_{g,n}=c_{g,n}$ from
\eqref{eq:vol}. Summing over the at most $2^R$ sequences $\mathbf q$ and
removing the weight $e^{-\sigma|\mathbf d|}$ gives \eqref{eq:external}.
\end{proof}

\begin{rem}\label{rem:wp-range}
In \eqref{eq:rem-weight} we apply Proposition~\ref{prop:wp} to the
complementary subsurface $B$ of genus $G$ with $b$ boundary components.
With $R$ as in \eqref{eq:cutoff-R},
\[
 m=(2g-2)-(2G-2+b),\qquad 1\le m<R,\qquad
 b\le m+2\le R+1,\qquad R\asymp\frac{g^{8/9}}{\sqrt{\log g}}.
\]
Thus $G\sim g$ and $b$ may grow faster than $\sqrt G$,
while $b+R=o\paren{G}$. For fixed $\sigma>0$, \eqref{eq:external} in
Proposition~\ref{prop:wp} then bounds the remainder by
$\paren{\frac{C_\sigma R}{G}}^R e^{\sigma\abs{\mathbf d}}$.
\end{rem}

\step{The error in the leading term}
In Sections~\ref{sec:nonsep} and~\ref{sec:graphmain} we need a bound linear in $n$
for the error in replacing $c_{g,n}$ by $1$.
We use the first differences in \eqref{eq:diff} directly.

\begin{cor}\label{cor:fixedb}
For $n\ge1$ and $2g-2+n\ge16$, we have
\begin{subequations}
\begin{align}
 0\le1-c_{g,n}\paren{\mathbf d}&\le \frac{Cn}{2g-2+n}\sum_{i=1}^n d_i^2,\label{eq:coefferror}\\
 0\le1-\frac{V_{g,n}\paren{\mathbf x}}{V_{g,n}\prod_i\shc\paren{\frac{x_i}{2}}}
 &\le\frac{Cn}{2g-2+n}\sum_{i=1}^n x_i^2,\label{eq:volerror}
\end{align}
\end{subequations}
where $C$ is an absolute constant.
\end{cor}
\begin{proof}
Write $\Delta_i\paren{\mathbf d}=c_{g,n}\paren{\mathbf d}
-c_{g,n}\paren{\mathbf d+\mathbf e_i}$.
By \eqref{eq:vol}, the upper bound of Mirzakhani and Zograf~\cite[Lemma~5.1(i)]{mz}
with $k=1$ reads
\[
 \Delta_i(\mathbf0)=1-c_{g,n}(\mathbf e_i)
 =1-\frac{\bracket{\tau_1\tau_0^{n-1}}_{g,n}}{V_{g,n}}
 \ll\frac{n}{2g-2+n}.
\]
Since $\Delta_i(\mathbf0)\le1$, it suffices to consider sequences with
$n/(2g-2+n)\to0$, equivalently $n=o(g)$.
For uniformity in this range, see Gatignol and Thomas~\cite[Lemma~3.9(i) and Appendix~A]{gt}.

For $\norm{\mathbf d}_\infty\le k$, we claim that
\[
 0\le\Delta_i\paren{\mathbf d}\ll (k+1)\Delta_i\paren{\mathbf0}.
\]
By symmetry take $i=1$. Use \eqref{eq:intersection-bound} in
\eqref{eq:diff} to bound each intersection number by the corresponding
volume. These volumes occur at $\mathbf d=\mathbf0$
in the merger term with $\ell=1$ and in the nonseparating and separating
terms with $\ell=2$. The factors $2d_j+1$ are at most $2k+1$, and there are at most
$k+\ell+1$ pairs $\paren{k_1,k_2}$ in each inner sum. The claim follows
since $a_\ell-a_{\ell-1}\asymp4^{-\ell}$.

Starting from $\mathbf0$, for $r=1,\ldots,\norm{\mathbf d}_\infty$ in turn,
raise each coordinate with $d_i\ge r$ from $r-1$ to $r$.
At this stage no degree exceeds $r$, so
\[
 0\le 1-c_{g,n}(\mathbf d)
 \le\frac{Cn}{2g-2+n}\sum_{i=1}^n\sum_{r=1}^{d_i}r
 \le\frac{Cn}{2g-2+n}\sum_{i=1}^n d_i^2 .
\]
To pass from \eqref{eq:coefferror} to \eqref{eq:volerror}, set $y=x_i/2$
and use $4d^2\le2d(2d+1)$ as in the proof of
\cite[Lemma~22]{nwx} to obtain
\begin{equation}\label{eq:shc-second-moment}
 \sum_{d\ge0}d^2\frac{y^{2d}}{(2d+1)!}
 \le\frac{y^2}{4}\sum_{d\ge1}\frac{y^{2d-2}}{(2d-1)!}
 =\frac{x_i^2}{16}\shc(y).
\end{equation}
Use \eqref{eq:coefferror} and \eqref{eq:shc-second-moment} in \eqref{eq:vol}
to bound the error in the leading term. We obtain
\[
 \prod_j\shc(x_j/2)-\frac{V_{g,n}(\mathbf x)}{V_{g,n}}
 \le\frac{Cn}{2g-2+n}\sum_i\frac{x_i^2}{16}\prod_j\shc(x_j/2).
\]
Dividing by the product gives \eqref{eq:volerror}.
\end{proof}

\step{The higher order terms}
To sum the terms with $s\ge1$ we express $F_{g,n,s}$ in products
of binomial functions and point masses. Even a merger applied to a
constant requires a point mass. For current degrees $x,y$,
\[
 \sum_{\substack{\ell\ge0\\x+y+\ell\ge1}}(a_\ell-a_{\ell-1})
 =1-a_0\1_{\{x=0\}}\1_{\{y=0\}}.
\]
The weight of a factor is the order of the coefficient we extract
in \eqref{eq:slots}. In particular a point mass at $l$ has weight
$2l+1$ since
\[
 \frac{x(x/2)^{2l}}{(2l+1)!}=2[v^{2l+1}]e^{vx/2},
\]
where $[v^j]$ denotes the coefficient of $v^j$ at zero.
The bound $3s-1$ on the total weight saves one power of the radius
in Cauchy's estimate in the proof of Corollary~\ref{prop:mainest}.

\begin{lem}\label{lem:weight}
Let $\mathcal B$ consist of the functions $\mathsf B_a\paren{d}=\binom{d}{a}$ and
$\delta_l\paren{d}=\1_{\braces{d=l}}$ on $\Z_{\ge0}$, where $a,l\in\Z_{\ge0}$.
Define the weight function $\operatorname{wt}\colon\mathcal B\to\Z_{\ge0}$ by
\[
 \operatorname{wt}\paren{\mathsf B_a}=a,\qquad
 \operatorname{wt}\paren{\delta_l}=2l+1.
\]
For $1\le s<R$ the coefficients defined by \eqref{eq:path-coeff}
in the proof of Proposition~\ref{prop:wp} have a finite expansion
\begin{subequations}
\begin{equation}\label{eq:weightexp}
 F_{g,n,s}\paren{\mathbf d}
 =\sum_{\nu}c_\nu\prod_{i=1}^n B_{\nu,i}\paren{d_i},
\end{equation}
where $B_{\nu,i}\in\mathcal B$ and
\begin{equation}\label{eq:weightbounds}
 \sum_\nu\abs{c_\nu}\le C^{n+s}\paren{n+s}^s,\qquad
 \sum_{i=1}^n\operatorname{wt}\paren{B_{\nu,i}}\le3s-1
 \quad\text{for each }\nu.
\end{equation}
\end{subequations}
\end{lem}
\begin{proof}
We first bound the weight of each product in \eqref{eq:weightexp}.
Apply $\mathcal L_{q_1}\cdots\mathcal L_{q_l}$ from right to left to $V$
in \eqref{eq:path-coeff} from the proof of Proposition~\ref{prop:wp}.
We show that $\mathcal L_q$
increases the total weight by at most $3q$, and by at most $3q-1$
if every input factor is a polynomial.

Along \eqref{eq:degree-path} write $x$ for the degree being
increased from $0$ to $d$ in \eqref{eq:diff}. Each other degree is either at its final
value or still zero. Evaluation at zero cannot increase the weight.
For the sum over $x$ we use
\begin{equation}\label{eq:basis-sums}
 \sum_{x=0}^{d-1}\binom{x}{a}=\binom{d}{a+1},\qquad
 \sum_{x=0}^{d-1}\delta_l(x)=1-\sum_{i=0}^l\delta_i(d).
\end{equation}
Thus summation raises polynomial degree by one and does not increase
the weight of a point mass. We include this summation in all the
bounds below. In polynomial identities we use $\binom{x}{a}$ also
for $x<0$, by polynomial continuation. We set $\delta_l(x)=0$
for $x<0$. The node degrees in \eqref{eq:diff} are always nonnegative.

\emph{Merger.}
Let $y$ be the degree at the other marking. Substituting $x+y+\ell-1$
in a polynomial and multiplying by $2y+1$ increases its total degree
by at most one. Summation in $x$ costs one more. The only negative
index occurs at $x=y=\ell=0$, so the correction is a multiple of
$\delta_0(x)\delta_0(y)$, of weight two. For a point mass,
\[
 (2y+1)\delta_l(x+y+\ell-1)
 =\sum_{\substack{u,v\ge0\\u+v=l+1-\ell}}
      (2v+1)\delta_u(x)\delta_v(y).
\]
The increase in weight is at most
$(2u+1)+(2v+1)-(2l+1)=3-2\ell\le3$.

\emph{Nonseparating term.}
Here the two node degrees $u,v$ satisfy $u+v=x+\ell-2$.
For two polynomial factors the convolution is
\[
 \sum_{\substack{u,v\ge0\\u+v=x+\ell-2}}\binom ua\binom v{a'}
 =\binom{x+\ell-1}{a+a'+1}
   -\1_{\{\ell=0\}}(-1)^{a+a'+1}\delta_0(x).
\]
Indeed, for $x+\ell\ge2$ this follows by multiplying the generating
functions $t^a/(1-t)^{a+1}$ and $t^{a'}/(1-t)^{a'+1}$.
For $x+\ell=1$ the binomial vanishes, and for $x+\ell=0$ the
correction cancels its value at $-1$. The increase is at most two.
With one point mass the convolution becomes
\begin{equation}\label{eq:node-point}
 \sum_{\substack{u,v\ge0\\u+v=x+\ell-2}}\delta_l(u)\binom va
 =\binom{x+\ell-2-l}{a}
  -\sum_{j=0}^{l+1-\ell}\binom{j+\ell-2-l}{a}\delta_j(x).
\end{equation}
The correction sum is empty if $l+1<\ell$. Summing the right side
in $x$ by \eqref{eq:basis-sums} gives weight at most
$\max\{a+1,2l+3\}\le a+(2l+1)+2$.
Two point masses give $\delta_{l+l'+2-\ell}(x)$, interpreted as
zero for a negative subscript. The increase is at most three.

\emph{Separating term.}
The smaller component has genus $g_0$ and $s_0$ old markings, with
$q=2g_0+s_0$. Write $\mathbf y$ for their degrees. For each degree
$u$ at the node, the dimension constraint gives the finite expansion
\[
 A_{g_0,s_0+1}(u,\mathbf y)
 =\sum_{|\mathbf a|\le3g_0+s_0-2-u}
    A_{g_0,s_0+1}(u,\mathbf a)\prod_{i=1}^{s_0}\delta_{a_i}(y_i).
\]
The old markings therefore contribute weight
\[
 2|\mathbf a|+s_0\le 6g_0+3s_0-4-2u=3q-4-2u.
\]
The other node has degree $x+\ell-2-u$. For a polynomial at this
node take $l=u$ in \eqref{eq:node-point} and sum in $x$ by \eqref{eq:basis-sums}.
The polynomial part costs one degree and the corrections have weight
at most $2u+3$. For a point mass $\delta_l$ we get
$\delta_{u+l+2-\ell}(x)$. Thus the total increase is at most
\[
 \begin{cases}
  2|\mathbf a|+s_0+2u+3\le3q-1 &\text{for a polynomial},\\
  2|\mathbf a|+s_0+2u+4\le3q   &\text{for a point mass}.
 \end{cases}
\]

In each case the corrections vanish for large $\ell$. The remaining
sums use only polynomial moments of $a_\ell-a_{\ell-1}$, which
decays geometrically. This gives a finite expansion. Since $V$ is
constant in the degrees, the rightmost operator saves one unit of
weight. For $q_1+\cdots+q_l=s$ the total weight is at most
\[
 (3q_l-1)+\sum_{i=1}^{l-1}3q_i=3s-1 .
\]

It remains to bound $\sum_\nu|c_\nu|$. We recover the coefficients
from values of $F_{g,n,s}$ with $|\mathbf d|\le2(3s-1)$, where
\eqref{eq:wpcoeff} in Proposition~\ref{prop:wp} applies with a fixed
$\sigma$. First consider one variable. Let $P_{-1}=0$. For $j\ge0$, set
$a=\left\lfloor\frac{j+1}{2}\right\rfloor$ and let
$\Delta f\paren{x}=f\paren{x+1}-f\paren{x}$. Define
\[
 \begin{aligned}
 p_j\paren{x}&=\sum_{k=0}^j\binom{x-a}{k}\Delta^k f\paren{a},\\
 \paren{P_j f}\paren{x}
 &=p_j\paren{x}+\sum_{l=0}^{a-1}
 \paren{f\paren{l}-p_j\paren{l}}\delta_l\paren{x}.
 \end{aligned}
\]
The polynomial $p_j$ interpolates $f$ at $a,\ldots,a+j$.
These points avoid the supports of all point masses of weight at
most $j$, since $2l+1\le j$ exactly when $l<a$. The correction
restores the values at $0,\ldots,a-1$. Thus
\[
 P_j\mathsf B_k=\mathsf B_k\quad(k\le j),\qquad
 P_j\delta_l=\delta_l\quad(2l+1\le j).
\]
To estimate the coefficients in this basis, use for $0\le k\le j$
\[
 \abs{\Delta^k f\paren{a}}\le2^k\max_{0\le l\le a+j}\abs{f\paren{l}},
 \qquad
 \binom{x-a}{k}=\sum_{l=0}^k\binom{-a}{k-l}\binom{x}{l}.
\]
Since $\sum_{l=0}^k\abs{\binom{-a}{l}}=\binom{a+k}{k}\le4^j$,
the sum of the absolute coefficients of $p_j$ is at most
$C^j\max_{0\le l\le a+j}\abs{f(l)}$. For $0\le l<a$ we have
$|\binom{l-a}{k}|\le4^j$, so the same bound holds for $P_j f$
after increasing $C$. Applying the bound to the $a+j+1$ unit
vectors of sample values shows that the sum of the absolute entries
of the matrix from values to coefficients is at most
$(a+j+1)C^j\le(C')^j$.

Put $D'=3s-1$. On products of total weight at most $D'$ we have
\[
       \Id=\sum_{\sum_i l_i\le D'}\ \bigotimes_i\paren{P_{l_i}-P_{l_i-1}}.
\]
Indeed, $\paren{P_l-P_{l-1}}B=0$ for $B\in\mathcal B$ and
$l>\operatorname{wt}\paren{B}$, and the remaining sums telescope.
For each multi-index we sample only $d_i\le2l_i$, hence
$|\mathbf d|\le2D'$. Each difference costs at most $2(C')^{l_i}$
in the sum of absolute matrix entries. Applying the identity to
$F_{g,n,s}$ in \eqref{eq:weightexp} and collecting like products gives
\[
 \sum_\nu|c_\nu|
 \le\binom{D'+n}{n}2^n(C')^{D'}
       \max_{|\mathbf d|\le2D'}|F_{g,n,s}(\mathbf d)|
 \le (C'')^{n+s}(n+s)^s
\]
by \eqref{eq:wpcoeff} in Proposition~\ref{prop:wp}.
\end{proof}

\step{Extracting coefficients}
We now sum each factor in \eqref{eq:weightexp} of Lemma~\ref{lem:weight}
against the corresponding length variable in $W[F_{G,b,s}]$ from \eqref{eq:Wgen}.
Put $y=x/2$. For a binomial factor use $\binom da=[v^a](1+v)^d$ and
\[
 x\sum_{d\ge0}\frac{y^{2d}(1+v)^d}{(2d+1)!}
 =\frac{2\sinh(\sqrt{1+v}\,x/2)}{\sqrt{1+v}} .
\]
For a point mass only the term with $d=l$ remains. Thus
\begin{equation}\label{eq:slots}
 \begin{aligned}
 x\sum_{d\ge0}\frac{y^{2d}}{\paren{2d+1}!}\binom{d}{a}
 &= \bracket{v^a}\sum_{\epsilon=\pm1}
       \frac{\epsilon e^{\epsilon\frac{\sqrt{1+v}\,x}{2}}}{\sqrt{1+v}},\\
 \frac{x y^{2l}}{\paren{2l+1}!}&=2\bracket{v^{2l+1}}e^{\frac{v x}{2}}.
 \end{aligned}
\end{equation}
Here the square root is one at zero. Use \eqref{eq:slots} in each
factor of \eqref{eq:Wgen} to obtain \eqref{eq:weight-product}.

\step{Volume ratios and the truncation error}
We first estimate the volume ratio $V_{G,b}/V_g$ in \eqref{eq:wpavg}.
Recall that $8L^3=4\pi^2\paren{2g-2}$ by \eqref{eq:scale}.
With $m=(2g-2)-(2G-2+b)$ we now also allow $m=0$ for \rs{nonsep}.
Uniformly for $m=o(g)$ and $1\le b\le m+2$, we have
\begin{equation}\label{eq:ratio}
 \abs{\paren{8L^3}^m\frac{V_{G,b}}{V_g}-1}
                       \le \frac{C^{m+b+1}}{g} .
\end{equation}
Indeed, $G=g-\frac{m+b}{2}=g-O\paren{m+1}$. By \eqref{eq:zero},
\[
 \paren{8L^3}^m \frac{V_{G,b}}{V_g}
 \le C\prod_{j=1}^m\paren{1-\frac{j}{2g-2}}^{-1}\le C^{m+1}.
\]
For $m>\log g$ this proves \eqref{eq:ratio} on increasing $C$,
since $g<e^m$. If $m\le\log g$, then $b\le m+2\le\log g+2$,
so $b=o\paren{\sqrt G}$. Applying \eqref{eq:fewmarks} to both volumes gives
\[
 \paren{8L^3}^m\frac{V_{G,b}}{V_g}
 =\sqrt{\frac{g}{G}}\prod_{j=1}^m\paren{1-\frac{j}{2g-2}}^{-1}
     \paren{1+O\paren{\frac{1+b^2}{g}}}
 =1+O\paren{\frac{\paren{1+m}^2}{g}}.
\]
The last equality follows from
$-\sum_{j=1}^m\log\paren{1-\frac{j}{2g-2}}\ll m^2/g$.
This proves \eqref{eq:ratio}. The estimate from \eqref{eq:zero} also gives
$\frac{V_{G,b}}{V_g}\le C^{m+1}g^{-m}$ throughout the full range.

For the truncation error in $W[c_{G,b}]$ take $0\le m<R$ with $R$ as in
\eqref{eq:cutoff-R}. Since $b+R=o(g)$ and $2G-2+b\asymp g$,
Proposition~\ref{prop:wp} applies for large $g$. Write
\begin{subequations}
\begin{equation}\label{eq:wp-coeff-remainder}
 E_{G,b,R}(\mathbf d)=c_{G,b}(\mathbf d)
      -\sum_{s=0}^{R-1}\frac{F_{G,b,s}(\mathbf d)}{(2G-2+b)^s}.
\end{equation}
Substitute \eqref{eq:wp-coeff-remainder} into \eqref{eq:vol} and
multiply by $\prod_f x_f$. By \eqref{eq:Wgen} this gives
\eqref{eq:rem-weight} with
\begin{equation}\label{eq:wp-weight-remainder}
 \rho_{G,b}(\mathbf x)
 =\sum_{\mathbf d\ge0} E_{G,b,R}(\mathbf d)
          \prod_{f=1}^b\frac{x_f(x_f/2)^{2d_f}}{(2d_f+1)!}.
\end{equation}
\end{subequations}
For fixed $0<\sigma<\log4$, bound $E_{G,b,R}$ in
\eqref{eq:wp-weight-remainder} by \eqref{eq:external} in
Proposition~\ref{prop:wp}. We obtain
\begin{equation}\label{eq:tailV}
 \begin{aligned}
  \abs{\rho_{G,b}(\mathbf x)}
  &\le\sum_{\mathbf d\ge0}|E_{G,b,R}(\mathbf d)|
          \prod_{f=1}^b\frac{x_f(x_f/2)^{2d_f}}{(2d_f+1)!}\\
  &\le C^{R+b+1}\paren{\frac{b+R}{2G-2+b}}^R
                 \exp\paren{\frac{e^{\frac{\sigma}{2}}}{2}\sum_f x_f}\\
  &\le \exp\paren{-c L^\alpha\sqrt{\log g}+C\sum_f x_f}.
 \end{aligned}
\end{equation}
Indeed, for each boundary length $x\ge0$ we have
\[
 x\sum_{d\ge0}e^{\sigma d}\frac{(x/2)^{2d}}{(2d+1)!}
 =x\shc\paren{\frac{e^{\sigma/2}x}{2}}
 \le\exp\paren{\frac{e^{\sigma/2}x}{2}} .
\]
For the last inequality in \eqref{eq:tailV} use $b\le m+2\le R+1$ and
the asymptotic from \eqref{eq:cutoff-R},
\[
 R\log\frac gR\sim\paren{1-\frac{\alpha}{3}}L^\alpha\sqrt{\log g}.
\]
Taking $G=g-1$, $b=2$ and $\mathbf x=(t,t)$ in \eqref{eq:tailV}
bounds the remainder $\rho_{g-1,2}(t,t)$ in \eqref{eq:nonsep-split}
in the proof of Lemma~\ref{lem:simple}.

\subsection{Orthogeodesics, ribbon graphs and shear coordinates}\label{sec:collars}
In this subsection let $S$ be a compact connected oriented hyperbolic surface
of genus $g$ with $n\ge1$ geodesic boundary components $\beta_1,\ldots,\beta_n$.
Set $x_f=\ell_{\beta_f}$ for $1\le f\le n$ and $m=\abs{\chi\paren{S}}=2g-2+n>0$.
A \emph{cut} on $S$ is a simple orthogeodesic, an embedded geodesic
arc perpendicular to $\partial S$ at both ends.
Let $\widehat S$ be the double of $S$ along $\partial S$. Since
$\chi\paren{\widehat S}=2\chi\paren{S}=-2m$, its genus is $m+1$.

Let $\iota$ denote reflection across $\partial S$.
The $\frac{1}{10}$-thin part of $\widehat S$ consists of disjoint collars
about simple closed geodesics of length less than $\frac{1}{5}$.
A collar whose central geodesic misses $\partial S$ is disjoint from
its reflection and hence from $\partial S$. Each $\beta_f$ is fixed pointwise.

If a central geodesic $\gamma_i$ crosses $\partial S$, it meets
$\iota\paren{\gamma_i}$ at each crossing. By the collar lemma
\cite[Theorem~4.1.6]{buser}, distinct short simple closed geodesics
are disjoint, so $\iota\paren{\gamma_i}=\gamma_i$.
Since $\iota$ exchanges the two sides of $\partial S$, it reverses
the tangent to $\gamma_i$ at each crossing. It therefore acts on
$\gamma_i$ as a reflection of a circle. Thus $\gamma_i$ meets
$\partial S$ orthogonally at exactly two points and is the double of
a cut $\alpha_i$ on $S$. There are at most
$3\paren{m+1}-3=3m$ such $\gamma_i$.

Let $\ell_i=\ell\paren{\alpha_i}$ and let $w_i$ be the half-width of
the collar about $\gamma_i$. Since $\gamma_i$ has length $2\ell_i$, the injectivity
radius formula~\cite[4.1.7]{buser} at the collar boundary gives
\begin{equation}\label{eq:collar-width}
 \cosh w_i\sinh\ell_i=\sinh\paren{\frac{1}{10}}.
\end{equation}
We call this collar \emph{wide} if $w_i\ge4$.

At each endpoint of $\alpha_i$ the collar cuts out a segment of
$\partial S$ perpendicular to $\gamma_i$ and hence of length $2w_i$.
The two segments may lie on the same boundary component.
Let $m_{fi}\in\braces{0,1,2}$ count those on $\beta_f$, so $\sum_{f=1}^n m_{fi}=2$.
Let $E_f$ be the length of $\beta_f$ outside the wide collars about
the $\gamma_i$. Then for $1\le f\le n$,
\begin{equation}\label{eq:mirror}
 x_f=2\sum_{i:\,w_i\ge4} m_{fi}w_i+E_f,\qquad E_f\ge0,\qquad \sum_{f=1}^n E_f\le Cm.
\end{equation}
To bound $\sum_{f=1}^n E_f$, note that in the thin part only collars
centered on boundary components and those with $w_i<4$ contribute.
There are at most $3m$ such collars, each contributing $O\paren{1}$.
In the thick part, the area bound gives a cover of the fixed set by
$O\paren{m}$ balls of fixed radius centered at a maximal separated set.
In each lifted ball the fixed set lies on a diameter.

Let $I$ be a system of disjoint cuts on $S$.
Collapse each $\beta_f$ to a puncture and extend the resulting arcs to
an ideal triangulation. Truncate the ideal triangles along small circles
around the punctures. The unique orthogeodesic representatives of the
truncated edges on $S$ form a maximal system containing $I$.
By Euler's formula the triangulation has $3m$ edges and $2m$ triangles.
The orthogeodesics $\alpha_1,\ldots,\alpha_{3m}$ divide $S$ into $2m$ right-angled
hexagons. Their dual graph is a trivalent ribbon graph with cyclic
orders induced by the orientation of $S$. We label its $n$ faces so
that face $f$ corresponds to $\beta_f$. We retain the notation
$\ell_i$ and $m_{fi}$ for the lengths and endpoint counts of all $3m$ orthogeodesics.

Let $\pi\colon\widetilde S\to S$ be the universal covering map, where
$\widetilde S$ is a convex subset of the upper half-plane $\HH^2$.
Orient each lift of a boundary component so that $\widetilde S$ lies
on its right. Choose the ideal endpoint approached in this direction.
This choice is equivariant under deck transformations.

\begin{samepage}
Each connected component $\widetilde\alpha_i$ of $\pi^{-1}\paren{\alpha_i}$ is the
common perpendicular between two boundary lifts $B_1,B_2$, which may
project to the same boundary component. The geodesic $\widetilde e_i$
joining their chosen endpoints projects to the ideal edge $e_i$ on $S$
(see Figure~\ref{fig:shear}(a)). The three orthogeodesic sides of each
lifted hexagon thus give an ideal triangle (see Figure~\ref{fig:shear}(b)).
\par\nopagebreak
By an orientation-preserving isometry of $\HH^2$, send $\widetilde e_i$
to $\paren{0,\infty}$ and the third vertex on the left to $-1$.
Let $t$ denote the third vertex on the right. The ordinary shear along
$e_i$ is $z_i=\log t$ (see Figure~\ref{fig:shear}(c)). The two lifted
triangles may project to the same triangle on $S$ \cite[Section~10.7]{fg}.
\par
\end{samepage}
\addvspace{\medskipamount}\nopagebreak
\noindent\begin{minipage}{\linewidth}
\makeatletter\def\@captype{figure}\makeatother
\centering
\begin{tikzpicture}[scale=.82,deep,font=\small,thick,
  ideal/.style={accent,line width=1pt,dash pattern=on 3pt off 1.7pt}]
 \pgfmathsetmacro{\arcR}{sqrt(8)}
 \pgfmathsetmacro{\arcA}{atan(1/\arcR)}
 \draw[deep!50,thin] (-2.7,0)--(2.6,0);
 \draw (-2,0)--(-2,3.5);
 \draw[-stealth] (-2,.8)--(-2,1.85) node[midway,left] {$B_1$};
 \draw (2,0) arc (0:180:1);
 \draw[-stealth] (2,0) arc (0:65:1);
 \node at (1.08,.45) {$B_2$};
 \draw[line width=1.2pt] (-2,\arcR) coordinate (P)
   arc (90:\arcA:\arcR) coordinate (Q);
 \node at (-1.04,3.05) {$\widetilde\alpha_i$};
 \draw[thin] (P) ++(0,-.15)--++(.15,0)--++(0,.15);
 \begin{scope}[shift={(Q)},rotate=\arcA]
  \draw[thin] (0,.15)--(-.15,.15)--(-.15,0);
 \end{scope}
 \foreach \p in {P,Q} \fill (\p) circle (1.3pt);

 \begin{scope}[shift={(5.85,1.75)},scale=2.35]
  \pgfmathsetmacro{\hexR}{sqrt(2)}
  \pgfmathsetmacro{\idealR}{sqrt(3)}
  \draw[deep!45,thin] (0,0) circle (1);
  \fill[deep!7] (-15:{2*sin(15)})
    foreach \a in {15,75,...,315}{
      arc[start angle={195+\a},end angle={165+\a},radius=1]
    } --cycle;
  \foreach \a in {15,135,255}{
   \begin{scope}[rotate=\a,shift={(\hexR,0)}]
    \draw[deep!55,thin] (135:1) arc (135:225:1);
    \draw[-stealth] (139:1) arc (139:160:1);
    \draw (165:1) arc (165:195:1);
   \end{scope}
   \begin{scope}[rotate={\a+60},shift={(\hexR,0)}]
    \draw[line width=1.2pt] (165:1) arc (165:195:1);
   \end{scope}
  }

  \foreach \a in {30,150,270}{
   \begin{scope}[rotate=\a,shift={(2,0)}]
    \draw[ideal] (150:\idealR) arc (150:210:\idealR);
   \end{scope}
  }
  \foreach \a in {90,210,330} \fill[accent] (\a:1) circle (.88pt);
 \end{scope}
 \begin{scope}[xshift=11.65cm]
  \fill[deep!6] (-1.8,0) arc (180:0:.9)--(0,3.5)--(-1.8,3.5)--cycle;
  \fill[accent!9] (0,0) arc (180:0:1.4)--(2.8,3.5)--(0,3.5)--cycle;
  \draw[deep!50,thin] (-2.5,0)--(3.55,0);
  \draw (-1.8,3.5)--(-1.8,0) arc (180:0:.9) arc (180:0:1.4)--(2.8,3.5);
  \fill (-1.8,0) circle (1.4pt) node[below] {$-1$};
  \fill (2.8,0) circle (1.4pt) node[below] {$t=e^{z_i}$};
 \end{scope}
 \foreach \x in {0,11.65}{
  \draw[ideal] (\x,0)--(\x,3.5) node[above] {$\infty$};
  \fill[accent] (\x,0) circle (1.5pt) node[below] {$0$};
  \node[accent,right] at (\x,2.7) {$\widetilde e_i$};
 }
 \foreach \x/\panel in {0/a,5.85/b,12.15/c}
   \node at (\x,-1) {(\panel)};
\end{tikzpicture}
\setlength{\abovecaptionskip}{5pt}
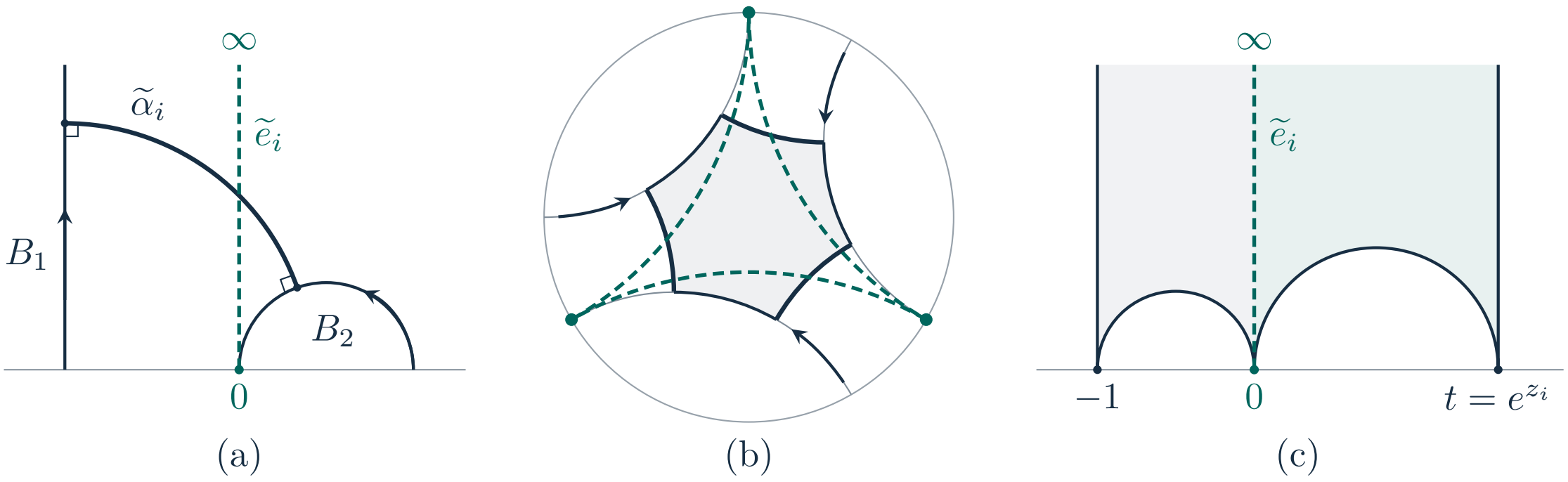
\caption{From orthogeodesics to shear coordinates.}
\label{fig:shear}
\end{minipage}\par
\addvspace{\intextsep}

\step{The dual trees}
The dual graph of the hexagons lifts to a tree since $S$ retracts onto it.
The lifted hexagons and the ideal triangles correspond to the same
topological triangles in the universal cover, by truncation and
straightening, respectively \cite[Section~3.8]{all}.
The correspondence $\widetilde\alpha_i\leftrightarrow\widetilde e_i$
therefore induces an isomorphism of the two dual trees that commutes
with deck transformations.
\par
In Figure~\ref{fig:dual-trees}(a), with $B_1=\paren{-c,\infty}$ and
$B_2=\paren{0,c^{-1}}$, the third vertices $p_-\in\paren{-c,0}$ and
$p_+\in\paren{c^{-1},\infty}$ lie on opposite sides of $\widetilde e_i$.
Along a simple path the successive edges bound nested hyperbolic
half-planes $P_j$ (see Figure~\ref{fig:dual-trees}(b)).
\par\nopagebreak\addvspace{\medskipamount}\nopagebreak
\noindent\begin{minipage}{\linewidth}
\makeatletter\def\@captype{figure}\makeatother
\centering
\begin{tikzpicture}[scale=.89,deep,font=\small,thick,
  ideal/.style={accent,line width=1pt,dash pattern=on 3pt off 1.7pt}]
 \pgfmathsetmacro{\arcR}{sqrt(8)}
 \pgfmathsetmacro{\arcA}{atan(1/\arcR)}
 \fill[deep!8] (-1.06,0) arc (180:0:.53)--(0,3.8)--(-1.06,3.8)--cycle;
 \fill[accent!10] (0,0) arc (180:0:1.78)--(3.56,3.8)--(0,3.8)--cycle;
 \draw[deep!45,thin] (-5.12,0)--(4.54,0);
 \draw[deep!65] (-2,0) ++(180:\arcR) arc (180:0:\arcR);
 \draw (-2,0)--(-2,3.8) (0,0) arc (180:0:1);
 \node[left] at (-2,1.2) {$B_1$};
 \node at (1.31,.43) {$B_2$};
 \draw[ideal,line width=.55pt] (-1.06,3.8)--(-1.06,0) arc (180:0:.53)
   arc (180:0:1.78)--(3.56,3.8);
 \draw[ideal] (0,0)--(0,3.8) node[above] {$\infty$};
 \node[accent,right] at (0,3.1) {$\widetilde e_i$};
 \draw[line width=1.25pt] (-2,\arcR) coordinate (P)
   arc (90:\arcA:\arcR) coordinate (Q);
 \node at (-1.53,3.23) {$\widetilde\alpha_i$};
 \draw[thin] (P) ++(0,-.15)--++(.15,0)--++(0,.15);
 \begin{scope}[shift={(Q)},rotate=\arcA]
   \draw[thin] (0,.15)--(-.15,.15)--(-.15,0);
 \end{scope}
 \foreach \p in {P,Q} \fill (\p) circle (1.3pt);
 \draw[accent,line width=1.35pt] (-2,0)--(0,0);
 \draw[accent,line width=1.35pt,-stealth] (2,0)--(4.54,0);
 \foreach \x/\lab in {-2/-c,0/0,2/c^{-1}}
   \fill (\x,0) circle (1.3pt) node[below] {$\lab$};
 \foreach \x/\lab in {-1.06/p_-,3.56/p_+}
   \fill[accent] (\x,0) circle (1.7pt) node[below] {$\lab$};
 \node at (-.29,-.96) {(a)};

 \begin{scope}[xshift=5.52cm]
   \fill[accent!8] (0,0) arc (180:0:3.2)--cycle;
   \fill[accent!17] (1.76,0) arc (180:0:2.32)--cycle;
   \fill[accent!29] (1.76,0) arc (180:0:1.44)--cycle;
   \draw[deep!45,thin] (-.25,0)--(6.65,0);
   \draw[deep!65,line join=round] (0,3.8)--(0,0) arc (180:0:.88) arc (180:0:.72)
     arc (180:0:.72) arc (180:0:.88)--(6.4,3.8);
   \draw[ideal] (0,0) arc (180:0:3.2)
     (1.76,0) arc (180:0:2.32) (1.76,0) arc (180:0:1.44);
   \coordinate (T0) at (3.2,3.73);
   \coordinate (T1) at (1.54,1.83);
   \coordinate (T2) at (4.86,1.73);
   \coordinate (T3) at (3.2,.62);
   \foreach \i/\j in {0/1,1/2,2/3}{
     \draw[line width=1pt,preaction={draw=white,line width=2.4pt}]
       (T\i)--(T\j) coordinate[pos=.72] (Head);
     \draw[line width=1pt,-stealth] (T\i)--(Head);
   }
   \foreach \j in {0,1,2,3} \fill (T\j) circle (1.85pt);
   \node at (.83,1.39) {$P_1$};
   \node at (5.52,1.34) {$P_2$};
   \node at (3.2,1.1) {$P_3$};
   \node at (3.2,-.96) {(b)};
 \end{scope}
\end{tikzpicture}
\setlength{\abovecaptionskip}{5pt}
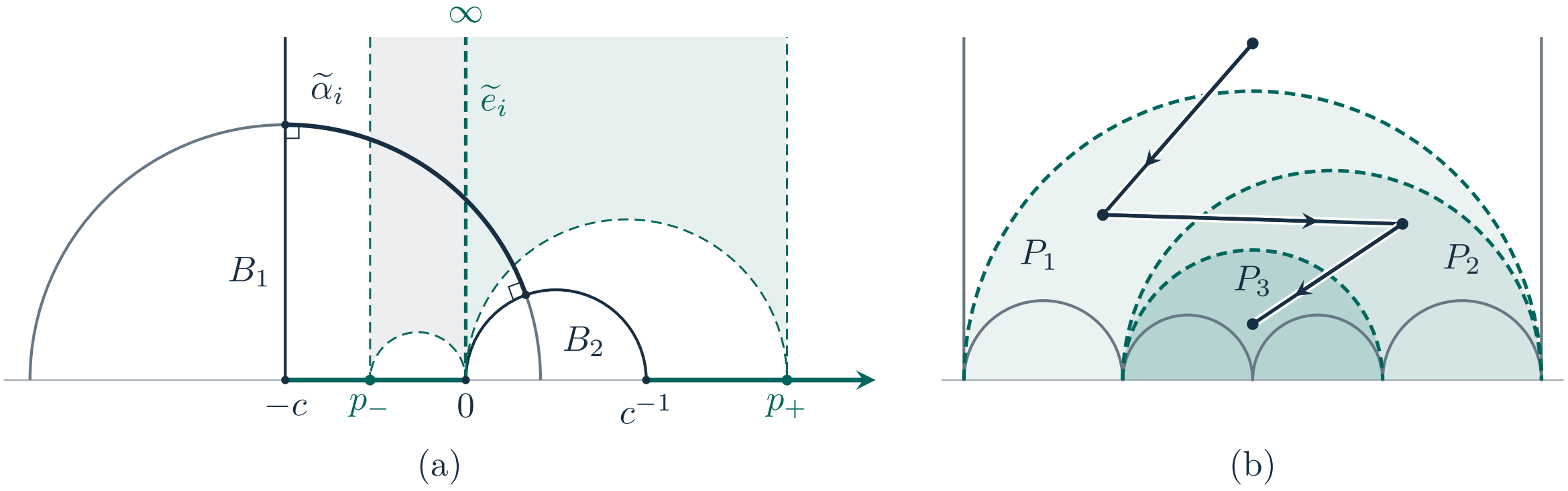
\caption{Adjacent ideal triangles and nested hyperbolic half-planes.}
\label{fig:dual-trees}
\end{minipage}\par
\addvspace{\medskipamount}

\step{Shear coordinates and the WP volume element}
Fock~\cite[Section~4.1 and (28)]{fock} identifies the enhanced
Teichm\"uller space with $\R^{3m}$ via the shears
(see also Allegretti~\cite[Proposition~3.5]{all}).
The orientation of each geodesic boundary component determines the sign
of its length, with zero corresponding to a cusp.

\begin{thm}\label{thm:density}
For a fixed ideal triangulation, the shears $z_1,\ldots,z_{3m}$ give
global coordinates on the Teichm\"uller space of surfaces of type
$(g,n)$ with variable positive boundary lengths. Their range is the
open cone in $\R^{3m}$ defined by
\begin{subequations}
\begin{equation}\label{eq:shear-boundaries}
 x_f=\sum_{i=1}^{3m}m_{fi}z_i>0,\qquad 1\le f\le n,
\end{equation}
where $x_f$ is the length of $\beta_f$. In these coordinates,
\begin{equation}\label{eq:shear-volume}
 \dWP_{g,n}(\mathbf x,S)
 =\dWP_{g,n,\mathbf x}(S)\dd\mathbf x
 =2^m\prod_{i=1}^{3m}\dd z_i.
\end{equation}
\end{subequations}
\end{thm}

Let $a_{ij}$ count the corners of the ideal triangles with $e_i$ on the
left and $e_j$ on the right as one faces the ideal vertex. Count each
corner separately, even if two sides project to the same edge.
The signed adjacency matrix is $B=(a_{ij}-a_{ji})$ \cite[Section~1]{bl}.
By \cite[(42)]{fock} the WP Poisson matrix is constant in shear coordinates.
To fix its normalization on the cusped leaf, let $r_i$ be the signed
distance between horocycles along $e_i$.
The log cross ratios give $\dd\mathbf z=\pm(B/2)\dd\mathbf r$, and
Penner's formula gives $\pm B/2$ for the pulled-back WP form
\cite[Theorem~4.5]{mondello}. Inverting modulo $\ker B$
gives the Poisson matrix $\pm B/2$ in shears.

By \cite[Proposition~5 and Lemma~8]{bl}, we can complete
$\mathbf y=\paren{x_1,\ldots,x_{n-1},\sum_i z_i}$ to unimodular
coordinates $\paren{\mathbf u,\mathbf v,\mathbf y}$ whose only nonzero
brackets up to sign are $\braces{u_j,v_j}=1$ for $j\le g$ and
$\braces{u_j,v_j}=1/2$ for $g<j\le g+m-1$.
For a pair of pants this follows from $\abs{\det\paren{m_{fi}}}=2$.
The $m-1$ brackets of absolute value $1/2$ give the factor $2^{m-1}$
in the volume at fixed $\mathbf x$. By \eqref{eq:shear-boundaries} in
Theorem~\ref{thm:density}, $\sum_f x_f=2\sum_i z_i=2y_n$.
Thus the change from $\mathbf y$ to $\mathbf x$ contributes a further
factor of two, giving \eqref{eq:shear-volume},
\[
 \dWP_{g,n}(\mathbf x,S)
 =2^{m-1}\prod_j\dd u_j\,\dd v_j\cdot 2\prod_f\dd y_f
 =2^m\prod_i\dd z_i.
\]

\step{Orthogeodesic lengths in shear coordinates}
To recover $\ell_i$ from the shears, we use the ideal edges at
the two endpoints of $\alpha_i$.
Take a lift $\paren{A,\infty}$ of $\beta_f$ with $\widetilde S$ on its
right. List the ideal edges $\paren{t_j,\infty}$, $j\in\Z$, in increasing
order of $t_j$. The corresponding orthogeodesics meet the lift in the same order.

Let $a$ and $a^+$ be the projections of two consecutive feet to $\beta_f$,
with indices $j$ and $j+1$, and let $\alpha_{i\paren{a}}$ end at $a$.
The definition of shear gives
\begin{equation}\label{eq:fan-gap}
 s_j=t_j-t_{j-1},\qquad z_{i\paren{a}}=\log\paren{s_{j+1}/s_j}.
\end{equation}
One circuit around $\beta_f$ acts by $\xi\mapsto A+e^{x_f}\paren{\xi-A}$.
Summing \eqref{eq:fan-gap} over one period gives $\sum_i m_{fi}z_i=x_f$,
which explains the sign in \eqref{eq:shear-boundaries} in Theorem~\ref{thm:density}.

Set $F_a=(t_j-A)/s_j$. The two ratios at the ends of $\alpha_i$
determine $\ell_i$ by \eqref{eq:fan-length}. Each ratio is well defined since one period
scales both $t_j-A$ and $s_j$ by $e^{x_f}$. Dividing
$t_{j+1}-A=s_{j+1}+t_j-A$ by $s_{j+1}$ and using \eqref{eq:fan-gap} gives
\begingroup
\setlength{\abovedisplayskip}{\medskipamount}
\setlength{\belowdisplayskip}{\medskipamount}
\begin{equation}\label{eq:fan-recurrence}
 F_{a^+}=1+e^{-z_{i\paren{a}}}F_a.
\end{equation}
Iterating \eqref{eq:fan-recurrence} once around $\beta_f$ gives an affine
map of $F_a$ with slope $e^{-x_f}<1$, so the periodic solution is unique.

Normalize $\widetilde e_i$ to $\paren{0,\infty}$ with third vertices
$-1$ and $t=e^{z_i}$. Write the boundary lifts met by $\widetilde\alpha_i$
as $B_+=\paren{-u,\infty}$ and $B_-=\paren{0,v}$ with $u,v>0$.
Let $F_{i,+}$ and $F_{i,-}$ be the corresponding endpoint ratios.
At $\infty$ we have $s_j=0-(-1)=1$ by \eqref{eq:fan-gap},
so $F_{i,+}=u$. The isometry $\xi\mapsto-1/\xi$ sends $B_-$ to
$\paren{-1/v,\infty}$ and $t$ to $-1/t$, giving $F_{i,-}=\frac{1/v}{1/t}=t/v$.
Now map $B_+$ and $B_-$ isometrically to concentric semicircles of radii
$e^{\ell_i}$ and $1$. By invariance of the cross ratio,
\begin{equation}\label{eq:fan-length}
 y_i:=\sinh^2\paren{\frac{\ell_i}{2}}=\frac{u}{v}=e^{-z_i}F_{i,+}F_{i,-}.
\end{equation}
\endgroup

\part{The limiting first moment and the main theorem}

\section{The first moment for a fixed test function}\label{sec:physical}\label{sec:moment}
The main step in the proof of Theorem~\ref{thm:main} is to reduce the
Weil--Petersson average of the smoothed eigenvalue count to the
explicit functional $\calJ\paren{Q}$ in \eqref{eq:J}. Once this is
done, it remains to count the walks in \eqref{eq:walk-count} and sum
the resulting series in \rs{maps}, then remove the smoothing and
evaluate the limit at the spectral threshold in \rs{positive}.
We use Part~II only in the proof of Proposition~\ref{prop:rem},
where we apply Corollary~\ref{prop:mainest} to \eqref{eq:rem-order}.
Recall from \eqref{eq:scale}
that $L^3=\pi^2\paren{g-1}$ and $\tau_j=L^2\paren{\tfrac14-\lambda_j\paren{X}}$.
We obtain the following quantitative estimate.

\begin{prop}\label{prop:first}
Let $Q$ be a fixed test function as in \rs{test-functions}. Then, as $g\to\infty$,
\[
 \E_g^{\mathrm{WP}}\sum_{j\ge1}Q\paren{\tau_j}
 =\calJ\paren{Q}+O_Q\paren{L^{-\frac{1}{2}+o\paren{1}}}.
\]
\end{prop}

Recall that in $\mathcal P\paren{X}$ we count the two orientations of each
primitive closed geodesic separately. A simple closed geodesic $\eta$ is
\emph{nonseparating} if $X$ remains connected after cutting along $\eta$.
We denote the set of such geodesics by $\mathcal P^{\textit{nsep}}\paren{X}$
and write
\[
 \mathcal P\paren{X}=\mathcal P^{\textit{nsep}}\paren{X}\sqcup\mathcal P^c\paren{X}.
\]

Taking the Weil--Petersson expectation in \eqref{eq:trace}, we obtain
\begin{equation}\label{eq:mean-trace}
\begin{aligned}
 \E_g^{\mathrm{WP}}\sum_{j\ge1}Q\paren{\tau_j}
 &=\paren{g-1}\int_\R v\tanh\paren{\pi v}h_g\paren{v}\dd v
     -h_g\paren{\frac{i}{2}}\\
 &\quad+\E_g^{\mathrm{WP}}
   \bracket{\sum_{\eta\in\mathcal P^{\textit{nsep}}\paren{X}}
   \sum_{k\ge1}\frac{w_g\paren{k\ell_\eta}}{k}}
   +\E_g^{\mathrm{WP}}\bracket{\sum_{\eta\in\mathcal P^c\paren{X}}
   \sum_{k\ge1}\frac{w_g\paren{k\ell_\eta}}{k}}.
\end{aligned}
\end{equation}

Here $H(v)=Q(-v^2)$, $h_g(v)=H(Lv)$ and $w_g$ is given by
\eqref{eq:wg} with $f=\widehat H$.

\begin{proof}[Proof of Proposition~\ref{prop:first}]
In the identity term of \eqref{eq:mean-trace}, we substitute $v=\frac{u}{L}$ and
$\tanh\paren{v}=v+O\paren{v^3}$ for $v\in\R$. Using $L^3=\pi^2(g-1)$
and \eqref{eq:H} in Lemma~\ref{lem:source}, we obtain
\[
 \paren{g-1}\int_\R v\tanh\paren{\pi v}h_g\paren{v}\dd v
 =\frac{1}{\pi}\int_\R u^2H\paren{u}\dd u+O_Q\paren{L^{-2}}.
\]
By \eqref{eq:iterate-weight} and Lemma~\ref{lem:simple}, the expected sum over
$\mathcal P^{\textit{nsep}}\paren{X}$ combines with $-h_g\paren{\frac{i}{2}}$
to give $\frac{Q\paren{0}}{4}+O_Q\paren{L^{-1}}$.

By Lemma~\ref{lem:remainder} with $D=1$, the expected sum over $\mathcal P^c\paren{X}$ is
$\mathcal G_g\paren{Q}+\mathcal R_g\paren{Q}+O_Q\paren{g^{-1}}$,
where the two sums are defined in \eqref{eq:graph-total} and \eqref{eq:geomrem}.
By Lemma~\ref{lem:conerate} and $U=O(\log\log L)$ from \eqref{eq:shear-cutoff},
$\mathcal G_g\paren{Q}$ equals the series in \eqref{eq:J} up to
$O_Q\paren{\frac{\log\log L}{L}}$. Substituting in \eqref{eq:mean-trace} gives
\begin{equation}\label{eq:reduction}
 \E_g^{\mathrm{WP}}\sum_{j\ge1}Q\paren{\tau_j}
   =\calJ\paren{Q}+\mathcal R_g\paren{Q}+O_Q\paren{\frac{\log\log L}{L}}.
\end{equation}
Apply Proposition~\ref{prop:rem} to $\mathcal R_g$ in \eqref{eq:reduction} to complete the proof.
\end{proof}

\subsection{Simple nonseparating geodesics}\label{sec:nonsep}
\begin{lem}\label{lem:simple}
For each fixed test function $Q$ as in \rs{test-functions},
\[
 \E_g^{\mathrm{WP}}\bracket{
 \sum_{\eta\in\mathcal P^{\textit{nsep}}\paren{X}}
 \sum_{k\ge1}\frac{\ell_\eta f_g\paren{k\ell_\eta}}{2\sinh\paren{\frac{k\ell_\eta}{2}}}}
 =h_g\paren{\frac{i}{2}}+\frac{Q\paren{0}}{4}+O_Q\paren{L^{-1}}.
\]
\end{lem}
\begin{proof}
Following Wu and Xue~\cite[Proposition~29]{wxtrace}, we separate the terms by $k$.
In Mirzakhani's integration formula \cite[Theorem~7.1]{mir}, the two
orientations cancel the factor $1/2$ for interchanging the two copies of $\eta$.
With $\shc(u)=\sinh(u)/u$, define $D_g$ by
\[
 V_{g-1,2}(t,t)=V_{g-1,2}\shc(t/2)^2 D_g(t).
\]
Substitute this expression for $V_{g-1,2}(t,t)$ in
$\frac{t f_g(kt)}{2\sinh(kt/2)}V_{g-1,2}(t,t)\,t\dd t$. The expectation is
\begin{equation}\label{eq:nonsep-integral}
 \frac{V_{g-1,2}}{V_g}\sum_{k\ge1}\int_0^\infty
 \frac{4\sinh^2\paren{t/2}}{2\sinh\paren{kt/2}}f_g\paren{kt}D_g\paren{t}\dd t.
\end{equation}
By \eqref{eq:ratio} with $m=0$ and $b=2$, we have $V_{g-1,2}/V_g=1+O\paren{g^{-1}}$.
Throughout the proof we use $0\le D_g\le1$ by \eqref{eq:upperV} and
$\norm{f_g}_\infty=L^{-1}\norm{f}_\infty\ll_Q L^{-1}$
by \eqref{eq:fdecay} in Lemma~\ref{lem:source}.

In the term with $k=1$ first replace $D_g$ by $1$. Take $h=\tfrac12$ in
\eqref{eq:q-transform} and use evenness to get
\begin{subequations}
\begin{equation}\label{eq:nonsep-first}
 \int_0^\infty 2\sinh\paren{t/2}f_g\paren{t}\dd t
 =h_g\paren{i/2}-2\int_0^\infty e^{-t/2}f_g\paren{t}\dd t
 =h_g\paren{i/2}+O_Q\paren{L^{-1}}.
\end{equation}
Here $h_g\paren{i/2}=Q\paren{L^2/4}$ is bounded.

In the term with $k=2$, the hyperbolic factor reduces to $\tanh\paren{t/2}$. By
\eqref{eq:volerror} in Corollary~\ref{cor:fixedb},
$1-D_g\paren{t}\le Ct^2/\paren{2g-2}$. Using
$1-\tanh\paren{t/2}\le2e^{-t}$ and \eqref{eq:scaled-fourier}
with $y=t/L$, we obtain
\begin{equation}\label{eq:nonsep-second}
 \begin{aligned}
 \int_0^\infty \tanh\paren{t/2}f_g\paren{2t}D_g\paren{t}\dd t
 &=\int_0^\infty f\paren{2y}\dd y
   +O_Q\paren{\frac1L+\frac{L^2}{2g-2}}\\
 &=\frac{Q\paren{0}}4+O_Q\paren{L^{-1}}.
 \end{aligned}
\end{equation}
\end{subequations}
Here $\int_0^\infty y^2\abs{f(2y)}\dd y\ll_Q 1$ by \eqref{eq:fdecay} in
Lemma~\ref{lem:source}. The last equality uses evenness, $\int_\R f(y)\dd y=Q(0)$
and $L^3=\pi^2(g-1)$.

We estimate the terms with $k\ge3$ by splitting the integral at $t=1$.
For $t\ge1$ the hyperbolic factors sum to at most
$C\sum_{k\ge3}e^{-\paren{k-2}t/2}\ll e^{-t/2}$. For $0<t<1$, splitting
at $kt=1$ gives
\[
 \sum_{k\ge3}\frac{4\sinh^2\paren{t/2}}{2\sinh\paren{kt/2}}
 \ll t\sum_{k\le1/t}\frac1k+t^2\sum_{k>1/t}e^{-kt/2}
 \ll t\paren{1+\abs{\log t}}.
\]
Both bounds are integrable, so the total contribution is $O_Q\paren{L^{-1}}$.

For the term with $k=1$, subtract \eqref{eq:nonsep-first} from the integral in
\eqref{eq:nonsep-integral}. We must show
\begin{equation}\label{eq:nonsep-error}
 \begin{aligned}
 &\int_0^\infty 2\sinh(t/2)f_g(t)(D_g(t)-1)\dd t\\
 &\quad=\int_0^\infty \frac{t^2 f_g(t)}{2\sinh(t/2)}
 \paren{\frac{V_{g-1,2}(t,t)}{V_{g-1,2}}-\shc(t/2)^2}\dd t
 =O_Q(L^{-1}).
 \end{aligned}
\end{equation}
For $0<t<1$ use $0\le1-D_g\le1$ and $\norm{f_g}_\infty\ll_Q L^{-1}$.
For $t\ge1$ the bound $1-D_g(t)\ll t^2/g$ would leave
a growing factor $2\sinh\paren{t/2}$.

Take $R$ as in \eqref{eq:cutoff-R}, with $\alpha=8/3$ and $p=8/5$
as in Lemma~\ref{lem:source}. Expand $c_{G,b}$ in \eqref{eq:vol}
by \eqref{eq:wp-coeff-remainder} at
$G=g-1$, $b=2$ and $x_1=x_2=t$. The term with $s=0$ cancels
$\shc\paren{t/2}^2$. By \eqref{eq:Wgen} and \eqref{eq:wp-weight-remainder},
\begin{equation}\label{eq:nonsep-split}
 t^2\paren{\frac{V_{g-1,2}\paren{t,t}}{V_{g-1,2}}-\shc\paren{t/2}^2}
 =\sum_{s=1}^{R-1}\frac{W[F_{g-1,2,s}](t,t)}{(2g-2)^s}
  +\rho_{g-1,2}(t,t).
\end{equation}
Substitute \eqref{eq:nonsep-split} into \eqref{eq:nonsep-error} on
$t\ge1$. For the remainder,
\eqref{eq:tailV} and \eqref{eq:fdecay} in Lemma~\ref{lem:source} give
\[
 \begin{aligned}
 \abs{\int_1^\infty \frac{f_g\paren{t}\rho_{g-1,2}(t,t)}{2\sinh\paren{t/2}}\dd t}
 &\ll_Q e^{-cL^\alpha\sqrt{\log g}}\int_1^\infty
    e^{Ct-c_Q\paren{t/L}^p}\frac{\dd t}{L}\\
 &\le e^{-cL^\alpha\sqrt{\log g}+C_Q L^\alpha}
    \int_0^\infty e^{-\frac{c_Q}{2}u^p}\dd u\\
 &\ll_Q e^{-L^\alpha\paren{c\sqrt{\log g}-C_Q}}
    =o_Q\paren{L^{-1}},
 \end{aligned}
\]
where we used Young's inequality $Ct\le\frac{c_Q}{2}\paren{t/L}^p+C_Q L^\alpha$
and the substitution $u=t/L$.

For $1\le s<R$, let $I_s$ be the contribution of order $s$ to
\eqref{eq:nonsep-error} on $t\ge1$.
Expand $F_{g-1,2,s}$ by \eqref{eq:weightexp} in Lemma~\ref{lem:weight},
writing $a_\nu,b_\nu$ for the weights of $B_{\nu,1},B_{\nu,2}$.
Applying \eqref{eq:slots} to both factors in \eqref{eq:Wgen} gives
\begin{equation}\label{eq:nonsep-order}
 \begin{aligned}
 I_s&=\frac{1}{\paren{2g-2}^s}\sum_\nu c_\nu
      \bracket{v_1^{a_\nu}v_2^{b_\nu}}\Phi_\nu\paren{v_1,v_2},\\
 \Phi_\nu\paren{v_1,v_2}
 &=\int_1^\infty\frac{f_g\paren{t}}{2\sinh\paren{t/2}}
       A_{\nu,1}\paren{v_1,t}A_{\nu,2}\paren{v_2,t}\dd t,
 \end{aligned}
\end{equation}
where $A_{\nu,j}\paren{v,t}$ equals $2\sinh\paren{\sqrt{1+v}\,t/2}/\sqrt{1+v}$
for $B_{\nu,j}=\mathsf B_a$ and $2e^{vt/2}$ for $B_{\nu,j}=\delta_l$.
By \eqref{eq:fdecay} in Lemma~\ref{lem:source}, we may integrate in $t$
before extracting coefficients.

Take $\abs{v_1}=\abs{v_2}=\rho$, where $\rho=s^{1/\alpha}/L=o\paren{1}$ uniformly in $s$.
Each $A_{\nu,j}$ has at most two terms $c\,e^{\xi_jt/2}$ with
$\abs{c}\ll1$ and $\xi_j\in\braces{\pm\sqrt{1+v_j},v_j}$.
Substitute these exponentials into \eqref{eq:nonsep-order} and write
$2\sinh(t/2)=e^{t/2}(1-e^{-t})$. Each $\Phi_\nu$ is a sum of at most
four bounded multiples of
\begin{equation}\label{eq:nonsep-transform}
 J\paren{h}=\int_1^\infty f_g\paren{t}\frac{e^{ht}}{1-e^{-t}}\dd t,
 \qquad h=\frac{\xi_1+\xi_2-1}{2}.
\end{equation}
Since $\abs{\sqrt{1+v_j}-1}\le\rho$, we have
$\Re h\le\frac12+\rho$ and $\abs{\Im h}\le\rho$.
Replacing $1-e^{-t}$ by one costs
$O_Q\paren{L^{-1}}$, since $\Re h\le3/4$ for large $g$ and
$\norm{f_g}_\infty\ll_Q L^{-1}$. For $\Re h\le0$ we then use
$\norm{f_g}_1=\norm{f}_1$ by \eqref{eq:scaled-fourier}.
For $\Re h>0$, \eqref{eq:q-transform} gives
\[
 \int_1^\infty f_g\paren{t}e^{ht}\dd t
 =Q\paren{L^2h^2}-\int_{-\infty}^1 f_g\paren{t}e^{ht}\dd t
 =Q\paren{L^2h^2}+O_Q\paren{1}.
\]
Integrate \eqref{eq:mg-def} horizontally from $i\Im h$ to $h$.
By \eqref{eq:Qglobal},
\eqref{eq:mg-x} in Lemma~\ref{lem:source} and $\paren{L\rho}^\alpha=s$,
\[
 \begin{aligned}
 \abs{Q\paren{L^2h^2}}
 &\le \abs{Q\paren{-L^2\paren{\Im h}^2}}
    +\int_0^{\Re h}\abs{M_g\paren{x+i\Im h}}\dd x\\
 &\le C_Q+C_Q e^{C_Q\paren{L\rho}^\alpha}
             \int_0^\infty L e^{-c_Q\paren{Lx}^\alpha}\dd x
 \le C_Q^s.
 \end{aligned}
\]
Thus \eqref{eq:nonsep-transform} gives $|J(h)|\le C_Q^s$ and hence
$|\Phi_\nu|\le(C'_Q)^s$. Cauchy's formula in each variable gives
\begin{equation}\label{eq:nonsep-coeff}
 \abs{\bracket{v_1^{a_\nu}v_2^{b_\nu}}\Phi_\nu}
 \le \rho^{-a_\nu}\rho^{-b_\nu}
     \sup_{\abs{v_1}=\abs{v_2}=\rho}\abs{\Phi_\nu\paren{v_1,v_2}}
 \le C_Q^s\rho^{1-3s},
\end{equation}
where we used $a_\nu+b_\nu\le3s-1$. This and
$\sum_\nu\abs{c_\nu}\le C^{s+2}(s+2)^s$ follow from
\eqref{eq:weightbounds} in Lemma~\ref{lem:weight}.
Using the coefficient bound \eqref{eq:nonsep-coeff} in \eqref{eq:nonsep-order} gives
\[
 \begin{aligned}
 \abs{I_s}
 &\le \frac{C_Q^s\paren{s+2}^s}{\paren{2g-2}^s}\rho^{1-3s}
 \le \frac{C_Q^s s^s}{L^{3s}}\paren{\frac{s^{1/\alpha}}{L}}^{1-3s}\\
 &=\frac{C_Q^s}{L}\,s^{s+\frac{1-3s}{\alpha}}
 =\frac{C_Q^s}{L}\,s^{\frac{3-s}{8}},
 \end{aligned}
\]
where $2g-2=2L^3/\pi^2$ and $\alpha=8/3$.
Since $\sum_{s\ge1}C_Q^s s^{\frac{3-s}{8}}$ converges, we obtain
$\sum_{1\le s<R}\abs{I_s}=O_Q\paren{L^{-1}}$. Together with the
remainder and the integral over $0<t<1$, this proves \eqref{eq:nonsep-error}.

Use \eqref{eq:nonsep-first} and \eqref{eq:nonsep-error} for $k=1$ and
\eqref{eq:nonsep-second} for $k=2$ in \eqref{eq:nonsep-integral}. Including the terms
with $k\ge3$ and multiplying by $1+O(g^{-1})$ completes the proof.
\end{proof}

\subsection{The support of a geodesic and the Euler characteristic cutoff}\label{sec:filled}
We turn to the last term of \eqref{eq:mean-trace}, the contribution
of simple separating and nonsimple geodesics and their iterates.
Let $\eta$ be a nonsimple primitive closed geodesic on a compact
hyperbolic surface $X$, possibly with geodesic boundary. We say that
$\eta$ \emph{fills} a connected geodesic subsurface $Y$ containing
$\eta$ if cutting $Y$ along $\eta$ gives only disks and annuli.

Following Wu and Xue~\cite[Proposition~7]{wxtrace}, take a sufficiently
small closed $\varepsilon$-neighborhood $N$ of $\eta$. Fill in the disks
bounded by contractible components of $\partial N$ and deform the remaining
components to their geodesic representatives. If two components of
$\partial N$ have the same representative, we also fill in the annulus
they cobound, so that this geodesic lies in the interior. The resulting
subsurface $Y$, called the \emph{support} of $\eta$, is filled by $\eta$
and has pairwise distinct boundary geodesics.
We call each connected component $B$ of $\overline{X\setminus Y}$
a \emph{complementary subsurface with geodesic boundary} of $\eta$.

Wu and Xue's proof applies equally to surfaces with geodesic boundary.
Together with Gauss--Bonnet, it gives
\begin{equation}\label{eq:py}
 \ell\paren{\partial Y}\le 2\ell_\eta,\qquad
 2\pi\abs{\chi\paren{Y}}=\operatorname{Area}\paren{Y}\le 4\ell_\eta.
\end{equation}

Now suppose that $X$ is closed of genus $g$. For a simple separating
geodesic $\eta$, we take the two connected components obtained by cutting $X$
along $\eta$ as its complementary subsurfaces. Set
\begin{equation}\label{eq:cutoff-R}
 R=\left\lceil\frac{L^\alpha}{\sqrt{\log g}}\right\rceil
 \sim\frac{\paren{\pi^2 g}^{\frac{8}{9}}}{\sqrt{\log g}}
 =o\paren{g},\qquad \alpha=\frac{8}{3}.
\end{equation}

\begin{lem}\label{lem:cut}
For every fixed $D>0$,
\[
 \E_g^{\mathrm{WP}}\bracket{
 \sum_{\eta}\sum_{k\ge1}\frac{\abs{w_g\paren{k\ell_\eta}}}{k}}
 =O_{Q,D}\paren{g^{-D}},
\]
where the first sum is over all $\eta\in\mathcal P^c\paren{X}$ for which
every complementary subsurface $B$ satisfies $\abs{\chi\paren{B}}\le 2g-2-R$.
\end{lem}
\begin{proof}
We first estimate the contribution of long geodesics.
Take $T=L^\alpha\paren{\log g}^{\frac{1}{4}}=o\paren{g}$. For $t\ge1$,
we bound $f$ in \eqref{eq:wg} by \eqref{eq:fdecay} in Lemma~\ref{lem:source} to get
\begin{equation}\label{eq:long-iterate-weight}
 \sum_{k\ge1}\frac{\abs{w_g\paren{kt}}}{k}\le C_Q e^{-\frac{t}{2}-c_Q\paren{\frac{t}{L}}^p}.
\end{equation}
By \eqref{eq:primitive-count},
$\#\braces{\eta\in\mathcal P\paren{X}:j\le\ell_\eta\le j+1}\le Cge^j$
for every $j\ge0$. Since
$\frac{1}{T}\paren{\frac{T}{L}}^p\to\infty$, summing \eqref{eq:long-iterate-weight}
over these intervals gives, uniformly in $X$,
\[
 \sum_{\substack{\eta\in\mathcal P\paren{X}\\\ell_\eta>T}}
 \sum_{k\ge1}\frac{\abs{w_g\paren{k\ell_\eta}}}{k}
 \ll_Q g\sum_{j\ge\lfloor T\rfloor}
 e^{\frac{j}{2}-c_Q\paren{\frac{j}{L}}^p}
 =O_{Q,D}\paren{g^{-D}}.
\]

It remains to consider $\ell_\eta\le T$. If $\eta$ is nonsimple, let
$Y$ be the subsurface filled by $\eta$. By \eqref{eq:py},
\[
 \ell\paren{\partial Y}\le 2T,\qquad
 \abs{\chi\paren{Y}}\le\frac{2T}{\pi}=o\paren{g}.
\]
Cutting along $\partial Y$ gives a dual graph $\Gamma$ with one vertex
for $Y$, one for each complementary subsurface and one edge for each
of the $a=\#\partial Y\le 2+\abs{\chi\paren{Y}}$ boundary components of $Y$. If $\eta$ is simple
and separating, cut along $\eta$ itself. In this case $\Gamma$ has
two vertices and $a=1$.

For each vertex $v$, let $h_v$ and $b_v$ denote the genus and the number
of boundary components of the corresponding subsurface, respectively.
Thus $b_v$ is the valency of $v$. Set $q_v=2h_v-2+b_v$.
By the hypothesis on the complementary subsurfaces
and the bound $\abs{\chi\paren{Y}}=o\paren{g}$ in the nonsimple case,
for large $g$ we have
\[
 1\le q_v\le 2g-2-R,\qquad \sum_v q_v=2g-2,\qquad \sum_v b_v=2a.
\]
Form the first group by taking vertices in nonincreasing order of $q_v$
until their sum $q$ first reaches or exceeds $R$. The remaining vertices
form the second group. If the first group contains more than one vertex,
then every $q_v<R$, so $q<2R\le 2g-2-R$ for large $g$. Thus the two
group sums $q$ and $2g-2-q$ both lie in $\bracket{R,2g-2-R}$.
The groups need not induce connected subgraphs.

For fixed $a$ and $q$, we claim that
\begin{equation}\label{eq:star}
 \frac{1}{V_g}\sum_\Gamma\prod_{v\in V\paren{\Gamma}}V_{h_v,b_v}
 \le \frac{C^a}{\sqrt{g}}\binom{2g-4}{q-1}^{-1}.
\end{equation}
The sum runs over all such dual graphs, including all assignments of
genera to the vertices and all choices of the two groups with sums
$q$ and $2g-2-q$.

First count the graphs before assigning genera. For nonsimple $\eta$,
order the $r$ vertices corresponding to the complementary subsurfaces.
All edges join these vertices to the vertex for $Y$, so their valencies
determine the graph up to isomorphism. Parallel edges are unlabeled.
The valencies are $r$ positive integers summing to $a$, so there are
$\sum_{r=1}^a\binom{a-1}{r-1}=2^{a-1}$ possible lists in total.
For simple separating $\eta$ the graph consists of a single edge.
In either case there are $s\le a+1$ vertices and at most $2^s$ choices
for the first group.

Fix the graph and the two groups. Write $C_0$ for the constant in
\eqref{eq:zero}. For each assignment of genera, use the upper bound
for each $V_{h_v,b_v}$ and the lower bound for $V_g$ to obtain
\begin{subequations}
\begin{equation}\label{eq:vertex-volumes}
 \frac{\prod_v V_{h_v,b_v}}{V_g}
 \le C_0^{s+1}\frac{\prod_v U_{q_v}}{U_{2g-2}}
 \le C^a\sqrt{g}\,\frac{\prod_v\paren{q_v-1}!}{\paren{2g-3}!}.
\end{equation}
Since $\sum_v q_v=2g-2$,
the powers of $4\pi^2$ give $\paren{4\pi^2}^{1-s}$ and the square roots
give $\sqrt{\frac{2g-2}{\prod_v q_v}}\le\sqrt{2g-2}$.

With the valencies fixed, each $q_v$ determines
$h_v=\paren{q_v+2-b_v}/2$. We may therefore bound the sum over genera
by summing over all positive integers $q_v$ with the prescribed group sums.
For a group of $l$ vertices with sum $q$, iterating
$\sum_{i=0}^d i!\paren{d-i}!\le3d!$ gives
\begin{equation}\label{eq:group-factorials}
 \sum_{\substack{q_1+\cdots+q_l=q\\q_i\ge1}}\prod_{i=1}^l\paren{q_i-1}!
 \le 3^{l-1}\paren{q-l}!\le3^{l-1}\paren{q-1}!.
\end{equation}
\end{subequations}
We sum \eqref{eq:vertex-volumes} over the genera using \eqref{eq:group-factorials}
for each group. Absorbing $3^{s-2}$ and the number of graphs and partitions
into $C^a$, we bound the left hand side of \eqref{eq:star} by
\[
 C^a\sqrt{g}\,\frac{\paren{q-1}!\paren{2g-3-q}!}{\paren{2g-3}!}
 =\frac{C^a\sqrt{g}}{2g-3}\binom{2g-4}{q-1}^{-1}.
\]
Since $2g-3\ge g$ for $g\ge3$, the claim follows.

Each boundary length occurs twice in the product of the volumes.
Thus \eqref{eq:upperV} gives a factor at most
$\prod_i\shc(x_i/2)^2\le e^{\sum_i x_i}\le e^{2T}$.
The twist and length integrals in Mirzakhani's integration formula
therefore contribute at most
\begin{equation}\label{eq:cut-twists}
 e^{2T}\int_{\substack{x_i\ge0\\\sum_i x_i\le2T}}\prod_{i=1}^a x_i\dd x_i
 =e^{2T}\frac{\paren{2T}^{2a}}{\paren{2a}!}\le e^{4T}.
\end{equation}
By \eqref{eq:primitive-count},
$\#\braces{\eta\in\mathcal P\paren{X}:\ell_\eta\le T}\le Cge^T$.
For $\ell_\eta\ge1$, \eqref{eq:long-iterate-weight} gives
$\sum_{k\ge1}\abs{w_g(k\ell_\eta)}/k\ll_Q 1$.
This includes every nonsimple $\eta$ by \eqref{eq:nonsimple-length}.
For simple separating geodesics of length $x<1$, we integrate the
bound \eqref{eq:short-iterate-weight} against $x\dd x$.

We have $\sum_{1\le a\le 2+2T/\pi}C^a\le e^{CT}$.
For $R\le q\le 2g-2-R$, symmetry and unimodality give
$\binom{2g-4}{q-1}\ge\binom{2g-4}{R-1}$.
Multiplying \eqref{eq:star} by the bound \eqref{eq:cut-twists} and
the count $Cge^T$, then summing over $a$ and $q$, bounds the
contribution from $\ell_\eta\le T$ by
\[
 \sqrt{g}\,e^{CT}\sum_{R\le q\le 2g-2-R}\binom{2g-4}{q-1}^{-1}
 \le 2g^{3/2}e^{CT}\binom{2g-4}{R-1}^{-1}
 =O_{Q,D}\paren{g^{-D}},
\]
since
\[
 \log\binom{2g-4}{R-1}\ge \paren{R-1}\log\frac{2g-4}{R-1}
 \asymp L^\alpha\sqrt{\log g},\qquad T=o\paren{L^\alpha\sqrt{\log g}}.
 \qedhere
\]
\end{proof}

\subsection{Integration over subsurfaces with connected complement}\label{sec:dt}
By Lemma~\ref{lem:cut}, it remains to consider $\eta\in\mathcal P^c\paren{X}$
with a complementary subsurface $B$ satisfying $\abs{\chi\paren{B}}>2g-2-R$.
Such a $B$ is unique for large $g$ since $R=o\paren{g}$ and
$\sum_{B'}\abs{\chi\paren{B'}}\le 2g-2$, where $B'$ runs over the
complementary subsurfaces of $\eta$. Let $S=\overline{X\setminus B}$. For nonsimple $\eta$,
$S$ is the union of its support $Y$ and all the other complementary
subsurfaces. Thus $S$ is connected and $\partial S\subseteq\partial Y$,
although $\eta$ need not fill $S$. For simple separating $\eta$,
$S$ is the other connected component of the cut surface and $\partial S=\eta$.

Let $h$ be the genus of $S$ and label its boundary components
$\beta_1,\ldots,\beta_b$. Then
\[
 m=\abs{\chi\paren{S}}=2h-2+b=2g-2-\abs{\chi\paren{B}}<R,\qquad
 b\le m+2.
\]
The genus of $B$ is $G=g-h-b+1$.
We say that a nonsimple geodesic on $S$ \emph{hits} $\beta_f$ if
$\beta_f$ is a boundary component of its support. A boundary geodesic
hits only itself, and an interior simple closed geodesic hits none.
Each $\eta^k$ hits the same boundary components as $\eta$.

Conversely, start with any $S$ of type $\paren{h,b}$ with $1\le m<R$
and glue a connected surface $B$ of genus $G$ along all $b$ boundary
components. Then $\abs{\chi\paren{B}}=2g-2-m>2g-2-R$.
For a nonsimple geodesic $\eta$ on $S$, its support $Y$ is unchanged
by gluing. The component of
$\overline{X\setminus Y}$ containing $B$ consists of $B$ together with
exactly those connected components of $\overline{S\setminus Y}$ that meet $\partial S$.
Thus $B$ is itself a complementary subsurface of $\eta$ precisely when
$\partial S\subseteq\partial Y$. For simple $\eta$, cutting along $\eta$
gives $B$ as a connected component precisely when $b=1$ and $\eta=\partial S$.
For each retained geodesic $\eta$, there is therefore exactly one such
subsurface $S$ on which $\eta$ hits every boundary component.
Here we regard the boundary components as unlabeled.

For $\eta\in\mathcal P(S)$ and $k\ge1$, write
\begin{subequations}
\begin{equation}\label{eq:hits}
 \operatorname{hit}(\eta^k)=\operatorname{hit}(\eta)=\braces{f:\eta\text{ hits }\beta_f},\qquad
 \mathcal C_*(S)=\braces{\eta^k:\operatorname{hit}(\eta)=\{1,\ldots,b\}} .
\end{equation}
Let $\mathcal C(S)\subseteq\mathcal C_*(S)$ be a measurable family determined
by the metric on $S$ and invariant under relabeling its boundary components.
For measurable $W$ with $\abs{W(\mathbf x)}\le C_W e^{C_W\sum_f x_f}$ set
\begin{equation}\label{eq:signed-integral}
 \mathcal S_{h,b}(W;\mathcal C)
 =\int_{\R_+^b} W(\mathbf x)
 \int_{\mathcal M_{h,b}(\mathbf x)}
 \sum_{\substack{\eta\in\mathcal P\paren{S},\ k\ge1\\\eta^k\in\mathcal C\paren{S}}}
 \frac{w_g(k\ell_\eta)}{k}\dWP_{h,b,\mathbf x}(S)\dd\mathbf x.
\end{equation}
Here $x_f=\ell_{\beta_f}$ and the inner integral uses the unnormalized WP measure
at fixed $\mathbf x$.
We count both orientations of each primitive geodesic, including those on the boundary.
We unfold along $\partial S$ as in the proof of \cite[Theorem~7.1]{mir}.
Integrating over $B$ gives $V_{G,b}(\mathbf x)$ and leaves the integral
over $S$ in \eqref{eq:signed-integral}. The contribution of $\mathcal C$
to \eqref{eq:mean-trace} is
\begin{equation}\label{eq:wpavg}
 \frac{V_{G,b}}{b!\,V_g}\mathcal S_{h,b}(W[c_{G,b}];\mathcal C),
 \qquad W[c_{G,b}](\mathbf x)=\frac{V_{G,b}(\mathbf x)}{V_{G,b}}\prod_f x_f .
\end{equation}
\end{subequations}
The weight follows from \eqref{eq:vol} and \eqref{eq:Wgen}.
Integration over the twists gives $\prod_f x_f$ and $1/b!$ accounts for the boundary labels.

Let $I=\braces{\alpha_1,\ldots,\alpha_{3m}}$ be a maximal system of
disjoint cuts on $S$. We single out the closed geodesics that cross
each $\alpha_i$ exactly twice.
Fix a sufficiently large constant $B_0$ and set
\begin{equation}\label{eq:shear-cutoff}
 \Phi=2+\log L,\qquad U=B_0\log\Phi.
\end{equation}
For type $(h,b)$ use the shear coordinates of \eqref{eq:shear-boundaries}
in Theorem~\ref{thm:density}. Consider the region
\begin{equation}\label{eq:cone}
              z_i\ge2U,\qquad x_f=\sum_i m_{fi}z_i,\qquad
                         \ell\paren{\partial S}=2\sum_{i=1}^{3m} z_i.
\end{equation}
Here $m_{fi}$ counts the ends of $\alpha_i$ on $\beta_f$.
Since $e^{-z_i}\le e^{-2U}$, the endpoint ratios in
\eqref{eq:fan-recurrence} satisfy $\max_a F_a\le1+e^{-2U}\max_a F_a$.
Using $1\le F_a\le(1-e^{-2U})^{-1}$ in \eqref{eq:fan-length}
gives $\ell_i\asymp e^{-z_i/2}$.
By \eqref{eq:collar-width} all $3m$ collars are wide for large $g$. There is at most one such $I$,
since at most $3m$ cuts have wide collars.

For $\eta\in\mathcal P\paren{S}$ and $k\ge1$, let $\gamma=\eta^k$
and let $n_i\paren{\gamma}$ be the number of times $\gamma$ crosses
$\alpha_i$, counted with multiplicity. If $\gamma$ runs along
$\beta_f$, we call it \emph{peripheral} and count the endpoints of $\alpha_i$
on $\beta_f$ once per traversal.
Write $n_i=n_i\paren{\gamma}$ when $\gamma$ is fixed. Define
\begin{equation}\label{eq:dt}
 \mathcal D\paren{S}=\braces{\eta^k\,\middle|\,
 \begin{gathered}
  \eta\in\mathcal P\paren{S},\quad k\in\Z_{\ge1},\\
  \exists\, I\text{ satisfying }\eqref{eq:cone}
  \text{ such that }n_i\paren{\eta^k}=2\quad\paren{1\le i\le 3m}
 \end{gathered}}.
\end{equation}

\begin{lem}\label{lem:double-crossing}
Every member of $\mathcal D\paren{S}$ is primitive and hits every boundary component. Thus
\[
 \mathcal D\paren{S}\subseteq\mathcal P\paren{S}\cap\mathcal C_*\paren{S}
 =\braces{\eta\in\mathcal P\paren{S}:\eta\text{ hits }\beta_f\text{ for all }1\le f\le b}.
\]
\end{lem}

\begin{proof}
Fix $\gamma=\eta^k\in\mathcal D\paren{S}$ and choose $I$ as in \eqref{eq:dt},
so that $n_i(\gamma)=2$ for every $i$.

\step{Step 1. Primitivity}
In each right-angled hexagon obtained by cutting $S$ along $I$, label
the three cut sides $i,j,r$, even if two project to the same orthogeodesic.
Each geodesic segment of $\gamma$ between successive cuts joins distinct
cut sides, since two geodesic lines in the plane meet at most once.
For a peripheral $\gamma$ these
segments are the sides of the hexagon lying on $\partial S$. Let $a_{ij},a_{jr},a_{ri}$
count the geodesic segments joining the indicated pairs of sides in either direction.
Each cut side has exactly two endpoints of geodesic segments, so
\[
 a_{ij}+a_{ri}=a_{ij}+a_{jr}=a_{jr}+a_{ri}=2.
\]
Hence $a_{ij}=a_{jr}=a_{ri}=1$. Since $\gamma=\eta^k$, each of these
counts is divisible by $k$. Thus $k=1$ and $\gamma=\eta$ is primitive.

\step{Step 2. Hitting all boundary components}
If $\eta$ runs along $\beta_f$, then $m_{fi}=n_i(\eta)=2$ for every $i$.
Since every boundary component is incident to a cut, $b=1$.

Suppose a nonperipheral $\eta$ misses $\beta_f$. For nonsimple $\eta$,
take the complementary subsurface containing $\beta_f$. For simple
$\eta$, cut along $\eta$ and take the connected component containing
$\beta_f$. In either case the resulting subsurface has negative Euler
characteristic, so it contains an essential arc from $\beta_f$ to itself.
Its orthogeodesic representative $\alpha$ is disjoint from $\eta$,
so $\alpha\notin I$.

In the first hexagon traversed by $\alpha$, let $i,j$ be the cut sides
adjacent to the side where $\alpha$ starts. Since $\alpha$, $i$ and $j$
are distinct perpendiculars to this side, $\alpha$ meets neither $i$ nor
$j$ there. If it ended on either of the other two boundary sides of the
hexagon, it would coincide with $i$ or $j$ by uniqueness of the common
perpendicular. Thus $\alpha$ reaches the third cut side $r$. The
segment of $\eta$ joining $i$ to $j$ in Step~1 separates $r$ from the
starting side, so $\alpha$ crosses $\eta$, a contradiction.
\end{proof}

By Lemma~\ref{lem:double-crossing} we may take $\mathcal C=\mathcal D$ in
\eqref{eq:wpavg}. Summing over types gives the graph contribution
\begin{equation}\label{eq:graph-total}
 \mathcal G_g\paren{Q}=
 \sum_{\substack{h\ge0,\ b\ge1\\1\le 2h-2+b<R}}
 \frac{V_{G,b}}{b!\,V_g}\mathcal S_{h,b}(W[c_{G,b}];\mathcal D).
\end{equation}

For the iterates in $\mathcal C_*\setminus\mathcal D$ write
\begin{subequations}
\begin{equation}\label{eq:delta-hb}
 \Delta_{h,b}(W)=\mathcal S_{h,b}(W;\mathcal C_*)-
                 \mathcal S_{h,b}(W;\mathcal D).
\end{equation}
Thus the remainder in \eqref{eq:reduction} is
\begin{equation}\label{eq:geomrem}
 \mathcal R_g\paren{Q}=
 \sum_{\substack{h\ge0,\ b\ge1\\1\le 2h-2+b<R}}
 \frac{V_{G,b}}{b!\,V_g}\Delta_{h,b}(W[c_{G,b}]).
\end{equation}
\end{subequations}

To expand $W[c_{G,b}]$ in \eqref{eq:geomrem}, order the markings by their
boundary labels and substitute \eqref{eq:wp-coeff-remainder} into \eqref{eq:Wgen}.
This gives
\begin{equation}\label{eq:rem-weight}
 W[c_{G,b}](\mathbf x)
 =\sum_{s=0}^{R-1}\frac{W[F_{G,b,s}](\mathbf x)}{(2G-2+b)^s}
   +\rho_{G,b}(\mathbf x),
\end{equation}
where $\rho_{G,b}$ is the truncation error in \eqref{eq:wp-weight-remainder},
bounded in \eqref{eq:tailV}.
Substitute \eqref{eq:rem-weight} into \eqref{eq:geomrem} and use the linearity
of $\Delta_{h,b}$. With the same range of $(h,b)$ we obtain
\begin{subequations}
\begin{align}
 \mathcal R_g(Q)
   &=\sum_{s=0}^{R-1}\mathcal R_{g,s}(Q)+\mathcal E_g(Q),\label{eq:rem-split}\\
 \mathcal R_{g,s}(Q)
   &=\sum_{h,b}\frac{V_{G,b}}{b!\,V_g(2G-2+b)^s}
                 \Delta_{h,b}\paren{W[F_{G,b,s}]},\label{eq:rem-order}\\
 \mathcal E_g(Q)
   &=\sum_{h,b}\frac{V_{G,b}}{b!\,V_g}\Delta_{h,b}\paren{\rho_{G,b}}.\label{eq:rem-tail}
\end{align}
\end{subequations}

\begin{prop}\label{prop:rem}
For each fixed test function $Q$ as in \rs{test-functions},
\[
 \abs{\mathcal R_g\paren{Q}}\le L^{-\frac{1}{2}+o_Q\paren{1}}
                    \qquad\paren{g\to\infty}.
\]
\end{prop}
\begin{proof}
We first estimate the terms of the volume expansion in \eqref{eq:rem-order}
using Corollary~\ref{prop:mainest} with $P_s=F_{G,b,s}$.
Since $2G-2+b=2g-2-m\ge g$, \eqref{eq:ratio} gives
\begin{equation}\label{eq:rem-prefactor}
 \frac{V_{G,b}}{b!\,V_g(2G-2+b)^s}\le\paren{\frac{A}{L^3}}^{m+s}
\end{equation}
for an absolute $A$. At order zero $F_{G,b,0}=1$, so the weight is
$W[1](\mathbf x)=\prod_f 2\sinh(x_f/2)$ by \eqref{eq:Wgen}.
For $1\le s<R$, \eqref{eq:weightexp} in Lemma~\ref{lem:weight} gives
\[
 F_{G,b,s}(\mathbf d)=\sum_\nu c_\nu\prod_{f=1}^b B_{\nu,f}(d_f).
\]
By \eqref{eq:weightbounds} in Lemma~\ref{lem:weight} and $b\le m+2$, we have
\[
 \sum_f\operatorname{wt}(B_{\nu,f})\le3s-1,\qquad
 \sum_\nu\abs{c_\nu}\le C^{b+s}(b+s)^s\le A^{m+s}(1+m+s)^s,
\]
after increasing $A$ if necessary. Use the volume bound \eqref{eq:rem-prefactor} in
\eqref{eq:rem-order}. The two bounds in Corollary~\ref{prop:mainest} now give
\begin{equation}\label{eq:rem-orders-bound}
 \abs{\mathcal R_{g,0}(Q)}\le L^{-1/2+o_Q(1)},\qquad
 \sum_{s=1}^{R-1}\abs{\mathcal R_{g,s}(Q)}\le L^{-1+o_Q(1)}.
\end{equation}

For the truncation error $\mathcal E_g(Q)$ in \eqref{eq:rem-tail},
take $W=\rho_{G,b}$ in \eqref{eq:signed-integral} and use \eqref{eq:delta-hb}.
Group the iterates in $\mathcal C_*\setminus\mathcal D$ by
$j\le t=k\ell_\eta<j+1$, $j\ge0$.
Since $\eta$ hits every boundary component, \eqref{eq:py} gives
$\sum_f x_f\le2t$ for nonsimple $\eta$, and the same bound holds for
a boundary geodesic. Use $\sum_f x_f\le2j+2$ in \eqref{eq:tailV}
and $t\ge j$ in the first bound of \eqref{eq:weight-fixed}. This gives
\begin{subequations}
\begin{equation}\label{eq:rem-kernel}
 \abs{\rho_{G,b}(\mathbf x)w_g(t)}
 \ll_Q L^{-1}\exp\paren{-cL^\alpha\sqrt{\log g}+Cj-c_Q(j/L)^p}.
\end{equation}
For fixed $j$, the boundary lengths lie in a simplex of volume
$(2j+2)^b/b!\le e^{2j+2}$. On this simplex,
\eqref{eq:upperV}, \eqref{eq:zero} and \eqref{eq:ratio} give
\begin{equation}\label{eq:rem-moduli}
 \frac{V_{G,b}}{V_g}V_{h,b}(\mathbf x)
 \le C^{m+1}(m-1)!\,g^{-m}e^{j+1}\ll e^{j+1},
\end{equation}
\end{subequations}
since $m<R=o(g)$. By \eqref{eq:primitive-count} and \eqref{eq:nonsimple-length},
there are at most $Cm(1+j)e^j$ nonsimple iterations
in this interval on each $S$. For a simple $\eta$ we must have $b=1$
and $\eta=\beta_1$ up to orientation. In this case $t=kx_1$, so
$\dd x_1/k=\dd t/k^2$ and the sum over $k$ converges.

Use \eqref{eq:rem-kernel} for the weight and \eqref{eq:rem-moduli} for the volume
in \eqref{eq:rem-tail}.
Summing over $j$ and all types gives
\[
 \abs{\mathcal E_g(Q)}
 \ll_Q \frac{g^C}{L}e^{-cL^\alpha\sqrt{\log g}}
               \sum_{j\ge0}e^{Cj-c_Q(j/L)^p},
\]
where $g^C$ absorbs the number of types and the factor $m$.
Since $p/(p-1)=\alpha$, we have $Cj\le\frac{c_Q}{2}(j/L)^p+C_Q L^\alpha$.
Hence the sum is $O_Q(Le^{C_Q L^\alpha})$, and
\begin{equation}\label{eq:rem-tail-bound}
 \abs{\mathcal E_g(Q)}
 \ll_Q g^C e^{-cL^\alpha\sqrt{\log g}+C_Q L^\alpha}=o_Q(L^{-1}).
\end{equation}
Use \eqref{eq:rem-orders-bound} for the volume expansion and \eqref{eq:rem-tail-bound}
for the truncation error in \eqref{eq:rem-split} to complete the proof.
\end{proof}

\begin{lem}\label{lem:remainder}
For every fixed $D>0$,
\[
 \E_g^{\mathrm{WP}}\bracket{
 \sum_{\eta\in\mathcal P^c\paren{X}}
 \sum_{k\ge1}\frac{w_g\paren{k\ell_\eta}}{k}}
 -\mathcal G_g\paren{Q}
 =\mathcal R_g\paren{Q}+O_{Q,D}\paren{g^{-D}}.
\]
In particular, the left hand side is $O_Q\paren{L^{-\frac{1}{2}+o_Q(1)}}$.
\end{lem}
\begin{proof}
By Lemma~\ref{lem:cut}, up to an error of $O_{Q,D}\paren{g^{-D}}$ we may
restrict the sum to $\eta$ with a complementary subsurface $B$ satisfying
$\abs{\chi\paren{B}}>2g-2-R$. For each type $\paren{h,b}$ of
$S=\overline{X\setminus B}$, take $\mathcal C=\mathcal C_*$ in \eqref{eq:wpavg}.
Splitting off $\mathcal D$ by \eqref{eq:delta-hb} and summing over types gives
$\mathcal G_g(Q)+\mathcal R_g(Q)$ by \eqref{eq:graph-total} and \eqref{eq:geomrem}.
Taking $D=1$ in the first assertion and applying Proposition~\ref{prop:rem}
gives the second.
\end{proof}

\subsection{The contribution of trivalent ribbon graphs}\label{sec:graphmain}

To compute $\mathcal G_g\paren{Q}$ in \eqref{eq:graph-total}, we encode
the geodesics in $\mathcal D(S)$ from \eqref{eq:dt} as walks on trivalent
ribbon graphs. For fixed $m$, each walk gives the same leading term.

The cuts in \eqref{eq:cone} divide $S$ into $2m$ hexagons. The dual
ribbon graph $\Gamma$ is connected and trivalent, with $2m$ vertices, $3m$ edges and
$b$ faces. We allow loops and multiple edges. Conversely, a connected trivalent ribbon graph with $2m$ vertices and $b$ faces recovers $S$ topologically.

Let $\vec E\paren{\Gamma}$ be the set of oriented edges. Write $s\paren{e}$
and $t\paren{e}$ for the initial and terminal vertices, $\bar e$ for the
reverse of $e$ and $\abs{e}$ for the underlying unoriented edge.
Reading the indices modulo $6m$, define
\begin{equation}\label{eq:walks}
 \mathcal T\paren{\Gamma}=
 \braces{\paren{e_1,\ldots,e_{6m}}\in\vec E\paren{\Gamma}^{6m}
 \,\middle|\,
 \begin{gathered}
 t\paren{e_k}=s\paren{e_{k+1}},\quad e_{k+1}\ne\bar e_k
 \quad\text{for all }k,\\
 \#\braces{k:\abs{e_k}=a}=2\quad\text{for all }a\in E\paren{\Gamma}
 \end{gathered}} \big/ {\sim},
\end{equation}
where $\sim$ identifies cyclic shifts only. An oriented closed geodesic
has no distinguished starting point, but reversing its direction gives
a different walk.

\begin{samepage}
Each crossing of a cut determines an oriented edge of $\Gamma$.
Between consecutive crossings, including the last and the first,
the geodesic lies in a single hexagon. In Figure~\ref{fig:walk-conditions}(a),
the two marked points on the dashed cut sides correspond to $e_k$
and $e_{k+1}$. The arc joining them represents the turn at the vertex
dual to the hexagon. In a lift, a geodesic cannot meet the same cut
side twice. This rules out the dotted return path and gives $e_{k+1}\ne\bar e_k$.

If $e_k$ is a loop, the two copies of the same cut lie in this
hexagon, so $e_{k+1}=e_k$ is allowed. In Figure~\ref{fig:walk-conditions}(b),
the geodesic crosses from $a^+$ to $a^-$ first at $p$ and then at $q$.
Thus the walk traverses the same oriented loop $e$ twice, with $\abs{e}=a$.
As shown in Step~1 of the proof of Lemma~\ref{lem:double-crossing},
exactly one segment joins each pair of cut sides in both (b) and (c).
\par\nopagebreak\addvspace{\medskipamount}\nopagebreak
\noindent\begin{minipage}{\linewidth}
\makeatletter\def\@captype{figure}\makeatother
\setlength{\abovecaptionskip}{5pt}
\centering
\begin{tikzpicture}[font=\small,deep,
 hexagon/.pic={
   \foreach \a in {30,150,270}{
     \draw[thick,rotate=\a] (-30:.517638)
       arc[start angle=195,end angle=165,radius=1];
   }
   \foreach \a in {90,210,330}{
     \draw[deep,thick,densely dashed,rotate=\a] (-30:.517638)
       arc[start angle=195,end angle=165,radius=1];
   }},
 passage/.pic={
   \draw[accent,line width=1.1pt,-stealth] (-60:.414214)
     arc[start angle=187.79235,end angle=179,radius=2.645751];
   \draw[accent,line width=1.1pt] (.183079,.046175)
     arc[start angle=179,end angle=172.20765,radius=2.645751];
 }]
 \foreach \x in {0,4.4,8.8}{
  \begin{scope}[shift={(\x,0)},scale=3]
   \pic[scale=3] {hexagon};
  \end{scope}
 }
 \begin{scope}[scale=3]
  \pic[scale=3,rotate=270] {passage};
  \fill[deep] (210:.414214) circle[radius=.55pt]
    node[left=2pt] {$e_k$};
  \fill[deep] (330:.414214) circle[radius=.55pt]
    node[right=2pt] {$e_{k+1}$};
  \draw[deep!65,densely dotted,-stealth] (-.14,.42406)
    .. controls (-.14,.05) and (.14,.05) .. (.14,.42406);
  \node at (0,.22) {$\times$};
 \end{scope}
 \begin{scope}[shift={(4.4,0)},scale=3]
  \draw[accent,line width=1.1pt,-stealth] (.14,.424062)
    arc[start angle=-162.67305,end angle=-150.29809,radius=1.539899];
  \draw[accent,line width=1.1pt] (.272440,.119680)
    arc[start angle=-150.29809,end angle=-140.17312,radius=1.539899];
  \draw[accent,line width=1.1pt,-stealth] (-.427403,-.103579)
    arc[start angle=82.30591,end angle=72.75431,radius=2.522693];
  \draw[accent,line width=1.1pt] (-.017250,-.194281)
    arc[start angle=72.75431,end angle=64.93937,radius=2.522693];
  \draw[accent,line width=1.1pt,-stealth] (-.303403,-.318353)
    arc[start angle=-21.42255,end angle=-11.51173,radius=2.427091];
  \draw[accent,line width=1.1pt] (-.184544,.083755)
    arc[start angle=-11.51173,end angle=-3.40288,radius=2.427091];
  \foreach \s/\side in {-1/-,1/+}{
   \fill[deep] (\s*.14,.424062) circle[radius=.55pt];
   \fill[deep] (\s*.427403,-.103579) circle[radius=.55pt];
   \fill[deep] (\s*.303403,-.318353) circle[radius=.55pt];
   \node at (\s*.555,-.076) {$p$};
   \node at (\s*.425,-.355) {$q$};
   \node at (\s*.595,-.218) {$a^{\side}$};
  }
  \node at (90:.57) {$r$};
 \end{scope}
 \begin{scope}[shift={(8.8,0)},scale=3]
  \foreach \a in {0,120,240}{
   \draw[accent,line width=1.1pt,rotate=\a] (-.303403,-.318353)
     arc[start angle=101.03371,end angle=78.96629,radius=1.585290];
   \foreach \s in {-1,1}{
    \fill[deep,rotate=\a] (\s*.303403,-.318353) circle[radius=.55pt];
   }
  }
  \foreach \a/\i in {90/r,210/i,330/j}{
   \node at (\a:.57) {$\i$};
  }
 \end{scope}
 \node at (0,-1.98) {(a) $e_{k+1}\ne\bar e_k$};
 \node at (4.4,-1.98) {(b) $e_k=e_{k+1}=e$};
 \node at (8.8,-1.98) {(c) $a_{ij}=a_{jr}=a_{ri}=1$};
\end{tikzpicture}
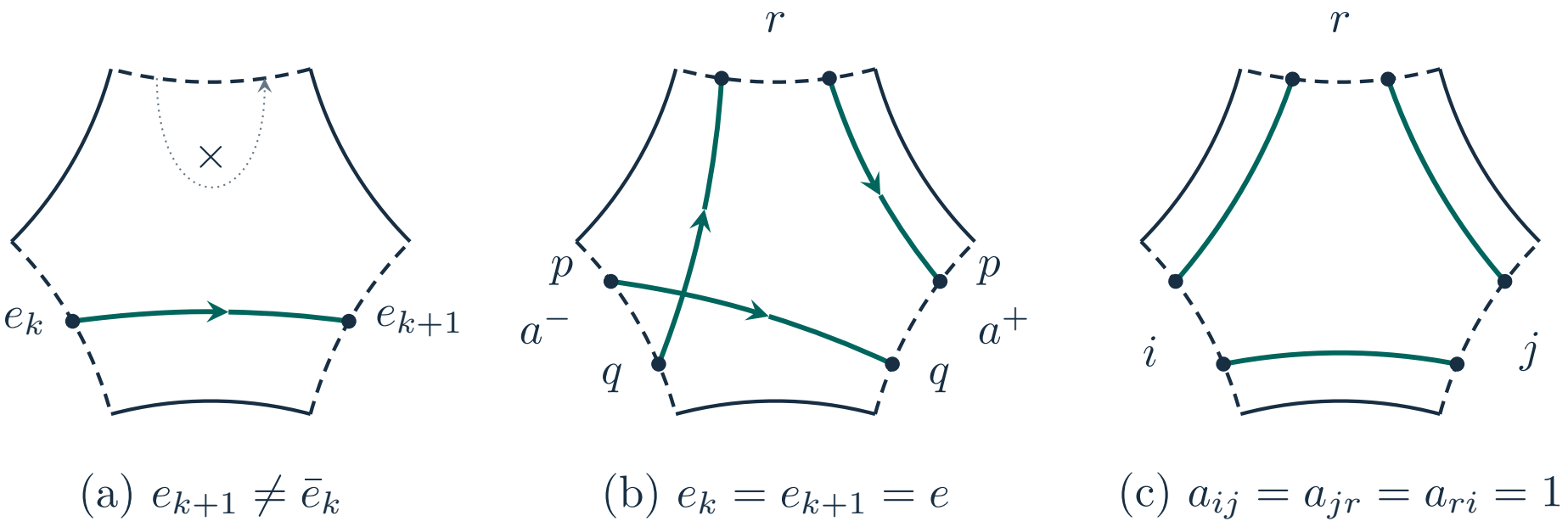
\caption{Crossings of cuts and turns on the dual graph.}\label{fig:walk-conditions}
\end{minipage}\par
\end{samepage}
\addvspace{\intextsep}

Conversely, a reduced cyclic walk determines a free homotopy class
on $S$ by retraction onto $\Gamma$. Its unique geodesic representative
has the same reduced walk. Thus on \eqref{eq:cone} we have
$\mathcal D\paren{S}\simeq\mathcal T\paren{\Gamma}$.

With the boundary components unlabeled, the stabilizer of the cuts is
$\operatorname{Aut}\Gamma$, which also includes automorphisms fixing all
shear coordinates. Indeed, every ribbon automorphism extends
over the hexagons, and a homeomorphism fixing every half-edge is
isotopic to the identity on each hexagon. Let $A=\operatorname{Aut}\Gamma$
act on the $b!$ face labelings and let $A_\lambda$ stabilize $\lambda$.
Relabeling permutes the length variables in \eqref{eq:signed-integral}
and preserves the weight in \eqref{eq:wpavg}.
Taking one representative per orbit, we obtain by orbit--stabilizer
\begin{subequations}
\begin{equation}\label{eq:face-labels}
 \frac{1}{b!}\sum_{[\lambda]}\frac{1}{\abs{A_\lambda}}
 =\frac{1}{b!\abs{A}}\sum_{[\lambda]}\abs{A\lambda}
 =\frac{1}{\abs{A}}.
\end{equation}
Thus the total weight of the walks is
\begin{equation}\label{eq:walk-count}
 T_m=\sum_{\Gamma}\frac{\abs{\mathcal T\paren{\Gamma}}}{\abs{\operatorname{Aut}\Gamma}},
\end{equation}
\end{subequations}
where $\Gamma$ runs over the isomorphism classes of connected trivalent
ribbon graphs with $2m$ vertices and isomorphisms preserve the cyclic orders at the vertices.

\par\addvspace{\medskipamount}
\noindent\begin{minipage}{\linewidth}
\step{The case $m=1$}
The three ribbon graphs in Figure~\ref{fig:first-graphs} give
$T_1=\frac{8}{6}+\frac{8}{6}+\frac{4}{2}=\frac{14}{3}$.

\makeatletter\def\@captype{figure}\makeatother
\setlength{\abovecaptionskip}{5pt}
\centering
\begin{tikzpicture}[scale=.93,font=\small,deep,
 band/.style={accent,thick,dash pattern=on 2pt off 1.25pt},
 hex/.style={deep,thick,fill=white}]
 \foreach \x/\kind/\surface/\walks/\aut in
   {0/1/{0,3}/8/6,5.15/2/{1,1}/8/6,10.3/3/{0,3}/4/2}{
  \begin{scope}[shift={(\x,0)}]
   \ifnum\kind<3
    \draw[band] (-1.62,-.32) .. controls (-1.06,-1.55) and (1.06,-1.55) .. (1.62,-.32);
    \draw[band] (-1.23,-.60) .. controls (-.82,-1.04) and (.82,-1.04) .. (1.23,-.60);
   \else
    \foreach \s in {-1,1}{
     \begin{scope}[xscale=\s]
      \draw[band] (1.23,.60) .. controls (2.65,1.96) and (2.65,-1.96) .. (1.23,-.60);
      \draw[band] (1.62,.32) .. controls (2.01,.70) and (2.01,-.70) .. (1.62,-.32);
     \end{scope}
    }
   \fi
   \ifnum\kind=2
    \draw[band] (-.58,.22) .. controls (.20,.22) and (.60,1.70) .. (1.62,.32);
    \draw[band] (-.58,-.22) .. controls (.30,-.22) and (.69,1.19) .. (1.23,.60);
    \path[fill=white] (-1.62,.32) .. controls (-.60,1.70) and (-.20,.22) .. (.58,.22)
      --(.58,-.22) .. controls (-.30,-.22) and (-.69,1.19) .. (-1.23,.60) --cycle;
    \draw[band] (-1.62,.32) .. controls (-.60,1.70) and (-.20,.22) .. (.58,.22);
    \draw[band] (-1.23,.60) .. controls (-.69,1.19) and (-.30,-.22) .. (.58,-.22);
   \else
    \draw[band] (-.58,.22)--(.58,.22) (-.58,-.22)--(.58,-.22);
    \ifnum\kind=1
     \draw[band] (-1.62,.32) .. controls (-1.06,1.55) and (1.06,1.55) .. (1.62,.32);
     \draw[band] (-1.23,.60) .. controls (-.82,1.04) and (.82,1.04) .. (1.23,.60);
    \fi
   \fi
   \foreach \s in {-1,1}{
    \begin{scope}[xscale=\s]
     \draw[hex] (1.62,.32)--(1.23,.60)--(.58,.22)--(.58,-.22)
      --(1.23,-.60)--(1.62,-.32)--cycle;
    \end{scope}
    \draw[deep,-stealth] (\s*1.12,0) ++(45:.14) arc (45:-235:.14);
   }
   \node at (-1.32,.32) {$a$};
   \node at (-.75,0) {$b$};
   \node at (-1.32,-.32) {$\ifnum\kind=3 a\else c\fi$};
   \node at (1.32,.32) {$\ifcase\kind\or a\or b\or c\fi$};
   \node at (.75,0) {$\ifnum\kind=2 a\else b\fi$};
   \node at (1.32,-.32) {$c$};
   \node at (0,-1.66) {$\ifnum\kind=3\text{Dumbbell}\else\theta\fi,\quad S_{\surface}$};
   \node at (0,-2.20) {$\abs{\mathcal T\paren{\Gamma}}=\walks,\quad
      \abs{\operatorname{Aut}\Gamma}=\aut$};
  \end{scope}
 }
\end{tikzpicture}
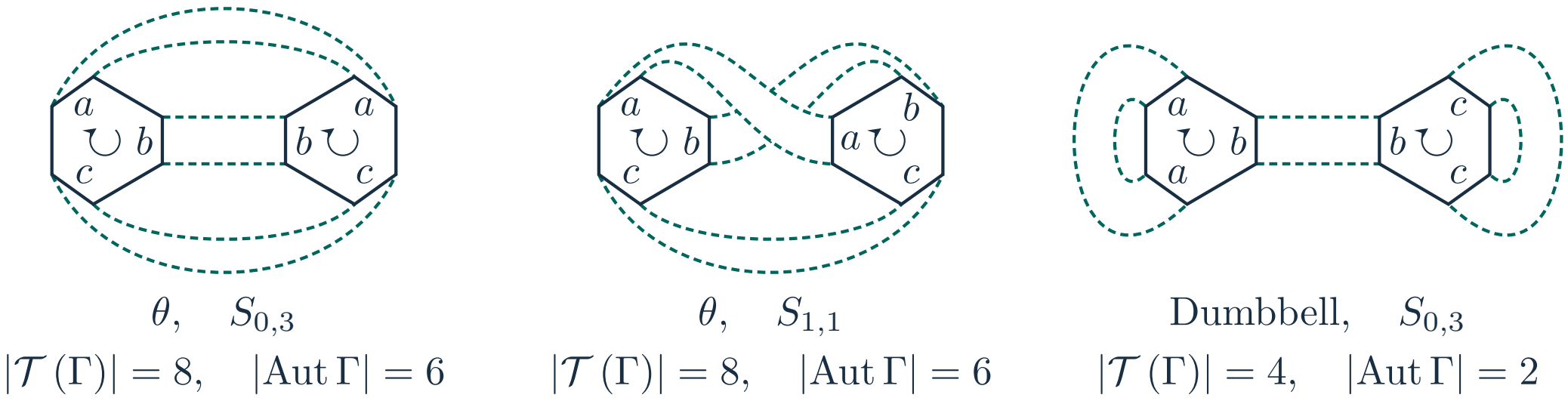
\caption{The three ribbon graphs for $m=1$. Solid lines bound the hexagons.
Dashed lines bound the bands joining equally labeled sides.}
\label{fig:first-graphs}
\end{minipage}\par
\addvspace{\intextsep}

We estimate the lengths in \eqref{eq:walks} and the total weight $T_m$ in \eqref{eq:walk-count}.

\begin{lem}\leavevmode\label{lem:graphs}
Let $S$ satisfy \eqref{eq:cone} and let $\Gamma$ be its dual ribbon graph.
For each $w\in\mathcal T\paren{\Gamma}$, the length $\ell_w$ of the
corresponding closed geodesic satisfies
\begin{equation}\label{eq:tlength}
 0\le\ell_w-\ell\paren{\partial S}
 \le 4\sum_{i=1}^{3m}\log\paren{1+e^{-z_i}}\le12m e^{-2U}.
\end{equation}
Moreover, for every $m\ge1$,
\begin{equation}\label{eq:graphs}
 0\le T_m\le\frac{2\paren{6m}!}{9^m\paren{3m}!\paren{2m}!}
 \le 2\cdot48^m m!.
\end{equation}
\end{lem}
\begin{proof}
To prove \eqref{eq:tlength}, we represent the holonomy of $w$ by a
product of matrices as in Fock~\cite[Section~4.1, p.~13]{fock}.
After traversing edge $i$ of $\Gamma$ with shear coordinate $z_i$,
the walk $w$ takes one of two turns, with corresponding matrices
\[
 L_i=e^{\frac{z_i}{2}}\begin{pmatrix}1&0\\ e^{-z_i}&e^{-z_i}\end{pmatrix},
 \qquad
 R_i=e^{\frac{z_i}{2}}\begin{pmatrix}1&1\\ 0&e^{-z_i}\end{pmatrix}.
\]
The product along $w$ has trace $2\cosh\paren{\frac{\ell_w}{2}}$.
Keeping only the diagonal entries gives $2\cosh(\sum_i z_i)$ since
each edge occurs twice. For the upper bound set $t_i=e^{-z_i}$. Both $L_i$ and $R_i$ are
bounded entrywise by $e^{z_i/2}B_i$, where
\[
 B_i=\begin{pmatrix}1&1\\ t_i&t_i\end{pmatrix}
 =\begin{pmatrix}1\\ t_i\end{pmatrix}\begin{pmatrix}1&1\end{pmatrix},
 \qquad B_iB_j=\paren{1+t_j}B_i.
\]
Using $\operatorname{tr} B_i=1+t_i$ and
$\ell\paren{\partial S}=2\sum_{i=1}^{3m}z_i$ from \eqref{eq:cone}, we obtain
\[
 2\cosh\paren{\frac{\ell\paren{\partial S}}{2}}
 \le 2\cosh\paren{\frac{\ell_w}{2}}
 \le e^{\frac{\ell\paren{\partial S}}{2}}\prod_{i=1}^{3m}\paren{1+e^{-z_i}}^2.
\]
Taking logarithms in the upper
bound and using $z_i\ge2U$ gives \eqref{eq:tlength}.

To prove \eqref{eq:graphs}, pair the $6m$ half-edges at $2m$ numbered
vertices, each with a fixed cyclic order.
By Step~1 of the proof of Lemma~\ref{lem:double-crossing},
each pair of half-edges at a vertex is joined by one geodesic segment.
There are two ways to match the endpoints along each of the $3m$ edges
and two orientations if the segments form a single circuit.
Dividing by vertex permutations and rotations at each vertex gives
the weight $1/\abs{\operatorname{Aut}\Gamma}$ in \eqref{eq:walk-count}. Thus
\[
 T_m\le\frac{\paren{6m-1}!!\,2^{3m+1}}{\paren{2m}!\,3^{2m}}
 =\frac{2\paren{6m}!}{9^m\paren{3m}!\paren{2m}!}.
\]
Expanding $\paren{\frac{1}{2}+\frac{1}{3}+\frac{1}{6}}^{6m}$ gives
$\frac{\paren{6m}!}{\paren{3m}!\paren{2m}!\,m!}\le 2^{3m}3^{2m}6^m$,
which gives the second inequality.
\end{proof}

\begin{lem}\label{lem:conerate}
For each fixed test function $Q$ as in \rs{test-functions} and $U$ as in \eqref{eq:shear-cutoff},
\[
 \mathcal G_g\paren{Q}
 =\sum_{m\ge1}\frac{T_m}{32^m\Gamma\paren{3m}}
       \int_0^\infty y^{3m}f\paren{y}\dd y
    +O_Q\paren{\frac{1+U}{L}}.
\]
\end{lem}
\begin{proof}
The system in \eqref{eq:cone} is unique since it contains all $3m$ cuts with wide collars.
By Lemma~\ref{lem:double-crossing}, each
$\eta^k\in\mathcal D\paren{S}$ has $k=1$. Substitute \eqref{eq:signed-integral}
with the weight in \eqref{eq:wpavg} into \eqref{eq:graph-total}.
The sum over face labelings gives
$1/\abs{\operatorname{Aut}\Gamma}$ by \eqref{eq:face-labels}, and the
change to shear coordinates gives $2^m$ by \eqref{eq:shear-volume}
in Theorem~\ref{thm:density}. Thus
\begin{equation}\label{eq:graph-integral}
 \mathcal G_g\paren{Q}
 =\sum_{1\le m<R}\sum_\Gamma\frac{2^m}{\abs{\operatorname{Aut}\Gamma}}
 \sum_{w\in\mathcal T\paren{\Gamma}}
 \int_{z_i\ge2U}\frac{V_{G,b}\paren{\mathbf x}}{V_g}
 w_g\paren{\ell_w}\prod_f x_f\prod_i\dd z_i.
\end{equation}

Here $b$ is the number of faces of $\Gamma$ and $G=g-(m+b)/2$ is
the genus of the complementary subsurface. To find the main term in
\eqref{eq:graph-integral}, fix $\Gamma$ and $w$ and set
$y=\ell(\partial S)/L$. Since $\sum_f x_f=Ly$, we have
\begin{equation}\label{eq:graph-factors}
 \frac{V_{G,b}\paren{\mathbf x}}{V_g}w_g\paren{\ell_w}\prod_f x_f
 =\frac{V_{G,b}}{V_g}
 \paren{\frac{V_{G,b}\paren{\mathbf x}}{V_{G,b}}
        \prod_f x_f e^{-\frac{x_f}{2}}}
 \paren{e^{\frac{Ly}{2}}w_g\paren{\ell_w}}.
\end{equation}
Apply \eqref{eq:volerror} in Corollary~\ref{cor:fixedb} to the volume
ratio in the first parenthesis of \eqref{eq:graph-factors}. Since
$x_f e^{-x_f/2}\shc(x_f/2)=1-e^{-x_f}$, we obtain
\begin{subequations}
\begin{equation}\label{eq:graph-volume}
 0\le1-\frac{V_{G,b}\paren{\mathbf x}}{V_{G,b}}
 \prod_f\paren{x_f e^{-\frac{x_f}{2}}}
 \le\sum_f e^{-x_f}+\frac{Cb}{2G-2+b}\sum_f x_f^2
 \le 2\sum_i e^{-z_i}+\frac{Cm y^2}{L}.
\end{equation}
Indeed, by \eqref{eq:cone}, $x_f\ge z_i$ for any edge $i$ incident to
face $f$, and each edge is incident to at most two faces. Also
$\sum_f x_f^2\le L^2y^2$, $b\le m+2$ and $2G-2+b\asymp g\asymp L^3$.
For the second parenthesis in \eqref{eq:graph-factors}, set $\delta=\ell_w-Ly$.
By \eqref{eq:tlength} in Lemma~\ref{lem:graphs},
$0\le\delta\le4\sum_i e^{-z_i}$. Since $\ell_w\ge Ly=2\sum_i z_i$,
\[
 \abs{\frac{e^{-\delta/2}}{1-e^{-\ell_w}}-1}
 \ll \delta+e^{-\ell_w}\ll\sum_i e^{-z_i}.
\]
Take $t=\ell_w$ in \eqref{eq:wg}. Apply the mean value theorem to
$t f\paren{t}$ on $[y,y+\delta/L]$ and use \eqref{eq:fdecay} in
Lemma~\ref{lem:source} to obtain
\begin{equation}\label{eq:graph-weight}
 e^{\frac{Ly}{2}}w_g\paren{\ell_w}
 =\frac{e^{-\frac{\ell_w-Ly}{2}}}{1-e^{-\ell_w}}
  \frac{\ell_w}{L}f\paren{\frac{\ell_w}{L}}
 =yf\paren{y}+O_Q\paren{e^{-c_Q y^p}\sum_i e^{-z_i}}.
\end{equation}
Use \eqref{eq:graph-volume} and \eqref{eq:graph-weight} for the two factors
in \eqref{eq:graph-factors}, respectively.
The exponential factors cancel, leaving $\frac{V_{G,b}}{V_g}yf\paren{y}$ as the main term.

Now set $u_i=\frac{2z_i}{L}$. Then
\[
 y=\sum_{i=1}^{3m}u_i,\qquad
 \prod_i\dd z_i=\paren{\frac{L}{2}}^{3m}\prod_i\dd u_i.
\]
The Jacobian $\paren{L/2}^{3m}$ cancels the factor $L^{-3m}$ in $V_{G,b}/V_g$. Indeed,
by \eqref{eq:ratio},
\begin{equation}\label{eq:graph-prefactor}
 2^m\paren{\frac{L}{2}}^{3m}\frac{V_{G,b}}{V_g}
 =\frac{\paren{8L^3}^m}{32^m}\frac{V_{G,b}}{V_g}
 =\frac{1}{32^m}\paren{1+O\paren{\frac{C^m}{g}}}.
\end{equation}
\end{subequations}
In \eqref{eq:graph-integral} use \eqref{eq:graph-factors} for the integrand
and \eqref{eq:graph-prefactor} for the normalization. Extending
the main term from $u_i\ge\frac{4U}{L}$ to the positive orthant and
integrating over the simplices $\sum_i u_i=y$, we obtain for each walk
\[
 \frac{1}{32^m}\int_{\R_+^{3m}}yf\paren{y}\prod_i\dd u_i
 =\frac{1}{32^m}\int_0^\infty
   yf\paren{y}\frac{y^{3m-1}}{\Gamma\paren{3m}}\dd y.
\]
Summing over $w$ and $\Gamma$ with the weights in \eqref{eq:walk-count}
gives the main term
\begin{equation}\label{eq:graph-main-truncated}
 \sum_{1\le m<R}\frac{T_m}{32^m\Gamma\paren{3m}}
 \int_0^\infty y^{3m}f\paren{y}\dd y.
\end{equation}

To estimate the error for each walk in \eqref{eq:graph-integral},
extend the rescaled integrand by zero
outside $u_i\ge\frac{4U}{L}$. By \eqref{eq:graph-volume}, \eqref{eq:graph-weight}
and \eqref{eq:graph-prefactor}, its absolute difference from $\frac{yf\paren{y}}{32^m}$ is at most
\[
 C_Q^m e^{-c_Q y^p}
 \paren{\frac{1}{L}+\sum_{i=1}^{3m}
 \bracket{\1_{\braces{u_i<\frac{4U}{L}}}+e^{-\frac{Lu_i}{2}}}}.
\]
Here we absorbed $y^2$ by decreasing $c_Q$. To integrate this bound, set
\[
 J_d=\int_{\R_+^d}e^{-c_Q\paren{u_1+\cdots+u_d}^p}\prod_{i=1}^d\dd u_i.
\]
For the term with $1/L$, the integral is $C_Q^m J_{3m}/L$.
For each $i$, use
$e^{-c_Q y^p}\le e^{-c_Q\paren{y-u_i}^p}$ and integrate first in $u_i$.
The integral of the bracket is $\frac{4U+2}{L}$, leaving $J_{3m-1}$
for the remaining variables. Thus for fixed $1\le m<R$, the total error
after summing over $\Gamma$ and $w$ with weight $1/\abs{\operatorname{Aut}\Gamma}$
is at most
\begin{equation}\label{eq:graph-error-m}
 C_Q^m\paren{\frac{1}{L}T_mJ_{3m}
 +\frac{3m\paren{4U+2}}{L}T_mJ_{3m-1}}.
\end{equation}
For $d=3m$ or $3m-1$, integrate over the simplices $\sum_i u_i=y$
and set $t=c_Q y^p$. This gives
\begin{equation}\label{eq:radial}
 T_mJ_d
 =\frac{T_m}{\Gamma\paren{d}}\int_0^\infty e^{-c_Q y^p}y^{d-1}\dd y
 =\frac{T_m\Gamma\paren{\frac{d}{p}}}{p c_Q^{\frac{d}{p}}\Gamma\paren{d}}
 \le C_Q^m m^{-\frac{m}{8}}.
\end{equation}
Indeed, by \eqref{eq:graphs} in Lemma~\ref{lem:graphs} and Stirling's
formula, the power of $m$ in the bound is
$m+d/p-d=-m/8+O(1)$ for $p=8/5$. We absorb the remaining polynomial
factor into $C_Q^m$.
Use \eqref{eq:radial} in \eqref{eq:graph-error-m} and sum over $1\le m<R$.
To extend \eqref{eq:graph-main-truncated} to all $m\ge1$, use
$\abs{yf(y)}\ll_Q e^{-c_Qy^p}$ from \eqref{eq:fdecay} in Lemma~\ref{lem:source}
and take $d=3m$ in \eqref{eq:radial}. The total error is at most
\[
 \frac{1+U}{L}\sum_{1\le m<R} C_Q^m m^{1-\frac{m}{8}}
 +\sum_{m\ge R} C_Q^m m^{-\frac{m}{8}}
 =O_Q\paren{\frac{1+U}{L}},
\]
since $\log L=o\paren{R}$.
\end{proof}

\section{Enumeration of walks traversing each edge twice}\label{sec:maps}
For $\Re z>0$, $Q\paren{x}=e^{zx}$ does not satisfy \eqref{eq:test}.
We substitute it formally into the formula for $\calJ\paren{Q}$ in
\eqref{eq:J} and denote the result by $D\paren{z}$. Then
$H\paren{v}=e^{-zv^2}$. Evaluate the first term by the Gaussian integral.
For the graph sum use \eqref{eq:gaussian-moment} from the proof of
Lemma~\ref{lem:invert}. This gives
\begin{equation}\label{eq:Dseries}
 D\paren{z}=\frac{1}{2\sqrt{\pi}\,q}+\frac{1}{4}
     +\sum_{m\ge1}a_m q^m,\qquad
 a_m=\frac{T_m}{32^m\Gamma\paren{\frac{3m}{2}}},
 \qquad q=z^{\frac{3}{2}},
\end{equation}
where we take the branch positive on the positive real axis.
We compute the weighted count $T_m$ in \eqref{eq:walk-count} by counting
graph embeddings in closed surfaces and then sum \eqref{eq:Dseries}.

\begin{prop}\label{lem:sumD}
For $\Re z>0$,
\begin{equation}\label{eq:sumD}
 D\paren{z}=\frac{e^{\frac{z^3}{12}}}{2\sqrt{\pi}\,z^{\frac{3}{2}}}
       +\frac{e^{\frac{z^3}{3}}}{4}
       +\frac{z^{\frac{3}{2}}}{4\sqrt{\pi}}
             \int_0^1 e^{\paren{\frac{1}{3}-\frac{u^2}{4}}z^3}\dd u .
\end{equation}
In particular, for each $a>0$ and all $v\in\R$,
\begin{equation}\label{eq:gaussD}
 \abs{D\paren{a+iv}}\le C_a\paren{1+\abs{v}}^{\frac{3}{2}}e^{-\frac{av^2}{4}}.
\end{equation}
\end{prop}

By \eqref{eq:gaussD}, the inversion integral
in Theorem~\ref{lem:limitcount} converges absolutely. Lemma~\ref{lem:invert}
justifies the substitution $Q(x)=e^{zx}$ under the integral for a
smoothed step function after taking $g\to\infty$.

\subsection{Embeddings of graphs in closed surfaces}
Fix $m=\abs{\chi\paren{S}}\ge1$. The trivalent ribbon graph $\Gamma$ dual to the cuts of $S$ has
$2m$ vertices and $3m$ edges. By \eqref{eq:walks}, each $w\in\mathcal T\paren{\Gamma}$ is
an oriented cyclic walk of $6m$ steps. It traverses each edge twice
and never immediately retraces a step. We realize $w$ as the boundary
word of a polygon whose side identifications give a closed surface
$\Sigma$ and an embedding $\Gamma\hookrightarrow\Sigma$.

Let $\Sigma$ range over closed connected surfaces, possibly nonorientable.
For fixed $\Gamma$, consider embeddings $\iota\colon\Gamma\hookrightarrow\Sigma$
such that $\Sigma\setminus\iota(\Gamma)$ is an open disk with orientation $o$. Two triples
$\paren{\Sigma,\iota,o}$ and $\paren{\Sigma',\iota',o'}$ are equivalent
if and only if there is a homeomorphism $f\colon\Sigma\to\Sigma'$ with
$f\circ\iota=\iota'$ and $f_*o=o'$.

Given $w=\paren{e_1,\ldots,e_{6m}}$, take an oriented $6m$-gon $P$ with
boundary word $e_1\cdots e_{6m}$. For each edge of $\Gamma$, glue its
two occurrences according to their directions in the word to obtain $\Sigma_w$.

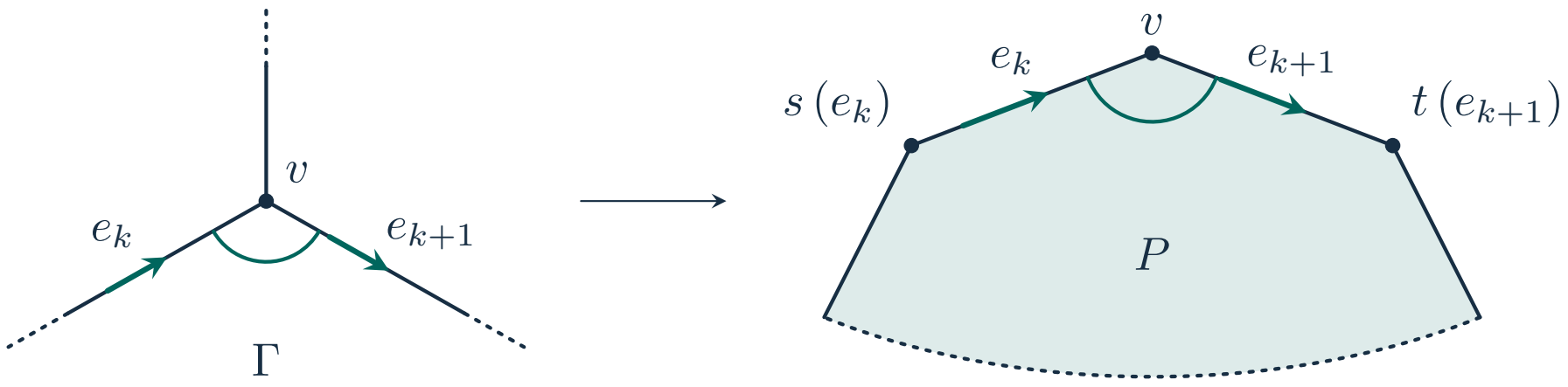
\begin{figure}[ht]
\centering
\begin{tikzpicture}[deep,thick,font=\small,line cap=round,line join=round]
 \coordinate (v) at (0,0);
 \draw (-1.5,-.85)--(v)--(1.5,-.85);
 \draw (v)--(0,1.02);
 \draw[dotted] (-1.5,-.85)--(-1.95,-1.105)
    (1.5,-.85)--(1.95,-1.105) (0,1.02)--(0,1.45);
 \draw[accent,very thick,-stealth] (-1.2,-.68)--(-.75,-.425);
 \draw[accent,very thick,-stealth] (.48,-.272)--(.93,-.527);
 \draw[accent] (210:.46) arc (210:330:.46);
 \fill (v) circle (1.65pt) node[above right] {$v$};
 \node at (-1.16,-.25) {$e_k$};
 \node at (1.25,-.25) {$e_{k+1}$};
 \node at (0,-1.2) {$\Gamma$};
 \draw[thin,-stealth] (2.38,0)--(3.48,0);
 \begin{scope}[shift={(6.7,0)}]
  \coordinate (a) at (-2.48,-.88);
  \coordinate (b) at (-1.82,.42);
  \coordinate (c) at (0,1.12);
  \coordinate (d) at (1.82,.42);
  \coordinate (f) at (2.48,-.88);
  \fill[accent!13] (a)--(b)--(c)--(d)--(f)
     .. controls (1,-1.48) and (-1,-1.48) .. cycle;
  \draw (a)--(b)--(c)--(d)--(f);
  \draw[dotted] (f) .. controls (1,-1.48) and (-1,-1.48) .. (a);
  \draw[accent,very thick,-stealth] (-1.43,.57)--(-.78,.82);
  \draw[accent,very thick,-stealth] (.52,.92)--(1.17,.67);
  \draw[accent] (c) ++(201:.52) arc (201:339:.52);
  \fill (b) circle (1.65pt) node[above left] {$s\paren{e_k}$};
  \fill (c) circle (1.65pt) node[above] {$v$};
  \fill (d) circle (1.65pt) node[above right] {$t\paren{e_{k+1}}$};
  \node at (-1.06,1.06) {$e_k$};
  \node at (1.06,1.06) {$e_{k+1}$};
  \node at (0,-.4) {$P$};
 \end{scope}
\end{tikzpicture}
\caption{A turn at $v=t\paren{e_k}=s\paren{e_{k+1}}$ and the
corresponding corner of the $6m$-gon.}\label{fig:walk-polygon}
\end{figure}

We check that the image of $\partial P$ after gluing is a copy of $\Gamma$.
At each visit to $v=t\paren{e_k}=s\paren{e_{k+1}}$, the short arc
in Figure~\ref{fig:walk-polygon} joins the distinct half-edges
$\bar e_k$ and $e_{k+1}$. Each of the three half-edges at $v$ occurs
twice, so each pair occurs once, as in Figure~\ref{fig:walk-conditions}(c).
The three arcs form a triangle in $\Sigma_w$. Thus the three corners
at $v$ represent a single vertex with a disk neighborhood.
This gives the embedding $\iota_w$, and the interior of $P$ gives
the complementary disk with its orientation $o_w$.

Conversely, cut $\Sigma$ along $\iota\paren{\Gamma}$. The resulting
disk has two sides for each edge. Read its boundary in the direction
induced by $o$, starting at any corner. Each corner joins two
distinct half-edges since the vertices are trivalent. Thus we obtain
a walk in $\mathcal T\paren{\Gamma}$. Equivalent triples give the same
list up to a cyclic shift, and the labeled polygon determines the
triple up to equivalence. Thus $w\mapsto(\Sigma_w,\iota_w,o_w)$
induces a bijection from $\mathcal T\paren{\Gamma}$ to the equivalence classes.

For $w\in\mathcal T\paren{\Gamma}$, Euler's formula gives
\[
 \chi\paren{\Sigma_w}=2m-3m+1=1-m.
\]
The orientation of $P$ extends across an edge exactly when $w$
traverses it in opposite directions. If this holds for every edge,
$\Sigma_w$ is orientable of genus $\frac{m+1}{2}$. Otherwise it is
a connected sum of $m+1$ projective planes.

To sum over $\Gamma$ we first distinguish a starting point. A
\emph{root} is a side of the cut polygon with a direction along it.
It specifies both the first step and the orientation of the disk.
Let $G\subset\Sigma$ be a connected trivalent graph with disk
complement and root $r$. Such an embedding is a \emph{rooted one-face map}.
We allow loops and multiple edges.
The graph is unlabeled and carries no prescribed cyclic orders.
Write $\bracket{\Sigma,G,r}$ for the class of $\paren{\Sigma,G,r}$,
where two triples are equivalent if there is a homeomorphism
$f\colon\Sigma\to\Sigma'$ with $f\paren{G}=G'$ whose induced map
on the cut polygons sends $r$ to $r'$.
We write
\[
 \begin{aligned}
 \tau_+\paren{j}&=\#\braces{\bracket{\Sigma,G,r}\mid
    \Sigma\text{ is orientable of genus }j},\\
 \tau_-\paren{k}&=\#\braces{\bracket{\Sigma,G,r}\mid
    \Sigma\text{ is a connected sum of }k\text{ projective planes}}.
 \end{aligned}
\]
For nonintegral $j$ we set $\tau_+\paren{j}=0$.

\begin{lem}\label{lem:maps}
For $m\ge1$,
\[
 T_m=\frac{4^m}{6m}
       \paren{\tau_+\paren{\frac{m+1}{2}}+\tau_-\paren{m+1}}.
\]
\end{lem}
\begin{proof}
Count walks with a distinguished first step up to isomorphism of
ribbon graphs. For fixed $\Gamma$, each cyclic walk gives $6m$
distinct lists, since each pair of half-edges at a vertex occurs
just once as a turn. An automorphism fixing a list fixes both ends
of every edge and is therefore the identity. Hence by \eqref{eq:walk-count}
the count is
\[
 \sum_\Gamma\frac{6m\abs{\mathcal T\paren{\Gamma}}}
                    {\abs{\operatorname{Aut}\Gamma}}=6mT_m.
\]

Taking the first side of the polygon as root gives a rooted embedding
together with the cyclic orders of the ribbon graph. Conversely,
on any closed surface of Euler characteristic $1-m$, a trivalent graph
with disk complement has $2m$ vertices by Euler's formula. At each
vertex we may choose either cyclic order of its three half-edges.
A homeomorphism preserving the embedded graph and the root fixes
each successive side of the polygon and hence every half-edge.
Thus the $2^{2m}=4^m$ choices give distinct isomorphism classes.
Comparing the two counts proves the lemma.
\end{proof}

For the orientable count $\tau_+$ see Walsh and Lehman~\cite{wl} and the
bijective proof of Chapuy~\cite[Corollary~8]{chapuy}. We use the
formulas of Bernardi and Chapuy~\cite{bc} for both cases.

In a precubic map \cite[Sections~2.1--2.2]{bc}, every vertex has degree
one or three and the root starts at a vertex of degree one, called a leaf.
As in Figure~\ref{fig:root-leaf}, subdivide $AB$ at $C$ and attach a leaf
$D$ on the chosen side. For a root from $A$ to $B$, the new tour starts
at $D$ and turns towards $B$ at $C$. Deleting $D$ and rejoining $AC$
and $CB$ recovers the root.
\par\nopagebreak\addvspace{\medskipamount}\nopagebreak
\noindent\begin{minipage}{\linewidth}
\makeatletter\def\@captype{figure}\makeatother
\centering
\begin{tikzpicture}[deep,thick,font=\small,
  tour/.style={accent,line width=1.1pt,-stealth}]
  \foreach \x in {0,6}{
    \begin{scope}[shift={(\x,0)}]
      \draw (-1.6,0)--(1.6,0);
      \foreach \s in {-1,1}{
        \draw[dotted] (2*\s,.38)--(1.6*\s,0)--(2*\s,-.38);
      }
      \fill (-1.6,0) circle (1.5pt) node[below] {$A$};
      \fill (1.6,0) circle (1.5pt) node[below] {$B$};
    \end{scope}
  }
  \draw[tour] (-1.28,.18)--(1.28,.18);
  \node at (3,.18) {$\longleftrightarrow$};
  \begin{scope}[shift={(6,0)}]
    \draw (0,0)--(0,1);
    \fill (0,0) circle (1.5pt) node[below] {$C$};
    \fill (0,1) circle (1.5pt) node[left] {$D$};
    \draw[tour] (.18,1)--(.18,.58);
    \draw[tour,rounded corners=5pt] (.18,.58)--(.18,.18)--(1.28,.18);
  \end{scope}
\end{tikzpicture}
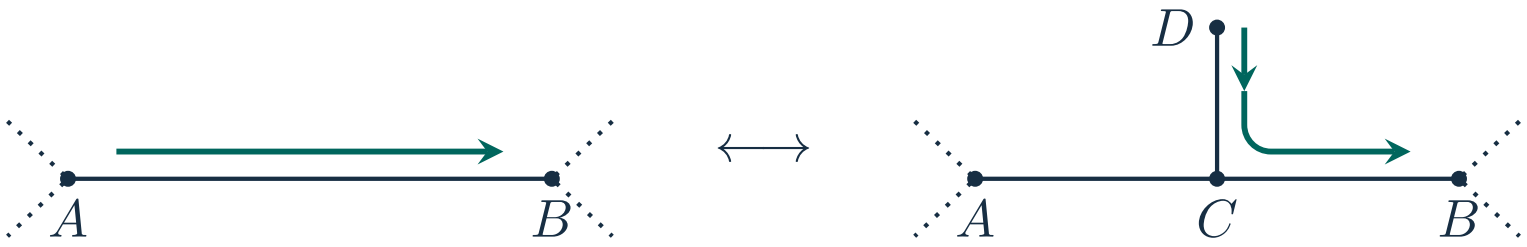
\caption{Attaching a leaf at the root.}\label{fig:root-leaf}
\end{minipage}\par
\addvspace{\medskipamount}

The complement is still a disk and the graph now has $3m+2$ edges.
Conversely, for such an embedding Euler's formula gives $2m+2$
vertices. If all degrees are one or three, the number of leaves is
\[
 \frac{3\paren{2m+2}-2\paren{3m+2}}{2}=1.
\]
In \cite{bc} the type is $h=1-\frac12\chi\paren{\Sigma}=\frac{m+1}{2}$.
The counts $\xi_h\paren{p}$ and $\eta_h\paren{p}$ refer respectively
to orientable and nonorientable surfaces, with $2p+1$ edges for
integral $h$ and $2p$ otherwise. Setting the edge count equal to
$3m+2$ gives
\[
 \tau_+\paren{j}=\xi_j\paren{3j-1},\qquad
 \tau_-\paren{2j}=\eta_j\paren{3j-1},\qquad
 \tau_-\paren{2j+1}=\eta_{j+\frac{1}{2}}\paren{3j+1}.
\]
Substituting these values of $p$ into \cite[(4) and Corollaries~8--9]{bc}
gives, for $j\ge1$,
\begin{equation}\label{eq:rooted}
 \begin{aligned}
 \tau_+\paren{j}&=\frac{2\paren{6j-3}!}{12^j j!\paren{3j-2}!},\\
 \tau_-\paren{2j+1}&=\frac{2^{6j}\paren{3j}!}{3^j j!},\\
 \tau_-\paren{2j}&=\frac{2^{2j-2}j!\paren{6j-2}!}{3^{j-1}\paren{2j}!\paren{3j-1}!}
                   \sum_{i=0}^{j-1}\binom{2i}{i}16^{-i}.
 \end{aligned}
\end{equation}

\subsection{Summing the series}
\begin{proof}[Proof of Proposition~\ref{lem:sumD}]
Use \eqref{eq:graphs} in Lemma~\ref{lem:graphs} to bound $T_m$ in
\eqref{eq:Dseries}. By Stirling's formula,
\[
 \abs{a_mq^m}\le
 \frac{2\cdot48^m m!}{32^m\Gamma\paren{3m/2}}\abs q^m
 \le\paren{C\abs{q}}^m m^{-\frac{m}{2}}.
\]
Thus $\sum_{m\ge1}a_mq^m$ converges absolutely for all $q$.
Substitute the formula for $T_m$ in Lemma~\ref{lem:maps} into \eqref{eq:Dseries}. Since
$6m\Gamma\paren{3m/2}=4\Gamma\paren{3m/2+1}$, we obtain
\begin{equation}\label{eq:am-count}
 a_m=\frac{\tau_+\paren{\frac{m+1}{2}}+\tau_-\paren{m+1}}
              {4\cdot8^m\Gamma\paren{\frac{3m}{2}+1}}.
\end{equation}
For $m=2j$ only $\tau_-\paren{2j+1}$ contributes. For $m=2j-1$ we
use $\Gamma\paren{3j-\frac12}=\sqrt{\pi}\,\frac{\paren{6j-2}!}
{4^{3j-1}\paren{3j-1}!}$. Substitute \eqref{eq:rooted} into \eqref{eq:am-count}.
For $j\ge1$, we obtain
\begin{equation}\label{eq:parity-coeff}
 \begin{aligned}
 a_{2j}&=\frac{1}{4\cdot3^j j!},\\
 a_{2j-1}&=\frac{1}{2\sqrt{\pi}\,12^j j!}
   +\frac{1}{8\cdot3^{j-1}\Gamma\paren{j+\frac12}}
           \sum_{i=0}^{j-1}\binom{2i}{i}16^{-i}.
 \end{aligned}
\end{equation}
The two summands of $a_{2j-1}$ come from
$\tau_+\paren{j}$ and $\tau_-\paren{2j}$, respectively.
Substitute \eqref{eq:parity-coeff} into \eqref{eq:Dseries}.
We group the even powers of $q$ with the constant
term and the contribution of $\tau_+\paren{j}$ with the $q^{-1}$ term. This gives
\begin{equation}\label{eq:map-exponentials}
 \frac14+\sum_{j\ge1}a_{2j}q^{2j}=\frac14 e^{q^2/3},
 \qquad
 \frac{1}{2\sqrt{\pi}\,q}
 +\sum_{j\ge1}\frac{q^{2j-1}}{2\sqrt{\pi}\,12^j j!}
 =\frac{e^{q^2/12}}{2\sqrt{\pi}\,q}.
\end{equation}

For the second summand of $a_{2j-1}$, write
$\binom{2i}{i}16^{-i}=\frac{\Gamma\paren{i+\frac12}}{\sqrt{\pi}\,4^i i!}$.
The beta integral then gives
\begin{equation}\label{eq:beta-sum}
 \begin{aligned}
 \frac{1}{\Gamma\paren{j+\frac12}}\sum_{i=0}^{j-1}\binom{2i}{i}16^{-i}
 &=\frac{1}{\sqrt{\pi}}\sum_{i=0}^{j-1}
 \frac{\int_0^1 t^{i-\frac12}\paren{1-t}^{j-1-i}\dd t}
      {4^i i!\paren{j-1-i}!}\\
 &=\frac{2}{\sqrt{\pi}\,\paren{j-1}!}\int_0^1
        \paren{1-u^2+\frac{u^2}{4}}^{j-1}\dd u,
 \end{aligned}
\end{equation}
where we set $t=u^2$ and used the binomial theorem.
Substitute \eqref{eq:beta-sum} into the second summand of $a_{2j-1}$
in \eqref{eq:parity-coeff}. Its contribution to \eqref{eq:Dseries} is
\[
 \frac{q}{4\sqrt{\pi}}\int_0^1\sum_{j\ge1}
     \frac{\bracket{\paren{\frac13-\frac{u^2}{4}}q^2}^{j-1}}{\paren{j-1}!}\dd u
 =\frac{q}{4\sqrt{\pi}}\int_0^1 e^{\paren{\frac13-\frac{u^2}{4}}q^2}\dd u.
\]
The exponential series converges uniformly for $0\le u\le1$.
Adding this term to the two sums in \eqref{eq:map-exponentials} and
using $q^2=z^3$ gives \eqref{eq:sumD}.

Finally, each exponential has the form $e^{bz^3}$
with $\frac{1}{12}\le b\le\frac{1}{3}$. For $z=a+iv$,
\begin{equation}\label{eq:cubic-gaussian}
 \abs{e^{bz^3}}=e^{b\paren{a^3-3av^2}}
 \le e^{a^3/3}e^{-av^2/4}.
\end{equation}
Use \eqref{eq:cubic-gaussian} and $a\le\abs z\le a+\abs v$ in
\eqref{eq:sumD} to obtain \eqref{eq:gaussD}.
\end{proof}

\section{Proof of the main theorem}\label{sec:positive}
We apply Proposition~\ref{prop:first} to smooth approximations of
$\1_{\left[t,\infty\right)}$. Laplace inversion expresses $\calJ$
from \eqref{eq:J} in terms of the series $D$ in \eqref{eq:Dseries}.
We remove the smoothing using \eqref{eq:gaussD} in Proposition~\ref{lem:sumD}
and evaluate the limit at $t=0$.
Recall from \eqref{eq:scale} that $\tau_j=L^2\paren{\tfrac14-\lambda_j\paren{X}}$
and $N_X(t)=\#\{j\ge1:\tau_j\ge t\}$.

\begin{thm}\label{lem:limitcount}
For each fixed $t\in\R$ and every $a>0$,
\[
 \lim_{g\to\infty}\E_g^{\mathrm{WP}} N_X\paren{t}
 =\frac{1}{2\pi i}\int_{\Re z=a}D\paren{z}e^{-zt}\frac{\dd z}{z}.
\]
\end{thm}

\subsection{Laplace inversion for a smoothed step function}
Since $e^{zx}$ is unbounded for $x>0$ when $\Re z>0$, we apply Laplace
inversion to $\calJ$ only after taking $g\to\infty$.

Recall the probability density $K$ and $K_s(t)=sK(st)$ from
\eqref{eq:step-kernel}. Write $F_K(x)=\int_{-\infty}^x K(y)\dd y$.
For $s>0$ and $h\in\R$, set
\begin{equation}\label{eq:step-transform}
  \calK_s\paren{z}=\int_\R e^{-zt}K_s\paren{t}\dd t=\calK_1\paren{\frac{z}{s}},
  \qquad F_{s,h}\paren{x}=F_K\paren{s\paren{x-h}}.
\end{equation}
Since $F_{s,h}'(x)=K_s(x-h)$, \eqref{eq:kernel-decay} gives \eqref{eq:test}
for the nonnegative function $F_{s,h}$.

\begin{lem}\label{lem:invert}
For every $a>0$ we have
\[
  \calJ\paren{F_{s,h}}=\frac{1}{2\pi i}
     \int_{\Re z=a}D\paren{z}\calK_s\paren{z}e^{-zh}\frac{\dd z}{z}.
\]
\end{lem}
\begin{proof}
For fixed $a,s>0$ the Laplace transform satisfies
\begin{subequations}
\begin{equation}\label{eq:step-decay}
 \abs{\calK_s\paren{a+iv}}\le C_{a,s}e^{-c_s\abs{v}^4}.
\end{equation}
Indeed, the convolution formula applied to \eqref{eq:step-kernel}
and the normalization $\int_\R K\paren{t}\dd t=1$ give
\[
 \calK_1\paren{iv}=2\pi\widehat K\paren{v}
 =\frac{\int_\R e^{-w^4-\paren{v-w}^4}\dd w}{\int_\R e^{-2w^4}\dd w}.
\]
Both sides are entire in $v$, the left side by \eqref{eq:kernel-decay}.
Replace $v$ by $v-ia$ to obtain
$\calK_1\paren{a+iv}$. Since $\Re\paren{-\paren{t-ia}^4}\le-t^4/2+Ca^4$,
the numerator satisfies
\[
 \begin{aligned}
 \abs{\int_\R e^{-w^4-\paren{v-w-ia}^4}\dd w}
 &\le C_a\int_\R e^{-w^4-\frac{1}{2}\paren{v-w}^4}\dd w\\
 &\le C_a e^{-v^4/16}\int_\R e^{-w^4/2}\dd w.
 \end{aligned}
\]
Replacing $(a,v)$ by $(a/s,v/s)$ in this bound gives
\eqref{eq:step-decay} by \eqref{eq:step-transform}.

Fourier inversion for $e^{-at}K_s\paren{t}$, followed by
multiplication by $e^{at}$, gives
\[
 K_s\paren{t}
 =\frac{1}{2\pi}\int_\R\calK_s\paren{a+iv}e^{\paren{a+iv}t}\dd v
 =\frac{1}{2\pi i}\int_{\Re z=a}\calK_s\paren{z}e^{zt}\dd z.
\]
Integrate over $t\le x-h$. The bound \eqref{eq:step-decay} and
$\int_{-\infty}^{x-h}e^{at}\dd t=e^{a\paren{x-h}}/a$ justify
interchanging the integrals. Thus
\begin{equation}\label{eq:step-inversion}
 \begin{aligned}
 F_{s,h}\paren{x}
 &=\int_{-\infty}^{x-h}K_s\paren{t}\dd t
 =\frac{1}{2\pi i}\int_{\Re z=a}\calK_s\paren{z}
        \paren{\int_{-\infty}^{x-h}e^{zt}\dd t}\dd z\\
 &=\frac{1}{2\pi i}\int_{\Re z=a}
             \calK_s\paren{z}e^{-zh}e^{zx}\frac{\dd z}{z}.
 \end{aligned}
\end{equation}
\end{subequations}
Take $Q=F_{s,h}$ in \eqref{eq:J}, so $H(v)=F_{s,h}(-v^2)$.
Substitute \eqref{eq:step-inversion}
at $x=-v^2$ and $x=0$ into the first two terms, respectively.
Since $\abs{e^{-zv^2}}=e^{-av^2}$ on $\Re z=a$ and $\calK_s$ is integrable
on this line, we may integrate in $v$ first. Thus
\begin{equation}\label{eq:step-first-two}
 \begin{aligned}
 &\frac{1}{\pi}\int_\R v^2H\paren{v}\dd v+\frac{F_{s,h}\paren{0}}{4}\\
 &\quad=\frac{1}{2\pi i}\int_{\Re z=a}
 \paren{\frac{1}{\pi}\int_\R v^2e^{-zv^2}\dd v+\frac{1}{4}}
 \calK_s\paren{z}e^{-zh}\frac{\dd z}{z}\\
 &\quad=\frac{1}{2\pi i}\int_{\Re z=a}
 \paren{\frac{1}{2\sqrt{\pi}\,z^{\frac{3}{2}}}+\frac{1}{4}}
 \calK_s\paren{z}e^{-zh}\frac{\dd z}{z}.
 \end{aligned}
\end{equation}

For the graph terms in \eqref{eq:J} we need $f=\widehat H$.
Take $x=-v^2$ in \eqref{eq:step-inversion} and apply the Fourier
transform in $v$. Since $\abs{e^{-zv^2}}=e^{-av^2}$, we obtain
\begin{equation}\label{eq:step-fourier}
 \widehat H\paren{y}=\frac{1}{2\pi i}\int_{\Re z=a}
 \widehat{e^{-zv^2}}\paren{y}\calK_s\paren{z}e^{-zh}\frac{\dd z}{z}.
\end{equation}
Fix $m\ge1$. We compute
\begin{equation}\label{eq:gaussian-moment}
 \begin{aligned}
  \widehat{e^{-zv^2}}\paren{y}&=\frac{1}{2\pi}\int_\R e^{-zv^2-ivy}\dd v
      =\frac{1}{2\sqrt{\pi z}}e^{-\frac{y^2}{4z}},\\
  \int_0^\infty y^{3m}\widehat{e^{-zv^2}}\paren{y}\dd y
   &=\frac{2^{3m-1}\Gamma\paren{\frac{3m+1}{2}}}{\sqrt{\pi}}\,z^{\frac{3m}{2}}
     =\frac{\Gamma\paren{3m}}{\Gamma\paren{\frac{3m}{2}}}\,z^{\frac{3m}{2}}.
 \end{aligned}
\end{equation}
For real $z>0$, the first identity follows from the Gaussian integral.
We evaluate the $3m$-th moment by substituting $t=\frac{y^2}{4z}$
and using the duplication formula for $\Gamma$.
Both identities extend to $\Re z>0$ since both sides are holomorphic there.
Moreover, on $\Re z=a$,
\[
 \int_0^\infty y^{3m}\abs{\widehat{e^{-zv^2}}\paren{y}}\dd y
 =\frac{1}{2\sqrt{\pi\abs{z}}}\int_0^\infty
      y^{3m} e^{-\frac{ay^2}{4\abs{z}^2}}\dd y
 \ll_{a,m}\abs{z}^{3m+\frac{1}{2}}.
\]
Substitute \eqref{eq:step-fourier} into the $m$-th graph term of
\eqref{eq:J}. For fixed $m$ the last bound and \eqref{eq:step-decay}
allow us to integrate in $y$ first. Using \eqref{eq:gaussian-moment} gives
\begin{equation}\label{eq:step-graph}
 \frac{T_m}{32^m\Gamma\paren{3m}}\int_0^\infty y^{3m}\widehat H\paren{y}\dd y
 =\frac{1}{2\pi i}\int_{\Re z=a}a_m z^{\frac{3m}{2}}
          \calK_s\paren{z}e^{-zh}\frac{\dd z}{z},
\end{equation}
where $a_m$ is defined in \eqref{eq:Dseries}.

To sum \eqref{eq:step-graph} over $m$, take $\abs z$ in place of $z$
in \eqref{eq:Dseries} and \eqref{eq:sumD} in Proposition~\ref{lem:sumD}.
Since $a_m\ge0$, on $\Re z=a$ we have
\[
 \sum_{m\ge1}a_m\abs{z}^{\frac{3m}{2}}\le D\paren{\abs{z}}\le C_a e^{C\abs{z}^3}.
\]
The decay in \eqref{eq:step-decay} dominates this growth, so we may
sum \eqref{eq:step-graph} under the contour integral. Adding
\eqref{eq:step-first-two} recovers $D\paren{z}$ by \eqref{eq:Dseries},
which proves the lemma.
\end{proof}

\subsection{Removing the smoothing}
\begin{proof}[Proof of Theorem~\ref{lem:limitcount}]
Shift the transition of $F_K\paren{sx}$ by $1/\sqrt{s}$ in each
direction. The shift tends to zero and is large compared with
the transition scale $1/s$. For the lower bound we use a second
step function to dominate the tail on $x\le0$.
For each integer $s\ge1$, set
\[
 \begin{aligned}
 Q_s^+\paren{x}&=\frac{F_K\paren{sx+\sqrt{s}}}{F_K\paren{\sqrt{s}}},\\
 Q_s^-\paren{x}&=F_K\paren{sx-\sqrt{s}}-F_K\paren{x-\sqrt{s}}.
 \end{aligned}
\]
By monotonicity, $Q_s^-\le0$ on $x\le0$ and $Q_s^+\ge1$ on $x\ge0$.
As $s\to\infty$, $Q_s^+\to\1_{\left[0,\infty\right)}$ and
$Q_s^-\to\1_{\paren{0,\infty}}$ pointwise.
Since $0\le F_K\le1$, the translates $Q_{s,t}^\pm\paren{x}=Q_s^\pm\paren{x-t}$ satisfy
\begin{subequations}
\begin{equation}\label{eq:step-order}
 Q_{s,t}^-\paren{x}\le\1_{\left[t,\infty\right)}\paren{x}\le Q_{s,t}^+\paren{x}.
\end{equation}
By \eqref{eq:step-transform},
\begin{equation}\label{eq:step-translates}
 Q_{s,t}^-=F_{s,t+1/\sqrt{s}}-F_{1,t+\sqrt{s}},\qquad
 Q_{s,t}^+=\frac{F_{s,t-1/\sqrt{s}}}{F_K(\sqrt{s})}.
\end{equation}
\end{subequations}
Thus both functions are real linear combinations of test functions.
Sum \eqref{eq:step-order} at $x=\tau_j$ over $j\ge1$ and use \eqref{eq:scale}.
Taking expectations and applying Proposition~\ref{prop:first} with $s,t$ fixed gives
\begin{equation}\label{eq:sandwich}
 \calJ\paren{Q_{s,t}^-}\le\liminf_{g\to\infty}\E_g^{\mathrm{WP}} N_X\paren{t}
   \le\limsup_{g\to\infty}\E_g^{\mathrm{WP}} N_X\paren{t}\le\calJ\paren{Q_{s,t}^+}.
\end{equation}
We may now let $s\to\infty$ without a uniform error bound in $s$.
Substitute \eqref{eq:step-translates}
into \eqref{eq:sandwich} and apply Lemma~\ref{lem:invert} to each term. We get
\begin{equation}\label{eq:step-bounds}
 \begin{aligned}
 \calJ\paren{Q_{s,t}^-}
 &=\frac{1}{2\pi i}\int_{\Re z=a}D\paren{z}e^{-zt}
 \paren{e^{-\frac{z}{\sqrt{s}}}\calK_s\paren{z}-e^{-z\sqrt{s}}\calK_1\paren{z}}\frac{\dd z}{z},\\
 \calJ\paren{Q_{s,t}^+}
 &=\frac{1}{2\pi i}\int_{\Re z=a}D\paren{z}e^{-zt}
 \frac{e^{\frac{z}{\sqrt{s}}}\calK_s\paren{z}}{F_K\paren{\sqrt{s}}}\frac{\dd z}{z}.
 \end{aligned}
\end{equation}
Both multipliers in \eqref{eq:step-bounds} tend to one, since
$\calK_s\paren{z}=\calK_1\paren{z/s}\to\calK_1\paren{0}=1$,
$F_K\paren{\sqrt{s}}\to1$ and $\abs{e^{-z\sqrt{s}}}=e^{-a\sqrt{s}}$.
The evenness and positivity of the measure $K\paren{u}\dd u$ give
\begin{equation}\label{eq:step-uniform}
 \abs{\calK_s\paren{a+iv}}\le \calK_1\paren{\frac{a}{s}}
     =\int_\R \cosh\paren{\frac{au}{s}}K\paren{u}\dd u\le \calK_1\paren{a}.
\end{equation}
In \eqref{eq:step-bounds}, use \eqref{eq:step-uniform} for $\calK_s$
and \eqref{eq:gaussD} in Proposition~\ref{lem:sumD} for $D$.
Since $F_K(\sqrt{s})\ge\frac12$ and $\abs{a+iv}\ge a$, both integrands
are bounded in absolute value by $C_{a,t}\paren{1+\abs{v}}^{3/2}e^{-av^2/4}$.
The dominated convergence theorem then shows that both bounds in
\eqref{eq:sandwich} tend to the stated integral as $s\to\infty$.
\end{proof}

\subsection{Evaluation at the spectral threshold}
\begin{proof}[Proof of Theorem~\ref{thm:main}]
Taking $t=0$ in Theorem~\ref{lem:limitcount} gives
\begin{equation}\label{eq:at0}
   \lim_{g\to\infty}\E_g^{\mathrm{WP}} N_X\paren{0}=
       \frac{1}{2\pi i}\int_{\Re z=a}D\paren{z}\frac{\dd z}{z}.
\end{equation}
We take $\log z$ real on the positive axis.
For $b>0$ and $\nu\in\C$ we claim that
\begin{equation}\label{eq:cubic}
 I_\nu\paren{b}:=\frac{1}{2\pi i}\int_{\Re z=a}e^{bz^3}z^{\nu-1}\dd z
       =\frac{b^{-\frac{\nu}{3}}}{3\Gamma\paren{1-\frac{\nu}{3}}} .
\end{equation}
\noindent For $\Re\nu>0$, deform the line as in Figure~\ref{fig:cubic-contour} to the rays of arguments
$-\frac{\pi}{3}$ and $\frac{\pi}{3}$, traversed towards and away from the origin,
respectively.
\par\nopagebreak\addvspace{\medskipamount}\nopagebreak
\noindent\begin{minipage}{\linewidth}
\makeatletter\def\@captype{figure}\makeatother
\centering
\setlength{\abovecaptionskip}{5pt}
\begin{tikzpicture}[x=1pt,y=1pt,deep,font=\small,>=stealth,
  pathline/.style={accent,line width=1.05pt},
  every node/.style={inner sep=2pt}]
  \pgfmathsetmacro{\outerangle}{acos(10/47)}
  \coordinate (Qp) at (\outerangle:47pt);
  \coordinate (Qm) at (-\outerangle:47pt);
  \draw[deep!55,thin,->] (-12,0)--(57,0) node[right,deep] {$\Re z$};
  \fill (0,0) circle (1pt) node[above left] {$0$};
  \draw[thick,dashed] (Qm)--(Qp);
  \draw[thick,->] (10,-6)--(10,8);
  \node[left] at (8,31) {$\Re z=a$};
  \draw[pathline] (Qm) arc[start angle=-\outerangle,end angle=-60,radius=47pt]
    --(-60:5.5pt) arc[start angle=-60,end angle=60,radius=5.5pt]
    --(60:47pt) arc[start angle=60,end angle=\outerangle,radius=47pt];
  \draw[pathline,->] (-60:42pt)--(-60:34pt);
  \draw[pathline,->] (60:32pt)--(60:40pt);
  \draw[thin,->] (26,0) arc[start angle=0,end angle=60,radius=26pt];
  \draw[thin,->] (26,0) arc[start angle=0,end angle=-60,radius=26pt];
  \node at (29:39pt) {$\pi/3$};
  \node at (-29:41pt) {$-\pi/3$};
  \node[right,accent] at (25,41) {$\abs{z}=A$};
  \node[left,accent] at (1,-9) {$\abs{z}=\epsilon$};
\end{tikzpicture}
\caption{Contour deformation in \eqref{eq:cubic} for $A>2a$.}
\label{fig:cubic-contour}
\end{minipage}\par
\addvspace{\medskipamount}

The integral over the arc of radius $\epsilon$ is
$O_{\nu,b}\paren{\epsilon^{\Re\nu}}$. On each outer arc of radius
$A$ we have $\frac{\pi}{3}\le\abs{\arg z}\le\arccos\paren{a/A}$.
Thus $\Re\paren{z^3}\le 4a^3-3aA^2$, so the outer integrals also
tend to zero. On the rays, write $z=te^{\pm i\pi/3}$. The lower ray is traversed
in the direction of decreasing $t$, so their sum is
\[
 \begin{aligned}
  I_\nu\paren{b}
  &=\frac{e^{i\pi\nu/3}-e^{-i\pi\nu/3}}{2\pi i}
                         \int_0^\infty e^{-bt^3}t^{\nu-1}\dd t\\
  &=\frac{\sin\paren{\frac{\pi\nu}{3}}}{3\pi}
                        b^{-\frac{\nu}{3}}\Gamma\paren{\frac{\nu}{3}}.
 \end{aligned}
\]
Euler's reflection formula and analytic continuation in $\nu$
give \eqref{eq:cubic}, since the vertical integral is entire in $\nu$.

Substitute \eqref{eq:sumD} in Proposition~\ref{lem:sumD} into \eqref{eq:at0}.
Since $b=1/3-u^2/4\in[1/12,1/3]$ for $0\le u\le1$,
\eqref{eq:cubic-gaussian} in the proof of Proposition~\ref{lem:sumD}
allows us to interchange the two integrals.
Use \eqref{eq:cubic} with $\nu=-3/2,0,3/2$, respectively, and then
set $u=\frac{2}{\sqrt3}\sin\theta$, $0\le\theta\le\pi/3$, in the last integral. We obtain
\begin{align*}
 \lim_{g\to\infty}\E_g^{\mathrm{WP}} N_X\paren{0}
  &= \frac{I_{-\frac{3}{2}}\paren{\frac{1}{12}}}{2\sqrt{\pi}}+\frac{I_0\paren{\frac{1}{3}}}{4}
       +\frac{1}{4\sqrt{\pi}}\int_0^1 I_{\frac{3}{2}}\paren{\frac{1}{3}-\frac{u^2}{4}}\dd u\\
  &= \frac{\sqrt{3}}{18\pi}+\frac{1}{12}
       +\frac{1}{12\pi}\int_0^1\frac{\dd u}{\sqrt{\frac{1}{3}-\frac{u^2}{4}}}\\
  &= \frac{5}{36}+\frac{\sqrt{3}}{18\pi}.\qedhere
\end{align*}
\end{proof}

\clearpage
\part{Signed length sums on surfaces with boundary}
\section{A comparison theorem for signed length sums}\label{sec:laurent}
We return to the remainder $\mathcal R_g(Q)$ in \eqref{eq:geomrem}.
In the proof of Proposition~\ref{prop:rem}, \eqref{eq:rem-tail-bound}
already bounds the truncation error. Our task in Part~II is to prove
the estimates \eqref{eq:rem-orders-bound} for the terms
$\mathcal R_{g,s}(Q)$ in \eqref{eq:rem-order}.

Let $S$ be a compact connected oriented hyperbolic surface of genus $h$
with $b\ge1$ labeled geodesic boundary components $\beta_1,\ldots,\beta_b$,
and set $m=\abs{\chi(S)}=2h-2+b>0$.
Recall the two families $\mathcal C_*(S)$ and $\mathcal D(S)$ from
\eqref{eq:hits} and \eqref{eq:dt}. The first consists of the iterations
that hit every $\beta_f$. The second consists of those crossing each of the
$3m$ cuts of a system satisfying \eqref{eq:cone} exactly twice, with
$\Phi=2+\log L$ and $U=B_0\log\Phi$ as in \eqref{eq:shear-cutoff}.

Fix $Q$ as in \rs{test-functions} and write $x_f=\ell_{\beta_f}$.
To compute $\Delta_{h,b}(W)$ in \eqref{eq:delta-hb}, sum $w_g(k\ell_\eta)/k$
from \eqref{eq:iterate-weight} over $\mathcal C_*\setminus\mathcal D$ and
integrate against $W(\mathbf x)\dWP_{h,b}(\mathbf x,S)$ as in \eqref{eq:signed-integral}.
We first take the weights
\begin{equation}\label{eq:boundary-exponential}
 E_{\boldsymbol\xi}(\mathbf x)=\exp\paren{\frac12\boldsymbol\xi\cdot\mathbf x},
 \qquad \boldsymbol\xi\cdot\mathbf x=\sum_{f=1}^b\xi_fx_f,\quad \boldsymbol\xi\in\C^b .
\end{equation}
For both families in \eqref{eq:delta-hb} we have $\ell(\partial S)\le 2k\ell_\eta$ by
\eqref{eq:py} or directly for a boundary geodesic. For $\ell_\eta\ge1$,
absolute convergence follows from the first bound in \eqref{eq:weight-fixed},
\eqref{eq:primitive-count} and the volume polynomial \eqref{eq:vol}.
If $\ell_\eta<1$, then $\eta$ is simple by \eqref{eq:nonsimple-length}.
It can hit every boundary component only if $b=1$ and $\eta$ is the
boundary itself. By \eqref{eq:short-iterate-weight}, in this case
$\sum_{k\ge1}|w_g(kx_1)|/k\ll_Q L^{-1}(1+|\log x_1|)$,
which is integrable at zero.

The term with $s=0$ in \eqref{eq:rem-weight} is $W[1]$. For each fixed type we seek
\[
 \mathcal S_{h,b}(W[1];\mathcal C_*)
 =\mathcal S_{h,b}(W[1];\mathcal D)
   +O_{Q,h,b}\paren{L^{3m-\frac{1}{2}+o(1)}}.
\]
Expanding the product using \eqref{eq:boundary-exponential} gives
\[
 W[1](\mathbf x)=\prod_{f=1}^b 2\sinh\paren{\frac{x_f}{2}}
 =\sum_{\boldsymbol\sigma\in\{\pm1\}^b}
 \paren{\prod_{f=1}^b\sigma_f}E_{\boldsymbol\sigma}(\mathbf x).
\]
By linearity it suffices to estimate
$\Delta_{h,b}(E_{\boldsymbol\sigma})$ for $\boldsymbol\sigma\in\{\pm1\}^b$.

The higher order terms also involve derivatives of $E_{\boldsymbol\xi}$
at points of $\{0,\pm1\}^b$. To apply Cauchy's formula we need a bound
for $\Delta_{h,b}(E_{\boldsymbol\xi})$ in a complex neighborhood of
each such point. For the term of order $s$ in \eqref{eq:rem-order} we
will take $M=m+s+1$ to allow larger radii for higher derivatives.
With $L$ and $R$ as in \eqref{eq:scale} and \eqref{eq:cutoff-R},
take an integer $M$ and set
\begin{equation}\label{eq:contourscales}
 1\le m<R,\quad m+1\le M\le m+R,\quad
 r=\frac{M^{\frac{3}{8}}}{L},\quad \Lambda=1+\log\Phi+\log(2+M).
\end{equation}
Here $L\asymp g^{1/3}$ and $R\asymp g^{8/9}/\sqrt{\log g}$.
Since $2\le M<2R$, we have $g^{-1/3}\ll r\ll(\log g)^{-3/16}$
uniformly in $m$ and $M$.

\begin{thm}\label{thm:comparison}
For $g$ sufficiently large, uniformly in the types and scales in
\eqref{eq:contourscales} and in $\boldsymbol\sigma\in\{0,\pm1\}^b$,
\[
 \sup_{\max_f\abs{\xi_f-\sigma_f}\le cr}
 \abs{\Delta_{h,b}(E_{\boldsymbol\xi})}
 \le C_Q^M m!\,\Lambda^{Cm}r^{-3m},
\]
where $c,C>0$ are absolute.
If $\boldsymbol\sigma\in\{\pm1\}^b$, the right-hand side improves to
\[
 C_Q^M m!\,\Lambda^{Cm}r^{-3m+\frac{1}{2}}.
\]
\end{thm}

For each fixed type, take $M=m+1$ in \eqref{eq:contourscales}. Then
$r\asymp_m L^{-1}$ and $\Lambda^{Cm}=L^{o(1)}$, so the second bound
gives the claimed estimate for $W[1]$ after summing over the $2^b$ signs.

\subsection{Summing the volume expansion}\label{sec:weights}
To apply Theorem~\ref{thm:comparison}, we express the weight $W[P]$ in
\eqref{eq:Wgen} in terms of $E_{\boldsymbol\xi}$.
In \eqref{eq:rem-order} we take $P=F_{G,b,s}$, where $G=g-h-b+1$
is the genus of the complementary subsurface.
Suppose that $P(\mathbf d)=\prod_{f=1}^b B_f(d_f)$, where each $B_f$
is a binomial function or a point mass in $\mathcal B$ as in
Lemma~\ref{lem:weight}. Let $I$ index the binomial factors and set
$d_f'=\operatorname{wt}(B_f)$. Thus $d_f'=a$ for $B_f=\mathsf B_a$
and $d_f'=2l+1$ for $B_f=\delta_l$.
For $\boldsymbol\epsilon\in\{\pm1\}^I$, set
\begin{equation}\label{eq:weight-factors}
 (a_f(v_f),\xi_f(v_f))=
 \begin{cases}
  \paren{\frac{\epsilon_f}{\sqrt{1+v_f}},\epsilon_f\sqrt{1+v_f}} & B_f=\mathsf B_a,\\
  (2,v_f) & B_f=\delta_l.
 \end{cases}
\end{equation}
Apply \eqref{eq:slots} with $x=x_f$ and $v=v_f$ to each factor in \eqref{eq:Wgen}.
Combining the exponentials by \eqref{eq:boundary-exponential} gives
\begin{equation}\label{eq:weight-product}
 W[P](\mathbf x)=
 \sum_{\boldsymbol\epsilon\in\{\pm1\}^{I}}
 [\mathbf v^{\mathbf d'}]\bracket{
 \paren{\prod_{f=1}^b a_f(v_f)}E_{\boldsymbol\xi(\mathbf v)}(\mathbf x)}.
\end{equation}

\begin{cor}\label{prop:mainest}
Fix $A\ge1$. For each type with $b\ge1$ and $1\le m<R$ and each
$1\le s<R$, let $P_s$ have a finite expansion
\[
 P_s(\mathbf d)=\sum_\nu c_\nu\prod_{f=1}^b B_{\nu,f}(d_f),\qquad
 B_{\nu,f}\in\mathcal B,
\]
with
\[
 \sum_\nu\abs{c_\nu}\le A^{m+s}(1+m+s)^s,
 \qquad \sum_f\operatorname{wt}(B_{\nu,f})\le 3s-1
\]
for each $\nu$. Summing over the indicated types, we have uniformly
in these choices as $g\to\infty$
\begin{align*}
 \sum_{h,b}\paren{\frac{A}{L^3}}^m\abs{\Delta_{h,b}(W[1])}
    &\le L^{-\frac12+o_{Q,A}(1)},\\
 \sum_{h,b}\sum_{1\le s<R}
  \paren{\frac{A}{L^3}}^{m+s}\abs{\Delta_{h,b}(W[P_s])}
    &\le L^{-1+o_{Q,A}(1)}.
\end{align*}
\end{cor}
\begin{proof}
Let $P_0=1=\prod_{f=1}^b\mathsf B_0(d_f)$. For $0\le s<R$, set
$t=m+s$ and take $M=t+1$ in \eqref{eq:contourscales}.
We first estimate the contribution of a single product
$P_{s,\nu}(\mathbf d)=\prod_{f=1}^b B_{\nu,f}(d_f)$ in $P_s$.
Let $d_f'=\operatorname{wt}(B_{\nu,f})$ and
$I_\nu=\braces{1\le f\le b:B_{\nu,f}=\mathsf B_{d_f'}}$.
Substitute \eqref{eq:weight-product} in the two integrals
\eqref{eq:signed-integral} defining \eqref{eq:delta-hb}.
Since the integrals converge absolutely and locally uniformly in
$\boldsymbol\xi$, we may extract the coefficients after integration. Thus
\begin{equation}\label{eq:weight-coefficient}
 \Delta_{h,b}(W[P_{s,\nu}])=
 \sum_{\boldsymbol\epsilon\in\{\pm1\}^{I_\nu}}
 [\mathbf v^{\mathbf d'}]\,
 \bracket{\paren{\prod_{f=1}^b a_f(v_f)}
 \Delta_{h,b}\paren{E_{\boldsymbol\xi(\mathbf v)}}}.
\end{equation}

By \eqref{eq:weight-factors}, the center $\boldsymbol\sigma=\boldsymbol\xi(\mathbf0)$
has $\sigma_f=\epsilon_f$ on $I_\nu$ and $\sigma_f=0$ elsewhere.
Since $r=o(1)$ uniformly, on $|v_f|=cr$ we have
$|a_f(v_f)|\ll1$ and $|\xi_f(v_f)-\sigma_f|\le cr$, using
$|1+\sqrt{1+v_f}|\ge1$. Applying Cauchy's estimate to the corresponding
coefficient in \eqref{eq:weight-coefficient} gives
\[
 \abs{[\mathbf v^{\mathbf d'}]\bracket{
 \paren{\prod_{f=1}^b a_f(v_f)}
 \Delta_{h,b}\paren{E_{\boldsymbol\xi(\mathbf v)}}}}
 \le C^b(cr)^{-\abs{\mathbf d'}}
 \sup_{\max_f|\xi_f-\sigma_f|\le cr}
 \abs{\Delta_{h,b}(E_{\boldsymbol\xi})}.
\]
Apply Theorem~\ref{thm:comparison} to this supremum and sum over the
$2^{|I_\nu|}$ choices of signs in \eqref{eq:weight-coefficient}.
For $s=0$, all the factors are $\mathsf B_0$, so $\abs{\mathbf d'}=0$
and every $\sigma_f$ is $\pm1$. The improved bound gives the factor
$r^{-3m+\frac12}$. For $s\ge1$, we use the general bound and
$r^{-3m-\abs{\mathbf d'}}\le r^{-3t+1}$ since $\abs{\mathbf d'}\le3s-1$.
In both cases, $|I_\nu|\le b\le m+2$, $\abs{\mathbf d'}\le3s$ and
$M\le2t$. Thus $\sum_\nu\abs{c_\nu}\le A^tM^s$ gives
\begin{equation}\label{eq:weight-order}
 \paren{\frac{A}{L^3}}^t\abs{\Delta_{h,b}(W[P_s])}
 \le C_{Q,A}^t m!M^s\Lambda^{Cm}(Lr)^{-3t}
 \begin{cases}
 r^{\frac12}&s=0,\\
 r&s\ge1.
 \end{cases}
\end{equation}

To sum \eqref{eq:weight-order}, we first bound the common factor.
By \eqref{eq:contourscales}, $Lr=M^{\frac38}$ and
$\Lambda^C\le C'(\log\log L)^C M^{\frac1{16}}$ for large $L$.
Since $m!M^s\le M^t$, we have
\begin{equation}\label{eq:weight-summable}
 m!M^s\Lambda^{Cm}(Lr)^{-3t}
 \le \Lambda^{Cm}M^{-\frac t8}
 \le \big(C'(\log\log L)^C\big)^t M^{-\frac{t}{16}}.
\end{equation}
Use \eqref{eq:weight-summable} in \eqref{eq:weight-order} and group the
terms by $t=m+s$. For each $t$ there are at most $t$ choices of $s$
and at most $m+1$ types for each $s$, since $b=m+2-2h\ge1$.
The remaining factor is $r^{\frac12}=L^{-\frac12}M^{\frac3{16}}$
for $s=0$ and $r=L^{-1}M^{\frac38}$ for $s\ge1$.
Absorb $t(m+1)M^{\frac38}$ into $C^t$ and put $D=C_{Q,A}(\log\log L)^C$. Thus
\begin{align*}
 \sum_{h,b}\paren{\frac{A}{L^3}}^m\abs{\Delta_{h,b}(W[1])}
 &\le L^{-\frac12}\sum_{t\ge1}D^t t^{-\frac{t}{16}},\\
 \sum_{h,b}\sum_{1\le s<R}
 \paren{\frac{A}{L^3}}^{m+s}\abs{\Delta_{h,b}(W[P_s])}
 &\le L^{-1}\sum_{t\ge2}D^t t^{-\frac{t}{16}}.
\end{align*}
To bound both series, maximize
$t\log(2D)-\frac{t}{16}\log t$ over $t>0$ to obtain
\[
 \sum_{t\ge1}D^t t^{-\frac{t}{16}}
 \le \sum_{t\ge1}2^{-t}\exp\paren{\frac{(2D)^{16}}{16e}}
 =L^{o_{Q,A}(1)},
\]
since $D^{16}=o_{Q,A}(\log L)$. The two bounds are therefore
$L^{-\frac{1}{2}+o_{Q,A}(1)}$ and $L^{-1+o_{Q,A}(1)}$, respectively.
\end{proof}

To prove Theorem~\ref{thm:comparison}, we first bound the spectral
weight on a suitable contour. We then show how Laurent projection
reduces the required bounds on polydiscs to estimates on circles
in the boundary parameters.

\subsection{Spectral weight estimates}\label{sec:det}
Recall from \eqref{eq:mg-transform} that $M_g$ is the bilateral Laplace
transform of $t f_g(t)$, where $f_g(t)=L^{-1}f(t/L)$ as in \eqref{eq:scaled-fourier}.
By \eqref{eq:euler}, for $t>0$ we have
\[
 w_g(t)=\frac{1}{2\pi i}\int_{\Re z=3}
 M_g\paren{z-\frac{1}{2}}\frac{e^{-zt}-e^{-3t}}{1-e^{-t}}\dd z.
\]
For $t=k\ell_\eta$, only the quotient depends on $\eta$, and only
$M_g$ depends on $Q$. We deform the contour to bound the integral
of $\abs{M_g(z-\tfrac12)}$ by $C_Q^M$ while avoiding possible real poles
of the geometric terms.

We first choose a truncation height independent of $g$.
Writing $z=u+i\omega$, we obtain from \eqref{eq:mg-y} in
Lemma~\ref{lem:source} that
\begin{equation}\label{eq:omega-pointwise}
 \sup_{\frac{1}{2}\le u\le3}
 \abs{M_g\paren{u-\frac{1}{2}+i\omega}}
 \le C_Q L\exp\braces{\paren{C_Q-c_Q\abs{\omega}^\alpha}L^\alpha}.
\end{equation}
Choose $\Omega=\Omega_Q>3$ so that $c_Q\Omega^\alpha\ge 2C_Q$.
For $\abs{\omega}\ge\Omega$ the exponent is then at most
$-\frac{c_Q}{2}\paren{L\abs{\omega}}^\alpha$. Integrating gives
\begin{equation}\label{eq:omegacut}
 \int_{\abs{\omega}\ge\Omega}\paren{1+\abs{\omega}}\,
 \sup_{\frac{1}{2}\le u\le3}\abs{M_g\paren{u-\frac{1}{2}+i\omega}}\dd\omega
     \le C_Q e^{-c_Q L^\alpha}.
\end{equation}
The factor $1+\abs{\omega}$ accounts for the numerator in \eqref{eq:euler}
on $\Re z=3$, since
$\abs{e^{-(3+i\omega)t}-e^{-3t}}\le\abs{\omega}t e^{-3t}$.

\begin{figure}[ht]
\centering
\begin{tikzpicture}[x=1cm,y=1cm,deep,font=\small]
 \fill[accent!6] (0.8,0.70) rectangle (7.7,1.60);
 \fill[accent!6] (0.8,-1.60) rectangle (7.7,-0.70);
 \draw[->] (-1.45,0)--(9.2,0) node[right] {$\Re z$};
 \draw[thin,dashed,deep!50] (0.8,-1.60)--(0.8,1.60) (7.7,-1.60)--(7.7,1.60);
 \draw[->,very thick,accent] (7.7,-1.60)--(4.25,-1.60);
 \draw[->,very thick,accent] (4.25,-1.60)--(0.8,-1.60)--(0.8,-.7)--(4.25,-.7);
 \draw[->,very thick,accent] (4.25,-.7)--(7.7,-.7)--(7.7,.20);
 \draw[->,very thick,accent] (7.7,.20)--(7.7,.7)--(4.25,.7);
 \draw[->,very thick,accent] (4.25,.7)--(.8,.7)--(.8,1.60)--(4.25,1.60);
 \draw[->,very thick,accent] (4.25,1.60)--(7.7,1.60);
 \node[right] at (7.78,1.60) {$3+i\Omega$};
 \node[right] at (7.78,-1.60) {$3-i\Omega$};
 \node[left] at (0.73,1.30) {$\frac{1}{2}+10r$};
 \node[below right,inner sep=1.6pt,xshift=2pt] at (7.7,0) {$3$};
 \draw[->,very thick,accent] (.8,-1.60)--(.8,-1.10);
 \draw[->,very thick,accent] (.8,.70)--(.8,1.20);
 \node[right] at (7.7,.7) {$3+5ri$};
 \node[right] at (7.7,-.7) {$3-5ri$};
 \draw[line width=1.45pt,deep] (0,0)--(3.18,0);
 \draw (0,.08)--(0,-.08) node[below] {$\frac{1}{2}$}
       (3.18,.08)--(3.18,-.08) node[below] {$1$};
 \node[above] at (1.59,.03) {\footnotesize possible real poles};
 \node[above,accent] at (4.98,.77) {$\mathcal C_r$};
\end{tikzpicture}
\caption{The two rectangles swept out by the contour. The segment
$\abs{\Im z}<5r$ stays on $\Re z=3$.}\label{fig:contour}
\end{figure}
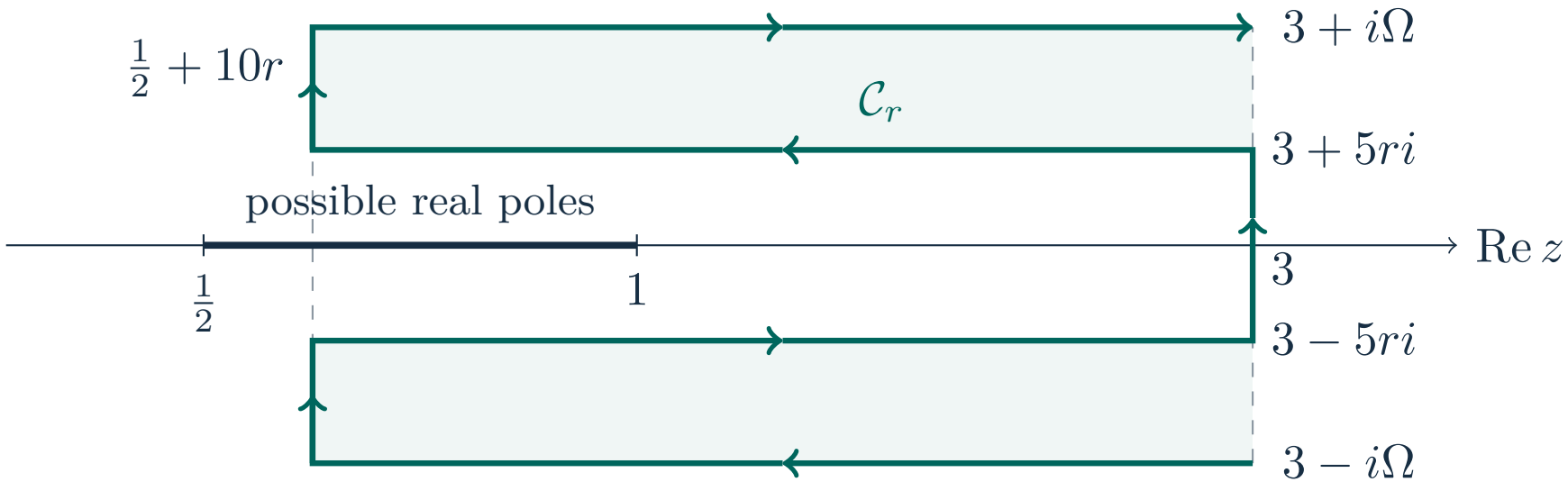

Let $\Gamma_\infty$ be the line $\Re z=3$ oriented upwards
and $\Gamma_\Omega$ its segment from $3-i\Omega$ to $3+i\Omega$.
For $L^{-1}\le r=o\paren{1}$, we obtain $\mathcal C_r$ by moving the
two segments of $\Gamma_\Omega$ with $5r\le\abs{\omega}\le\Omega$
to $u=\frac{1}{2}+10r$ and joining their endpoints to $\Gamma_\infty$
by horizontal segments, as in Figure~\ref{fig:contour}.

\begin{lem}\label{lem:contour-weight}
For $L^{-1}\le r=o(1)$ and $\mathcal C_r$ as in Figure~\ref{fig:contour},
we have
\begin{equation}\label{eq:moment}
 \begin{aligned}
 \int_{\mathcal C_r}\abs{M_g\paren{z-\frac{1}{2}}}\,\abs{\dd z}
 &\le C_Q e^{C_Q\paren{1+Lr}^\alpha},\\
 \int_{\mathcal C_r\cap\{u\ge\frac{3}{4}\}}
 \abs{M_g\paren{z-\frac{1}{2}}}\,\abs{\dd z}
 &\le C_Q e^{-c_Q L^\alpha}.
 \end{aligned}
\end{equation}
In particular, for $r$ as in \eqref{eq:contourscales}, the first
integral is at most $C_Q^M$.
\end{lem}
\begin{proof}
On the two vertical segments with $u=\frac{1}{2}+10r$, we use
\eqref{eq:mg-y} in Lemma~\ref{lem:source} and set $v=L\omega$. This gives
\[
 \int_{5r\le\abs{\omega}\le\Omega}\abs{M_g(10r+i\omega)}\dd\omega
 \le C_Q e^{C_Q(1+10Lr)^\alpha}
 \int_{\R}e^{-c_Q\abs{v}^\alpha}\dd v
 \le C_Q e^{C_Q(1+Lr)^\alpha}.
\]
For large $g$ these segments lie entirely in $u<\frac{3}{4}$.
Take $\omega=\pm\Omega$ in \eqref{eq:omega-pointwise}. Since
$c_Q\Omega^\alpha\ge2C_Q$, on the two outer horizontal segments we get
\[
 \int_{\frac{1}{2}+10r}^{3}
 \abs{M_g\paren{u-\frac{1}{2}\pm i\Omega}}\dd u
 \le C_Q L e^{-\frac{c_Q}{2}(L\Omega)^\alpha}
 \le C_Q e^{-c_Q L^\alpha}.
\]

For $|\omega|\le5r$ we use \eqref{eq:mg-x} in Lemma~\ref{lem:source}.
On the horizontal segments at height $\pm5r$, setting
$v=L\paren{u-\frac{1}{2}}$ gives
\[
 \int_{\frac12+10r}^3\abs{M_g\paren{u-\frac{1}{2}\pm5ri}}\dd u
 \le C_Q e^{C_Q(1+5Lr)^\alpha}
 \int_{10Lr}^\infty e^{-c_Qv^\alpha}\dd v
 \le C_Q e^{C_Q(1+Lr)^\alpha}.
\]
On the portions with $u\ge\frac34$ and on the segment
$\abs{\Im z}<5r$ of $\Gamma_\infty$,
$v\ge L/4$ and $(1+5Lr)^\alpha=o(L^\alpha)$, so
\[
 \abs{M_g\paren{z-\frac12}}
 \le C_Q L\exp\braces{C_Q(1+5Lr)^\alpha-c_Q\paren{\frac L4}^\alpha}
 \le C_Q e^{-c_Q L^\alpha}.
\]
Adding the contributions gives \eqref{eq:moment}.
By \eqref{eq:contourscales}, $(Lr)^\alpha=M\ge1$, so the first
bound in \eqref{eq:moment} is at most $C_Q^M$.
\end{proof}

We treat the subtraction in \eqref{eq:euler} on all of $\Gamma_\infty$
before truncating at height $\Omega$.

\subsection{The Laurent projection identity}
To bound $\mathcal R_{g,s}(Q)$ we need estimates for
$\Delta_{h,b}(E_{\boldsymbol\xi})$ by \eqref{eq:weight-coefficient}
in the proof of Corollary~\ref{prop:mainest}.
By \eqref{eq:delta-hb}, this is the contribution of the iterates
outside $\mathcal D$ that hit every boundary component, with boundary
weight $E_{\boldsymbol\xi}$. To sum over entire fundamental groups in
\rs{crossings}, we first drop the condition on which boundaries are hit.

Group the geodesics by the set $\operatorname{hit}(\eta)$ in \eqref{eq:hits}. After integration over
moduli in \eqref{eq:f}, the contribution of each group is polynomial
in each missed boundary length $x$. Its Laplace transform in $x$ has only negative powers of $\xi$,
since for $\Re\xi<0$ and $d\in\Z_{\ge0}$,
\begin{equation}\label{eq:missed-monomial}
 \int_0^\infty x^d e^{\frac{\xi x}{2}}\dd x
     =d!\paren{-\frac{2}{\xi}}^{d+1}.
\end{equation}
We show that the transform is holomorphic at zero in each of the
variables corresponding to boundary components that the geodesic hits.
Hence the regular part of the Laurent expansion at zero gives the
contribution of geodesics that hit all boundary components.
We call this operation \emph{Laurent projection}.

At fixed $\mathbf x$, we sum the quotient in
\eqref{eq:euler} with weight $1/k$ over all iterates and integrate
over moduli. We then take the Laplace transform in $\mathbf x$.
For $\Re z=3$ and $t=k\ell_\eta$, set
\begin{align}
 F\paren{\mathbf x,z}&=\int_{\mathcal M_{h,b}\paren{\mathbf x}}
       \sum_{\eta\in\mathcal P\paren{S}}\sum_{k\ge1}
       \frac{e^{-zt}-e^{-3t}}{k\paren{1-e^{-t}}}\dWP_{h,b,\mathbf x}(S),\label{eq:f}\\
 \mathcal G\paren{\boldsymbol\xi,z}
   &=\int_{\R_+^b}F\paren{\mathbf x,z}E_{\boldsymbol\xi}(\mathbf x)\dd\mathbf x
       \qquad\paren{\Re \boldsymbol\xi<0}. \label{eq:G}
\end{align}
Write $\mathcal G_{\mathcal D}$ for the contribution of $\mathcal D$
to $\mathcal G$. Set $\mathcal G_{\mathrm{rem}}=\mathcal G-\mathcal G_{\mathcal D}$ and define
\begin{equation}\label{eq:spectral-pairing}
 T(\boldsymbol\xi)=\frac{1}{2\pi i}\int_{\Re z=3}
 M_g\paren{z-\frac12}\mathcal G_{\mathrm{rem}}(\boldsymbol\xi,z)\dd z .
\end{equation}
Substituting \eqref{eq:f} and \eqref{eq:G} into \eqref{eq:spectral-pairing}
restores $w_g(k\ell_\eta)/k$ by \eqref{eq:euler}. Thus $T(\boldsymbol\xi)$ contains
$\Delta_{h,b}(E_{\boldsymbol\xi})$ and the contribution of iterates
missing at least one boundary component. Laurent projection removes
precisely the latter contribution.

\begin{prop}\label{prop:project}
For each $z$ with $\Re z=3$, $\mathcal G$ and $\mathcal G_{\mathrm{rem}}$
extend meromorphically to $\Re\boldsymbol\xi<\frac{5}{4}$, as does $T$.
Their only possible poles lie on $\xi_f=0$. In their Laurent expansions
at the origin, each exponent $\mathbf e$
with nonzero coefficient satisfies $\sum_f(-e_f)_+\le3m$.
Let $P_f^+$ retain the nonnegative powers of $\xi_f$ in the Laurent
expansion at $\xi_f=0$. Then
\[
 \prod_f P_f^+T(\boldsymbol\xi)
      =\Delta_{h,b}(E_{\boldsymbol\xi}).
\]
\end{prop}
\begin{proof}
Fix $H\subseteq\{1,\ldots,b\}$. We show that the contribution of
$\operatorname{hit}(\eta)=H$ to \eqref{eq:f} is polynomial in the $x_f$ with $f\notin H$.

For nonsimple $\eta$, fix one of the finitely many topological types of $(S,Y)$,
where $Y$ is the support of $\eta$ as in \rs{filled}. Thus
$H=\{f:\beta_f\subset\partial Y\}$. Let $B_1,\ldots,B_s$ be the connected
components of $\overline{S\setminus Y}$ and set $J_i=\braces{f:\beta_f\subset\partial B_i}$.
Let $b_i$ be the number of curves shared by $Y$ and $B_i$ and set
$\mathbf b=(b_i)_{i=1}^s$. Write $y_{ij}$ and $\tau_{ij}$ for the length
and twist along the $j$-th such curve. Write $\mathbf y_i=(y_{ij})_{j=1}^{b_i}$
and $\mathbf y=(\mathbf y_i)_{i=1}^s$. For $A\subseteq\{1,\ldots,b\}$ write
$\mathbf x_A=(x_f)_{f\in A}$. The surfaces $Y$ and $B_i$ have types
$(g_Y,n_Y)$ and $(g_i,n_i)$, respectively, with
\[
 n_Y=\abs H+\sum_i b_i,\qquad \mathbf x_Y=(\mathbf x_H,\mathbf y),\qquad
 n_i=b_i+\abs{J_i},\qquad \mathbf x_{B_i}=(\mathbf y_i,\mathbf x_{J_i}).
\]
We unfold the sum over the mapping class group orbit of $Y$,
labeling the shared curves and their two sides.
In Fenchel--Nielsen coordinates the volume element factors as
\[
 \dWP_{h,b,\mathbf x}(S)
 =\dWP_{g_Y,n_Y,\mathbf x_Y}(Y)
 \prod_{i=1}^s\dWP_{g_i,n_i,\mathbf x_{B_i}}(B_i)
 \prod_{i,j}\dd\tau_{ij}\dd y_{ij}.
\]
The length $\ell_\eta$ depends only on the metric on $Y$. Integrating
each twist $\tau_{ij}$ over one period gives
$\mathbf y\cdot\dd\mathbf y=(\prod_{i,j}y_{ij})\dd\mathbf y$, and
integrating over the metrics on $B_i$ gives $V_{g_i,n_i}(\mathbf x_{B_i})$.

Write $A_z(\ell_\eta)$ for the sum over $k$ in \eqref{eq:f}.
The contribution of this type of $(S,Y)$ to $F$ is
\begin{equation}\label{eq:support-integral}
 C_{S,Y}\int_{\R_+^{\abs{\mathbf b}}}
 \left(
 \int_{\mathcal M_{g_Y,n_Y}(\mathbf x_Y)}
 \sum_{\substack{\eta\in\mathcal P(Y)\\ \eta\ \mathrm{nonsimple}\\ \operatorname{supp}(\eta)=Y}}
 A_z(\ell_\eta)\dWP_{g_Y,n_Y,\mathbf x_Y}(Y)
 \right)
 \prod_{i=1}^s V_{g_i,n_i}(\mathbf x_{B_i})
 \,\mathbf y\cdot\dd\mathbf y .
\end{equation}
Here $C_{S,Y}$ accounts for the finite symmetries of the gluing
and depends only on the topological type. The missed lengths
$x_f$, $f\notin H$, occur only in the factors $V_{g_i,n_i}(\mathbf y_i,\mathbf x_{J_i})$, which are
polynomial in $\mathbf x_{J_i}$ by \eqref{eq:vol}.

Use \eqref{eq:missed-monomial} in \eqref{eq:G}. Transforming
$\prod_{f\notin H}x_f^{d_f}$ gives a factor $\xi_f^{-(d_f+1)}$
for each $f\notin H$.
Since $n_i=b_i+\abs{J_i}$, the degree bound
in \eqref{eq:vol} gives
\[
 \sum_{f\notin H}(d_f+1)
 =\sum_{i=1}^s\left(\sum_{f\in J_i}d_f+\abs{J_i}\right)
 \le\sum_{i=1}^s\left(-3\chi(B_i)-b_i\right)\le -3\chi(S)=3m .
\]
For a simple interior geodesic $\eta$, we have $H=\varnothing$.
Cutting along $\eta$ gives two boundary circles of the same length $y$
and a single twist, hence the factor $y\dd y$. The cut surface has
Euler characteristic $\chi(S)$ and $b+2$ boundary circles. Summing
the degree bound over its connected components gives
$\sum_f(d_f+1)\le 3m-2$.
Finally, if $\eta=\beta_j$, then $H=\{j\}$ and $\ell_\eta=x_j$ is
constant on $\mathcal M_{h,b}(\mathbf x)$. Thus
\[
 \int_{\mathcal M_{h,b}(\mathbf x)} A_z(\ell_\eta)\dWP_{h,b,\mathbf x}(S)
 =A_z(x_j)V_{h,b}(\mathbf x),\qquad
 \sum_{f\ne j}(d_f+1)\le (3m-b)+(b-1)=3m-1.
\]

We next integrate in $\mathbf x_H$. Write $\boldsymbol\xi_H=(\xi_f)_{f\in H}$.
For $z=3+i\omega$,
the numerator in \eqref{eq:f} satisfies
\[
 \abs{e^{-zt}-e^{-3t}}\le e^{-3t}\min\{2,|\omega|t\}
 \le C(1+|\omega|)e^{-3t}(1-e^{-t}).
\]
Thus the sum of the absolute values of the terms in $A_z(x)$ satisfies
\begin{subequations}
\begin{equation}\label{eq:short}
 \sum_{k\ge1}\frac{\abs{e^{-zkx}-e^{-3kx}}}{k\paren{1-e^{-kx}}}
 \le C(1+|\omega|)\log\frac1{1-e^{-3x}}.
\end{equation}

For nonsimple $\eta$ with $d\le\ell_\eta<d+1$, \eqref{eq:py} gives
$\ell\paren{\partial Y}\le2\paren{d+1}$. Thus for $\Re\boldsymbol\xi_H<\frac54$,
\[
 \abs{\exp\paren{\frac12\boldsymbol\xi_H\cdot\mathbf x_H}}\le e^{\frac54(d+1)}.
\]
By \eqref{eq:primitive-count} there are at most $C_m e^d$ such $\eta$ on $Y$,
and $\log\frac1{1-e^{-3\ell_\eta}}\ll e^{-3d}$ by \eqref{eq:nonsimple-length}.
By positivity in \eqref{eq:vol}, setting the missed lengths equal to $1$
bounds each coefficient of the volume polynomials in those lengths.
Since the integrand below is polynomial, we have
\[
 \int_{\substack{0<\mathbf x_H\le 2(d+1)\\0<\mathbf y\le 2(d+1)}}
 V_{g_Y,n_Y}(\mathbf x_H,\mathbf y)
 \prod_{i=1}^s V_{g_i,n_i}(\mathbf y_i,\mathbf 1)
 \,\mathbf y\cdot\dd\mathbf y\,\dd\mathbf x_H
 \ll_m (1+d)^{C_m}.
\]
Use this volume bound and \eqref{eq:short} in \eqref{eq:support-integral}.
After integration against the exponential weight in $\mathbf x_H$,
the absolute integral for each coefficient is at most
\begin{equation}\label{eq:hit-coefficient-bound}
 C_m(1+|\omega|)\sum_{d\ge0}(1+d)^{C_m}e^d e^{-3d}e^{\frac54(d+1)}
 \ll_m 1+|\omega|.
\end{equation}
\end{subequations}

For a simple interior geodesic and a boundary geodesic $\beta_j$,
taking coefficients in the missed lengths leaves integrals of the form
\[
 \int_0^\infty A_z(x)P(x)\,x\,\dd x,\qquad
 \int_0^\infty A_z(x)P(x)e^{\frac12\xi_j x}\,\dd x,
\]
respectively, with $P$ a polynomial in each case. Both converge absolutely
by \eqref{eq:short}, since $\log\frac1{1-e^{-3x}}$ is
$O(1+|\log x|)$ at zero and $O(e^{-3x})$ at infinity, while
$\abs{e^{\frac12\xi_j x}}\le e^{\frac58 x}$.

Let $F_H$ and $\mathcal G_H$ denote the contributions to $F$ and $\mathcal G$
from iterations hitting precisely the $\beta_f$ with $f\in H$.
With $\mathbf d=(d_f)_{f\notin H}\ge0$, write
\[
 F_H(\mathbf x,z)=\sum_{\mathbf d}
 a_{H,\mathbf d}(\mathbf x_H,z)\prod_{f\notin H}x_f^{d_f},\qquad
 A_{H,\mathbf d}(\boldsymbol\xi_H,z)
 :=\int_{\R_+^{|H|}}a_{H,\mathbf d}(\mathbf x_H,z)
 e^{\frac12\boldsymbol\xi_H\cdot\mathbf x_H}\,\dd\mathbf x_H.
\]
For $\Re\boldsymbol\xi<0$, substitute the expansion of $F_H$ into
\eqref{eq:G} and apply \eqref{eq:missed-monomial} to each $f\notin H$. We get
\begin{equation}\label{eq:byhit}
 \mathcal G_H=\sum_{\substack{\mathbf d\ge0\\|\mathbf d|+b-|H|\le3m}}
    A_{H,\mathbf d}\paren{\boldsymbol\xi_H,z}
          \prod_{f\notin H}d_f!\paren{-\frac{2}{\xi_f}}^{d_f+1}.
\end{equation}
For $\Re\boldsymbol\xi_H<\frac54$, use \eqref{eq:hit-coefficient-bound}
for nonsimple geodesics and \eqref{eq:short} for simple ones.
Each $A_{H,\mathbf d}$ is then holomorphic and locally
$O_m(1+|\Im z|)$. Summing \eqref{eq:byhit} over $H$ gives the
continuation and pole bounds for $\mathcal G$. Moreover,
$P_f^+\mathcal G_H=\1_{\braces{f\in H}}\mathcal G_H$.
Set $H_*=\{1,\ldots,b\}$. The projections commute and their product
retains only $\mathcal G_{H_*}$, the contribution of $\mathcal C_*$.
By Lemma~\ref{lem:double-crossing}, $\mathcal D\subseteq\mathcal C_*$,
so the absolute bounds for $H=H_*$ also give holomorphy and local
growth $O_m(1+|\Im z|)$ for $\mathcal G_{\mathcal D}$.
Subtracting $\mathcal G_{\mathcal D}$ thus preserves the pole bounds.

Use the bounds for $A_{H,\mathbf d}$ and $\mathcal G_{\mathcal D}$
with \eqref{eq:omegacut} in \eqref{eq:spectral-pairing}.
This gives the same continuation and pole bounds for $T$. Applying
$\prod_f P_f^+$ under the integral retains only $H=H_*$, so
\[
 \prod_f P_f^+T(\boldsymbol\xi)
 =\frac{1}{2\pi i}\int_{\Re z=3}M_g\paren{z-\frac12}
    \paren{\mathcal G_{H_*}-\mathcal G_{\mathcal D}}(\boldsymbol\xi,z)\dd z.
\]
The difference contains exactly the iterations in $\mathcal C_*\setminus\mathcal D$.
Applying \eqref{eq:euler} with $t=k\ell_\eta$ to each term gives
$\Delta_{h,b}(E_{\boldsymbol\xi})$ by \eqref{eq:signed-integral} and \eqref{eq:delta-hb}.
\end{proof}

\subsection{From circles to polydiscs}
By Proposition~\ref{prop:project}, Theorem~\ref{thm:comparison} reduces
to bounding $\prod_f P_f^+T(\boldsymbol\xi)$ on each polydisc
$\max_f\abs{\xi_f-\sigma_f}\le cr$.
For a cut $\alpha_i$ joining $\beta_f$ to $\beta_{f'}$, possibly with $f=f'$,
set $\theta_i=(\xi_f+\xi_{f'})/2$. If a geodesic misses this cut, integrating
over the increase $X_i\ge0$ in its shear gives the factor
$\int_0^\infty e^{\theta_i X_i}\dd X_i=-1/\theta_i$ for $\Re\theta_i<0$,
as in \eqref{eq:zero-increments} in the proof of Proposition~\ref{prop:crossings}.
For $f\ne f'$ the denominator can vanish on
$\abs{\xi_f}=\abs{\xi_{f'}}=r$, although $T$ has poles only on coordinate hyperplanes.

We first fix $\boldsymbol\sigma'$ and $\mathbf u=(u_1,\ldots,u_b)$ and then
let $v$ run around the circle $\abs{v}=r/4$. We estimate $T(\boldsymbol\xi)$
uniformly over all choices satisfying
\begin{equation}\label{eq:circle}
 \boldsymbol\xi=\boldsymbol\sigma'+v\mathbf u,\qquad
 \boldsymbol\sigma'\in\braces{0,\pm1}^b,\qquad
 \abs{v}=\frac r4,\qquad \abs{u_f-\frac32}\le\frac12 .
\end{equation}
A point of the target polydisc need not lie on any of these circles.
Under the pole bounds of Proposition~\ref{prop:project}, Lemma~\ref{lem:laurent}
with $P=3m$ shows that uniform bounds for $T$ on these circles control
$\prod_f P_f^+T$ throughout the polydisc.

Substituting \eqref{eq:circle} into $\theta_i=(\xi_f+\xi_{f'})/2$ gives
\begin{equation}\label{eq:theta}
 \theta_i=\frac{\sigma'_f+\sigma'_{f'}}2+\frac v2(u_f+u_{f'}),\qquad
 \abs{\theta_i-\frac{\sigma'_f+\sigma'_{f'}}2}\le\frac r2,\qquad
 \abs{\theta_i}\ge\frac r4.
\end{equation}
If $\sigma'_f+\sigma'_{f'}=0$, then
$\abs{\theta_i}=\frac r8\abs{u_f+u_{f'}}\ge\frac r4$ since each $\Re u_f\ge1$.
Otherwise $\abs{\theta_i}\ge\frac12-\frac r2$.

\begin{lem}\label{lem:laurent}
Let $T$ be meromorphic on $\Re\boldsymbol\xi<\frac54$, with poles only
at $\xi_f=0$. Suppose that every exponent $\mathbf e$ occurring in the
Laurent expansion of $T$ at the origin satisfies $\sum_f\paren{-e_f}_+\le P$.
For $0<r<\frac14$, suppose that $\abs T\le B$ on all the circles
\eqref{eq:circle} and $\abs T\le B_\pm$ when $\boldsymbol\sigma'\in\{\pm1\}^b$.
There are absolute constants $c,C>0$ such that, for $\boldsymbol\sigma\in\braces{0,\pm1}^b$,
\[
 \sup_{\max_f\abs{\xi_f-\sigma_f}\le cr}
 \abs{\prod_f P_f^+T(\boldsymbol\xi)}
 \le C^{b+P}
 \begin{cases}
  B_{\pm}+rB &\text{if }\boldsymbol\sigma\in\{\pm1\}^b,\\
  B &\text{otherwise}.
 \end{cases}
\]
\end{lem}
\begin{proof}
Fix $\boldsymbol\sigma'\in\{0,\pm1\}^b$. The Laurent series at the origin
converges normally for $0<\abs{\xi_f}<\frac54$ in every variable.
Let $I=\{f:\sigma'_f=0\}$ and $J=\{1,\ldots,b\}\setminus I$.
Grouping the terms by the powers of the variables in $I$ gives
\[
 T(\boldsymbol\xi)=
 \sum_{\substack{\mathbf k\in\Z^I\\\sum_{f\in I}(-k_f)_+\le P}}
 A_{\mathbf k}(\boldsymbol\xi_J)\prod_{f\in I}\xi_f^{k_f}.
\]
Each $A_{\mathbf k}$ is holomorphic near $\boldsymbol\sigma'_J$.
Its Taylor expansion contributes only nonnegative powers of
$\xi_f-\sigma'_f$ for $f\in J$. Thus $\sum_f(-e_f)_+\le P$ still
holds at $\boldsymbol\sigma'$.

Let $a_{\mathbf e}$ be the Laurent coefficients at $\boldsymbol\sigma'$.
The power of $v$ in each term is its total degree $\abs{\mathbf e}=\sum_f e_f$.
For $0<\abs v\le\frac r4$ and $0<\abs{u_f}\le2$, write
\begin{equation}\label{eq:common-circle-series}
 T(\boldsymbol\sigma'+v\mathbf u)
 =\sum_{\mathbf e}a_{\mathbf e}\prod_{f=1}^b(vu_f)^{e_f}
 =\sum_{j\ge-P}v^j\sum_{|\mathbf e|=j}a_{\mathbf e}\mathbf u^{\mathbf e}
 =:\sum_{j\ge-P}p_j(\mathbf u)\paren{\frac{4v}{r}}^j.
\end{equation}
Cauchy's integral formula in $v$ applied to \eqref{eq:common-circle-series} gives
\[
 p_j(\mathbf u)=\frac1{2\pi i}\int_{\abs v=\frac r4}
 T(\boldsymbol\sigma'+v\mathbf u)\paren{\frac r{4v}}^j\frac{\dd v}{v}.
\]
Applying the bound $\abs T\le B$ on the circles \eqref{eq:circle} to this integral yields
\[
 \sup_{\max_f\abs{u_f-\frac32}\le\frac12}\abs{p_j(\mathbf u)}\le B.
\]
For $\abs{\mathbf e}=j$ we have
\[
 \sum_f\abs{e_f}=j+2\sum_f(-e_f)_+\le j+2P.
\]
Hence each $p_j$ is a Laurent polynomial.

We now allow the arguments of the $u_f$ to vary independently.
Choose $\boldsymbol\phi=(\phi_f)_{f=1}^b\in[-\pi,\pi]^b$ so that
\[
 \max_{\abs{u_f}=\frac32}\abs{p_j(\mathbf u)}
 =\abs{p_j\paren{\frac32 e^{i\phi_1},\ldots,\frac32 e^{i\phi_b}}}.
\]
To estimate this maximum, consider the entire function
\[
 h(t)=p_j\paren{\frac32 e^{it\phi_1},\ldots,\frac32 e^{it\phi_b}}.
\]
For $\abs t\le\frac1{16}$ we have
$\abs{\frac32 e^{it\phi_f}-\frac32}\le\frac32(e^{\frac{\pi}{16}}-1)<\frac12$.
Thus
\begin{equation}\label{eq:small-circle}
 \sup_{\abs t\le\frac1{16}}\abs{h(t)}\le B.
\end{equation}

For $\abs t=2$ we have
\[
 \frac32 e^{-2\pi}\le\abs{\frac32 e^{it\phi_f}}
 =\frac32 e^{-\phi_f\Im t}\le\frac32 e^{2\pi}.
\]
By the maximum modulus principle in each variable, it suffices to bound
$p_j$ when each coordinate lies on one of the two boundary circles.
For $\abs{u_f}=\frac32$ and $\boldsymbol\delta\in\{\pm1\}^b$, \eqref{eq:common-circle-series} gives
\[
 z^{\lfloor j+2P\rfloor}p_j\paren{u_1z^{\delta_1},\ldots,u_bz^{\delta_b}}
 =\paren{\frac r4}^j\sum_{|\mathbf e|=j}
 a_{\mathbf e}\mathbf u^{\mathbf e}z^{\lfloor j+2P\rfloor+\mathbf e\cdot\boldsymbol\delta}.
\]
This is a polynomial in $z$ since $\mathbf e\cdot\boldsymbol\delta\ge-\sum_f\abs{e_f}\ge-(j+2P)$.
On $\abs z=1$ its modulus is at most $\abs{h(1)}$ by the choice of
$\boldsymbol\phi$. Apply the maximum modulus principle at $z=e^{-2\pi}$
and vary the signs $\delta_f$ independently. We obtain
\begin{equation}\label{eq:large-circle}
 \sup_{\abs t=2}\abs{h(t)}
 \le\max_{\abs{u_f}\in\{\frac32 e^{-2\pi},\frac32 e^{2\pi}\}}\abs{p_j(\mathbf u)}
 \le e^{2\pi(j+2P)}\abs{h(1)}.
\end{equation}
By \eqref{eq:small-circle}, \eqref{eq:large-circle} and Hadamard's three-circles
theorem at radii $\frac1{16},1,2$, we obtain
\[
 \begin{aligned}
 \abs{h(1)}\le{}&\paren{\sup_{\abs t=\frac1{16}}\abs{h(t)}}^{\frac15}
        \paren{\sup_{\abs t=2}\abs{h(t)}}^{\frac45}\\
 \le{}&B^{\frac15}\paren{e^{2\pi(j+2P)}\abs{h(1)}}^{\frac45}.
 \end{aligned}
\]
Hence
\begin{subequations}
\begin{equation}\label{eq:laurent-torus}
 \max_{\abs{u_f}=\frac32}\abs{p_j(\mathbf u)}
 =\abs{h(1)}\le e^{8\pi(j+2P)}B.
\end{equation}
Use \eqref{eq:laurent-torus} in \eqref{eq:common-circle-series} with
$\abs v=\frac r8 e^{-8\pi}$, so $(4\abs v/r)^je^{8\pi j}=2^{-j}$.
Then $\abs{vu_f}=\frac{3r}{16}e^{-8\pi}=:2cr$ and
\begin{equation}\label{eq:independent-circle-bound}
 \sup_{\abs{\xi_f-\sigma'_f}=2cr}\abs{T(\boldsymbol\xi)}
 \le e^{16\pi P}B\sum_{j\ge-P}2^{-j}
  \le (2e^{16\pi})^{P+1}B.
\end{equation}
\end{subequations}
For $\boldsymbol\sigma'\in\{\pm1\}^b$ the same argument gives this
bound with $B_\pm$ in place of $B$.

In one variable let $\sigma\in\{0,\pm1\}$ and $\abs{\xi-\sigma}\le cr$.
To recover the nonnegative powers at zero, integrate $T(w)/(w-\xi)$
on $\abs w=1+3cr$. Deforming this circle around $\sigma$ and $0$ gives
\begin{equation}\label{eq:one-variable-projection}
 P^+T(\xi)=\frac1{2\pi i}
 \left(\int_{\abs{w-\sigma}=2cr}
 +\1_{\braces{\sigma\ne0}}\int_{\abs w=2cr}\right)
  \frac{T(w)}{w-\xi}\dd w .
\end{equation}
On the circle centered at $\sigma$ the Cauchy kernel satisfies
\[
 \frac1{2\pi}\int_{\abs{w-\sigma}=2cr}\frac{\abs{\dd w}}{\abs{w-\xi}}
 \le\frac{2cr}{2cr-cr}=2.
\]
For $\sigma=\pm1$ the circle centered at zero gives
\[
 \frac1{2\pi}\int_{\abs w=2cr}\frac{\abs{\dd w}}{\abs{w-\xi}}
 \le\frac{2cr}{1-3cr}\le r.
\]

For $\max_f\abs{\xi_f-\sigma_f}\le cr$, apply \eqref{eq:one-variable-projection}
in each variable. Use \eqref{eq:independent-circle-bound} to bound $T$
on each resulting product of circles.
If $\boldsymbol\sigma\in\{\pm1\}^b$, choosing no additional circle
leaves the center $\boldsymbol\sigma$ unchanged, so we may use $B_\pm$.
Choosing $k\ge1$ additional circles replaces $k$ coordinates of
$\boldsymbol\sigma$ by zero and gives a factor $r^k$. Thus
\[
\abs{\prod_f P_f^+T(\boldsymbol\xi)}
 \le(2e^{16\pi})^{P+1}
 \left(2^b B_\pm+B\sum_{k=1}^b\binom bk 2^{b-k}r^k\right)
 \le C^{b+P}(B_\pm+rB).
\]
If some $\sigma_f=0$, we use $B$ on every product of circles and obtain
\[
 \abs{\prod_f P_f^+T(\boldsymbol\xi)}
 \le (2e^{16\pi})^{P+1}(2+r)^b B\le C^{b+P}B.\qedhere
\]
\end{proof}

\begin{rem}\label{rem:mixed}
We apply Lemma~\ref{lem:laurent} only after summing the geometric terms.
Consider the contribution of $\beta_1$ on a pair of pants to
\eqref{eq:G}. For fixed $x_1$, only the weight $E_{\boldsymbol\xi}$
depends on $x_2,x_3$. For $\Re\xi_2,\Re\xi_3<0$,
the region $x_2>x_1+x_3$ gives the factor
\[
 \int_0^\infty\int_{x_1+x_3}^\infty
 e^{\frac12(\xi_2x_2+\xi_3x_3)}\dd x_2\,\dd x_3
 =\frac{4e^{\frac12\xi_2x_1}}{\xi_2(\xi_2+\xi_3)}.
\]
On all of $\R_+^2$, \eqref{eq:missed-monomial} with $d=0$ gives $\frac4{\xi_2\xi_3}$.
Thus the pole at $\xi_2+\xi_3=0$ cancels when we add the other regions.
The remaining factor has order $r^{-2}$ on \eqref{eq:circle} when
$\sigma'_2=\sigma'_3=0$ and vanishes under Laurent projection.
\end{rem}


\section{Independent shear increments}\label{sec:shear}

We estimate $T$ in \eqref{eq:spectral-pairing} before Laurent projection.
As in \eqref{eq:signed-integral}, we integrate over $\mathbf x\in\R_+^b$
and $S\in\mathcal M_{h,b}(\mathbf x)$, with $m=2h-2+b$.
For $\Re\boldsymbol\xi<0$, the absolute convergence in the proof of
Proposition~\ref{prop:project} allows us to apply \eqref{eq:euler} with
$t=k\ell_\eta$ term by term in \eqref{eq:spectral-pairing}. This gives
\begin{equation}\label{eq:unprojected}
 T(\boldsymbol\xi)
 =\int E_{\boldsymbol\xi}(\mathbf x)
   \sum_{\substack{\eta\in\mathcal P(S),\ k\ge1\\
                   \eta^k\notin\mathcal D(S)}}
   \frac{w_g(k\ell_\eta)}{k}\dWP_{h,b}(\mathbf x,S) .
\end{equation}
Here $\mathcal D(S)$ is the family in \eqref{eq:dt}. The sum includes
iterates missing boundary components. We take the absolute value only
after summing and integrating with the signed weight $w_g$.

\begin{prop}\label{prop:raw}
Fix $Q$ as in \rs{test-functions}. There is an absolute constant $C$ such that
for all sufficiently large $g$, uniformly in the types and scales in
\eqref{eq:contourscales} and on each circle \eqref{eq:circle},
the continuation of $T$ in Proposition~\ref{prop:project} satisfies
\[
 \abs{T(\boldsymbol\xi)}
 \le C_Q^M m!\,\Lambda^{Cm}r^{-3m}
 \begin{cases}
 r^{\frac{1}{2}}&\boldsymbol\sigma'\in\{\pm1\}^b,\\
 1&\text{otherwise}.
 \end{cases}
\]
\end{prop}

We prove Proposition~\ref{prop:raw} in \rs{global}.

\begin{proof}[Proof of Theorem~\ref{thm:comparison} assuming Proposition~\ref{prop:raw}]
Since $r=o(1)$ uniformly in \eqref{eq:contourscales},
Propositions~\ref{prop:project} and~\ref{prop:raw} allow us to apply
Lemma~\ref{lem:laurent} with
\[
 P=3m,\qquad B=C_Q^M m!\,\Lambda^{Cm}r^{-3m},\qquad
 B_\pm=r^{\frac{1}{2}}B.
\]
For the absolute constant $c$ of that lemma we obtain
\[
 \sup_{\max_f\abs{\xi_f-\sigma_f}\le cr}
       \abs{\Delta_{h,b}(E_{\boldsymbol\xi})}
 =\sup_{\max_f\abs{\xi_f-\sigma_f}\le cr}
       \abs{\prod_f P_f^+T(\boldsymbol\xi)}
 \le C^{b+3m}
 \begin{cases}
 B_\pm+rB&\boldsymbol\sigma\in\{\pm1\}^b,\\
 B&\text{otherwise}.
 \end{cases}
\]
Now $B_\pm+rB\le2r^{\frac{1}{2}}B$ and $b+3m\le4m+2\le4M$,
which gives both bounds after increasing $C_Q$.
\end{proof}

For vectors with the same index set and any subset $J$ of that set, write
\[
 \mathbf u_J\cdot\mathbf v_J=\sum_{i\in J}u_iv_i,\qquad
 \abs{\mathbf u_J}=\sum_{i\in J}u_i\quad(u_i\ge0).
\]

To estimate \eqref{eq:unprojected} we vary the shears along cuts
crossed at most twice by $\eta^k$. Increasing the shear along a cut
from $\beta_f$ to $\beta_{f'}$ by $X_i$ multiplies the boundary
weight by $e^{\theta_i X_i}$, where $\theta_i=(\xi_f+\xi_{f'})/2$.
Indeed, by \eqref{eq:shear-boundaries} in Theorem~\ref{thm:density},
each endpoint adds $X_i$ to the length of its boundary component.

Lemma~\ref{lem:shear} gives coordinates in which the increments
$X_i$ vary independently over $[0,\infty)$. Lemma~\ref{lem:admissible}
shows how to choose the cuts so that the choice remains fixed
throughout the integration. Lemma~\ref{lem:initial-pairs} then separates
the integral over the increments from that over the initial surfaces.

\subsection{A change of shear coordinates}

Let $I$ be a system of disjoint cuts on $S$.
Complete it to a maximal system and fix
$\mathbf z_{I^c}=(z_j)_{j\notin I}$. We seek variables $v_i$,
$i\in I$, which can vary independently in $(0,\infty)$ and for
which $v_i\ge2U$ for all $i\in I$ guarantees wide collars.
Here $U=B_0\log\Phi$ with $\Phi=2+\log L$ as in \eqref{eq:shear-cutoff}.

At the two feet $a,\bar a$ of $\alpha_i$, \eqref{eq:fan-length} gives
$y_i=\sinh^2\paren{\frac{\ell_i}{2}}=e^{-z_i}F_aF_{\bar a}$.
If $a^+$ is the next foot, then $F_{a^+}=1+e^{-z_i}F_a$
by \eqref{eq:fan-recurrence}. Set $e^{-z_i}=0$ for $i\in I$
in this recurrence and denote the resulting factors by $F_a^0$.
They depend only on $\mathbf z_{I^c}$ and equal $F_a$ on boundaries
disjoint from $I$. For $i\in I$ set
\begin{equation}\label{eq:cut-variables}
 q_i^I=e^{-z_i}F_a^0F_{\bar a}^0,\qquad
 v_i=-\log q_i^I=z_i-\log F_a^0-\log F_{\bar a}^0.
\end{equation}
At fixed $\mathbf z_{I^c}$ the change of variables
$\mathbf z_I\mapsto\mathbf v_I$ is a translation, so
$\prod_{i\in I}\dd z_i=\prod_{i\in I}\dd v_i$.

\begin{lem}\label{lem:shear}
Let $I$ and its completion be as above.
\renewcommand{\theenumi}{\roman{enumi}}
\renewcommand{\labelenumi}{\textup{(\theenumi)}}
\setlength{\leftmargini}{2.5em}
\begin{enumerate}
\item\label{it:shear-domain}
With $\mathbf z_{I^c}$ fixed, the $v_i$, $i\in I$, may be chosen
independently in $(0,\infty)$. The boundary lengths satisfy
\begin{equation}\label{eq:box}
 x_f=x_{f,*}(\mathbf z_{I^c})+\sum_{i\in I}m_{fi}v_i,
 \qquad x_{f,*}(\mathbf z_{I^c})\ge0 .
\end{equation}

\item\label{it:shear-comparison}
For $i\in I$ we have $q_i^I\le y_i$. If $0\le\varepsilon<1$ and
$q_i^I\le\varepsilon$ for all $i\in I$, then
\begin{equation}\label{eq:q}
 1\le\frac{F_a}{F_a^0}\le\frac{1}{1-\varepsilon}\quad\text{at every foot }a,
 \qquad q_i^I\le y_i\le\frac{q_i^I}{(1-\varepsilon)^2}\quad(i\in I).
\end{equation}

\item\label{it:shear-intrinsic}
The values $q_i^I$, $i\in I$, are independent of the completion of $I$.
If $I\subseteq J$, then $q_i^J\le q_i^I$ for every $i\in I$.

\item\label{it:shear-deformation}
On a marked surface $Y$ with $\mathbf v_I(Y)>0$, let $Y[\mathbf u]$
be obtained by replacing $\mathbf v_I(Y)$ by $\mathbf u>0$ at
fixed $\mathbf z_{I^c}$. This operation is independent of the
completion of $I$ and commutes with changes of marking. For
$\mathbf u'>0$ we have
$Y[\mathbf u][\mathbf u']=Y[\mathbf u']$.

\item\label{it:shear-disjoint}
Every closed geodesic disjoint from $I$ has the same length on $Y$
and $Y[\mathbf u]$.
\end{enumerate}
\end{lem}

\begin{proof}
On a lift of a boundary meeting $I$, index all feet by $a\in\Z$ in
their order along the lift. For each $a$ let $c$ be the last foot
of $I$ strictly before $a$, possibly a lift of the same foot one
period earlier. Since $F_{c+1}^0=1$, iterating \eqref{eq:fan-recurrence}
from $c$ to $a$ gives
\begin{equation}\label{eq:truncated-fan}
 F_a^0=\sum_{j=c+1}^a\exp\paren{-\sum_{l=j}^{a-1}z_{i(l)}},
 \qquad F_a=F_a^0+F_c\exp\paren{-\sum_{j=c}^{a-1}z_{i(j)}} .
\end{equation}
The terms $j=a$ and $j=c+1$ give
\[
 F_a^0\ge\max\braces{1,\exp\paren{-\sum_{c<j<a}z_{i(j)}}}.
\]
When $a=c+1$ these are the same term, equal to one.

For~(\ref{it:shear-domain}), we first compute the boundary lengths.
If $a$ is a foot of $I$, substitute $z_{i(a)}$ from \eqref{eq:cut-variables}
into the contribution of $(c,a]$ to $x_f$ in \eqref{eq:shear-boundaries}
of Theorem~\ref{thm:density}. We obtain
\[
 \sum_{c<j\le a}z_{i(j)}
 =v_{i(a)}+\paren{\sum_{c<j<a}z_{i(j)}+\log F_a^0}
             +\log F_{\bar a}^0\ge v_{i(a)} .
\]
The two terms following $v_{i(a)}$ depend only on $\mathbf z_{I^c}$.
Their sum over one period gives $x_{f,*}$ in \eqref{eq:box}.
For a boundary disjoint from $I$
we have $x_{f,*}=x_f>0$. Thus $\mathbf v_I>0$ implies all the
boundary inequalities in Theorem~\ref{thm:density}.

For~(\ref{it:shear-comparison}), we compare the cut length parameters $y_i$ with $q_i^I$.
Equation~\eqref{eq:truncated-fan} gives $F_a\ge F_a^0$, with equality on boundaries
disjoint from $I$. Hence $q_i^I\le y_i$ by \eqref{eq:fan-length}.
Suppose $q_i^I\le\varepsilon<1$ for every $i\in I$. On a boundary meeting
$I$, divide the second identity in \eqref{eq:truncated-fan} by $F_a^0$.
Using the term $j=c+1$ in the first identity and \eqref{eq:cut-variables} gives
\[
 \frac{F_a}{F_a^0}
 =1+e^{-z_{i(c)}}F_c\,
      \frac{\exp\paren{-\sum_{c<j<a}z_{i(j)}}}{F_a^0}
 \le 1+\frac{q_{i(c)}^I}{F_{\bar c}^0}\frac{F_c}{F_c^0}
 \le 1+\varepsilon\frac{F_c}{F_c^0}.
\]
Taking the maximum over one period gives
$(1-\varepsilon)\max_a\frac{F_a}{F_a^0}\le1$. At the two feet of $\alpha_i$
we obtain
\[
 1\le\frac{y_i}{q_i^I}
 =\frac{e^{-z_i}F_aF_{\bar a}}{e^{-z_i}F_a^0F_{\bar a}^0}
 =\frac{F_a}{F_a^0}\frac{F_{\bar a}}{F_{\bar a}^0}
 \le\frac{1}{(1-\varepsilon)^2}.
\]

For~(\ref{it:shear-intrinsic}), let $a$ be a foot of $\alpha_i$ with $i\in I$.
On the boundary lift $(A,\infty)$ let $(t_j,\infty)$ be the ideal
edge at foot $j$, as in \eqref{eq:fan-gap}. Substituting
$e^{-z_{i(j)}}=(t_j-t_{j-1})/(t_{j+1}-t_j)$ into \eqref{eq:truncated-fan} gives
\[
 F_a^0=\sum_{j=c+1}^a\frac{t_j-t_{j-1}}{t_a-t_{a-1}}
       =\frac{t_a-t_c}{t_a-t_{a-1}},\qquad
 \frac{F_a^0}{F_a}=\frac{t_a-t_c}{t_a-A}.
\]
This ratio depends only on the boundary lift and the two consecutive
ideal edges of $I$ at $c$ and $a$, since it is unchanged by an affine
change of coordinate fixing $\infty$. Applying this at both feet in
\eqref{eq:fan-length}, we see that
\[
 q_i^I=y_i\frac{F_a^0}{F_a}\frac{F_{\bar a}^0}{F_{\bar a}}
\]
is independent of the completion. Enlarging $I$ to $J$ can only
increase $t_c$ at each foot, so both ratios can only decrease.
Thus $q_i^J\le q_i^I$.

For~(\ref{it:shear-deformation}), keep $\mathbf z_{I^c}$ fixed.
Then $F_a^0$ and $F_{\bar a}^0$ are fixed, so by \eqref{eq:cut-variables}
we obtain $Y[\mathbf u]$ by adding $u_i-v_i$ to each shear $z_i$
with $i\in I$.
Each lifted ideal triangle moves by an orientation-preserving
isometry. Across an unchanged edge the two isometries agree since
the cross ratio fixes the fourth vertex. Thus one isometry $D_V$
carries the ideal vertices of all triangles in each lifted component
$V$ cut out by $I$. Across a side in $I$ from $V$ to $W$, normalize
the old ideal edge to $(0,\infty)$ with $V$ on the left. The right
vertex changes from $t$ to $e^{u_i-v_i}t$ in the frame of $V$, so
\begin{equation}\label{eq:shear-dilation}
 D_V^{-1}D_W(\zeta)=e^{u_i-v_i}\zeta .
\end{equation}

The marking identifies boundary lifts by their peripheral stabilizers
and orientations. On each such lift the feet of $I$ divide the
boundary into intervals, each incident to one lifted component.
If there are no such feet, take the entire lift. Any two completions
subdivide the same intervals and use the same ideal endpoint of
the lift. Thus $D_V$ carries all three ideal vertices of each
triangle of the second completion in $V$. The shears outside $I$
stay fixed and the relative dilations across $I$ give precisely
the increments $u_i-v_i$.
This proves independence of the completion.

A change of marking relabels the lifted
triangles and their edges, so it commutes with the construction.
Since the increments add,
$Y[\mathbf u][\mathbf u']=Y[\mathbf u']$ for
$\mathbf u'>0$.

For~(\ref{it:shear-disjoint}), we consider a deck transformation $\gamma$
that preserves $V$. If $\gamma'$ denotes its new action, then $\gamma'D_V=D_V\gamma$ on the
three ideal vertices of any triangle in $V$. Hence
$\gamma'=D_V\gamma D_V^{-1}$. A closed geodesic disjoint from $I$
lifts to an axis in such a component and retains its length.
\end{proof}

\subsection{The maximal admissible system}\label{sec:admissible}

Fix $\gamma=\eta^k$, $\eta\in\mathcal P(S)$, $k\ge1$.
Write $n_i=n_i(\gamma)=k n_i(\eta)$. If $\eta$ is a boundary
geodesic, count each endpoint of $\alpha_i$ on $\eta$ once per traversal.
Set $\varepsilon=e^{-2U}$.
We call $I$ \emph{admissible} for $\gamma$ if
\begin{equation}\label{eq:active}
 n_i\in\{0,1,2\},\qquad q_i^I\le\varepsilon
 \qquad(i\in I).
\end{equation}

Fix $I$ and $\mathbf z_{I^c}$. For any $S$ with
$\mathbf v_I(S)>0$, use Lemma~\ref{lem:shear}(\ref{it:shear-deformation})
to define the family with \emph{initial pair} $(S_0,I)$ by
\begin{subequations}
\begin{equation}\label{eq:initial-family}
 S_{\mathbf X}=S[2U\mathbf1+\mathbf X]\quad(\mathbf X\ge0),\qquad
 S_0=S_{\mathbf0},\qquad \mathbf x^0=\mathbf x(S_0).
\end{equation}
Here $\mathbf X=(X_i)_{i\in I}$ and $\mathbf1$ is the all-ones vector on $I$. Thus
$v_i(S_0)=2U$ and $v_i(S_{\mathbf X})=2U+X_i$ for every $i\in I$.
With $\boldsymbol\theta_I=(\theta_i)_{i\in I}$, \eqref{eq:box} in
Lemma~\ref{lem:shear}(\ref{it:shear-domain}) gives
\[
 x_f(S_{\mathbf X})-x_f^0=\sum_{i\in I}m_{fi}X_i,\qquad
 \frac12\boldsymbol\xi\cdot\paren{\mathbf x(S_{\mathbf X})-\mathbf x^0}
 =\sum_{i\in I}X_i\paren{\frac12\sum_f m_{fi}\xi_f}
 =\boldsymbol\theta_I\cdot\mathbf X.
\]
Substituting in \eqref{eq:boundary-exponential} gives
\begin{equation}\label{eq:shear-weight}
 E_{\boldsymbol\xi}(\mathbf x(S_{\mathbf X}))
 =E_{\boldsymbol\xi}(\mathbf x^0)e^{\boldsymbol\theta_I\cdot\mathbf X}.
\end{equation}
\end{subequations}
The marking identifies cuts and closed geodesics on each $S_{\mathbf X}$
with those on the initial surface $S_0$.

\begin{lem}\label{lem:admissible}
For all sufficiently large $g$ the following hold.
\renewcommand{\theenumi}{\roman{enumi}}
\renewcommand{\labelenumi}{\textup{(\theenumi)}}
\setlength{\leftmargini}{2.5em}
\begin{enumerate}
\item\label{it:admissible-largest}
On $S$ there is a unique largest admissible system $\Act_S(\gamma)$
for $\gamma$. Moreover,
\[
 \gamma\in\mathcal D(S)
 \quad\Longleftrightarrow\quad
 \abs{\Act_S(\gamma)}=3m\quad\text{and}\quad n_i=2\quad(i\in\Act_S(\gamma)).
\]

\item\label{it:admissible-invariance}
Suppose $n_i\le2$ for every $i\in I$. Then $I$ is admissible on
every $S_{\mathbf X}$ and $\Act_{S_{\mathbf X}}(\gamma)$ is independent of
$\mathbf X\ge0$. In particular, we can test both
$I=\Act_{S_{\mathbf X}}(\gamma)$ and $\gamma\in\mathcal D(S_{\mathbf X})$
on $S_0$.

\item\label{it:admissible-widths}
On $S_0$ let $w_i$ be the half-width of the collar about the double
of $\alpha_i$ as in \eqref{eq:collar-width}. With no restriction on the crossing
numbers of $I$, we have
\begin{equation}\label{eq:inactive}
 \abs{w_i-U}\le4\quad(i\in I),\qquad
 \braces{j:w_j\ge U+4,\ n_j\le2}
 \subseteq\Act_{S_0}(\gamma)\subseteq\braces{j:w_j\ge U-4}.
\end{equation}
\end{enumerate}
\end{lem}

\begin{proof}
For~(\ref{it:admissible-largest}), we first check that every cut in
an admissible system has a wide collar. By \eqref{eq:active} and \eqref{eq:q} in
Lemma~\ref{lem:shear}(\ref{it:shear-comparison}), we have
$y_i\le\frac{\varepsilon}{(1-\varepsilon)^2}$.
Since $y_i=\sinh^2(\ell_i/2)$, \eqref{eq:collar-width} gives
\[
 2\sqrt{y_i(1+y_i)}\cosh w_i=\sinh\paren{\frac{1}{10}} .
\]
For $\varepsilon\le y_i\le\frac{\varepsilon}{(1-\varepsilon)^2}$
we have $y_i=e^{-2U}(1+o(1))$. Since $\cosh w_i\to\infty$,
\begin{equation}\label{eq:active-width}
 w_i=\log(2\cosh w_i)+o(1)
 =\log\frac{\sinh\paren{\frac{1}{10}}}{\sqrt{y_i(1+y_i)}}+o(1)
 =U+\log\sinh\paren{\frac{1}{10}}+o(1).
\end{equation}
Since $w_i$ decreases with $y_i$, all admissible cuts have wide
collars for large $g$.

The wide collars in the double are disjoint. Hence any two admissible
systems have a common completion. Their union is admissible by the
monotonicity in Lemma~\ref{lem:shear}(\ref{it:shear-intrinsic}).
The empty system is admissible and there are at most $3m$ wide
collars. Thus there is a largest admissible system
\[
 \Act_S(\gamma)=\bigcup_{I\ \text{admissible for }\gamma} I .
\]
In a full system all $F_a^0=1$, so \eqref{eq:cut-variables} gives
$q_i^I=e^{-z_i}$. Thus $q_i^I\le\varepsilon$ is equivalent to
$z_i\ge2U$, which gives the characterization of $\mathcal D(S)$ by \eqref{eq:dt}.

For~(\ref{it:admissible-invariance}), the crossing numbers are unchanged
since geodesics realize minimal intersection and peripheral counts use the endpoints.
Let $J\supseteq I$ be any system of disjoint cuts and put $X_j=0$ on $J\setminus I$.
By Lemma~\ref{lem:shear}(\ref{it:shear-deformation}) we may use a completion of $J$.
In \eqref{eq:cut-variables} for $J$, both $F_a^0$ and $F_{\bar a}^0$ depend
only on shears outside $J$, while $z_j$ increases by $X_j$. Thus
\[
 q_j^J(S_{\mathbf X})=e^{-X_j}q_j^J(S_0)\qquad(j\in J).
\]
On $I$ we have $n_i\le2$ and, by Lemma~\ref{lem:shear}(\ref{it:shear-intrinsic}),
\[
 q_i^J(S_{\mathbf X})\le e^{-X_i}q_i^I(S_0)=\varepsilon e^{-X_i}\le\varepsilon .
\]
Taking $J=I$ gives the admissibility of $I$. For $j\in J\setminus I$
we have $q_j^J(S_{\mathbf X})=q_j^J(S_0)$. Thus \eqref{eq:active} selects
the same extensions of $I$ on every $S_{\mathbf X}$, and the conclusion
follows from~(\ref{it:admissible-largest}).

For~(\ref{it:admissible-widths}), we measure all lengths and widths
on $S_0$. For $i\in I$, \eqref{eq:q} in
Lemma~\ref{lem:shear}(\ref{it:shear-comparison}) gives
\[
 \varepsilon=q_i^I(S_0)\le y_i\le\frac{\varepsilon}{(1-\varepsilon)^2}.
\]
Since $\abs{\log\sinh(1/10)}<4$, \eqref{eq:active-width} gives
$\abs{w_i-U}\le4$ for large $g$. For any cut $j$ with $n_j\le2$ we have
\[
 y_j\le\varepsilon
 \ \Longrightarrow\ \{j\}\text{ is admissible}
 \ \Longrightarrow\ j\in\Act_{S_0}(\gamma)
 \ \Longrightarrow\ y_j\le\frac{\varepsilon}{(1-\varepsilon)^2}.
\]
Indeed, Lemma~\ref{lem:shear}(\ref{it:shear-comparison}) gives
$q_j^{\{j\}}\le y_j$, and \eqref{eq:q} applies with $I=\Act_{S_0}(\gamma)$.
By \eqref{eq:active-width} and monotonicity, $y_j\le\varepsilon$ if
$w_j\ge U+4$, and $w_j\ge U-4$ if $y_j\le\varepsilon/(1-\varepsilon)^2$.
\end{proof}

From now on we measure cut lengths and widths on $S_0$ unless
otherwise indicated. By \eqref{eq:inactive} in
Lemma~\ref{lem:admissible}(\ref{it:admissible-widths}), a cut outside
$\Act_{S_0}(\gamma)$ with $w_j\ge U+4$ has $n_j\ge3$.
To test whether an admissible $I$ is largest, we need
only consider extensions by subsets of the cuts outside $I$ with
$w_j\ge U-4$ and $n_j\le2$.

It need not suffice to test one cut at a time.
For example, let $S_0$ be a one-holed torus with $z_1=z_2=z_3=2U$.
Take $I=\varnothing$ and let $\gamma$ be the boundary geodesic. The cyclic order of the feet is $1,2,3,1,2,3$.
Each cut has two crossings. Between two consecutive feet of the
same cut there are two other feet. Using \eqref{eq:fan-recurrence} in
\eqref{eq:cut-variables} gives
\[
 q_i^{\{i\}}=\varepsilon(1+\varepsilon+\varepsilon^2)^2>\varepsilon,
 \qquad q_i^{\{1,2,3\}}=\varepsilon.
\]
Thus all three cuts together satisfy \eqref{eq:active}, but no singleton does.

\subsection{Measure on the initial surfaces}\label{sec:initial-surfaces}

To integrate \eqref{eq:unprojected}, we separate the choice of an
initial pair $(S_0,I)$ from the increments $\mathbf X$.
We first do this without imposing crossing conditions.
On a surface $Y$ of type $(h,b)$ we
sum over unordered systems $I$ of disjoint cuts, up to homotopy with
endpoints free on the boundary. Set $a=\abs I$ and
$\mathbf v=\mathbf v_I(Y)$.

Fix $v_*>1$, independent of $g$, so that $v_i\ge v_*$ for all $i\in I$
ensures wide collars on $I$.
This is possible by \eqref{eq:collar-width} and \eqref{eq:q} in
Lemma~\ref{lem:shear}(\ref{it:shear-comparison}),
since $y_i\le C e^{-v_i}$ when all $v_i\ge1$.
For large $g$ we have $2U\ge v_*$. Set $\mathcal B_I=[v_*,v_*+1]^I$.
We use unit intervals so that $\mathcal B_I$ has volume one.
Define the measure $\mu$ on initial pairs $(S_0,I)$ by
\begin{equation}\label{eq:initial-measure}
 \int F(S_0,I)\dd\mu
 =\int\sum_{I:\,\mathbf v_I(Y)\in\mathcal B_I}
 F(Y[2U\mathbf1],I)\dWP_{h,b}(\mathbf x,Y)
\end{equation}
for every nonnegative measurable $F$ invariant under changes of marking.
In a marked chart there are countably many systems $I$ and the
shear changes for each $I$ are continuous.

\begin{lem}\label{lem:initial-pairs}
For every nonnegative measurable $G(Y,I)$ invariant under changes
of marking,
\[
 \int\dd\mu\int_{\R_+^I}G(S_{\mathbf X},I)\dd\mathbf X
 =\int\sum_{I:\,\mathbf v_I(Y)\ge2U}G(Y,I)\dWP_{h,b}(\mathbf x,Y) .
\]
Here $S_{\mathbf X}=S_0[2U\mathbf1+\mathbf X]$. For $I=\varnothing$
we have $S_{\mathbf X}=S_0=Y$ and $\R_+^I$ has mass one.
\end{lem}

\begin{proof}
Resetting the shears in $I$ may change the stabilizer of $Y$.
We therefore introduce an auxiliary vector $\mathbf u$ indexed,
like $\mathbf v$, by the cuts themselves. For $\mathbf v,\mathbf u>0$,
Lemma~\ref{lem:shear}(\ref{it:shear-deformation}) gives the involution
\[
 (Y,I,\mathbf u)\longmapsto
 (Y[\mathbf u],I,\mathbf v).
\]
In a marked chart for a completion of $I$, the involution exchanges
$\mathbf v$ and $\mathbf u$ at fixed $\mathbf z_{I^c}$.
By Lemma~\ref{lem:shear}(\ref{it:shear-domain}) both range independently
over $(0,\infty)^I$. The change of variables \eqref{eq:cut-variables}
is a translation at fixed $\mathbf z_{I^c}$. Thus the involution
preserves the measure in \eqref{eq:shear-volume} of Theorem~\ref{thm:density},
\[
 \dWP_{h,b}(\mathbf x,Y)\dd\mathbf u
 =2^m\dd\mathbf z_{I^c}\dd\mathbf v\dd\mathbf u .
\]

The same holds on moduli space. A change of marking $\phi$ relabels
the coordinates by $(\phi\mathbf u)_{\phi(i)}=u_i$ and similarly
for $\mathbf v$. By Lemma~\ref{lem:shear}(\ref{it:shear-deformation}),
the following diagram commutes, with the involution in both rows.
\[
\begin{tikzpicture}[baseline=(current bounding box.center),inner sep=2pt]
 \node (a) at (0,0) {$(Y,I,\mathbf u)$};
 \node (b) at (5.4,0) {$(Y[\mathbf u],I,\mathbf v)$};
 \node (c) at (0,-1.15) {$(\phi Y,\phi I,\phi\mathbf u)$};
 \node (d) at (5.4,-1.15) {$((\phi Y)[\phi\mathbf u],\phi I,\phi\mathbf v)$};
 \draw[->] (a) -- (b);
 \draw[->] (c) -- (d);
 \draw[->] (a) -- node[left] {$\phi$} (c);
 \draw[->] (b) -- node[right] {$\phi$} (d);
\end{tikzpicture}
\]
Thus the involution preserves the stabilizer of the triple.
In a chart with finite group $A$ we sum over $I$ and integrate
in $\mathbf u$ before dividing by $\abs A$. Systems in the
same orbit give equal integrals by a change of marking and a
permutation of the coordinates. Thus the weight of the orbit is
\[
 \frac{\abs{A\cdot I}}{\abs A}
 =\frac{1}{\abs{\operatorname{Stab}_A(I)}}.
\]
Here $\abs A$ counts even the elements acting trivially on the
chart. Since $I$ is unordered, there is no further factor.

By Lemma~\ref{lem:shear}(\ref{it:shear-deformation}),
$S_{\mathbf X}=S_0[2U\mathbf1+\mathbf X]=Y[2U\mathbf1+\mathbf X]$.
Use \eqref{eq:initial-measure} on the left-hand side
and set $\mathbf u=2U\mathbf1+\mathbf X$. Exchanging $\mathbf v$
and $\mathbf u$ by the involution and applying Tonelli's theorem gives
\[
 \begin{aligned}
 &\int\dd\mu\int_{\R_+^I}G(S_{\mathbf X},I)\dd\mathbf X
 =\int\sum_{I:\,\mathbf v\in\mathcal B_I}
       \int_{\mathbf u\ge2U}G(Y[\mathbf u],I)
          \dd\mathbf u\dWP_{h,b}(\mathbf x,Y)\\
 ={}&\int\sum_{I:\,\mathbf v\ge2U}
       G(Y,I)\int_{\mathcal B_I}\dd\mathbf u\dWP_{h,b}(\mathbf x,Y)
 =\int\sum_{I:\,\mathbf v\ge2U}G(Y,I)\dWP_{h,b}(\mathbf x,Y) .
 \end{aligned}
\]
The last equality holds because $\mathcal B_I$ has volume one, including
when $I=\varnothing$.
\end{proof}

Before applying Lemma~\ref{lem:initial-pairs} to
\eqref{eq:unprojected}, we verify absolute convergence of the sum
over all iterations. Let $\sys(Y)$ be the length
of a shortest closed geodesic on $Y$, including boundary geodesics.
Set
\begin{equation}\label{eq:sys-log}
 \mathcal L(Y)=1+\log^-\sys(Y),\qquad \log^-x=\max(0,-\log x).
\end{equation}
For fixed $g$, \eqref{eq:weight-fixed} gives $\abs{w_g(t)}\le C_{Q,g}e^{-3t}$
for $t>0$. We therefore estimate
\begin{equation}\label{eq:absolute-series}
 \sum_{\eta\in\mathcal P(Y)}\sum_{k\ge1}\frac{e^{-3k\ell_\eta}}{k}
 =\sum_{\eta\in\mathcal P(Y)}-\log(1-e^{-3\ell_\eta})
 \le Cm\mathcal L(Y).
\end{equation}
Indeed, for $\ell_\eta<1$ we have
$1-e^{-3\ell_\eta}\ge(1-e^{-3})\ell_\eta$, so each logarithm costs
at most $C\mathcal L(Y)$. There are at most $Cm$ such $\eta$ by
\eqref{eq:primitive-count}. For $\ell_\eta\ge1$ we use
$-\log(1-e^{-3\ell_\eta})\le Ce^{-3\ell_\eta}$.
We sum over the intervals $[j,j+1)$ and use \eqref{eq:primitive-count}
with $T=j+1$ to obtain
\[
 \sum_{\ell_\eta\ge1} e^{-3\ell_\eta}
 \le \sum_{j\ge1}e^{-3j}
    \#\braces{\eta\in\mathcal P(Y):j\le\ell_\eta<j+1}
 \le Cm\sum_{j\ge1}e^{-3j}e^{j+1}\le Cm.
\]

We use \eqref{eq:surface-moment} in Lemma~\ref{lem:initial-moments} to
integrate \eqref{eq:absolute-series}.
For initial pairs we replace $\ell(\partial S_0)$ by $\ell(\partial S_0)-4aU$.

\begin{lem}\label{lem:initial-moments}
Let $c>0$. Then
\begin{equation}\label{eq:surface-moment}
 \int e^{-c\ell(\partial Y)}\mathcal L(Y)^2\dWP_{h,b}(\mathbf x,Y)\le C_c^m m!.
\end{equation}
For an initial pair $(S_0,I)$ set $\mathcal L=\mathcal L(S_0)$ and
$P_*=\sum_f x_{f,*}$, with $x_{f,*}\ge0$ as in \eqref{eq:box}
of Lemma~\ref{lem:shear}(\ref{it:shear-domain}). With $\mu$ as in
\eqref{eq:initial-measure} and $a=\abs I$, we have
\begin{gather}
 P_*=\ell(\partial S_0)-4aU
 =4\sum_{i\notin I,\,w_i\ge4}w_i+O(m),\label{eq:pminus}\\
 \int e^{-cP_*}\mathcal L^2\dd\mu\le (C'_c)^m m! .\label{eq:initial-moment}
\end{gather}
\end{lem}

\begin{proof}
We first prove \eqref{eq:surface-moment}.
By \eqref{eq:nonsimple-length} a shortest geodesic of length less
than one is simple. Hence
\[
 \mathcal L(Y)^2
 \le2\paren{1+\sum_{f:\,x_f<1}(\log x_f)^2
            +\sum_{\delta:\,\ell_\delta<1}(\log\ell_\delta)^2},
\]
where $\delta$ runs over unoriented simple interior closed geodesics.
Cutting along $\delta$ gives at most one nonseparating type and at
most $2^b(h+1)$ separating types by distributing the labels and genus.
For each type, Mirzakhani's integration formula
\cite[Theorem~7.1]{mir} bounds its contribution at fixed $\mathbf x$
by
\begin{equation}\label{eq:short-cut-integral}
 C\int_0^1(\log t)^2\mathcal V(\mathbf x,t)\,t\dd t,
\end{equation}
where $\mathcal V$ is the product of the volumes of the pieces with
both new boundary lengths equal to $t$. The twist integral gives
$t$ and the symmetry factor is bounded. The weight at zero is
allowed by monotone convergence applied to
$\min\braces{n,(\log^-t)^2}$.

For the uncut terms use $V_{h,b}(\mathbf x)$ in place of
$\mathcal V(\mathbf x,t)$ and take $t=0$ in the bounds below.
In either case the pieces of types $(h_j,b_j)$ have
$m_j=2h_j-2+b_j>0$ and $\sum_jm_j=m$. By \eqref{eq:vol},
$\mathcal V$ has nonnegative coefficients and total degree
$\sum_j(3m_j-b_j)\le3m$ in the lengths. Set $\rho=\min(c,1)$.
Scaling $\mathbf x$ by $\rho$ multiplies each monomial by at least
$\rho^{3m}$. The two new boundaries contribute at most
$\shc\paren{\frac t2}^2\le e^t$. Thus \eqref{eq:upperV} and
\eqref{eq:zero} give
\[
 \begin{aligned}
 \mathcal V(\mathbf x,t)
 \le{}&\rho^{-3m}\mathcal V(\rho\mathbf x,t)
 \le\rho^{-3m}e^t\prod_f\shc\paren{\frac{\rho x_f}{2}}\prod_j V_{h_j,b_j}\\
 \le{}&\rho^{-3m}e^{t+\frac{\rho}{2}\ell(\partial Y)}
        C^m\prod_j(m_j-1)!
 \le C_c^m m!\,e^{\frac{c}{2}\ell(\partial Y)} .
 \end{aligned}
\]
Use the bound for $\mathcal V(\mathbf x,t)$ in \eqref{eq:short-cut-integral}.
The weight in \eqref{eq:surface-moment} leaves $e^{-c\ell(\partial Y)/2}$. Thus
the boundary and cut integrals are bounded, respectively, by
\[
 \int_0^\infty e^{-\frac c2 x}\big(1+(\log^-x)^2\big)\dd x\le C_c,
 \qquad \int_0^1 t(\log t)^2\dd t\le C .
\]
Since $b\le m+2$, the number of terms and the product of these
bounds are at most $C_c^m$.

To prove \eqref{eq:pminus}, take $S_0=Y[2U\mathbf1]$. Since $P_*$
depends only on $\mathbf z_{I^c}$ and $\sum_f m_{fi}=2$, summing
\eqref{eq:box} in Lemma~\ref{lem:shear}(\ref{it:shear-domain}) over $f$ gives
\begin{equation}\label{eq:reset-lengths}
 \ell(\partial Y)=P_*+2\abs{\mathbf v_I(Y)},\qquad
 \ell(\partial S_0)=P_*+4aU .
\end{equation}
By \eqref{eq:inactive} in Lemma~\ref{lem:admissible}(\ref{it:admissible-widths}),
$w_i=U+O(1)$ for $i\in I$. Sum \eqref{eq:mirror} over $f$ and
substitute the result for $\ell(\partial S_0)$ in \eqref{eq:reset-lengths}. This gives
\[
 P_*=4\sum_{i\notin I,\,w_i\ge4}w_i+4\sum_{i\in I}(w_i-U)+O(m).
\]
The second sum is $O(m)$ since $a\le3m$.

To prove \eqref{eq:initial-moment}, suppose $\mathbf v_I(Y)\in\mathcal B_I$.
Since $2U\ge v_*$, the cuts in $I$
have wide collars on both $Y$ and $S_0$. On either surface an
interior closed geodesic crossing $\alpha_i$ has length at least
$2w_i$ by passage through the collar in the double. Each boundary
meeting $I$ has length greater than one by \eqref{eq:box} in
Lemma~\ref{lem:shear}(\ref{it:shear-domain}).
Thus all closed geodesics of length less than one are disjoint
from $I$ and retain their lengths by Lemma~\ref{lem:shear}(\ref{it:shear-disjoint}).
In particular $\mathcal L(Y)=\mathcal L(S_0)$.

On $\mathcal B_I$ we have
$\abs{\mathbf v}\le a(v_*+1)=O(m)$. Each $I$ is a subset of the at
most $3m$ cuts with wide collars on $Y$. Take $F=e^{-cP_*}\mathcal L^2$
in \eqref{eq:initial-measure}. Using \eqref{eq:reset-lengths} to replace
$P_*$ and then applying \eqref{eq:surface-moment} gives
\begin{align*}
 \int e^{-cP_*}\mathcal L^2\dd\mu
 &=\int e^{-c\ell(\partial Y)}\mathcal L(Y)^2
   \sum_{I:\,\mathbf v_I(Y)\in\mathcal B_I}e^{2c\abs{\mathbf v_I(Y)}}\dWP_{h,b}(\mathbf x,Y)\\
 &\le C_c^m\int e^{-c\ell(\partial Y)}\mathcal L(Y)^2\dWP_{h,b}(\mathbf x,Y)
 \le (C'_c)^m m! .\qedhere
\end{align*}
\end{proof}

For $\Re\boldsymbol\xi<0$, group the terms in \eqref{eq:unprojected}
by the largest system $\Act_Y(\eta^k)$ satisfying \eqref{eq:active}.
At $Y$ the contribution of $I$ to the integrand of $T(\boldsymbol\xi)$ is
\begin{equation}\label{eq:grouped-weight}
 T_I(Y;\boldsymbol\xi)=E_{\boldsymbol\xi}(\mathbf x(Y))
 \sum_{\substack{\eta\in\mathcal P(Y),\ k\ge1\\
                  \eta^k\notin\mathcal D(Y)}}
 \1_{\{I=\Act_Y(\eta^k)\}}\frac{w_g(k\ell_\eta)}{k}.
\end{equation}
Changing the marking merely reindexes this sum.
Replace $E_{\boldsymbol\xi}$ and $w_g$ by their absolute values and take
the resulting function as $G$ in Lemma~\ref{lem:initial-pairs}.
By Lemma~\ref{lem:admissible}(\ref{it:admissible-largest}), each
$\eta^k\notin\mathcal D(Y)$ occurs exactly once on the right,
for $I=\Act_Y(\eta^k)$. Take
$c=\frac{1}{2}\min_f(-\Re\xi_f)>0$. Then
$\abs{E_{\boldsymbol\xi}(\mathbf x(Y))}
 =e^{\frac12\Re\boldsymbol\xi\cdot\mathbf x(Y)}\le e^{-c\ell(\partial Y)}$.
Using \eqref{eq:weight-fixed} and \eqref{eq:absolute-series} for the sum
in \eqref{eq:grouped-weight} and \eqref{eq:surface-moment}
in Lemma~\ref{lem:initial-moments} for the integral, we bound the
right side by
\[
 C_{Q,g}m\int e^{-c\ell(\partial Y)}\mathcal L(Y)\dWP_{h,b}(\mathbf x,Y)
 \le C_{Q,g}m\int e^{-c\ell(\partial Y)}\mathcal L(Y)^2\dWP_{h,b}(\mathbf x,Y)<\infty .
\]
Restoring the original weights, we take $G(Y,I)=T_I(Y;\boldsymbol\xi)$ in
Lemma~\ref{lem:initial-pairs}. By \eqref{eq:unprojected} this gives
\begin{equation}\label{eq:initial-T}
 T(\boldsymbol\xi)
 =\int\sum_{I:\,\mathbf v_I(Y)\ge2U}T_I(Y;\boldsymbol\xi)\dWP_{h,b}(\mathbf x,Y)
 =\int\left(\int_{\R_+^I}T_I(S_{\mathbf X};\boldsymbol\xi)\dd\mathbf X\right)
       \dd\mu(S_0,I).
\end{equation}
In a marked chart identify the classes on $S_{\mathbf X}$ with
those on $S_0$. By \eqref{eq:active}, $I$ cannot be admissible if
$n_i\ge3$ for any $i\in I$.
For every remaining class, Lemma~\ref{lem:admissible}(\ref{it:admissible-invariance})
allows us to test $I=\Act_{S_0}(\eta^k)$ and $\eta^k\notin\mathcal D(S_0)$
before integrating in $\mathbf X$.

\section{A trace formula for prescribed crossings}\label{sec:crossings}
For the inner integral in \eqref{eq:initial-T}, we group the iterates
by their crossing numbers. Throughout this section we fix the initial
pair $(S_0,I)$ in \eqref{eq:initial-family} and suppress it in the notation.
We retain the \emph{active} cuts in $I$ and any subset of the other
cuts with wide collars on $S_0$. Write $\mathcal E$ for the retained system.
Extend $\mathbf X$ by $X_i=0$ on the \emph{stationary} cuts
$i\in\mathcal E\setminus I$. Thus $\mathbf X_I$ is the original vector of increments.
Prescribe the crossing numbers $\mathbf n=(n_i)_{i\in\mathcal E}$,
including zero counts, and write $N$ for their sum. Then
\[
 N=|\mathbf n|=\sum_{i\in\mathcal E}n_i,\qquad
 \mathbf n\cdot\mathbf X=\mathbf n_I\cdot\mathbf X_I.
\]
For $\Re z>1$ and $\ell_\eta=\ell_\eta(S_{\mathbf X})$ set
\begin{equation}\label{eq:crossing-sum}
 F_{\mathbf n}(z,\mathbf X)=
 \sum_{\substack{\eta\in\mathcal P(S_{\mathbf X}),\,k\ge1\\
                 \mathbf n(\eta^k)=\mathbf n}}
 \frac{e^{-zk\ell_\eta}}{k(1-e^{-k\ell_\eta})}.
\end{equation}
In the Selberg Euler product we count both orientations of each
primitive geodesic, including boundary geodesics. Expanding the negative
logarithm of this product and keeping the terms with crossing numbers
$\mathbf n$ gives \eqref{eq:crossing-sum}. On $\Re z=3$ these terms
contribute $F_{\mathbf n}(z,\mathbf X)-F_{\mathbf n}(3,\mathbf X)$
to the integrand in \eqref{eq:f} at $S_{\mathbf X}$.
We impose $I=\Act_{S_0}(\eta^k)$ and $\eta^k\notin\mathcal D(S_0)$
in \eqref{eq:record-expansion}, before gluing back any stationary cuts.

For $N>0$ we recover the weights in \eqref{eq:unprojected} by taking
$t=k\ell_\eta$ in \eqref{eq:euler}, dividing by $k$ and summing over
the iterates with crossing numbers $\mathbf n$. By \eqref{eq:sub},
$F_{\mathbf n}(3,\mathbf X)$ integrates to zero against
$M_g(z-\tfrac12)$ on the line $\Gamma_\infty=\{\Re z=3\}$. Thus
\begin{equation}\label{eq:crossing-euler}
 \sum_{\substack{\eta\in\mathcal P(S_{\mathbf X}),\,k\ge1\\
                 \mathbf n(\eta^k)=\mathbf n}}
 \frac{w_g(k\ell_\eta)}{k}
 =\frac{1}{2\pi i}\int_{\Gamma_\infty}
 M_g\paren{z-\frac12}F_{\mathbf n}(z,\mathbf X)\dd z .
\end{equation}
For fixed $S_{\mathbf X}$, \eqref{eq:primitive-count} and the
positive systole give absolute convergence in \eqref{eq:crossing-sum}.
Thus \eqref{eq:omegacut} allows termwise integration.
By \eqref{eq:crossing-length} in Proposition~\ref{prop:crossings}(\ref{it:crossings-trace}),
$k\ell_\eta\ge4N$, so the denominator
$1-e^{-k\ell_\eta}$ stays away from zero even as the surface varies.
For $N=0$ we keep $w_g$ in the sum over chambers in \eqref{eq:closed-contribution}.

To integrate \eqref{eq:crossing-euler} in $\mathbf X_I$, we extract
$e^{-z\mathbf n\cdot\mathbf X}$ from \eqref{eq:crossing-sum}.
Each crossing of cut $i$ gives a factor $e^{-X_i}$ in the derivative
of the holonomy at its attracting fixed point. In \eqref{eq:fixed-crossings}
in Proposition~\ref{prop:crossings}(\ref{it:crossings-trace}) we express
the remaining factor by a contour integral of a trace.

\subsection{Bands and chambers}\label{sec:bands}

All cut lengths $\ell_i$ and half-widths $\mathbf w=(w_i)_i$ refer to $S_0$.

Cut $S_0$ along $\mathcal E$ and call each connected component $v$ a \emph{chamber}.
The complete geodesics containing the lifted cuts divide the convex
set $\widetilde S_0$ into convex regions. Thus each lift $\widetilde v$
is simply connected and $\widetilde v\to v$ is the universal cover.
For the deck group $\Gamma$ of $\widetilde S_0\to S_0$ set
\begin{subequations}
\begin{equation}\label{eq:chamber-surface}
 \Gamma_v=\operatorname{Stab}_{\Gamma}(\widetilde v)
 =\braces{\gamma\in\Gamma:\gamma\widetilde v=\widetilde v}
 \simeq\pi_1(v),\qquad
 Y_v=\Gamma_v\backslash\HH^2 .
\end{equation}
The isometry class of $Y_v$ depends only on $v$, since different
lifts of $v$ have conjugate stabilizers in $\Gamma$.
By the rank of $v$ we mean $\rk\Gamma_v$. The complete surface $Y_v$
is the hyperbolic plane in rank zero and a cylinder in rank one.
The boundary of $v$ is piecewise geodesic, with right angles at the
endpoints of the cuts. If $\Gamma_v$ has rank at least two, we obtain
the convex core of $Y_v$ by tightening the boundary circles of $v$ to
closed geodesics. Attaching a funnel along each of these geodesics
recovers $Y_v$.

Indeed, in this case each boundary circle of $v$ is essential.
Since $v$ is compact, every point of $\widetilde v$ lies within a
bounded distance of a fixed $\Gamma_v$-orbit. Thus $\partial_\infty\widetilde v$
is the limit set of $\Gamma_v$. Its convex hull lies in $\widetilde v$ and has
compact quotient.

By periodicity, each lift of a boundary circle is a proper polygonal
line at bounded distance from the axis of its stabilizer. Its endpoints
at infinity belong to the limit set, and the open arc on its exterior
side is disjoint from the limit set. Thus this arc is a connected
component of $\partial_\infty\HH^2\setminus\partial_\infty\widetilde v$.
Conversely, a ray from an interior point of $\widetilde v$ to a point
of this complement must leave $\widetilde v$. It crosses every boundary
lift whose exterior arc contains that point and by convexity exits only once.
Thus the exterior arcs are precisely the connected components of the
complement, each corresponding to a unique boundary lift. In particular,
the stabilizers agree, so the axes of the boundary stabilizers project
to the boundary geodesics of the convex core, each bounding a funnel.

Tightening cannot increase perimeter. With at most $3m$ cuts of length
$\ell_i<1$, the total core perimeter, counting the simple closed geodesic
on each cylinder once, is at most
\begin{equation}\label{eq:core-perimeter}
 \sum_v\ell(\partial v)=\ell(\partial S_0)+2\sum_{i\in \mathcal E}\ell_i
 \le\ell(\partial S_0)+6m .
\end{equation}
\end{subequations}
Every nonidentity element of $\Gamma_v$ acts on $\widetilde S_0$
with translation length $\ell\ge\sys(S_0)$. Hence
$1+\log^-\ell\le\mathcal L(S_0)$ by \eqref{eq:sys-log}.

To separate turns at different cuts, we use strips of normal geodesics
to construct disjoint bands extending into the funnels. We give the
construction for any compact hyperbolic surface with geodesic boundary,
since in \rs{further-cuts} we also apply it to the convex cores of the
surfaces $Y_v$.

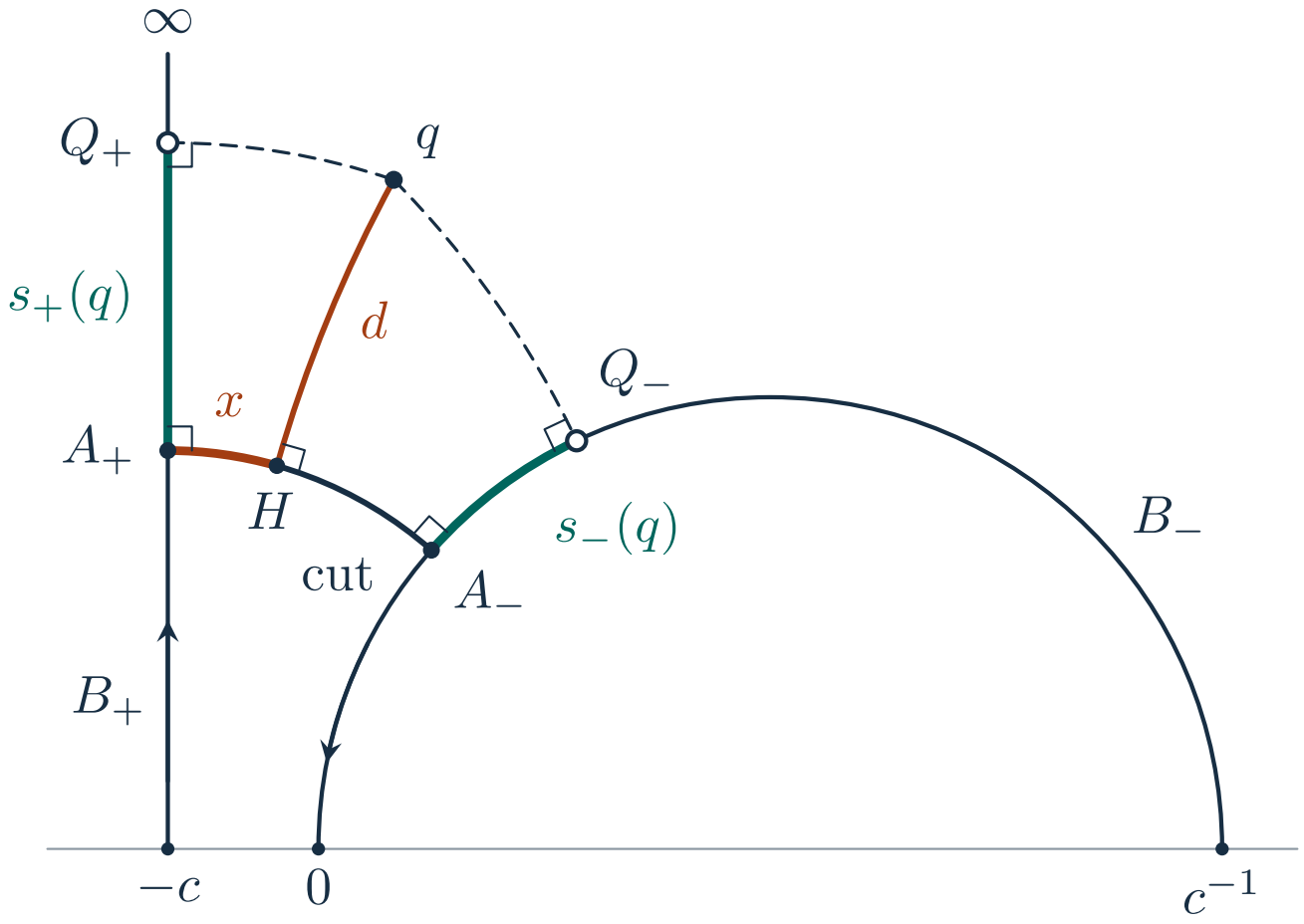
\begin{figure}[ht]
\centering
\begin{tikzpicture}[deep,font=\small,thick,line cap=round,line join=round,
  normal/.style={densely dashed,semithick},
  measured/.style={accent,line width=1.65pt}]
  
 \pgfmathsetmacro{\cutangle}{acos(sqrt(7)/4)}
 \pgfmathsetmacro{\projangle}{acos(sqrt(40)/7)}
 \draw[deep!50,thin] (-1.8,0)--(6.5,0);
 \draw (-1,0)--(-1,5.28) node[above] {$\infty$};
 \draw (0,0) arc (180:0:3);
 \draw[-stealth] (-1,.45)--(-1,1.52) node[midway,left] {$B_+$};
 \draw[-stealth] (3,0) ++(153:3) arc (153:169:3);
 \node at (5.65,2.18) {$B_-$};
 \foreach \x/\lab in {-1/-c,0/0,6/c^{-1}}
   \fill (\x,0) circle (1.25pt) node[below] {$\lab$};
 \draw[line width=1.1pt] (-1,{sqrt(7)}) coordinate (Ap)
   arc (90:\cutangle:{sqrt(7)}) coordinate (Am);

 \definecolor{fermi}{HTML}{A33D12}
 \pgfmathsetmacro{\footangle}{acos(3*sqrt(7)/29)}
 \draw[fermi,line width=1.65pt] (Ap) arc (90:\footangle:{sqrt(7)}) coordinate (H);
 \draw[fermi,line width=1.08pt] (H) arc ({90+\footangle}:{acos(-24.5/sqrt(778))}:{sqrt(778)/3})
      node[midway,right=2pt] {$d$};
 \begin{scope}[shift={(H)},rotate=\footangle]
   \draw[thin] (0,-.15)--(.15,-.15)--(.15,0);
 \end{scope}
 \node[fermi] at (-.59,2.95) {$x$};
 \fill[deep] (H) circle (1.55pt) node[below,xshift=-1.2pt,yshift=-1pt] {$H$};
 \node at (.13,1.83) {cut};
 \draw[normal] (-1,{sqrt(22)}) coordinate (Qp)
   arc (90:{acos(1.5/sqrt(22))}:{sqrt(22)}) coordinate (q);
 \draw[normal] (q) arc ({acos(4.5/sqrt(40))}:\projangle:{sqrt(40)})
   coordinate (Qm);
 \draw[measured] (Ap)--(Qp) node[midway,left=2pt] {$s_+(q)$};
 \draw[measured] (Am) arc ({90+\cutangle}:{90+\projangle}:3);
 \node[accent,right] at (1.42,2.13) {$s_-(q)$};
 \draw[thin] (Ap) ++(0,.16)--++(.16,0)--++(0,-.16)
             (Qp) ++(0,-.16)--++(.16,0)--++(0,.16);
 \foreach \p/\a/\d in {Am/\cutangle/.16,Qm/\projangle/-.16}{
   \begin{scope}[shift={(\p)},rotate=\a]
    \draw[thin] (0,.16)--(\d,.16)--(\d,0);
   \end{scope}
 }
 \fill (Ap) circle (1.6pt) node[left=2pt] {$A_+$};
 \fill (Am) circle (1.6pt) node[below right] {$A_-$};
 \draw[fill=white] (Qp) circle (1.8pt) node[left=2pt] {$Q_+$};
 \draw[fill=white] (Qm) circle (1.8pt) node[above right,yshift=4pt] {$Q_-$};
 \fill (q) circle (1.7pt) node[above right] {$q$};
\end{tikzpicture}
\caption{The arrows indicate the positive directions of $s_\pm$. Here $s_-(q)<0<s_+(q)$.}
\label{fig:normal-projections}
\end{figure}

Take a cut of length $\ell$ whose double has a collar of half-width
$w\ge4$ as in \eqref{eq:collar-width}.
Choose an upper half-plane coordinate $\zeta$ in which the associated
ideal edge is $(0,\infty)$ and a lift of the cut joins the boundary
lines $B_+=(-u,\infty)$ and $B_-=(0,v)$, with $u,v>0$.
Set $q=\zeta/\sqrt{uv}$. This dilation fixes $0$ and $\infty$ and
makes the other two endpoints negative reciprocals of each other.
In the $q$-coordinate we have, by \eqref{eq:fan-length},
\[
 B_+=(-c,\infty),\qquad B_-=(0,c^{-1}),\qquad
 c=\sqrt{\frac{u}{v}}=\sinh\paren{\frac{\ell}{2}}.
\]
By \eqref{eq:collar-width},
\begin{equation}\label{eq:strip-width}
 ce^w\le 2c\cosh w\le\cosh w\sinh\ell=\sinh\paren{\frac{1}{10}}.
\end{equation}
In this section let $\iota q=-\tfrac{1}{q}$. It interchanges the
lines $\Re q=-c$ and $\Re q=c|q|^2$ and preserves their common perpendicular
$|q+c|=\sqrt{1+c^2}$, which contains the lifted cut.
On each line $B_\pm$, we measure signed length from the foot $A_\pm$
of the cut towards the chosen ideal endpoint. The orthogonal projections
$Q_\pm$ of $q$ onto $B_\pm$ have respective coordinates
(Figure~\ref{fig:normal-projections})
\[
 s_+(q)=\log\frac{|q+c|}{\sqrt{1+c^2}},\qquad
 s_-(q)=\log\frac{|\iota q+c|}{\sqrt{1+c^2}} .
\]
The normals to $B_+$ are semicircles centered at $-c$, so $A_+$ and
$Q_+$ have heights $\sqrt{1+c^2}$ and $|q+c|$, respectively.
Applying $\iota$ gives the second formula.
When $Q_\pm$ is the foot of another orthogeodesic, $s_\pm(q)$ is the
signed distance between the two feet along $B_\pm$, as in the
$\theta$-coordinates of Anantharaman and Monk~\cite[Definition~3.1]{am}.

\begin{lem}\label{lem:normal-strips}
Each of the two strips of complete normals $|s_\pm|\le w-1$ embeds
in the surface completed by funnels. In the universal cover, strips
from distinct lifted half-collars are disjoint even at infinity.
For each lifted half-collar, both strips contain the band given
in the normalized coordinate $q$ by
\[
                  R^{-1}\le|q|\le R,\qquad R=e^{w-2}.
\]
\end{lem}

\begin{proof}
Set $t=\log|q|$. For $|t|\le w$ we have $\max\{\abs{\tfrac cq},|cq|\}\le ce^w$. Since
\[
 s_+-t=\log\abs{1+\frac cq}-\frac12\log(1+c^2),\qquad
 s_-+t=\log\abs{1-cq}-\frac12\log(1+c^2),
\]
the triangle inequality and \eqref{eq:strip-width} give
\[
 \max\braces{|s_+-t|,|s_-+t|}
 \le-\log(1-ce^w)+\frac12\log(1+c^2)<\frac12 .
\]
In particular $|t|\le w-2$ implies $|s_\pm|<w-1$.
Conversely, if $|s_+|\le w-1$, then
\[
 e^{-w}<e^{1-w}-c\le |q|\le e^{w-1}\sqrt{1+c^2}+c<e^w .
\]
Hence $|s_-|\le|s_-+t|+|t-s_+|+|s_+|<1+|s_+|\le w$.
By symmetry, every point $q$ of either strip satisfies
\[
 |s_+(q)|<w,\qquad |s_-(q)|<w .
\]
The same inequalities hold at both ideal endpoints of each normal.

Consider the inward normal to $B_+$ at $Q_+$ with $|s_+|\le w-1$.
For a point $q$ on this normal between $B_+$ and $B_-$, let $H$ be
its orthogonal projection onto the cut (Figure~\ref{fig:normal-projections}).
Let $x$ be the arclength along the cut from $A_+$ to $H$ and $d$ the
signed distance from the cut to $q$, with $d=s_+$ on $B_+$.
The half-collar is given by $0\le x\le\ell$ and $|d|<w$.
If $s_+=0$, the normal follows the cut. Otherwise the quadrilateral
$A_+Q_+qH$ has right angles at $A_+$, $Q_+$ and $H$. Since $d$ and
$s_+$ have the same sign, the standard formula~\mbox{\cite[2.3.1(iv)]{buser}} gives
\[
 \tanh d=\tanh s_+\cosh x,\qquad
 |\tanh d|\le\tanh(w-1)+\cosh\ell-1\qquad(0\le x\le\ell).
\]
Using \eqref{eq:collar-width} and the addition formula for $\tanh$, we get
\[
 \cosh\ell-1=\frac{\sinh^2\ell}{\cosh\ell+1}
 <\frac{1}{\cosh^2 w}\le\frac{\sinh 1}{\cosh w\cosh(w-1)}
 =\tanh w-\tanh(w-1).
\]
Thus $|d|<w$ as long as the normal lies between $B_+$ and $B_-$.
Since the lifted half-collar has compact closure and the normal
cannot return to $B_+$, it must reach $B_-$.

The remaining two rays lie in the respective funnels. By the bounds
on $s_\pm$, their projections onto $B_\pm$ stay in the open intervals
of length $2w$ centered at $A_\pm$, even at infinity. Intervals
centered at distinct lifted feet are disjoint even on the same
boundary line. Thus the half-collars separate the strips in the
core and the intervals separate them in the funnels
and at infinity. A deck transformation preserving a lifted cut fixes
its midpoint and is trivial. This proves the embedding of each strip.
\end{proof}

We next describe the two sides of the band.
On the common perpendicular, $|q+c|=\sqrt{1+c^2}$. The triangle
inequality and $c=\sinh(\ell/2)$ give
\[
 e^{-\frac{\ell}{2}}=\sqrt{1+c^2}-c\le |q|\le\sqrt{1+c^2}+c=e^{\frac{\ell}{2}}.
\]
Since $\ell/2<w-2$, the cut lies inside the band.
Call the sides of radii $R$ and $R^{-1}$ the large and
small sides, respectively. Substituting $q=e^{t+i\theta}$ into
the inequalities $-c\le\Re q\le c|q|^2$ defining the region
between $B_+$ and $B_-$ gives
\[
 -ce^{-t}\le\cos\theta\le ce^t .
\]
For $|t|\le w-2$, \eqref{eq:strip-width} gives $ce^{\pm t}\le ce^w<1$.
Thus $|q|=e^t$ meets both lines and the arc between them
lies in the half-collar. Each intermediate geodesic $x=\mathrm{const}$
separates its endpoints and meets it once. Taking $t=\pm(w-2)$ gives
the arcs on $|q|=R$ and $|q|=R^{-1}$, one on each side of the cut.
Each is a graph $|d|=a(x)$ over $0\le x\le\ell$ with $0<a(x)<w$.
Trimming the chamber to this arc preserves connectedness in every
lift. Indeed, on this side of the cut replace
\[
 |d|\quad\text{by}\quad a(x)+\paren{1-\frac{a(x)}{w}}|d|
\]
and fix the rest of the chamber.

Each of these two arcs determines a \emph{port} $e$ of the adjacent
chamber $v(e)$. We also use $e$ for the directed edge that crosses
the band $i(e)$ from $v(e)$ to the chamber at the opposite port
$\bar e$. If $v(e)=v(\bar e)$, the edge is a loop but the two
ports are distinct.

Fix a lift of the band. Let $L_e$
be the complete geodesic containing the lifted arc at $e$.
To describe both ports in the same way, we use the upper half-plane
coordinate $B_e$ (the $e$-frame) defined by
\begin{subequations}
\begin{equation}\label{eq:port-frame}
 R_e=e^{w_{i(e)}-2},\qquad
 B_e=
 \begin{cases}
 q & \text{if $e$ is on the large side},\\
 \iota q & \text{if $e$ is on the small side},
 \end{cases}
 \qquad \mathcal I_e=B_e^{-1}([-R_e,R_e]).
\end{equation}
Since $|\iota q|=1/|q|$, in either case $L_e$ is the semicircle
$|B_e|=R_e$ and the opposite side is $|B_e|=R_e^{-1}$.
The outward half-plane of $L_e$ is the side $|B_e|<R_e$ containing
the interior of the band. Write $\mathcal D_e$ for its closure in
$\HH^2\cup\partial_\infty\HH^2$. Its ideal arc is $\mathcal I_e$.

In the $B_e$-coordinate the imaginary axis meets the two semicircles
orthogonally at $iR_e$ and $iR_e^{-1}$, respectively. We denote
the foot of this common perpendicular on $L_e$ by $p_e=B_e^{-1}(iR_e)$.
The hyperbolic distance between the two sides is therefore
\[
 \int_{R_e^{-1}}^{R_e}\frac{dy}{y}=2\log R_e .
\]

A lifted cut separates $\widetilde S_0$, so a lifted chamber $\widetilde v$
meets only one side of each incident band, even for a loop downstairs.
Its incident lines are therefore disjoint even at infinity by
Lemma~\ref{lem:normal-strips}. From an interior point of the trimmed
chamber we can reach each line without meeting any other. Hence each
line lies on the inward side of all the others. The closed outward
half-planes are therefore pairwise disjoint.
A deck transformation preserving a side preserves its band by
disjointness, hence fixes the midpoint of its cut. Thus each
half-plane projects injectively to $Y_v$.

The $\Gamma_v$-orbit of the interior point stays on the inward
side of each line. Since $L_e$ crosses both boundary lines $B_\pm$,
its endpoints lie in open funnel intervals of $S_0$.
Choose one lift of each port incident to $\widetilde v$. Then for $\gamma\in\Gamma_v$,
\begin{equation}\label{eq:port-arcs}
 \mathcal D_e\cap\gamma\mathcal D_f=\varnothing
 \quad\big((f,\gamma)\ne(e,1)\big),\qquad
 \mathcal I_e\cap\partial_\infty\widetilde v=\varnothing .
\end{equation}
\end{subequations}

We also need the projection of $\widetilde S_0$ onto $L_e$.
First suppose that $e$ is on the large side, so $B_e=q$, and
write $R=R_e$. The map $q\mapsto\tfrac{q+R}{R-q}$
takes $L_e$ to the vertical axis and $iR$ to $i$. The projection
onto this axis preserves the modulus. Thus the signed distance $s$
of the projection from $p_e$ satisfies
\[
 e^{2s}=\frac{|q+R|^2}{|q-R|^2},\qquad
 \tanh s=\frac{e^{2s}-1}{e^{2s}+1}
 =\frac{|q+R|^2-|q-R|^2}{|q+R|^2+|q-R|^2}.
\]
Using $-c\le\Re q\le c|q|^2$, $R=e^{w-2}$ and \eqref{eq:strip-width}, we obtain
\[
 -\frac{2c}{R}\le\tanh s=\frac{2R\Re q}{|q|^2+R^2}
 \le 2Rc\le 2e^{-2}\sinh\paren{\frac{1}{10}}
 \qquad(q\in\widetilde S_0),
\]
and the same estimate holds on the small side after replacing
$q$ by $\iota q$, since $\iota$ interchanges $B_+$ and $B_-$.
In particular $|s|<\tfrac{1}{10}$.

Let a complete geodesic $L$ in $\widetilde S_0$ cross $L_e$ at $p$.
Write $\operatorname{pr}_L$ for orthogonal projection onto $L$.
Since $|s|<\tfrac1{10}$, the interval $\operatorname{pr}_{L_e}L$ has length
less than $\tfrac15$. By half-turn symmetry it is centered at $p$,
and reflection in an angle bisector interchanges the two lines. Thus
\begin{equation}\label{eq:mutual-projection}
 \sup_{q\in L_e}\operatorname{dist}(p,\operatorname{pr}_L q)
 =\sup_{q\in L}\operatorname{dist}(p,\operatorname{pr}_{L_e}q)<\frac1{10}.
\end{equation}

\subsection{Lifted walks and holonomy}

Extend $\mathcal E$ to a maximal system of $3m$ disjoint cuts.
They divide $S_0$ into $2m$ right-angled hexagons. Since each chamber
contains at least one of these hexagons, there are at most $2m$ chambers.

In the universal cover $\widetilde S_0$, the dual graph of the lifted
hexagons is a trivalent tree, which we identify with the dual tree of
the ideal triangles. In this tree we contract every edge dual to a
lift of an added cut.
The vertices of the resulting tree correspond to the lifted chambers
and its edges to the lifts of the retained cuts.
The action of $\Gamma$ on the set of unoriented edges is free, since
any element preserving an edge fixes the midpoint of the corresponding
lifted cut.

Fix an oriented primitive closed geodesic $\eta$ on $S_0$ and $k\ge1$.
For $k$ traversals of $\eta$ write
\[
 \mathbf n(\eta^k)=(n_i(\eta^k))_{i\in\mathcal E},\qquad
 N=|\mathbf n(\eta^k)|=\sum_{i\in\mathcal E}n_i(\eta^k).
\]
This sum includes all crossings of the stationary cuts in $\mathcal E\setminus I$,
even though $X_i=0$ for each such cut.

If $\eta$ lies in the interior of $S_0$, its axis is disjoint from the boundary lifts,
even at infinity. Indeed, $\eta$ has positive distance from $\partial S_0$
by compactness, so its axis stays at least this far from every boundary lift.

A lifted cut is the common perpendicular
segment between two boundary lines. The corresponding ideal edge is
the complete geodesic joining their chosen ideal endpoints
(Figure~\ref{fig:shear}(a)). For each boundary line, the foot of the cut
and the chosen ideal endpoint lie on the same side of the
axis. Thus the axis crosses both the cut and its ideal edge if it
separates the two boundary lines, and neither otherwise.

If $\eta$ is a boundary geodesic $\beta_f$, we count the feet of the
cuts as in the definition of $n_i$ before \eqref{eq:dt}. For $i\in \mathcal E$,
any half-open fundamental interval on the axis of $\beta_f$ contains
exactly one lift of each endpoint of $\alpha_i$ on $\beta_f$. Thus
\[
 n_i(\beta_f^k)=k\,m_{fi},\qquad
 N=k\sum_{i\in \mathcal E}m_{fi}.
\]

In either case, choose a representative of $\eta$ in $\Gamma$ and
follow its axis in $\widetilde S_0$. The successive lifted chambers
give a path in the dual tree. Each time the axis meets a lift of a
retained cut $\alpha_i$, the path traverses the corresponding edge,
labeled $i$.
The path is reduced because the axis meets each lifted cut at most
once. If $N>0$, the crossings repeat in both directions, giving a
bi-infinite path along which $\eta^k$ translates by $N$ edges.
If $N=0$, the axis stays in one lifted chamber and the path consists
of a single vertex.

Gluing back the cuts in $J\subseteq \mathcal E\setminus I$
contracts the edges dual to all their lifts. Each contracted subtree
meets our path in an interval or misses it entirely. Thus the remaining
edges occur in the same order, with no backtracking. The new tree records
only $(n_i(\eta^k))_{i\in \mathcal E\setminus J}$. The omitted counts for $i\in J$
may be positive.

For fixed $\mathcal E$, varying the shear parameters preserves the decomposition
into chambers up to isotopy. By matching lifted chambers and cuts, the
marking identifies the dual trees of $S_0$ and $S_{\mathbf X}$, preserving
the edge labels and the $\Gamma$-action. This action determines the path
of $\eta$ in the tree. It is the translation axis of $\eta$ if $N>0$
and its unique fixed vertex if $N=0$, since edge stabilizers are trivial.
Thus the number $n_i(\eta)$ of edges labeled $i$ in one period is
independent of $\mathbf X$. Counting $k$ periods gives
$n_i(\eta^k)=k\,n_i(\eta)$ for every $i\in \mathcal E$.

For each chamber $v$, fix a lift $\widetilde v$. Choose one orientation
$e\colon v\to w$ of each edge and fix a lift $\widetilde e$ starting at
$\widetilde v$. Its terminal vertex lies over $w$, so we may choose $g_e\in\Gamma$ with
\[
 \widetilde e\colon\widetilde v\longrightarrow g_e\widetilde w.
\]
The choice of $g_e$ need not be unique, since $g_e\gamma$ gives the same
terminal vertex for every $\gamma\in\Gamma_w$.
For the reverse orientation, apply $g_e^{-1}$ to the reversed edge
$\overline{\widetilde e}$ so that the lift starts at $\widetilde w$.
\[
\begin{tikzpicture}[baseline=(current bounding box.center),inner sep=2pt]
 \node (a) at (0,0) {$g_e\widetilde w$};
 \node (b) at (3.5,0) {$\widetilde v$};
 \node (c) at (0,-1.35) {$\widetilde w$};
 \node (d) at (3.5,-1.35) {$g_e^{-1}\widetilde v$};
 \draw[->] (a) -- node[above] {$\overline{\widetilde e}$} (b);
 \draw[->] (c) -- node[above] {$\widetilde{\bar e}$} (d);
 \draw[->] (a) -- node[left] {$g_e^{-1}$} (c);
 \draw[->] (b) -- node[right] {$g_e^{-1}$} (d);
\end{tikzpicture}
\]
Thus $\widetilde{\bar e}=g_e^{-1}\overline{\widetilde e}$, and we take
$g_{\bar e}=g_e^{-1}$.
Use these lifts for $B_e$ and $B_{\bar e}$. If the band coordinate
at $\widetilde e$ is $q$, take $q\circ g_e$ at $\widetilde{\bar e}$.

\begin{lem}\label{lem:chamber-classes}
Let $\eta$ be an oriented primitive closed geodesic on $S_0$ and let
$k\ge1$. Suppose
$N=|\mathbf n(\eta^k)|>0$. Then $\eta^k$ occurs exactly
$\tfrac{N}{k}$ times among closed walks $e_1,\ldots,e_N$ with a
designated first edge and turns $\gamma_j\in\Gamma_{v(\bar e_j)}$
satisfying, for $1\le j\le N$,
\[
 e_{N+1}=e_1,\qquad
 v(\bar e_j)=v(e_{j+1}),\qquad
 e_{j+1}\ne\bar e_j\ \text{or}\ \gamma_j\ne1 .
\]
Here $v(\bar e_j)$ is the terminal vertex of $e_j$, and
$\Gamma_{v(\bar e_j)}$ is the stabilizer of its chosen lift in the dual tree.
The walk represents the conjugacy class of
$g_{e_1}\gamma_1\cdots g_{e_N}\gamma_N$. Cyclic shifts giving
identical edge and turn data count only once.

The nontrivial conjugacy classes in $\Gamma$ with $N=0$ correspond
bijectively to the nontrivial conjugacy classes in $\Gamma_v$ as $v$
runs over the chambers. This correspondence preserves the exponent $k$.
\end{lem}

\begin{proof}
Suppose $N>0$. Proposition~6.1 of Broise-Alamichel and Paulin~\cite{broisepaulin}
gives a surjection from parametrized geodesics in the dual tree modulo
$\Gamma$ onto the bi-infinite sequences of edges and turns satisfying
the no-backtracking condition of the lemma.
It commutes with the shift. As they observe after the proof, this map
is injective when the edge stabilizers are trivial.
In our case each double coset at a turn
consists of a single element $\gamma_j\in\Gamma_{v(\bar e_j)}$,
and $e_{j+1}=\bar e_j$ is allowed precisely when $\gamma_j\ne1$.

Repeat the walk in both directions and lift it to a line in the tree.
Write its successive edges uniquely as $E_j=s_j\widetilde e_j$
with $s_j\in\Gamma$. With our choice of lifts,
$g_{e_j}\widetilde{\bar e_j}=\overline{\widetilde e_j}$, so the turn
at the common vertex of $E_j$ and $E_{j+1}$ gives
\[
 s_{j+1}=s_jg_{e_j}\gamma_j .
\]
For any period $d$ of the edge and turn data, set
$P_d=g_{e_1}\gamma_1\cdots g_{e_d}\gamma_d$. Then $s_1P_ds_1^{-1}$
translates the line by $d$ edges. Taking $d=N$ gives the stated product.

Fix a representative of $\eta$ in $\Gamma$. By uniqueness
of the translation axis, the walks representing $\eta^k$ are precisely
the cyclic shifts of the $N$ successive edges and turns read along
its axis in the direction of translation. Since $\eta$ translates
by $d=N/k$ edges, the data have period $d$. Both $\eta$ and
$s_1P_ds_1^{-1}$ send $E_1$ to $E_{d+1}$, so $P_d=s_1^{-1}\eta s_1$.
A smaller least period $d_0$ would divide $d$ and give
$P_d=P_{d_0}^{d/d_0}$, contrary to the primitivity of $\eta$.
Thus there are exactly $N/k$ distinct walks.

For $N=0$ the axis lies in one lifted chamber, so $\eta^k$ fixes a
unique vertex of the dual tree. Moving it to the chosen lift $\widetilde v$
conjugates the element into $\Gamma_v$. If $b\in\Gamma$ conjugates a
nonidentity element of $\Gamma_v$ into $\Gamma_w$, uniqueness gives
$b\widetilde v=\widetilde w$. Hence $v=w$ and $b\in\Gamma_v$.
Finally, the primitive root commutes with the element and thus fixes
the same vertex, so the exponent is unchanged.
\end{proof}

To compute the shear across a band, we use the deformation in
Lemma~\ref{lem:shear}(\ref{it:shear-deformation}) with a completion
containing all retained cuts.
For band $i$ set $a_i=e^{-X_i}$.
In the band coordinate the adjacent third vertices satisfy
$-c<x_-<0<c^{-1}<x_+$ as in Figure~\ref{fig:dual-trees}(a).
By \eqref{eq:strip-width}, $cR<1$, so $|x_-|<R^{-1}$ and $x_+>R$.
Taking $u_i-v_i=X_i$ in \eqref{eq:shear-dilation} in the proof of
Lemma~\ref{lem:shear}(\ref{it:shear-deformation}), we fix the left
triangle and dilate the right one by $q\mapsto
\tfrac{q}{a_i}$. The new shear is
\[
                  \log\frac{x_+}{a_i|x_-|}=z_i+X_i .
\]
For a lifted edge $E$ from the small to the large side let $U_E$
be this dilation in the band coordinate, and set $U_{\bar E}=U_E^{-1}$.

For each lifted chamber $V$, let $D_V$ be the isometry of the lifted
component cut out by $I$ that contains $V$, as in \eqref{eq:shear-dilation}.
Normalize it to be the identity on a base chamber. If $E$ goes from $V$ to $W$,
then $D_W=D_VU_E$. In particular $D_W=D_V$ across a stationary cut.

Let $\tau_{\mathbf X}$ be the marked holonomy of $S_{\mathbf X}$.
For every $\gamma\in\Gamma$, the following diagram commutes.
\[
\begin{tikzpicture}[baseline=(current bounding box.center),inner sep=2pt]
 \node (v) at (0,0) {$V$};
 \node (gv) at (3.5,0) {$\gamma V$};
 \node (dv) at (0,-1.25) {$D_V(V)$};
 \node (dgv) at (3.5,-1.25) {$D_{\gamma V}(\gamma V)$};
 \draw[->] (v) -- node[above] {$\gamma$} (gv);
 \draw[->] (v) -- node[left] {$D_V$} (dv);
 \draw[->] (gv) -- node[right] {$D_{\gamma V}$} (dgv);
 \draw[->] (dv) -- node[above] {$\tau_{\mathbf X}(\gamma)$} (dgv);
\end{tikzpicture}
\]
Indeed, the marking ensures that the two compositions agree on the
three ideal vertices of any triangle associated with $V$.

For $\gamma\in\Gamma_v$ we have $\gamma\widetilde v=\widetilde v$, so
the diagram gives $\tau_{\mathbf X}(\gamma)=D_{\widetilde v}\gamma D_{\widetilde v}^{-1}$.
By Lemma~\ref{lem:chamber-classes} every closed geodesic with $N=0$
has such a representative. Since conjugation preserves translation length,
this geodesic has the same length on $S_0$ and $S_{\mathbf X}$.

For the chosen lift $\widetilde e\colon\widetilde v\to g_e\widetilde w$,
the crossing matrix on $S_{\mathbf X}$ is
\begin{equation}\label{eq:crossing-matrix}
 H_e=D_{\widetilde v}^{-1}\tau_{\mathbf X}(g_e)D_{\widetilde w}
     =D_{\widetilde v}^{-1}D_{g_e\widetilde w}g_e=U_{\widetilde e}g_e .
\end{equation}
Thus $H_e$ expresses points of $\widetilde w$ in the frame of $\widetilde v$.
For $p\in\widetilde w$, the two squares follow from the
preceding diagram and $D_{g_e\widetilde w}=D_{\widetilde v}U_{\widetilde e}$,
respectively.
\[
\begin{tikzpicture}[baseline=(current bounding box.center),inner sep=2pt]
 \node (p) at (0,0) {$p$};
 \node (gp) at (4,0) {$g_ep$};
 \node (hp) at (8,0) {$H_ep$};
 \node (dp) at (0,-1.35) {$D_{\widetilde w}(p)$};
 \node (dgp) at (4,-1.35) {$D_{g_e\widetilde w}(g_ep)$};
 \node (dhp) at (8,-1.35) {$D_{\widetilde v}(H_ep)$};
 \draw[->] (p) -- node[above] {$g_e$} (gp);
 \draw[->] (gp) -- node[above] {$U_{\widetilde e}$} (hp);
 \draw[->] (p) -- node[left] {$D_{\widetilde w}$} (dp);
 \draw[->] (gp) -- node[right] {$D_{g_e\widetilde w}$} (dgp);
 \draw[->] (hp) -- node[right] {$D_{\widetilde v}$} (dhp);
 \draw[->] (dp) -- node[above] {$\tau_{\mathbf X}(g_e)$} (dgp);
 \draw[double,double distance=1.6pt] (dgp) -- (dhp);
\end{tikzpicture}
\]
The coordinates are $y=B_{\bar e}(p)$ at the port $\bar e$ of $w$
and $y'=B_e(H_ep)$ at the port $e$ of $v$ (Figure~\ref{fig:frames}).
For $i=i(e)$, substituting \eqref{eq:crossing-matrix} into $y'$ and using
\eqref{eq:port-frame} gives
\begin{equation}\label{eq:band-dilation}
  y'=(B_e H_e B_{\bar e}^{-1})(y)
  =\begin{cases}
     \iota\paren{\frac{y}{a_i}}&\text{if }e\text{ is on the small side},\\
     a_i\iota^{-1}(y)&\text{if }e\text{ is on the large side}
   \end{cases}
  =-\frac{a_i}{y}.
\end{equation}
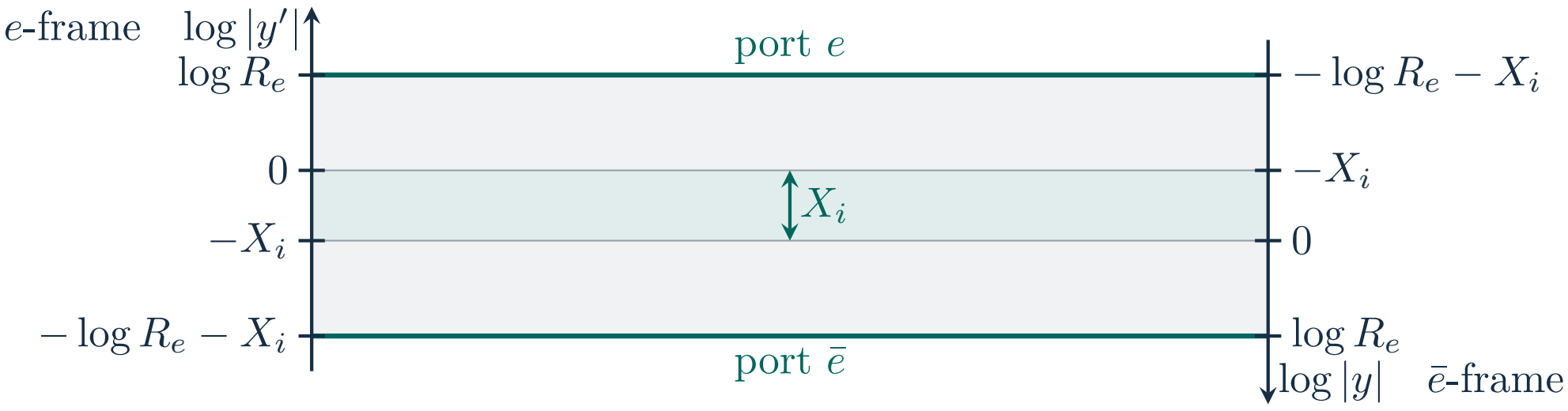
\begin{figure}[!ht]
\centering
\begin{tikzpicture}[deep,font=\small,thick,y=.84cm,inner sep=2pt]
 \fill[deep!6] (0,0) rectangle (8,2.6);
 \fill[accent!12] (0,.95) rectangle (8,1.65);
 \draw[deep!45,thin] (0,.95)--(8,.95) (0,1.65)--(8,1.65);
 \draw[accent,line width=1.2pt] (0,2.6)--(8,2.6) node[midway,above] {port $e$};
 \draw[accent,line width=1.2pt] (0,0)--(8,0) node[midway,below] {port $\bar e$};
 \draw[-stealth] (0,-.35)--(0,3.28) node[anchor=north east,inner ysep=0pt] {$e$-frame\quad$\log|y'|$};
 \draw[-stealth] (8,2.95)--(8,-.68) node[anchor=south west,inner ysep=0pt] {$\log|y|$\quad$\bar e$-frame};
 \foreach \t in {0,.95,1.65,2.6}{
   \draw (-.11,\t)--(.11,\t) (7.89,\t)--(8.11,\t);
 }
 \node[left] at (-.11,2.6) {$\log R_e$};
 \node[left] at (-.11,1.65) {$0$};
 \node[left] at (-.11,.95) {$-X_i$};
 \node[left] at (-.11,0) {$-\log R_e-X_i$};
 \node[right] at (8.11,2.6) {$-\log R_e-X_i$};
 \node[right] at (8.11,1.65) {$-X_i$};
 \node[right] at (8.11,.95) {$0$};
 \node[right] at (8.11,0) {$\log R_e$};
 \draw[accent,stealth-stealth] (4,.95)--(4,1.65) node[midway,right] {$X_i$};
\end{tikzpicture}
\caption{Log radii in the $e$-frame (left) and the $\bar e$-frame
(right). Since $\log|y'|=-X_i-\log|y|$, the two sides are
$2\log R_e+X_i$ apart.}\label{fig:frames}
\end{figure}

For $v_j=v(e_j)$ we have $\gamma_j\in\Gamma_{v_{j+1}}$, so \eqref{eq:crossing-matrix} gives
\[
 H_{e_j}\gamma_j
 =D_{\widetilde v_j}^{-1}\tau_{\mathbf X}(g_{e_j})D_{\widetilde v_{j+1}}\gamma_j
 =D_{\widetilde v_j}^{-1}\tau_{\mathbf X}(g_{e_j}\gamma_j)D_{\widetilde v_{j+1}}.
\]
With $v_{N+1}=v_1=v$, multiplying these identities gives
\begin{equation}\label{eq:walk-holonomy}
 D_{\widetilde v}^{-1}\tau_{\mathbf X}(g_{e_1}\gamma_1\cdots g_{e_N}\gamma_N)D_{\widetilde v}
       =H_{e_1}\gamma_1\cdots H_{e_N}\gamma_N .
\end{equation}
We can change the port lifts independently. Replacing
$\widetilde e$ by $\lambda_e\widetilde e$, $\lambda_e\in\Gamma_{v(e)}$,
replaces $B_e$ by $B_e\lambda_e^{-1}$ and $g_e$ by
$\lambda_e g_e\lambda_{\bar e}^{-1}$. The turn from port $e$ to
port $f$ is relabeled by $\gamma\mapsto\lambda_e\gamma\lambda_f^{-1}$,
leaving $B_e\gamma B_f^{-1}$ unchanged.

\subsection{The matrix of turns}

Consider a closed walk with $N>0$ as in Lemma~\ref{lem:chamber-classes}.
Starting at $E_1=\widetilde e_1$, iterate $s_{j+1}=s_jg_{e_j}\gamma_j$
with $s_1=1$ as in the proof of that lemma. This gives
$E_{N+1}=g_{e_1}\gamma_1\cdots g_{e_N}\gamma_N\widetilde e_1$.
Thus after one circuit we reach a different lift of the same port $e_1$.

In the port frames the $j$-th factor on the right of \eqref{eq:walk-holonomy} splits
into a crossing of band $i(e_j)$ and a turn from $\bar e_j$ to $e_{j+1}$.
\begin{equation}\label{eq:crossing-turn}
 B_{e_j}H_{e_j}\gamma_j B_{e_{j+1}}^{-1}
 =\underbrace{B_{e_j}H_{e_j}B_{\bar e_j}^{-1}}_{\text{crossing}}\,
  \underbrace{B_{\bar e_j}\gamma_j B_{e_{j+1}}^{-1}}_{\text{turn }A_j}.
\end{equation}
The intermediate changes of frame cancel in the product, leaving
conjugation by $B_{e_1}$ since $e_{N+1}=e_1$.

For a turn from $e$ to $f$ in a chamber $v$, fix the incoming lift
on $L_e$. The element $\gamma\in\Gamma_v$ selects the outgoing lift
on $\gamma L_f$. In $\sum_{\gamma\in\Gamma_v}'$ we omit the term
with $\gamma=1$ precisely when $e=f$. For each remaining turn set
\begin{subequations}
\begin{equation}\label{eq:turn-map}
 A=B_e\gamma B_f^{-1}
   =\begin{pmatrix}\alpha&\beta\\ c&d\end{pmatrix},\qquad
 \det A=1,\qquad M_A(y)=\iota A(y)=-\frac{cy+d}{\alpha y+\beta}.
\end{equation}
Here $c$ denotes a matrix entry. Since $A(B_f(p))=B_e(\gamma p)$
for $p\in L_f$, $A$ expresses the outgoing line $\gamma L_f$ in the
$e$-frame. By \eqref{eq:band-dilation}, a crossing ending at $e$
followed by this turn sends $y$ to
$a_{i(e)}M_A(y)$. We first bound $M_A$ independently of the increments.

Fix the incoming port $e$. Distinct pairs $(f,\gamma)\ne(e,1)$ give
distinct lines $\gamma L_f$ since the side stabilizers are trivial.
By \eqref{eq:port-arcs}, the sets $\gamma\mathcal D_f$ are pairwise
disjoint and miss $\mathcal D_e$. In the $e$-frame, $A$ maps the closed upper half-disk
$|y|\le R_f$ onto the closed outward half-plane of $\gamma L_f$.
Hence $|A(y)|>R_e$ on this half-disk, allowing $A(y)=\infty$.
By reflection $M_A$ is holomorphic on the full closed disk, with
\begin{equation}\label{eq:turn-disk}
 |M_A(y)|<R_e^{-1}\quad (|y|\le R_f),\qquad |\alpha|R_f<\beta,
\end{equation}
\end{subequations}
where we choose the sign of $A$ so that $\beta>0$.

As $(f,\gamma)$ varies, the outward ideal arcs $A([-R_f,R_f])$ in
the fixed $e$-frame are pairwise disjoint. Applying $\iota$ gives
pairwise disjoint intervals $M_A([-R_f,R_f])$ in $[-R_e^{-1},R_e^{-1}]$.
Since $\det A=1$,
\[
 M_A'(y)=\frac{1}{(\alpha y+\beta)^2},\qquad
 M_A(R_f)-M_A(-R_f)=\frac{2R_f}{\beta^2-\alpha^2R_f^2}
 \ge\frac{2R_f}{\beta^2}.
\]
For fixed $e$, the intervals have total length at most $2/R_e$, so
$\sum_{f,\gamma}' 2R_f/\beta^2\le 2/R_e$. Multiplying by $R_e/2$
gives the row bound.

The reverse turn from $f$ to $e$ corresponds to $\gamma^{-1}$, so
$B_f\gamma^{-1}B_e^{-1}=A^{-1}$. With our sign convention we take
$-A^{-1}$, whose upper right entry is again $\beta$. Thus reversing
the turn preserves $R_eR_f/\beta^2$. Applying the row bound to the
reverse turns with $f$ fixed gives the column bound.
\begin{equation}\label{eq:ideal-arcs}
 a_A=\frac{\sqrt{R_eR_f}}{\beta},\qquad
 \sum_{f,\gamma}' a_A^2\le1,\qquad
 \sum_{e,\gamma}' a_A^2\le1 .
\end{equation}

Each turn from $e$ to $f$ contributes one term to the
entry $\mathcal H_{ef}$ of the matrix of turns in \eqref{eq:turn-matrix}.
For all turns we take $(x,y)$ in the common bidisk $|x|,|y|<e^2$.
Before weighting the two ports, this term is
\begin{equation}\label{eq:turn}
 h_A(z;x,y)=M_A'(y)^z(1+xM_A(y))^{-2z}.
\end{equation}
By the chain rule, multiplying the turn factors $M_A'(y)^z$ and the
crossing factors $a_{i(e)}^z$ along a closed walk representing $\eta^k$ gives
$e^{-zk\ell_\eta}$ at the attracting fixed point of the holonomy.
The integral in \eqref{eq:kernel-matrix} converts $(1+xM_A(y))^{-2z}$
into the Cauchy kernel in \eqref{eq:kernel-turn}.

We take $M_A'(y)^z=(\alpha y+\beta)^{-2z}$, with both logarithms in
\eqref{eq:turn} real for real $x,y$. Since $R_e,R_f\ge e^2$, we have
$|x|<R_e$ and $|y|<R_f$ throughout this bidisk. Thus \eqref{eq:turn-disk} gives
\begin{equation}\label{eq:turn-bidisk}
 \abs{\frac{\alpha y}{\beta}}\le\frac{|y|}{R_f}<1,\qquad
 |xM_A(y)|\le\frac{|x|}{R_e}<1 .
\end{equation}
By \eqref{eq:turn-map}, the product
\[
 (\alpha y+\beta)(1+xM_A(y))=\beta+\alpha y-dx-cxy
\]
is unchanged under $(A,x,y)\mapsto(-A^{-1},y,x)$. Hence
$h_{-A^{-1}}(z;y,x)=h_A(z;x,y)$, first for real arguments and
then by holomorphy.

To bound the matrix of turns, fix $b_e\ge1$ at each port and
$r\le\rho\le1$, where $r=M^{3/8}/L$ as in \eqref{eq:contourscales}.
Each turn in a chamber of positive rank counts as one visit.
We give it weight $\rho$, split equally between its two ports.
For a port $e$ of band $i$ in chamber $v$ set
\begin{equation}\label{eq:port-weight}
 \omega(e)=\frac{e^{\frac12 w_i}}{b_e}
 \begin{cases}
  1 & \rk\Gamma_v=0,\\
  \sqrt\rho & \rk\Gamma_v>0 .
 \end{cases}
\end{equation}
Set $\mathcal H_{ef}=0$ if $v(e)\ne v(f)$.
For two ports $e,f$ of $v$ and $\Re z>1$ set
\begin{equation}\label{eq:turn-matrix}
 \mathcal H_{ef}(z;x,y)
 =\omega(e)\omega(f)\sum_{\gamma\in\Gamma_v}'h_A(z;x,y),
 \qquad A=B_e\gamma B_f^{-1}.
\end{equation}

In a closed walk each crossing of band $i$ uses both ports $e,\bar e$.
Dividing by the product of the weights in \eqref{eq:turn-matrix} gives
$e^{-w_i}b_e b_{\bar e}$ per crossing and $\rho^{-1}$ per visit
to a chamber of positive rank (see \eqref{eq:walk-weights} in the proof
of Lemma~\ref{lem:walk-contribution}).
We choose $b_e$ in \eqref{eq:fixedlayers} and $\rho$ in \eqref{eq:visit-parameters}.

In the matrix we take $x=x_e$ and $y=y_f$ independently, even for $e=f$.
For $|x|,|y|\le4$, \eqref{eq:turn-bidisk} gives $|\alpha y/\beta|,|xM_A(y)|\le4e^{-2}$.
Factoring out $\beta$ in \eqref{eq:turn} gives
$|h_A(z;x,y)|\le C_Q\beta^{-2u}$ for $u=\Re z>\tfrac12$ and $|z|\le2\Omega$.
Here $\Omega=\Omega_Q$ is the truncation height in \eqref{eq:omegacut}.
By \eqref{eq:port-frame} and \eqref{eq:port-weight},
$\omega(e)\omega(f)\le e^2\sqrt{R_eR_f}$. Using \eqref{eq:ideal-arcs}, we obtain
\begin{equation}\label{eq:turn-size}
 \omega(e)\omega(f)|h_A(z;x,y)|
 \le C_Q\sqrt{R_eR_f}\,\beta^{-2u}
 = C_Q(R_eR_f)^{\frac12-u}a_A^{2u}\le C_Q a_A^{2u}.
\end{equation}
For $u\ge1$ use $a_A^{2u}\le a_A^2$ in \eqref{eq:turn-size}.
By \eqref{eq:ideal-arcs} both absolute row and column sums
in \eqref{eq:turn-matrix} are then at most $C_Q$.
By Schur's test the $\ell^2$ operator norm is at most $C_Q$ on
$\Gamma_\Omega=\{3+i\omega:|\omega|\le\Omega\}$.
On each compact subset $K$ of $u>\tfrac12$, $|x|,|y|<e^2$,
\eqref{eq:turn-bidisk} gives
$\max\{|\alpha y/\beta|,|xM_A(y)|\}\le c_K<1$.
Thus \eqref{eq:turn-size} holds with $C_K$ in place of $C_Q$.
For $u>1$, \eqref{eq:ideal-arcs} then gives normal convergence in \eqref{eq:turn-matrix}.

\subsection{A contour integral for the length sum}

For $N>0$ we express \eqref{eq:crossing-sum} as a contour integral of
a trace. To compose successive turns, we first recover the Cauchy kernel
$1/(\lambda-a_{i(e)}M_A(y))$ from the factor $(1+xM_A(y))^{-2z}$
in \eqref{eq:turn} by one integration.
For $\Re\mu>0$ and a scalar or matrix function $f$ holomorphic near
$[0,1]$, integration by parts gives
\begin{equation}\label{eq:crossing-J}
 \mathcal J_\mu f:=\mu\int_0^1 t^{\mu-1}f(t)\dd t
 =f(1)-\int_0^1 t^\mu f'(t)\dd t .
\end{equation}
The right side extends $\mathcal J_\mu$ holomorphically to $\Re\mu>-1$.
If $f$ is holomorphic on the closed unit neighborhood of $[0,1]$,
Cauchy's estimate on the unit circle about each $t\in[0,1]$ gives,
for $\Re\mu\ge-\tfrac12$,
\begin{equation}\label{eq:crossing-J-bound}
 \norm{\mathcal J_\mu f}
 \le\norm{f(1)}+\int_0^1t^{-\frac12}\dd t\sup_{[0,1]}\norm{f'}
 \le 3\sup_{\operatorname{dist}(s,[0,1])\le1}\norm{f(s)} .
\end{equation}
For constant $f$ take $\mathcal J_\mu f=f$ for all $\mu$.

To prescribe the crossing numbers separately, assign a variable $Y_i$,
$|Y_i|\le1$, to each band $i$.
For $i\in I$ let $a_i$, initially $e^{-X_i}$, vary independently in
$|a_i|\le2$. Keep $a_i=1$ on stationary cuts. All crossings of band $i$ use
the same $Y_i$ and $a_i$ in either direction. Write
$\mathbf Y=(Y_i)_i$ and $\mathbf a=(a_i)_{i\in I}$.
Keep $b_e$ and $\rho$ fixed as in \eqref{eq:port-weight}.
For $|\lambda|=|\nu|=1$ a crossing of $e$ followed by a turn from
$\bar e$ to $f$ gives the entry
\begin{equation}\label{eq:kernel-matrix}
 K(\lambda,\nu)_{ef}=\frac{Y_{i(e)}}{\lambda}\,
 \mathcal J_{2z-1}\bracket{t\mapsto
   \mathcal H_{\bar e f}\paren{z;-\frac{(1-t)a_{i(e)}}{\lambda},\nu}} .
\end{equation}
For $\Re z>1$ substitute \eqref{eq:turn-matrix} into \eqref{eq:kernel-matrix}.
Normal convergence allows termwise integration. Each turn $A=B_{\bar e}\gamma B_f^{-1}$
contributes
\begin{equation}\label{eq:kernel-turn}
 Y_{i(e)}\omega(\bar e)\omega(f)
 \frac{M_A'(\nu)^z}{\lambda-a_{i(e)}M_A(\nu)} .
\end{equation}
Indeed, put $\zeta=a_{i(e)}M_A(\nu)/\lambda$. By \eqref{eq:turn-disk}, $|\zeta|\le2e^{-2}<1$.
For the second factor in \eqref{eq:turn}, \eqref{eq:crossing-J} gives
\[
 \mathcal J_{2z-1}\bracket{t\mapsto(1-(1-t)\zeta)^{-2z}}
 =\frac{1}{1-\zeta}\left[\left(\frac{t}{1-(1-t)\zeta}\right)^{2z-1}\right]_0^1
 =\frac{1}{1-\zeta}.
\]

For $N>0$ take $\lambda_{N+1}=\lambda_1$ and write $K_j=K(\lambda_j,\lambda_{j+1})$. Set
\begin{equation}\label{eq:trace-coefficient}
 \Psi_{\mathbf n}(z,\mathbf a)
 =[\mathbf Y^{\mathbf n}]\frac{1}{(2\pi i)^N}
 \oint_{|\lambda_1|=\cdots=|\lambda_N|=1}
   \Tr(K_1\cdots K_N)\,\dd\lambda_1\cdots\dd\lambda_N
\end{equation}
with positively oriented circles. The trace over the ports is
\[
 \Tr(K_1\cdots K_N)
 =\sum_{e_1,\ldots,e_N}(K_1)_{e_1e_2}\cdots(K_N)_{e_Ne_1}.
\]
The last step returns to $e_1$, and $[\mathbf Y^{\mathbf n}]$ selects
the closed walks with crossing numbers $\mathbf n$.

Suppose $u>\tfrac{1}{2}$
and \eqref{eq:turn-matrix} is holomorphic for $|x_e|,|y_f|\le4$
with operator norm at most $B$. Then $\Psi_{\mathbf n}$ is holomorphic
in $\mathbf a$ and
\begin{equation}\label{eq:walk-coefficient}
 \sup_{|a_i|\le2}|\Psi_{\mathbf n}(z,\mathbf a)|
                  \le 6m(3B)^N .
\end{equation}
For $\operatorname{dist}(t,[0,1])\le1$ we have $|1-t|\le2$,
so $|x_{\bar e}|=|(1-t)a_{i(e)}/\lambda|\le4$ and $|y_f|=|\nu|=1$.
Permuting rows preserves the norm and $|Y_{i(e)}/\lambda|\le1$.
Applying \eqref{eq:crossing-J-bound} with $\mu=2z-1$ to the
whole matrix in \eqref{eq:kernel-matrix} gives
$\norm{K_j}\le3B$. Thus $|\Tr(K_1\cdots K_N)|\le6m(3B)^N$ since there
are at most $6m$ ports.
Using this bound in \eqref{eq:trace-coefficient} and applying Cauchy's
coefficient formula on $|Y_i|=1$ gives \eqref{eq:walk-coefficient}.

We now integrate in the shear increments as in \eqref{eq:initial-T}.
For $N>0$, $\Re\boldsymbol\xi<0$ and $\Re z=3$, set
\begin{subequations}
\begin{equation}\label{eq:crossing-integral}
 \mathcal G_{\mathbf n}(\boldsymbol\xi,z)
 =\int_{\R_+^I} e^{\boldsymbol\theta_I\cdot\mathbf X_I}
 F_{\mathbf n}(z,\mathbf X)\dd\mathbf X_I .
\end{equation}
If cut $i$ joins $\beta_f$ and $\beta_{f'}$, then $2\theta_i=\xi_f+\xi_{f'}$
by \eqref{eq:shear-weight}. Thus for fixed $(S_0,I)$ the terms with
counts $\mathbf n$ in \eqref{eq:f} contribute
\[
 E_{\boldsymbol\xi}(\mathbf x^0)\big(
 \mathcal G_{\mathbf n}(\boldsymbol\xi,z)
 -\mathcal G_{\mathbf n}(\boldsymbol\xi,3)\big)
\]
to \eqref{eq:G} after integration in $\mathbf X_I$.
The term at $3$ integrates to zero by \eqref{eq:sub}. Thus before
imposing the two restrictions in \eqref{eq:record-expansion}, the contribution
to the inner integral in \eqref{eq:initial-T} is
\[
 \frac{E_{\boldsymbol\xi}(\mathbf x^0)}{2\pi i}
 \int_{\Gamma_\infty} M_g\paren{z-\frac12}
 \mathcal G_{\mathbf n}(\boldsymbol\xi,z)\,\dd z .
\]
The bound \eqref{eq:positive-length} in the proof of
Proposition~\ref{prop:crossings}(\ref{it:crossings-euler}) and
\eqref{eq:omegacut} justify interchanging the integrals in \eqref{eq:crossing-euler}.

To remove the weights in \eqref{eq:port-weight}, write
$b_{i,-},b_{i,+}$ for the two $b_e$ of band $i$ and set
\begin{equation}\label{eq:port-product}
 \mathbf b=(b_{i,-}b_{i,+})_{i\in \mathcal E},\qquad
 \mathbf b^{\mathbf n}=\prod_{i\in \mathcal E}(b_{i,-}b_{i,+})^{n_i}.
\end{equation}
\end{subequations}

\begin{prop}\label{prop:crossings}
Let $N=|\mathbf n|>0$. If no $\eta^k$ has crossing numbers
$\mathbf n$, then $\Psi_{\mathbf n}=0$. Otherwise the following hold.
\renewcommand{\theenumi}{\roman{enumi}}
\renewcommand{\labelenumi}{\textup{(\theenumi)}}
\setlength{\leftmargini}{2.5em}
\begin{enumerate}
\item\label{it:crossings-trace}
Each $\eta^k$ in \eqref{eq:crossing-sum} makes $q$ visits to chambers
of positive rank, with $2q=\sum_{e:\,\rk\Gamma_{v(e)}>0} n_{i(e)}$.
The sum counts both ports of a loop in such a chamber. We have
\begin{equation}\label{eq:crossing-length}
             k\ell_\eta(S_{\mathbf X})
             \ge\mathbf n\cdot(\mathbf X+2\mathbf w)-4N\ge4N .
\end{equation}
For $\Re z>1$ and $a_i=e^{-X_i}$ we have
\begin{equation}\label{eq:fixed-crossings}
 F_{\mathbf n}(z,\mathbf X)
 =\frac{\mathbf b^{\mathbf n}}{N\rho^q}
   e^{-\mathbf n\cdot(\mathbf w+z\mathbf X)}\Psi_{\mathbf n}(z,\mathbf a).
\end{equation}
\item\label{it:crossings-euler}
On $\Gamma_\infty=\{\Re z=3\}$ the integral \eqref{eq:crossing-integral}
converges absolutely for $\Re\boldsymbol\xi<0$ and extends holomorphically to
$\Re\boldsymbol\xi<\tfrac54$, $\theta_i\ne0$ for $i\in Z=\{i\in I:n_i=0\}$.
Uniformly in $\Im z$,
\begin{equation}\label{eq:euler-positive}
 \abs{\mathcal G_{\mathbf n}(\boldsymbol\xi,z)}
 \le\frac{6m C_Q^N}{N\rho^q}\,\mathbf b^{\mathbf n}e^{-\mathbf n\cdot\mathbf w}
   \prod_{i\in Z}\frac1{|\theta_i|}.
\end{equation}

\item\label{it:crossings-contour}
Suppose that \eqref{eq:turn-matrix} extends holomorphically
to a neighborhood of $\Gamma_\Omega$ and the two closed rectangles
of Figure~\ref{fig:contour}, jointly in $z$ and the independent
variables $|x_e|,|y_f|\le4$, with operator norm at most $B\ge1$ on
these sets. Then for $\boldsymbol\xi$ on \eqref{eq:circle},
$\mathcal G_{\mathbf n}$ continues holomorphically in $z$ to a neighborhood
of both closed rectangles. On $\Gamma_\Omega$ with $\boldsymbol\xi$
as in \textup{(\ref{it:crossings-euler})}, and on either rectangle with
$\boldsymbol\xi$ on \eqref{eq:circle}, we have
\begin{equation}\label{eq:integrated-crossings}
 |\mathcal G_{\mathbf n}(\boldsymbol\xi,z)|
 \le C_Q^m(C_QB)^N\rho^{-q}\mathbf b^{\mathbf n}e^{-\mathbf n\cdot\mathbf w}
   \prod_{i\in I}\frac{1}{|n_i z-\theta_i|}.
\end{equation}
\end{enumerate}
\end{prop}

To prove \eqref{eq:crossing-length} and \eqref{eq:fixed-crossings}, fix
a walk in Lemma~\ref{lem:chamber-classes} representing $\eta^k$
with crossing numbers $\mathbf n$ and $N>0$. Take $a_i=e^{-X_i}$,
$i_j=i(e_j)$ and $v_j=v(e_j)$. Substituting \eqref{eq:band-dilation}
into \eqref{eq:crossing-turn} gives the $j$-th step in the port frames,
$\varphi_j(y)=a_{i_j}M_{A_j}(y)$.

\begin{lem}\label{lem:walk-multiplier}
The map $\varphi=\varphi_1\circ\cdots\circ\varphi_N$ has a unique fixed
point $p_1$ in the closed unit disk. We have $p_1\in(-1,1)$ and
\[
 0<\varphi'(p_1)=e^{-k\ell_\eta(S_{\mathbf X})}
 \le e^{4N-\mathbf n\cdot(\mathbf X+2\mathbf w)} .
\]
\end{lem}
\begin{proof}
The columns below give the $j$-th holonomy factor on $S_{\mathbf X}$,
in the frames of the lifted chambers of $S_0$ and in the port frames.
\[
\begin{tikzpicture}[baseline=(current bounding box.center),inner sep=2pt]
 \node (a) at (0,0) {$\HH^2$};
 \node (b) at (3.5,0) {$\HH^2$};
 \node (c) at (7,0) {$\HH^2$};
 \node (d) at (0,-1.45) {$\HH^2$};
 \node (e) at (3.5,-1.45) {$\HH^2$};
 \node (f) at (7,-1.45) {$\HH^2$};
 \draw[->] (a) -- node[above] {$D_{\widetilde v_{j+1}}^{-1}$} (b);
 \draw[->] (b) -- node[above] {$B_{e_{j+1}}$} (c);
 \draw[->] (a) -- node[left] {$\tau_{\mathbf X}(g_{e_j}\gamma_j)$} (d);
 \draw[->] (b) -- node[right] {$H_{e_j}\gamma_j$} (e);
 \draw[->] (c) -- node[right] {$\varphi_j$} (f);
 \draw[->] (d) -- node[below] {$D_{\widetilde v_j}^{-1}$} (e);
 \draw[->] (e) -- node[below] {$B_{e_j}$} (f);
\end{tikzpicture}
\]
Compose the diagrams from $j=N$ down to $j=1$. By \eqref{eq:walk-holonomy},
$\varphi$ is conjugate to the holonomy of $\eta^k$. Since $e_{N+1}=e_1$,
rescaling gives
\[
 \psi_j(y):=\frac{\varphi_j(R_{e_{j+1}}y)}{R_{e_j}},\qquad
 (\psi_1\circ\cdots\circ\psi_N)(y)=\frac{\varphi(R_{e_1}y)}{R_{e_1}}.
\]
By \eqref{eq:turn-disk} and $R_{\bar e_j}=R_{e_j}$,
\[
 |\varphi_j(y)|<\frac{a_{i_j}}{R_{e_j}}\le e^{-2}
 \quad(|y|\le R_{e_{j+1}}),\qquad
 |\psi_j(y)|<\frac{a_{i_j}}{R_{e_j}^2}=:r_j\quad(|y|\le1).
\]
Here $-\log r_j=X_{i_j}+2w_{i_j}-4$ is the band width in Figure~\ref{fig:frames}.
Applying Schwarz--Pick to $\frac1{r_j}\psi_j$ gives
\[
 \frac{(1-|y|^2)|\psi_j'(y)|}{1-|\psi_j(y)|^2}
 \le\frac{r_j^2-|\psi_j(y)|^2}{r_j(1-|\psi_j(y)|^2)}
 \le r_j\qquad(|y|<1).
\]
Thus $\psi_1\circ\cdots\circ\psi_N$ is a contraction with constant
$\prod_j r_j<1$ in the complete hyperbolic metric on the unit disk.
Rescaling back gives a unique fixed point $p_1$ of $\varphi$ in $|y|<R_{e_1}$.
By the bound for $\varphi_1$, $|p_1|<e^{-2}$. Since $\varphi$ has real
coefficients, uniqueness gives $p_1=\overline{p_1}\in(-1,1)$.

At its fixed point $\frac{p_1}{R_{e_1}}$ the composition has hyperbolic
derivative $|\varphi'(p_1)|$. By \eqref{eq:turn-map}, $\varphi_j'>0$ on
$(-1,1)$. Hence
\[
 0<\varphi'(p_1)\le\prod_{j=1}^N r_j
 =e^{4N-\mathbf n\cdot(\mathbf X+2\mathbf w)}<1 .
\]
Sending the attracting point $p_1$ and
the repelling point to $0,\infty$ conjugates $\varphi$ to
$y\mapsto e^{-k\ell_\eta}y$. Thus $\varphi'(p_1)=e^{-k\ell_\eta}$.
\end{proof}

\begin{lem}\label{lem:walk-contribution}
If the walk makes $q$ visits to chambers of positive rank, its contribution
to \eqref{eq:trace-coefficient} for $\Re z>1$ is
\[
 \frac{\rho^q e^{\mathbf n\cdot(\mathbf w+z\mathbf X)}}{\mathbf b^{\mathbf n}}
 \frac{e^{-zk\ell_\eta}}{1-e^{-k\ell_\eta}} .
\]
\end{lem}
\begin{proof}
Write $C_\phi(\lambda,\nu)=\phi'(\nu)^z/(\lambda-\phi(\nu))$.
Substituting $M_{A_j}'=e^{X_{i_j}}\varphi_j'$ into \eqref{eq:kernel-turn}
gives the contribution of the $j$-th turn,
\begin{equation}\label{eq:walk-step}
 Y_{i_j}\omega(\bar e_j)\omega(e_{j+1})e^{zX_{i_j}}
 C_{\varphi_j}(\lambda_j,\lambda_{j+1}).
\end{equation}
Since each $\varphi_j$ maps the closed unit disk into its interior,
Cauchy's formula gives for successive factors
\[
 \frac{1}{2\pi i}\oint_{|\nu|=1}
 C_\phi(\lambda,\nu)C_\psi(\nu,\zeta)\dd\nu
 =C_\phi(\lambda,\psi(\zeta))\psi'(\zeta)^z
 =C_{\phi\circ\psi}(\lambda,\zeta).
\]
With logarithms real on $(-1,1)$, the second equality follows there
by the chain rule and then throughout the disk by holomorphy.
Insert \eqref{eq:walk-step} in \eqref{eq:trace-coefficient}.
Composing the $C_{\varphi_j}$ in order integrates out
$\lambda_2,\ldots,\lambda_N$. By Lemma~\ref{lem:walk-multiplier}
the only pole in the disk is simple and lies at $p_1$. Thus
\begin{equation}\label{eq:walk-residue}
 \frac{1}{2\pi i}\oint_{|\lambda|=1}
      \frac{\varphi'(\lambda)^z}{\lambda-\varphi(\lambda)}\dd\lambda
 =\frac{\varphi'(p_1)^z}{1-\varphi'(p_1)}
 =\frac{e^{-zk\ell_\eta}}{1-e^{-k\ell_\eta}} .
\end{equation}
This is the fixed point factor in Weich's expansion~\cite[(3.8)]{weich}
with weight $(\varphi')^z$. For $N=1$ the walk uses a loop and
\eqref{eq:walk-residue} applies directly.

Substitute \eqref{eq:port-weight} into the product of the weights in
\eqref{eq:walk-step}. Each visit to a chamber of positive rank gives
two factors $\sqrt\rho$. Thus by \eqref{eq:port-product},
\begin{equation}\label{eq:walk-weights}
 \prod_{j=1}^N\omega(\bar e_j)\omega(e_{j+1})
 =\prod_{j=1}^N\omega(\bar e_j)\omega(e_j)
 =\rho^q\frac{e^{\mathbf n\cdot\mathbf w}}{\mathbf b^{\mathbf n}} .
\end{equation}
Use \eqref{eq:walk-residue}, \eqref{eq:walk-weights} and
$\prod_jY_{i_j}e^{zX_{i_j}}=\mathbf Y^{\mathbf n}e^{z\mathbf n\cdot\mathbf X}$
in \eqref{eq:trace-coefficient} to complete the proof.
\end{proof}

\begin{proof}[Proof of Proposition~\ref{prop:crossings}]
The trace in \eqref{eq:trace-coefficient} runs over the walks of
Lemma~\ref{lem:chamber-classes}. For fixed ports the turns are independent.
A turn between different chambers or a return at the same port of a disk
gives a zero entry, even after continuation. Thus $\Psi_{\mathbf n}=0$
if no walk has crossing numbers $\mathbf n$.

For~(\ref{it:crossings-trace}), each visit uses two ports, counted with
multiplicity, and each crossing uses both ports of its band. This gives
the formula for $2q$. Taking negative logarithms in
Lemma~\ref{lem:walk-multiplier} and using $w_i\ge4$ gives
\eqref{eq:crossing-length} also for iterates of boundary geodesics.

Expand \eqref{eq:trace-coefficient} by \eqref{eq:kernel-turn}.
On compact subsets $D$ of $\Re z>1$, use \eqref{eq:turn-size} at
$(x,y)=(0,\nu)$ with $C_D$ in place of $C_Q$.
Since $|\lambda-a_{i(e)}M_A(\nu)|\ge1-2e^{-2}$ by \eqref{eq:turn-disk},
each term \eqref{eq:kernel-turn} is bounded by $C'_D a_A^{2\Re z}\le C'_D a_A^2$.
By the row bound in \eqref{eq:ideal-arcs}, the absolute sum in the
trace is at most $6m(C'_D)^N$ uniformly on the circles, so we may
integrate term by term. By Lemma~\ref{lem:chamber-classes} each $\eta^k$
occurs $N/k$ times. Summing the contributions of Lemma~\ref{lem:walk-contribution}
in \eqref{eq:trace-coefficient} gives
\[
 \Psi_{\mathbf n}(z,\mathbf a)
 =\frac{\rho^q e^{\mathbf n\cdot(\mathbf w+z\mathbf X)}}{\mathbf b^{\mathbf n}}
 \sum_{\substack{\eta\in\mathcal P(S_{\mathbf X}),\,k\ge1\\
                 \mathbf n(\eta^k)=\mathbf n}}
 \frac{N}{k}\frac{e^{-zk\ell_\eta}}{1-e^{-k\ell_\eta}} .
\]
By \eqref{eq:crossing-sum} the sum is $N F_{\mathbf n}(z,\mathbf X)$.
Solving for $F_{\mathbf n}$ gives \eqref{eq:fixed-crossings}.

For~(\ref{it:crossings-euler}), used on the tails of \eqref{eq:crossing-euler},
we need only the matrix bound at $z=3$. By \eqref{eq:turn-size} and
\eqref{eq:ideal-arcs} the norm there is at most $C_Q$.
Take absolute values in \eqref{eq:crossing-sum} on $\Gamma_\infty$
and use \eqref{eq:walk-coefficient} with $B=C_Q$ in
\eqref{eq:fixed-crossings} at $z=3$ to get
\begin{equation}\label{eq:positive-length}
 |F_{\mathbf n}(3+it,\mathbf X)|
 \le F_{\mathbf n}(3,\mathbf X)
 \le\frac{6m C_Q^N}{N\rho^q}\,\mathbf b^{\mathbf n}
      e^{-\mathbf n\cdot(\mathbf w+3\mathbf X)}.
\end{equation}
Using the bound for $F_{\mathbf n}$ in \eqref{eq:positive-length},
we get absolute convergence in \eqref{eq:crossing-integral} for
$\Re\boldsymbol\xi<0$ since
$3n_i-\Re\theta_i>0$ for every $i\in I$.

For $i\in Z$ we have $n_i=0$, so we may set $Y_i=0$ in
\eqref{eq:trace-coefficient}. Every row of \eqref{eq:kernel-matrix}
containing $a_i$ then vanishes. Thus $\Psi_{\mathbf n}$ is
independent of $a_i$ and \eqref{eq:fixed-crossings} makes
$F_{\mathbf n}$ independent of $X_i$. Integrating first in
$\mathbf X_Z$ in \eqref{eq:crossing-integral} gives
\begin{equation}\label{eq:zero-increments}
 \mathcal G_{\mathbf n}(\boldsymbol\xi,z)
 =\prod_{i\in Z}\paren{-\frac1{\theta_i}}
   \int_{\R_+^{I\setminus Z}} F_{\mathbf n}(z,\mathbf X)
       e^{\boldsymbol\theta_{I\setminus Z}\cdot\mathbf X_{I\setminus Z}}
       \dd\mathbf X_{I\setminus Z} .
\end{equation}
Here we may set $\mathbf X_Z=\mathbf 0$. For $Z=I$ the integral is just
$F_{\mathbf n}(z,\mathbf 0)$. For $\Re\boldsymbol\xi<\tfrac54$,
use \eqref{eq:positive-length} in \eqref{eq:zero-increments}. Each
$i\in I\setminus Z$ gives a factor $(3n_i-\Re\theta_i)^{-1}\le1$.
This gives locally uniform convergence and proves \eqref{eq:euler-positive}.

For~(\ref{it:crossings-contour}), set $\mu_i=n_i z-\theta_i$ and write
$\mathcal J_{\mu_i}^{(a_i)}$ for the operator in \eqref{eq:crossing-J}
acting in the variable $a_i=e^{-X_i}$. For $z\in\Gamma_\Omega$ and
$\Re\boldsymbol\xi<0$, substitute \eqref{eq:fixed-crossings} into
\eqref{eq:crossing-integral} and change variables from $X_i$ to $a_i$.
This gives
\begin{equation}\label{eq:integral-operators}
\begin{aligned}
 \frac{N\rho^q e^{\mathbf n\cdot\mathbf w}}{\mathbf b^{\mathbf n}}
          \mathcal G_{\mathbf n}(\boldsymbol\xi,z)
 &=\int_{[0,1]^I}\Psi_{\mathbf n}(z,\mathbf a)
               \prod_{i\in I}a_i^{\mu_i-1}\dd a_i\\
 &=\left(\prod_{i\in I}\frac{\mathcal J_{\mu_i}^{(a_i)}}{\mu_i}\right)
              \Psi_{\mathbf n}(z,\mathbf a).
\end{aligned}
\end{equation}
For $i\in Z$, $\mathcal J_{\mu_i}$ fixes constants, leaving
$1/\mu_i=-1/\theta_i$. On $\Gamma_\Omega$ with $\boldsymbol\xi$ as
in~(\ref{it:crossings-euler}), $\Re\mu_i>0$ for $i\in I\setminus Z$,
so \eqref{eq:integral-operators} agrees with \eqref{eq:zero-increments}.

Now take $\boldsymbol\xi$ on \eqref{eq:circle} and $z$ in either
closed rectangle. For $n_i>0$, \eqref{eq:theta} gives
\[
 \Re\mu_i\ge\Re z-\Re\theta_i\ge\frac12+10r-\paren{1+\frac r2}>-\frac12,
 \quad |\Im\mu_i|\ge|\Im z|-|\Im\theta_i|\ge5r-\frac r2>0 .
\]
For $i\in Z$ we have $\mu_i=-\theta_i\ne0$ and
$\mathcal J_{\mu_i}^{(a_i)}\Psi_{\mathbf n}=\Psi_{\mathbf n}$
for all $\mu_i$ by independence of $a_i$.
By the hypothesis on \eqref{eq:turn-matrix}, $\Psi_{\mathbf n}$
is jointly holomorphic in $z,\mathbf a$ near these sets with $|a_i|\le2$.
Thus \eqref{eq:crossing-J} for $i\in I\setminus Z$ continues
\eqref{eq:integral-operators} in $z$.
The closed unit neighborhood of $[0,1]$ lies in $|a_i|\le2$.
Apply \eqref{eq:crossing-J-bound} for
$i\in I\setminus Z$ and then \eqref{eq:walk-coefficient} to get
\[
 \abs{\left(\prod_{i\in I}\mathcal J_{\mu_i}^{(a_i)}\right)\Psi_{\mathbf n}}
 \le 3^{|I\setminus Z|}\sup_{|a_i|\le2}|\Psi_{\mathbf n}(z,\mathbf a)|
 \le 3^{|I|}\,6m(3B)^N .
\]
Restoring the factors $\mu_i^{-1}=(n_i z-\theta_i)^{-1}$
in \eqref{eq:integral-operators} gives
\[
 |\mathcal G_{\mathbf n}(\boldsymbol\xi,z)|
 \le \frac{3^{|I|}\,6m(3B)^N}{N\rho^q}\,
 \mathbf b^{\mathbf n}e^{-\mathbf n\cdot\mathbf w}
 \prod_{i\in I}\frac{1}{|n_i z-\theta_i|}.
\]
Since $|I|\le3m$ and $N\ge1$, this proves \eqref{eq:integrated-crossings}.
\end{proof}

The multiplicity $N/k$ in Lemma~\ref{lem:chamber-classes} also occurs
in Chaubet's flat supertrace formula~\cite[Proposition~3.7, (3-12)]{chaubet}
for a $k$-th iterate crossing a simple closed geodesic $N$ times.
For disjoint curves Chaubet prescribes the cyclic order of crossings
and alternates crossings with loops in the cut surface
\cite[Theorem~4.9.1, (4.9.2), (4.9.5)]{chaubetthesis}.
Here the lifted cuts have trivial stabilizers, so a single group element
specifies each turn. Weich~\cite[Theorem~1.2]{weich} weights windings
around three funnels in a generalized Selberg zeta function.
For a trivalent spine, Talbott~\cite[Section~3]{talbott} counts crossings
of the dual orthogeodesics with a single variable. In \eqref{eq:trace-coefficient}
the coefficient of $\mathbf Y^{\mathbf n}$ prescribes the count at each cut.


\section{Spectral estimates for the turn matrices}\label{sec:operators}

Fix an initial pair $(S_0,I)$ as in \eqref{eq:initial-family}.
The retained cuts $\mathcal E$ consist of the active cuts $I$ and the stationary
cuts $\mathcal E\setminus I$, chosen among the other cuts with wide collars on $S_0$.
After integrating over $\mathbf X_I$ in \eqref{eq:crossing-integral},
we deform $\Gamma_\Omega$ to $\mathcal C_r$ as in Figure~\ref{fig:contour}.
For this we verify the hypothesis of
Proposition~\ref{prop:crossings}(\ref{it:crossings-contour}) with
$B=C_Q\log(2+m)$. In \eqref{eq:integrated-crossings} of that proposition each crossing
of a stationary cut $i$ contributes $C_QB e^{-w_i}b_{i,-}b_{i,+}$.
The port weights $b_e$ in \eqref{eq:fixedlayers}
and the half-widths $w_i$ are fixed on $S_0$ before we prescribe the crossing
numbers. In \eqref{eq:visit-parameters} we choose $\rho$ to control the factor
$\rho^{-q}$ from the $q$ visits to chambers with $\rk\Gamma_v>0$. The same $B$ must
bound the operator norm of \eqref{eq:turn-matrix} for every choice of
stationary cuts in Proposition~\ref{prop:ports}(\ref{it:ports-matrix}).

We call the connected components obtained by cutting $S_0$ along $I$
the \emph{initial chambers} and those obtained by cutting $S_0$ along
$\mathcal E$ the \emph{final chambers}. For either choice, let $\Gamma_v$ and
$Y_v$ be as in \eqref{eq:chamber-surface}. Since $\Gamma_v\simeq\pi_1(v)$
is free, $\chi(v)=1-\rk\Gamma_v$. Set
\begin{equation}\label{eq:rank}
 k_v=(\rk\Gamma_v-1)_+,\qquad K(\mathcal E)=\sum_v k_v.
\end{equation}
The sum runs over the chambers for $\mathcal E$, so $K(I)$ uses the initial chambers.
We have $k_v=0$ precisely for disks and annuli.

Fix $\delta>0$ so small that $\tfrac52(1-3\delta)>\tfrac94$.
This allows a choice of $\kappa<\tfrac52$ in \eqref{eq:visit-exponent}.
Choose $C_*$ with $\delta C_*>3$ and then $B_0>2C_*$.
Recall $\Phi,U$ from \eqref{eq:shear-cutoff} and $M,r,\Lambda$ from
\eqref{eq:contourscales}. For the stationary cuts set
\begin{equation}\label{eq:marking-scales}
 W=C_*\log\Lambda .
\end{equation}
Since $M\le2R\ll L^{8/3}$ by \eqref{eq:cutoff-R} and \eqref{eq:contourscales},
we have $\Lambda\ll\Phi$ and $4<W<U-4$ for large $L$.

We choose a single system $\mathcal E_0$ on $S_0$ and allow
$I\subseteq\mathcal E\subseteq\mathcal E_0$. By \eqref{eq:inactive} in
Lemma~\ref{lem:admissible}(\ref{it:admissible-widths}), every cut in
an admissible extension of $I$ has $w_i\ge U-4$. We include all
these cuts in $\mathcal E_0$ so that the crossing numbers in
\eqref{eq:original-record} suffice to test whether $I=\Act_{S_0}(\eta^k)$.

\begin{prop}\label{prop:ports}
For all sufficiently large $g$ and every initial pair $(S_0,I)$
as in \eqref{eq:initial-family}, the following hold.
\renewcommand{\theenumi}{\roman{enumi}}
\renewcommand{\labelenumi}{\textup{(\theenumi)}}
\setlength{\leftmargini}{2.5em}
\begin{enumerate}
\item\label{it:ports-weights}
We can choose a system $\mathcal E_0$ of cuts and weights $b_e\ge1$
at its ports, measurably in $(S_0,I)$, such that
\[
 I\subseteq\{i:w_i\ge U-4\}\subseteq\mathcal E_0\subseteq\{i:w_i\ge W\},
 \qquad b_e\le e^{\delta w_{i(e)}}\quad(i(e)\in\mathcal E_0\setminus I).
\]
With $E_{\rm omit}=\sum_{i\notin\mathcal E_0,\,w_i\ge W}w_i$, we have
\begin{equation}\label{eq:layer-price}
 E_{\rm omit}+\sum_{e:\,i(e)\in I}2\log b_e
 \ll m\log\Lambda+K(I)\Phi\Lambda^{-4}.
\end{equation}
If $K(I)=0$, then $\mathcal E_0=\{i:w_i\ge W\}$ and $b_e=1$ at every port of $\mathcal E_0$.

\item\label{it:ports-matrix}
Let $I\subseteq\mathcal E\subseteq\mathcal E_0$.
Keep the port weights $b_e$ from \textup{(\ref{it:ports-weights})} and form
$\omega(e)$ in \eqref{eq:port-weight} using $\rk\Gamma_{v(e)}$ for this $\mathcal E$.
With $\mathcal L=\mathcal L(S_0)=1+\log^-\sys(S_0)$ as in \eqref{eq:sys-log}, take
\[
 \rho=r\quad\text{if }K(\mathcal E)>0,\qquad
 r\le\rho\le\max\braces{r,\frac{1}{1+\mathcal L}}\quad\text{if }K(\mathcal E)=0 .
\]
Then the matrix \eqref{eq:turn-matrix} extends holomorphically
to a neighborhood of $\Gamma_\Omega$ and the two closed rectangles
of Figure~\ref{fig:contour}, jointly in $z$ and the independent
variables $\abs{x_e},\abs{y_f}\le4$. On these sets
\[
 \norm{(\mathcal H_{ef}(z;x_e,y_f))_{e,f}}_{\ell^2\to\ell^2}
 \le C_Q\log(2+m)
\]
uniformly in $S_0,I,\mathcal E$ and $\rho$.
\end{enumerate}
\end{prop}

Lemmas~\ref{lem:disk-block} and~\ref{lem:annulus-block} estimate the
blocks of \eqref{eq:turn-matrix} for disks and annuli, respectively.
For $k_v>0$ we use a \emph{cutoff layer} at each port $e$.
The two strips based at the ends of a half-collar contain the band
by Lemma~\ref{lem:normal-strips}. The layer has width one and starts
at distance $T_e$ from the side $L_e$ towards the interior of the band.
In \rs{further-cuts} we choose $T_e$ and $b_e$ by \eqref{eq:fixedlayers}
once for all $\mathcal E$ and prove Proposition~\ref{prop:ports}(\ref{it:ports-weights}).

For a final chamber $v$ with $k_v>0$, write $X=Y_v$ and let
$\mathcal A\subset X$ be the union of its cutoff layers.
Let $P$ be the orthogonal projection onto $L^2(\mathcal A)\subset L^2(X)$
and $R_X(z)$ the resolvent. Thus
\[
 Pf=\1_{\mathcal A}f,\qquad R_X(z)=(\Delta_X-z(1-z))^{-1}.
\]
Lemma~\ref{lem:layer-location} places the layers in the regions
\eqref{eq:layer-regions} where Lemma~\ref{lem:model-window} applies.
This gives the resolvent bound \eqref{eq:resP} in
Lemma~\ref{lem:layer-resolvent}. By \eqref{eq:layerestimate} in
Lemma~\ref{lem:weighted-sources}, each source operator contributes a
factor $\sqrt\rho=\sqrt r$ from \eqref{eq:port-weight}. Thus
\eqref{eq:sourceidentity} in Lemma~\ref{lem:turn-resolvent} gives
\[
 \norm{(\mathcal H_{ef})_{e,f\in v}}
 \le C_Q\sqrt r\,\norm{P R_X(z)P}\,\sqrt r
 \le C'_Q\sqrt r\,\frac1r\,\sqrt r=C'_Q .
\]

\subsection{Disks and annuli}\label{sec:elementary}

Let $\mathcal E$ and $\rho$ be as in Proposition~\ref{prop:ports}(\ref{it:ports-matrix})
and let $v$ be a disk or an annulus. We bound the block of
\eqref{eq:turn-matrix} at $v$ using the ideal arcs of the lifted ports.
Set $u=\Re z$. On the sets of Proposition~\ref{prop:ports}(\ref{it:ports-matrix}),
\eqref{eq:turn} and \eqref{eq:turn-bidisk} give $\abs{h_A(z;x,y)}\le C_Q\beta^{-2u}$.
In an annulus each weight in \eqref{eq:port-weight} contains $\sqrt\rho$.
Use $e^{w_{i(e)}/2}=e\sqrt{R_e}$ from \eqref{eq:port-frame} in
\eqref{eq:port-weight} and substitute $\beta=\sqrt{R_eR_f}/a_A$
from \eqref{eq:ideal-arcs} to get
\begin{equation}\label{eq:elementary-turn}
 \omega(e)\omega(f)\abs{h_A(z;x,y)}
 \le C_Q
 \begin{cases}
 a_A & \text{in a disk},\\
 \rho\,a_A^{2u} & \text{in an annulus}.
 \end{cases}
\end{equation}
Here $u>\tfrac12$, $R_e,R_f\ge e^2$ and $a_A\le1$, so
$(R_eR_f)^{1/2-u}\le1$ and $a_A^{2u}\le a_A$.
We keep the exponent $2u$ for the distant translates.

\step{The ideal arcs}
Fix a lift of $v$. By \eqref{eq:port-arcs} the outward ideal arcs
$\gamma\mathcal I_e$ of the lifted ports are pairwise disjoint
and miss the limit set of $\Gamma_v$. In a disk send a point outside
their union to infinity. In an annulus send the two points of the
limit set to $0$ and $\infty$. In this common upper half-plane coordinate $q$ set
\begin{equation}\label{eq:arc-data}
 \kappa_e=B_e^{-1}(0),\qquad \sigma_e=R_e(B_e^{-1})'(0).
\end{equation}
Fix a port $e$ and write $B_e^{-1}(y)=(ay+b)/(cy+d)$ with $ad-bc=1$.
Since $B_e^{-1}$ has no pole on $[-R_e,R_e]$, we have $|c|R_e<|d|$.
Hence
\[
 \kappa_e=\frac{b}{d},\qquad \sigma_e=\frac{R_e}{d^2},\qquad
 d_\pm\coloneqq\abs{B_e^{-1}(\pm R_e)-\kappa_e}
 =\frac{\sigma_e}{1\pm\frac{c}{d}R_e}.
\]
Thus $\sigma_e$ is the harmonic mean of the distances from $\kappa_e$
to the two endpoints of the arc,
\[
 \frac1{\sigma_e}=\frac12\paren{\frac1{d_-}+\frac1{d_+}}.
\]
In particular, $d_\pm\ge\sigma_e/2$, so
\[
 [\kappa_e-\tfrac12\sigma_e,\kappa_e+\tfrac12\sigma_e]\subset\mathcal I_e .
\]

For two distinct lifted sides $L_e,L_f$ take $A=B_eB_f^{-1}$ as in
\eqref{eq:turn-map}.
The right column of $B_e^{-1}$ is $(b,d)^t=d(\kappa_e,1)^t$.
Write the right column of $B_f^{-1}$ as $d'(\kappa_f,1)^t$.
The upper right entry $\beta$ of $A$ is the absolute value of their determinant, so
\begin{equation}\label{eq:arc-determinant}
 \beta=|dd'|\,\abs{\det\begin{pmatrix}\kappa_e&\kappa_f\\1&1\end{pmatrix}}
 =|dd'|\,\abs{\kappa_e-\kappa_f}
 =\sqrt{\frac{R_eR_f}{\sigma_e\sigma_f}}\abs{\kappa_e-\kappa_f}.
\end{equation}

\step{A bound for disjoint intervals}
For any $n$ disjoint intervals of lengths $\sigma_e$ centered at
$\kappa_e$, set $D=(D_{ef})$ with
\begin{equation}\label{eq:disk-matrix}
 D_{ef}=
 \begin{cases}
 \dfrac{\sqrt{\sigma_e\sigma_f}}{\abs{\kappa_e-\kappa_f}} &\text{if }e\ne f,\\[6pt]
 0 &\text{if }e=f.
 \end{cases}
\end{equation}
For the lifted ports $e\ne f$, substituting \eqref{eq:arc-determinant} into
\eqref{eq:ideal-arcs} gives $a_A=D_{ef}$.
We bound $\norm D$ for use in both the disk and the annulus.

For $n\le1$ we have $D=0$. For $n\ge2$ we use Schur's test
with weights $\sigma_f^{\frac12-\tau}$, where $\tau=1/\log(2+n)$.
Since $(D_{ef})$ is real and symmetric, it has an eigenvector $(c_f)$
with eigenvalue $\lambda$ such that $\abs{\lambda}=\norm{(D_{ef})}$.
Choose an index $e$ at which $\abs{c_f}/\sigma_f^{\frac12-\tau}$ is maximal.
Then $c_e\ne0$ and
\begin{equation}\label{eq:disk-row}
 \norm{(D_{ef})}=\abs{\lambda}
 =\frac{\abs{\sum_{f\ne e}D_{ef}c_f}}{\abs{c_e}}
 \le\sum_{f\ne e}D_{ef}\frac{\abs{c_f}}{\abs{c_e}}
 \le\sum_{f\ne e}D_{ef}
      \frac{\sigma_f^{\frac12-\tau}}{\sigma_e^{\frac12-\tau}}.
\end{equation}

Since the centered intervals are disjoint, for $f\ne e$ we have
$\abs{\kappa_e-\kappa_f}\ge(\sigma_e+\sigma_f)/2$.
Thus the indices $f\ne e$ split into
\[
 I_j=\braces{f:2^{j-1}\sigma_e\le\abs{\kappa_e-\kappa_f}<2^j\sigma_e},
 \qquad j\ge0.
\]
For $f\in I_j$ and $\abs{x-\kappa_f}\le\sigma_f/2$ we have
$\abs{x-\kappa_e}\le\sigma_f/2+\abs{\kappa_f-\kappa_e}
\le2\abs{\kappa_f-\kappa_e}<2^{j+1}\sigma_e$.
The intervals are disjoint, hence $\sum_{f\in I_j}\sigma_f
\le 2^{j+2}\sigma_e$. For the terms with $f\in I_j$ in \eqref{eq:disk-row},
use \eqref{eq:disk-matrix} and H\"older's inequality to get
\begin{equation}\label{eq:disk-shell}
 \sum_{f\in I_j}D_{ef}\frac{\sigma_f^{\frac12-\tau}}{\sigma_e^{\frac12-\tau}}
 \le\frac{\sigma_e^\tau}{2^{j-1}\sigma_e}\sum_{f\in I_j}\sigma_f^{1-\tau}
 \le\frac{\sigma_e^\tau n^\tau(2^{j+2}\sigma_e)^{1-\tau}}{2^{j-1}\sigma_e}
 \le C n^\tau 2^{-j\tau}.
\end{equation}
Sum \eqref{eq:disk-shell} over $j$ in \eqref{eq:disk-row}.
Since $n^\tau\le e$ and $1-2^{-\tau}\ge c\tau$,
\begin{equation}\label{eq:disk-norm}
 \norm{(D_{ef})}
 \le C n^\tau\sum_{j\ge0}2^{-j\tau}
 =\frac{C n^\tau}{1-2^{-\tau}}\le C'\log(2+n).
\end{equation}

\begin{lem}\label{lem:disk-block}
Let $v$ be a disk. The block of \eqref{eq:turn-matrix} at $v$ is
jointly holomorphic for $z\in\mathbb C$ and $\abs{x_e},\abs{y_f}<e^2$.
On the sets of Proposition~\ref{prop:ports}(\ref{it:ports-matrix}),
\[
 \norm{(\mathcal H_{ef})_{e,f\in v}}_{\ell^2\to\ell^2}
 \le C_Q\log(2+m).
\]
\end{lem}

\begin{proof}
Since $\Gamma_v$ is trivial, the sum in \eqref{eq:turn-matrix} is empty
for $e=f$ and has only the term with $\gamma=1$ for $e\ne f$.
Joint holomorphy follows from \eqref{eq:turn}.
For $e\ne f$ we have $A=B_eB_f^{-1}$ and $a_A=D_{ef}$.
Apply \eqref{eq:elementary-turn} to this term in \eqref{eq:turn-matrix}.
Then
\begin{equation}\label{eq:disk-comparison}
 \abs{\mathcal H_{ef}}\le C_Q D_{ef},\qquad
 \norm{(\mathcal H_{ef})_{e,f\in v}}_{\ell^2\to\ell^2}
 \le C_Q\norm{D}_{\ell^2\to\ell^2}.
\end{equation}
With $n$ the number of ports of $v$, we have $n\le2|\mathcal E|\le6m$.
Use the bound \eqref{eq:disk-norm} for $\norm D$ in \eqref{eq:disk-comparison} to complete the proof.
\end{proof}

\begin{figure}[htbp]
\centering
\begin{tikzpicture}[deep,font=\small,>=stealth,inner sep=1.4pt,
   side/.style={line width=.8pt},ideal/.style={line width=2.25pt,line cap=butt},
   seam/.style={densely dashed,deep!65,thin}]
 \definecolor{outport}{HTML}{A34824}
 \colorlet{otherport}{deep!72}
 \def\period{2.55}
 \def\radDisk{2.48}
 \def\portarc#1#2#3{%
   \pgfmathsetmacro{\angA}{2*atan(exp(.5*\period-(#1)))}
   \pgfmathsetmacro{\angB}{2*atan(exp(.5*\period-(#2)))}
   \pgfmathsetmacro{\halfangle}{.5*(\angA-\angB)}
   \begin{scope}[rotate={.5*(\angA+\angB)}]
    \path[fill=#3!14] (-\halfangle:\radDisk)
      arc (-\halfangle:\halfangle:\radDisk)
      arc ({90+\halfangle}:{270-\halfangle}:{\radDisk*tan(\halfangle)}) -- cycle;
    \draw[side,#3] (\halfangle:\radDisk)
      arc ({90+\halfangle}:{270-\halfangle}:{\radDisk*tan(\halfangle)});
    \draw[ideal,#3] (-\halfangle:\radDisk) arc (-\halfangle:\halfangle:\radDisk);
   \end{scope}}
 \pgfmathsetmacro{\cutangle}{2*atan(exp(-.5*\period))}
 \pgfmathsetmacro{\cutrad}{\radDisk*tan(\cutangle)}
 \fill[deep!6] (\cutangle:\radDisk)
    arc (\cutangle:{180-\cutangle}:\radDisk)
    arc ({90-\cutangle}:{-90+\cutangle}:\cutrad)
    arc ({180+\cutangle}:{360-\cutangle}:\radDisk)
    arc ({270-\cutangle}:{90+\cutangle}:\cutrad) -- cycle;
 \draw[deep!70] (0,0) circle (\radDisk);
 \foreach \j in {-1,0,1}{
   \portarc{-.37+\j*\period}{.75+\j*\period}{accent}
   \portarc{1.03+\j*\period}{1.99+\j*\period}{otherport}
   \begin{scope}[yscale=-1]
     \portarc{.48+\j*\period}{1.95+\j*\period}{outport}
   \end{scope}
 }
 \foreach \sign in {-1,1}{
   \begin{scope}[xscale=\sign]
    \draw[seam] (\cutangle:\radDisk)
      arc ({90+\cutangle}:{270-\cutangle}:\cutrad);
   \end{scope}
   \fill (\sign*\radDisk,0) circle (1.2pt);
 }
 \draw[deep!65] (-\radDisk,0) node[left=2pt,deep] {$0$} --
       (\radDisk,0) node[right=2pt,deep] {$\infty$};
 \draw[->,semithick] (-.72,0)--(.72,0) node[midway,above] {$\gamma$};
 \node[accent] at (139:2.83) {$\mathcal I_e$};
 \node[accent] at (139:1.38) {$L_e$};
 \node[otherport] at (78:2.83) {$\mathcal I_h$};
 \node[otherport] at (78:1.18) {$L_h$};
 \node[accent] at (31:2.99) {$\gamma\mathcal I_e$};
 \node[outport] at (-93:2.83) {$\mathcal I_f$};
 \node[outport] at (-93:.86) {$L_f$};
 \node[outport] at (-2.49,-1.73) {$\gamma^{-1}L_f$};
 \draw[outport,thin,->] (-2.46,-1.49)--(-2.19,-1.08)--(-2.19,-.61);
 \node[outport] at (2.44,-1.73) {$\gamma L_f$};
 \draw[outport,thin,->] (2.42,-1.49)--(2.16,-1.08)--(2.16,-.69);
 \begin{scope}[shift={(6.02,0)},x=1.52cm,y=1.52cm]
   \def\stripcap#1#2#3{%
    \pgfmathsetmacro{\midS}{.5*((#1)+(#2))}
    \pgfmathsetmacro{\halfS}{.5*((#2)-(#1))}
    \path[draw=#3,side,fill=#3!14]
      plot[domain=0:180,samples=33,variable=\a]
      ({\midS+\halfS*cos(\a)},{pi/2-rad(acos(min(1,
       (exp(\halfS*cos(\a))+exp(-\halfS*cos(\a)))/(exp(\halfS)+exp(-\halfS)))))});
    \draw[ideal,#3] ({#1},pi/2)--({#2},pi/2);}
   \fill[deep!6] (0,-pi/2) rectangle (\period,pi/2);
   \foreach \y in {-1,1}{\draw[deep!70] (-1.24,\y*pi/2)--(3.79,\y*pi/2);}
   \begin{scope}
    \clip (-1.24,-1.65) rectangle (3.79,1.65);
    \foreach \j in {-1,0,1}{
     \stripcap{-.37+\j*\period}{.75+\j*\period}{accent}
     \stripcap{1.03+\j*\period}{1.99+\j*\period}{otherport}
     \begin{scope}[yscale=-1]
       \stripcap{.48+\j*\period}{1.95+\j*\period}{outport}
     \end{scope}
    }
   \end{scope}
   \fill[white,opacity=.54] (-1.24,-1.62) rectangle (0,1.62)
      (\period,-1.62) rectangle (3.79,1.62);
   \foreach \x in {0,\period}{\draw[seam] (\x,-1.62)--(\x,1.62);}
   \draw[->,deep!70] (-1.24,0)--(3.91,0) node[below,deep] {$s$};
   \node[above left] at (0,0) {$0$};
   \node[above right] at (\period,0) {$\ell$};
   \draw[<->,semithick] (0,-.41)--(\period,-.41)
     node[midway,fill=deep!6] {$\ell$};
   \draw[accent,semithick,->] (-.185,1.13)
     .. controls (.22,.32) and (1.96,.32) ..
     (2.365,1.13) node[midway,below] {$s\mapsto s+\ell$};
   \node[accent,above] at (.19,1.65) {$J_e$};
   \node[otherport,above] at (1.51,1.65) {$J_h$};
   \node[accent,above] at (2.74,1.65) {$J_e+\ell$};
   \node[outport,below] at (1.215,-1.65) {$J_f$};
   \node[left] at (-1.28,-1.57) {$q>0$};
   \node[left] at (-1.28,1.57) {$q<0$};
 \end{scope}
\end{tikzpicture}
\caption{The ideal arc $\gamma^j\mathcal I_e$ (left) and its image $J_e+j\ell$ (right).}
\label{fig:annulus-lifts}
\end{figure}
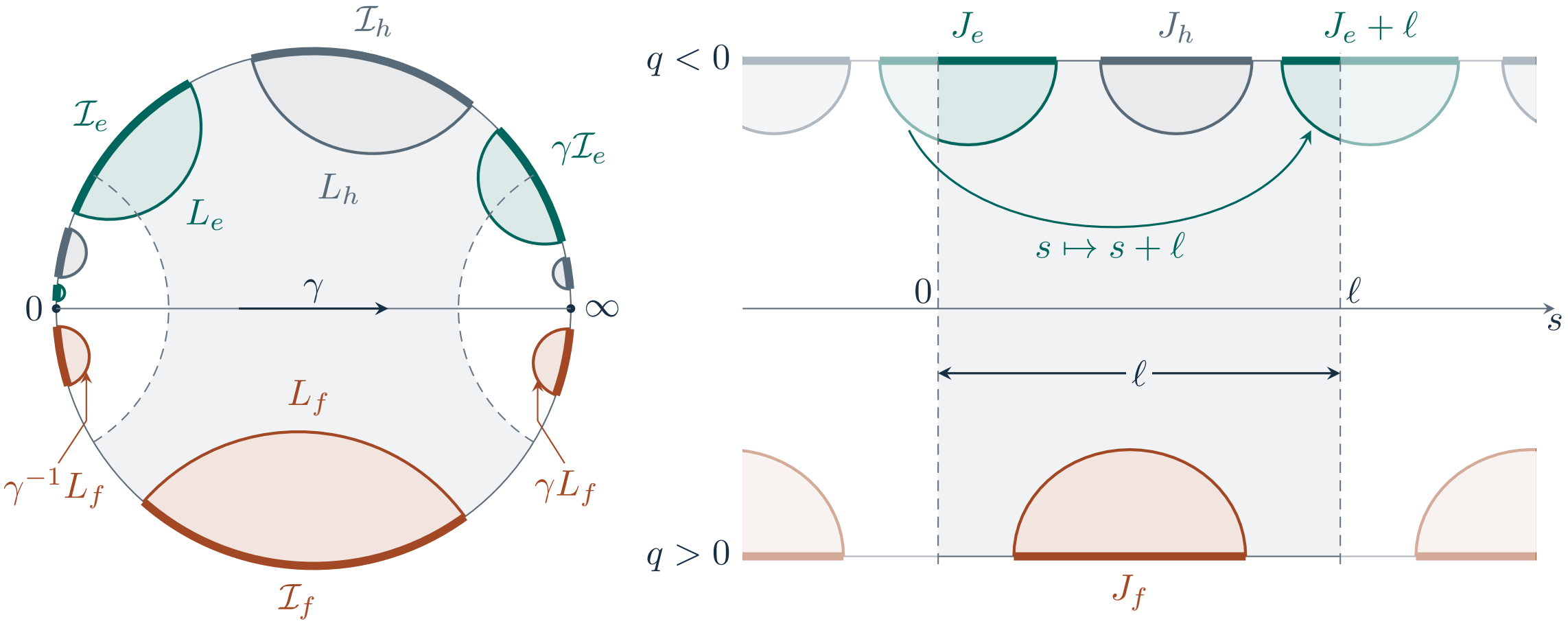

\step{The lifts in an annulus}
Let $v$ be an annulus. We index the terms of \eqref{eq:turn-matrix}
by the lifts of the outgoing port $f$.
Write $\Gamma_v=\langle\gamma\rangle$ and let $\ell$
be the length of the unique simple closed geodesic on the cylinder $Y_v$.
In the coordinate $q$ used in \eqref{eq:arc-data} the axis of $\gamma$ has
endpoints $0,\infty$. Choose the generator so that $\gamma(q)=e^\ell q$.
Fix the incoming lift $L_e$. The outgoing lifts of $f$ and the
corresponding terms in \eqref{eq:turn-matrix} are indexed by $j\in\Z$,
with $(f,j)=(e,0)$ omitted (Figure~\ref{fig:annulus-lifts}).
\[
 \gamma^j L_f,\qquad \gamma^j\mathcal I_f=e^{j\ell}\mathcal I_f,\qquad
 A=B_e\gamma^jB_f^{-1}.
\]
For $e\ne f$, replacing $L_f$ or $L_e$ by its
image under $\gamma$ only shifts the summation index, since
\[
 B_e\gamma^j(B_f\gamma^{-1})^{-1}=B_e\gamma^{j+1}B_f^{-1},\qquad
 (B_e\gamma^{-1})\gamma^j B_f^{-1}=B_e\gamma^{j-1}B_f^{-1}.
\]
For $e=f$ the two shifts cancel and we still omit $j=0$.
Since replacing $L_e$ by $\gamma L_e$ multiplies
$\kappa_e$ by $e^\ell$, we may choose the lifts so that
$s_e=\log\abs{\kappa_e}\in[0,\ell)$ for every $e$.

Since $\gamma^j(q)=e^{j\ell}q$,
\[
 (\gamma^j B_f^{-1})(0)=e^{j\ell}\kappa_f,\qquad
 R_f(\gamma^j B_f^{-1})'(0)=e^{j\ell}\sigma_f.
\]
Replacing $B_f^{-1}$ by $\gamma^j B_f^{-1}$ in \eqref{eq:arc-determinant}
therefore gives
\[
 \beta=\sqrt{\frac{R_eR_f}{\sigma_e e^{j\ell}\sigma_f}}\,
 \abs{\kappa_e-e^{j\ell}\kappa_f}.
\]
Thus by \eqref{eq:ideal-arcs},
\begin{equation}\label{eq:annulus-coefficient}
 a_A=\frac{\sqrt{R_eR_f}}{\beta}
 =\frac{\sqrt{\sigma_e e^{j\ell}\sigma_f}}{\abs{\kappa_e-e^{j\ell}\kappa_f}}.
\end{equation}

In the coordinate $s=\log|q|$ on each half-line, write
$J_e=\{\log|q|:q\in\mathcal I_e\}$. The arc $\gamma^j\mathcal I_e$
then gives the interval $J_e+j\ell$.

We decompose the annulus block in \eqref{eq:turn-matrix} according to $j$.
Let $\mathcal H^{(j)}=(\mathcal H^{(j)}_{ef})_{e,f\in v}$ be the
contribution of $\gamma^j$ and set $D^{(j)}_{ef}=a_A$ as in
\eqref{eq:annulus-coefficient}. Set $D^{(0)}_{ee}=\mathcal H^{(0)}_{ee}=0$.
\begin{subequations}
Then
\begin{equation}\label{eq:annulus-block}
 (\mathcal H_{ef})_{e,f\in v}=\sum_{j\in\Z}\mathcal H^{(j)}
 \qquad(\Re z>1).
\end{equation}
For each entry, \eqref{eq:elementary-turn} gives
\begin{equation}\label{eq:annulus-turn}
 \abs{\mathcal H^{(j)}_{ef}}\le C_Q\rho\,(D^{(j)}_{ef})^{2u}.
\end{equation}
\end{subequations}

\begin{lem}\label{lem:annulus-block}
Let $v$ be an annulus. The block of \eqref{eq:turn-matrix} at $v$
extends holomorphically to $\Re z>\tfrac12$, $\abs{x_e},\abs{y_f}<e^2$,
jointly in all variables. On the sets of
Proposition~\ref{prop:ports}(\ref{it:ports-matrix}),
\[
 \norm{(\mathcal H_{ef})_{e,f\in v}}_{\ell^2\to\ell^2}
 \le C_Q\big(1+\rho\log(2+m)\big).
\]
\end{lem}

\begin{proof}
For the terms with $\abs j\le1$ in \eqref{eq:annulus-block}, we use
\eqref{eq:disk-norm} as in the disk case. Let $n$ be the number of
ports of the annulus. For $j=0$, \eqref{eq:annulus-coefficient} gives
$D^{(0)}=D$. For $j=1$ or $-1$
take the $n$ arcs of the chosen port lifts followed by their $n$ images under
$\gamma^j$. Forming the matrix \eqref{eq:disk-matrix} for these $2n$
disjoint arcs gives
\[
 \begin{pmatrix}
 D & D^{(j)}\\
 (D^{(j)})^t & D
 \end{pmatrix},\qquad
 D^{(j)}_{ef}=\frac{\sqrt{\sigma_e e^{j\ell}\sigma_f}}
                       {\abs{\kappa_e-e^{j\ell}\kappa_f}} .
\]
The two diagonal blocks agree since scaling both arcs by $e^{j\ell}$
leaves $D_{ef}$ unchanged. Restricting to the first $n$ rows and the
last $n$ columns cannot increase the operator norm. Hence, by
\eqref{eq:disk-norm} with $2n$ in place of $n$,
\[
 \norm{D^{(j)}}\le
 \norm{\begin{pmatrix}D&D^{(j)}\\(D^{(j)})^t&D\end{pmatrix}}
 \le C\log(2+2n).
\]
For $\abs j\le1$ use $a_A^{2u}\le a_A$ in \eqref{eq:annulus-turn}.
Since $n\le6m$,
\begin{equation}\label{eq:annulus-near}
 \sum_{|j|\le1}\norm{\mathcal H^{(j)}}
 \le C_Q\rho\sum_{|j|\le1}\norm{D^{(j)}}\le C'_Q\rho\log(2+m).
\end{equation}

For $\abs j\ge2$ we show that $\sum_{|j|\ge2}\norm{\mathcal H^{(j)}}\le C_Q$.
To bound the numerator in \eqref{eq:annulus-coefficient}, put
$v_e=\sigma_e/|\kappa_e|$ and recall that $J_e=\{\log|q|:q\in\mathcal I_e\}$.
Each $\mathcal I_e$ lies on one side of $0$ and contains the interval
of length $\sigma_e$ centered at $\kappa_e$. Thus $v_e<2$ and
\[
 |J_e|\ge\log\frac{|\kappa_e|+\frac12\sigma_e}{|\kappa_e|-\frac12\sigma_e}
 =2\operatorname{arctanh}\paren{\frac{v_e}{2}}\ge v_e .
\]
On each half-line the arcs $\gamma^j\mathcal I_e$ are disjoint by \eqref{eq:port-arcs},
so the intervals $J_e+j\ell$ are disjoint as $e$ and $j$ vary.
If $J_e$ crosses $0$, its part to the left of $0$ reappears at the
right end of $[0,\ell)$ in $J_e+\ell$ (Figure~\ref{fig:annulus-lifts}).
For either sign we therefore have
\[
 \sum_{\pm\kappa_e>0}|J_e|
 =\int_0^\ell\sum_{\pm\kappa_e>0}\sum_{j\in\Z}
     \1_{J_e+j\ell}(s)\dd s\le\ell .
\]
Hence
\begin{equation}\label{eq:annulus-lengths}
 \sum_{\kappa_e>0}v_e\le\ell,\qquad
 \sum_{\kappa_e<0}v_e\le\ell,\qquad \sum_e v_e\le2\ell.
\end{equation}

We next bound the denominator in \eqref{eq:annulus-coefficient} from below.
Since $s_e,s_f\in[0,\ell)$, we have
$\abs{s_e-s_f-j\ell}\ge\abs j\ell-\abs{s_e-s_f}\ge(\abs j-1)\ell$.
By the reverse triangle inequality,
\[
 \frac{\abs{\kappa_e-e^{j\ell}\kappa_f}}{\sqrt{\abs{\kappa_e}e^{j\ell}\abs{\kappa_f}}}
 \ge \frac{\abs{e^{s_e}-e^{s_f+j\ell}}}{e^{\frac12(s_e+s_f+j\ell)}}
 =2\sinh\paren{\frac{\abs{s_e-s_f-j\ell}}{2}}
 \ge2\sinh\paren{\frac{(\abs j-1)\ell}{2}}.
\]
Substituting $\sigma_e=v_e\abs{\kappa_e}$ and $\sigma_f=v_f\abs{\kappa_f}$
in \eqref{eq:annulus-coefficient} and applying this lower bound gives
\begin{equation}\label{eq:annulus-decay}
 a_A^{2u}=(v_ev_f)^u
 \paren{\frac{\sqrt{\abs{\kappa_e}e^{j\ell}\abs{\kappa_f}}}{\abs{\kappa_e-e^{j\ell}\kappa_f}}}^{2u}
 \le\frac{v_e^u v_f^u}{\big(2\sinh((\abs j-1)\ell/2)\big)^{2u}} .
\end{equation}
The numerators form the rank one matrix $\mathbf v\mathbf v^t$ with
$\mathbf v=(v_e^u)_e$. Its norm is
$\norm{\mathbf v}_2^2=\sum_e v_e^{2u}\le(\sum_e v_e)^{2u}\le(2\ell)^{2u}$
by \eqref{eq:annulus-lengths}. Use \eqref{eq:annulus-decay} in
\eqref{eq:annulus-turn}. For $\abs j\ge2$ we obtain
\[
 \begin{aligned}
 \norm{\mathcal H^{(j)}}
 &\le C_Q\rho\,\norm{\big((D^{(j)}_{ef})^{2u}\big)_{e,f}}\\
 &\le C_Q\rho\,\frac{\sum_e v_e^{2u}}{\big(2\sinh((\abs j-1)\ell/2)\big)^{2u}}
 \le C_Q\rho\paren{\frac{\ell}{\sinh((\abs j-1)\ell/2)}}^{2u}\\
 &\le C'_Q\rho\,(\abs j-1)^{-2u}e^{-(\abs j-1)\ell/4}.
 \end{aligned}
\]
In the last step we used $\sinh(t/2)\ge ct e^{t/4}$ with
$t=(\abs j-1)\ell$ and $\tfrac12<u\le3$.
Summing over both signs of $j$ gives
\begin{subequations}
\begin{equation}\label{eq:annulus-far}
 \sum_{|j|\ge2}\norm{\mathcal H^{(j)}}
 \le C_Q\rho\sum_{j\ge2}\frac{e^{-(j-1)\ell/4}}{(j-1)^{2u}}
 \le C'_Q\rho\min\braces{1+\frac1{2u-1},\,1+\log^-\ell}.
\end{equation}
For the first bound use
$\sum_{j\ge2}(j-1)^{-2u}\le1+\int_1^\infty x^{-2u}\dd x$.
For the second use $2u>1$ and
$\sum_{j\ge2}e^{-(j-1)\ell/4}/(j-1)=-\log(1-e^{-\ell/4})$.
On $\Gamma_\Omega$ and the two rectangles of Figure~\ref{fig:contour},
$2u-1\ge20r$. The axis of $\gamma$ projects to a closed geodesic
of length $\ell$ on $S_0$, so $\ell\ge\sys(S_0)$.
By the choice of $\rho$ in Proposition~\ref{prop:ports}(\ref{it:ports-matrix}),
\[
 \rho=r\ \Longrightarrow\ \rho\paren{1+\frac1{2u-1}}\le r+\frac1{20},
 \qquad
 \rho>r\ \Longrightarrow\ \rho(1+\log^-\ell)\le\rho\mathcal L\le1 .
\]
Use the first bound in \eqref{eq:annulus-far} for $\rho=r$ and the second
for $\rho>r$. In both cases
\begin{equation}\label{eq:annulus-far-norm}
 \sum_{|j|\ge2}\norm{\mathcal H^{(j)}}_{\ell^2\to\ell^2}\le C_Q.
\end{equation}
\end{subequations}

To prove the holomorphic extension, we fix the annulus and verify
normal convergence of the series in \eqref{eq:annulus-block}.
On each compact subset $K$ of $\Re z>\tfrac12$, $\abs{x_e},\abs{y_f}<e^2$,
use \eqref{eq:turn-size} with $C_K$ in place of $C_Q$.
For $\abs j\ge2$ take the $2u$-th root in \eqref{eq:annulus-decay}
and use \eqref{eq:annulus-lengths} to obtain
\[
 \omega(e)\omega(f)\abs{h_A(z;x_e,y_f)}
 \le C_K a_A^{2u}\le C_K a_A
 \le C_K\frac{\sqrt{v_ev_f}}{2\sinh((\abs j-1)\ell/2)}
 \le \frac{C_K\ell}{\sinh((\abs j-1)\ell/2)} .
\]
Since $\ell>0$ is fixed, this bound decays exponentially in $\abs j$,
so the series in \eqref{eq:annulus-block} converges normally.
Each term is jointly holomorphic by
\eqref{eq:turn}, so the annulus block extends holomorphically to this domain.

Finally, on $\Gamma_\Omega$ and the two rectangles, apply the triangle inequality
to \eqref{eq:annulus-block} and use \eqref{eq:annulus-near} and
\eqref{eq:annulus-far-norm} to obtain
\[
 \norm{(\mathcal H_{ef})_{e,f\in v}}
 \le \sum_{|j|\le1}\norm{\mathcal H^{(j)}}
    +\sum_{|j|\ge2}\norm{\mathcal H^{(j)}}
 \le C_Q\big(1+\rho\log(2+m)\big). \qedhere
\]
\end{proof}

\subsection{One choice of layers for all cuts}\label{sec:further-cuts}

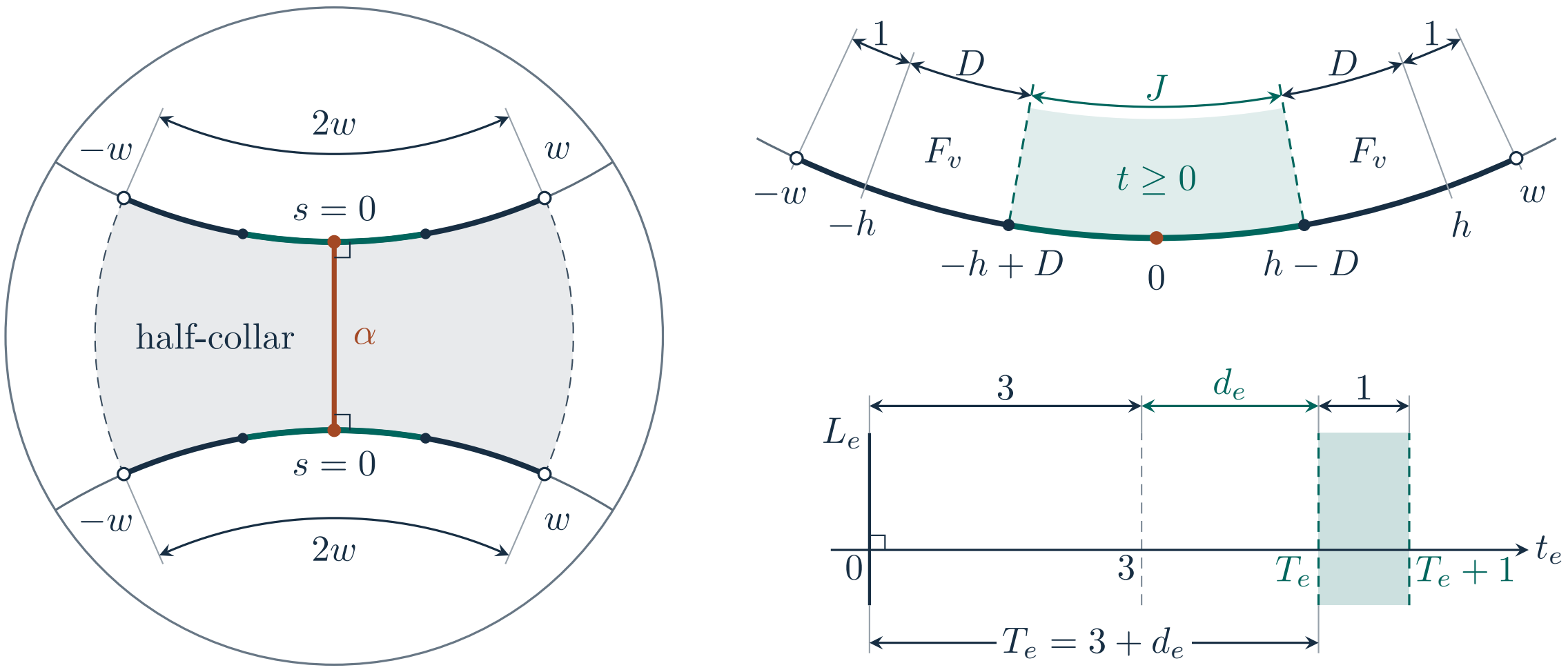
\begin{figure}[!ht]
\centering
\begin{tikzpicture}[x=1cm,y=1cm,deep,font=\small,>=stealth,inner sep=1.5pt,
   guide/.style={deep!45,thin},measure/.style={<->,semithick},
   level/.style={accent,densely dashed,semithick}]
 \definecolor{cutcolour}{HTML}{A34824}
 \begin{scope}
  \def\diskR{3.15}
  \def\cornerX{.64}
  \def\cornerY{.42}
  \pgfmathsetmacro{\coreK}{(1+\cornerX^2+\cornerY^2)/(2*\cornerY)}
  \pgfmathsetmacro{\sideC}{(1-\cornerX^2-\cornerY^2)/(2*\cornerX)}
  \pgfmathsetmacro{\coreR}{\diskR*sqrt(\coreK^2-1)}
  \pgfmathsetmacro{\sideR}{\diskR*sqrt(1+\sideC^2)}
  \pgfmathsetmacro{\footY}{\diskR*\coreK-\coreR}
  \pgfmathsetmacro{\bend}{asin(\cornerX*\diskR/\coreR)}
  \pgfmathsetmacro{\ideal}{asin(1/\coreK)}
  \coordinate (nw) at (-\cornerX*\diskR,\cornerY*\diskR);
  \coordinate (ne) at (\cornerX*\diskR,\cornerY*\diskR);
  \fill[deep!10] (nw)
    arc ({-90-\bend}:{-90+\bend}:\coreR)
    arc (\bend:-\bend:\sideR)
    arc ({90-\bend}:{90+\bend}:\coreR)
    arc ({180+\bend}:{180-\bend}:\sideR) -- cycle;
  \draw[deep!65,semithick] (0,0) circle (\diskR);
  \draw[deep!85,densely dashed] (ne) arc (\bend:-\bend:\sideR);
  \draw[deep!85,densely dashed] (nw) arc ({180-\bend}:{180+\bend}:\sideR);
  \draw[cutcolour,line width=1.35pt] (0,-\footY)--(0,\footY)
    node[pos=.5,right=3pt] {$\alpha$};
  \node at (-1.14,0) {half-collar};
  \foreach \m in {-1,1}{
   \begin{scope}[yscale=\m]
    \draw[deep!70,semithick] ({180-\ideal}:\diskR)
      arc ({-90-\ideal}:{-90+\ideal}:\coreR);
    \draw[deep,line width=1.5pt] (0,\footY)
      arc (-90:{-90-\bend}:\coreR);
    \draw[deep,line width=1.5pt] (0,\footY)
      arc (-90:{-90+\bend}:\coreR);
    \foreach \k in {-1,1}{
     \draw[accent,line width=1.65pt] (0,\footY)
       arc (-90:{-90+\k*10}:\coreR);
     \fill ({\k*\coreR*sin(10)},{\footY+\coreR*(1-cos(10))}) circle (1.45pt);
     \draw[guide] (\k*\cornerX*\diskR,\cornerY*\diskR)
       -- ++({90+\k*\bend}:.94);
     \draw[fill=white,semithick] (\k*\cornerX*\diskR,\cornerY*\diskR) circle (1.65pt);
    }
    \draw[thin] (0,{\footY-.15})--(.15,{\footY-.15})--(.15,\footY);
    \fill[cutcolour] (0,\footY) circle (1.85pt);
    \node at (0,{\footY+.32}) {$s=0$};
    \node at (-2.19,1.78) {$-w$};
    \node at (2.14,1.78) {$w$};
    \draw[measure] ({-\cornerX*\diskR+.85*sin(\bend)},
                    {\cornerY*\diskR+.85*cos(\bend)})
      arc ({-90-\bend}:{-90+\bend}:{\coreR-.85});
    \node at (0,{\footY+1.14}) {$2w$};
   \end{scope}
  }
 \end{scope}
 \begin{scope}[shift={(7.88,9.1)}]
  \def\arcR{8.16}
  \def\dimR{6.9}
  \fill[accent!12] (-100:\arcR) arc (-100:-80:\arcR)
     --(-80:7.02) arc (-80:-100:7.02) -- cycle;
  \draw[deep!70,semithick] (-118:\arcR) arc (-118:-62:\arcR);
  \draw[accent,line width=1.65pt] (-100:\arcR) arc (-100:-80:\arcR);
  \foreach \m in {-1,1}{
    \draw[deep,line width=1.5pt] ({-90+\m*10}:\arcR)
       arc ({-90+\m*10}:{-90+\m*25}:\arcR);
    \foreach \a in {20,25}
      \draw[guide] ({-90+\m*\a}:6.79)--({-90+\m*\a}:8.28);
    \draw[level] ({-90+\m*10}:6.79)--({-90+\m*10}:\arcR);
    \draw[measure] ({-90+\m*10}:\dimR)
      arc ({-90+\m*10}:{-90+\m*20}:\dimR) node[midway,above] {$D$};
    \draw[measure] ({-90+\m*20}:\dimR)
      arc ({-90+\m*20}:{-90+\m*25}:\dimR) node[midway,above] {$1$};
    \node at ({-90+\m*15.5}:7.62) {$F_v$};
    \fill ({-90+\m*10}:\arcR) circle (1.65pt);
    \draw[fill=white,semithick] ({-90+\m*25}:\arcR) circle (1.65pt);
  }
  \draw[measure,accent] (-100:\dimR) arc (-100:-80:\dimR)
     node[midway,above] {$J$};
  \node[accent] at (-90:7.61) {$t\ge0$};
  \fill[cutcolour] (-90:\arcR) circle (1.85pt);
  \foreach \a/\lab in {-25/{-w},-20/{-h},-10/{-h+D},0/{0},
                        10/{h-D},20/{h},25/{w}}
    \node at ({-90+\a}:8.54) {$\lab$};
 \end{scope}
 \begin{scope}[shift={(5.13,-2.05)},x=1.06cm]
  \fill[accent!20] (4.06,-.53) rectangle (4.88,1.12);
  \draw[thick] (0,-.53)--(0,1.12) node[left] {$L_e$};
  \draw[thin] (0,.14)--(.14,.14)--(.14,0);
  \draw[deep!55,densely dashed] (2.46,-.53)--(2.46,1.12);
  \foreach \x in {4.06,4.88}
    \draw[level] (\x,-.53)--(\x,1.12);
  \foreach \x in {0,2.46,4.06,4.88}
    \draw[guide] (\x,1.12)--(\x,1.48);
  \draw[measure] (0,1.38)--node[above] {$3$} (2.46,1.38);
  \draw[measure,accent] (2.46,1.38)--node[above] {$d_e$} (4.06,1.38);
  \draw[measure] (4.06,1.38)--node[above] {$1$} (4.88,1.38);
  \draw[->,semithick] (-.35,0)--(5.96,0) node[right] {$t_e$};
  \node[below left] at (0,0) {$0$};
  \node[below left] at (2.46,0) {$3$};
  \node[below left,accent] at (4.06,0) {$T_e$};
  \node[below right,accent] at (4.88,0) {$T_e+1$};
  \foreach \x in {0,4.06}
    \draw[guide] (\x,-.53)--(\x,-.99);
  \draw[measure] (0,-.89)--node[fill=white] {$T_e=3+d_e$} (4.06,-.89);
 \end{scope}
\end{tikzpicture}
\caption{The half-collar about the cut $\alpha$ and the layer at $e$ (not to scale).}
\label{fig:layer-lengths}
\end{figure}

To locate the layers we use Fermi coordinates $(t,s)$ about a geodesic
in $\HH^2$. Take the imaginary axis and write $q=e^{s+i\theta}$,
$0<\theta<\pi$. Here $s$ is arclength up the axis from $i$.
The semicircle $|q|=e^s$ meets the axis orthogonally at $ie^s$.
Along this semicircle $|\dd q|/\Im q=|\dd\theta|/\sin\theta$.
For the signed distance $t$ from the axis, positive to the right, we obtain
\[
 t=\int_\theta^{\pi/2}\frac{\dd\varphi}{\sin\varphi}
   =\log\cot\frac\theta2,\qquad
 \cos\theta=\tanh t,\qquad \sin\theta=\operatorname{sech}t .
\]
Thus $p=(t,s)$ has coordinate $q=e^s(\tanh t+i\operatorname{sech}t)$.
For $p'=(t',s')$, substitution in
$\cosh\operatorname{dist}(p,p')=1+|q-q'|^2/(2\Im q\,\Im q')$ gives
\begin{subequations}
\begin{equation}\label{eq:fermi-distance}
 \cosh\operatorname{dist}(p,p')
 =\cosh t\cosh t'\cosh(s-s')-\sinh t\sinh t' .
\end{equation}

Let $v$ be an initial chamber with $k_v>0$. The convex core of $Y_v$
has Euler characteristic $-k_v$ by \eqref{eq:rank}. On each lifted
boundary geodesic of this core take $t$ positive in the funnel.

Take the wide collars on the double of the core, with $w$ as in
\eqref{eq:collar-width}. Each collar about the double of a cut $\alpha$
restricts to a half-collar about $\alpha$ in the core
(Figure~\ref{fig:layer-lengths}, left). Since $\alpha$ meets the boundary
orthogonally, the half-collar cuts out a boundary interval of length
$2w$ at each endpoint of $\alpha$, where $w$ is the collar half-width.
With $s=0$ at the respective endpoints, both intervals are $(-w,w)$.
Set
\begin{equation}\label{eq:layer-scales}
 h=w-1,\qquad T=\log(4\Phi),\qquad D=3T+2 .
\end{equation}
By Lemma~\ref{lem:normal-strips}, the perpendicular geodesics with
$\abs s<h$ form an embedded strip $(t,s)\in\R\times(-h,h)$.
For $h>D$ remove a length $D$ from each end of $(-h,h)$ and write
$J=(-h+D,h-D)$. Lemma~\ref{lem:model-window} requires $t\ge T$ in a
funnel. In the strip it allows the full outward rays based on $J$, which fill
\[
 (t,s)\in[0,\infty)\times J
 =\{(t,s):t\ge0,\ \abs s<h-D\}.
\]

Remove all such open intervals $J$ from the boundary of the core and
write $F_v$ for the remainder (Figure~\ref{fig:layer-lengths}, upper right).
If $h\le D$, the whole interval $(-w,w)$ remains in $F_v$.
The length left in each $(-w,w)$ is $2w-2(w-1-D)_+\le2(D+1)$.
There are at most $3k_v$ such half-collars, hence at most
$6k_v$ such intervals on at most $k_v+2$ boundary geodesics.
Taking $m=k_v$ in \eqref{eq:mirror} gives $\sum_f E_f\le Ck_v$ for
the boundary outside these intervals. Hence
\begin{equation}\label{eq:core-complement}
 \ell(F_v)\le C k_v+12k_v(D+1),\qquad
 \#\pi_0 F_v\le k_v+2+6k_v,\qquad
 \ell(F_v)+\#\pi_0 F_v\le C' k_v T .
\end{equation}
\end{subequations}

For a port of $I$ take the adjacent initial chamber $v$.
For both ports of a cut $i\notin I$ with $w_i\ge W$, take the
initial chamber $v$ containing the cut. Set
\begin{equation}\label{eq:fixedlayers}
 d_e=\begin{cases}
 0 &\text{if }k_v=0,\\
 \big(T-\operatorname{dist}_{Y_v}(L_e,F_v)\big)_+ &\text{if }k_v>0,
 \end{cases}
 \qquad T_e=3+d_e,\qquad b_e=e^{\frac{d_e}{2}}.
\end{equation}
For $k_v>0$ we measure the distance from one lift of $L_e$ to all
lifts of $F_v$. Thus $d_e$ is the least nonnegative displacement with
$d_e+\operatorname{dist}_{Y_v}(L_e,F_v)\ge T$. We keep it fixed when
passing to a subgroup. In the frame \eqref{eq:port-frame} measure signed
distance $t_e$ from $L_e=\{|B_e|=R_e\}$, positive into the band. Translating $3<t_e<4$
by $d_e$ gives the layer $T_e<t_e<T_e+1$ (Figure~\ref{fig:layer-lengths},
lower right). Each active port contributes $d_e$ to \eqref{eq:layer-price}.

\begin{proof}[Proof of Proposition~\ref{prop:ports}(\ref{it:ports-weights})]
Take $\mathcal E_0$ to consist of $I$ and all cuts $i\notin I$ with
$w_i\ge W$ and $d_e\le2\delta w_i$ at both ports. Then
$b_e\le e^{\delta w_i}$ at these ports by \eqref{eq:fixedlayers}.
To see measurability, fix a marking and prescribe the wide collars on $S_0$
and on the initial cores, and the sublists with $h>D$. Lengths
for fixed topological labels are continuous, so this gives a
countable Borel partition. On each piece the labeled axes and
arc endpoints vary continuously. Use a compact fundamental segment
for each uncut boundary geodesic. The distance in \eqref{eq:fixedlayers} is the
infimum of the distances to the lifted compact arcs from points
of $L_e$ at rational signed arclength from $p_e=B_e^{-1}(iR_e)$,
the foot of the common perpendicular to the two sides of the band.

Use $U$ and $T$ from \eqref{eq:shear-cutoff} and \eqref{eq:layer-scales} in
\eqref{eq:fixedlayers}. Since $B_0>2C_*$ and $\delta C_*>3$, for large $L$ we have
\[
 d_e\le T=\log\Phi+\log 4\le 2\delta(B_0\log\Phi-4)=2\delta(U-4).
\]
Thus $\mathcal E_0$ contains every cut with $w_i\ge U-4$. For $i\in I$ we have
$w_i\ge U-4$ by \eqref{eq:inactive} in
Lemma~\ref{lem:admissible}(\ref{it:admissible-widths}).
At each retained port \eqref{eq:fixedlayers} now gives
\begin{equation}\label{eq:layer-clearance}
 d_e\le2\delta w_{i(e)},\qquad
 w_{i(e)}-T_e\ge(1-2\delta)W-3\longrightarrow\infty .
\end{equation}
In particular $T_e+1<2w_{i(e)}-4$ for large $L$, so the layer lies
between the two sides of the band.

To bound both terms in \eqref{eq:layer-price}, let $N_*$ count the ports
with $w_{i(e)}\ge W$ and $d_e>2\delta W$. Each cut contributing to
$E_{\rm omit}$ has a port with $d_e>2\delta w_i\ge2\delta W$.
For each counted port, \eqref{eq:fixedlayers} gives a point of $L_e$
within $T-2\delta W$ of a lift of $F_v$.
Move one unit normally into the band
and take a ball of radius $\tfrac12$ there. These balls embed
disjointly in the completion of $S_0$ by funnels. Indeed, distinct
lifted bands are disjoint and a deck transformation preserving a
band fixes the midpoint of its common perpendicular. The two sides
are $2w_i-4>3$ apart, which also separates the ports of a loop.

Each connected component of $F_v$ of length $a$ can be covered by
$O(1+a)$ unit balls. Summing \eqref{eq:core-complement} over the initial
chambers and using $\sum_v k_v=K(I)$ in \eqref{eq:rank}, we need
$O(K(I)T)$ such balls to cover all the $F_v$. Under the covering
$Y_v\to\Gamma\backslash\HH^2$ their centers project to the funnel
completion of $S_0$. Every point of a small ball lies within
$\tfrac12+1+(T-2\delta W)+1<T+3-2\delta W$ of a projected center.
Comparing areas, with $2\pi(\cosh a-1)$ the area of a ball of radius
$a$ in $\HH^2$, gives
\begin{equation}\label{eq:large-displacements}
 N_*\le C K(I)T e^{T-2\delta W}
 \le C' K(I)T\Phi\Lambda^{-2\delta C_*}.
\end{equation}
For each cut contributing to $E_{\rm omit}$ we have $2\delta w_i<d_e\le T$ at a counted port.
For active ports use $2\log b_e=d_e$ from \eqref{eq:fixedlayers}.
Thus
\[
 E_{\rm omit}\le\frac{T}{2\delta}N_*,
 \qquad
 \sum_{e:\,i(e)\in I}2\log b_e\le 2|I|\cdot 2\delta W+TN_* .
\]
Adding and using $|I|\le3m$ and \eqref{eq:large-displacements} gives
\[
 E_{\rm omit}+\sum_{e:\,i(e)\in I}2\log b_e
 \le CmW+CTN_*
 \le CmW+C K(I) T^2\Phi\Lambda^{-2\delta C_*}.
\]
Taking $W=C_*\log\Lambda$ from \eqref{eq:marking-scales} and using
$T^2\le C\Lambda^2$ and $2\delta C_*>6$ proves \eqref{eq:layer-price}.
If $K(I)=0$, then $d_e=0$ and $b_e=1$ at every port by
\eqref{eq:fixedlayers}, so $\mathcal E_0=\{i:w_i\ge W\}$.
\end{proof}

Let $\mathcal E$ be as in Proposition~\ref{prop:ports}(\ref{it:ports-matrix}).
Let $v$ be a final chamber with $k_v>0$ and $v_0$ the initial
chamber containing it. Choose nested lifts. The inclusion
$\Gamma_v\subseteq\Gamma_{v_0}$ gives a covering
\[
 \pi\colon X=Y_v=\Gamma_v\backslash\HH^2\longrightarrow Y_{v_0}=\Gamma_{v_0}\backslash\HH^2 .
\]
We use two kinds of regions $B$ in $X$. Take all funnels of $X$ and
all connected components of the inverse images under $\pi$ of the
initial strips with $h>D$. In each region use Fermi coordinates $(t,s)$
about the corresponding boundary geodesic, with $t$ positive in the
funnel. In a strip measure $s$ from the foot of the cut.
The layers assigned to $B$ will lie in the region $I_t\times J$
shaded in Figure~\ref{fig:layer-regions}.
\begin{subequations}\label{eq:layer-regions}
For a funnel of boundary length $\ell$ we take
\begin{equation}\label{eq:funnel-region}
 B=(0,\infty)\times(\R/\ell\Z),\qquad I_t=[T,\infty),\qquad J=\R/\ell\Z .
\end{equation}
For a strip of half-width $h$ we take
\begin{equation}\label{eq:strip-region}
 B=\R\times(-h,h),\qquad I_t=[0,\infty),\qquad J=(-h+D,h-D) .
\end{equation}
\end{subequations}

\noindent\begin{minipage}{\linewidth}
\makeatletter\def\@captype{figure}\makeatother
\centering
\begin{tikzpicture}[x=1cm,y=1cm,deep,font=\small,>=stealth,
  edge/.style={deep!65,densely dashed},axis/.style={->,semithick},
  limit/.style={accent,densely dashed,semithick}]
 \begin{scope}
  \node at (2.35,3.27) {Funnel of $X$};
  \fill[accent!12] (0,1.1) rectangle (4.7,2.84);
  \foreach \x in {.8,1.6,2.35,3.1,3.9}
    \draw[deep!24,thin] (\x,0)--(\x,2.84);
  \draw[axis] (-.2,0)--(5.18,0) node[right] {$s$};
  \draw[axis] (0,-.12)--(0,2.98) node[left] {$t$};
  \draw[edge] (4.7,0)--(4.7,2.84);
  \foreach \x in {0,4.7}
   \draw[semithick] (\x-.074,.50)--(\x,.63)--(\x+.074,.50);
  \draw[accent,thick] (0,1.1) node[left] {$T$}--(4.7,1.1);
  \node[accent,fill=accent!12,inner sep=2pt] at (2.35,1.99) {$t\ge T$};
  \node[below] at (0,0) {$0$};
  \node[below] at (4.7,0) {$\ell$};
  \draw[<->] (0,-.73)--node[fill=white,inner sep=2pt] {$J=\R/\ell\Z$} (4.7,-.73);
 \end{scope}
 \begin{scope}[xshift=9.78cm]
  \node at (0,3.27) {Lift of an initial strip};
  \fill[accent!12] (-1.87,0) rectangle (1.87,2.84);
  \foreach \x in {-2.6,-1.35,-.68,.68,1.35,2.6}
   \draw[deep!24,thin] (\x,-.96)--(\x,2.84);
  \draw[axis] (-3.52,0)--(3.69,0) node[right] {$s$};
  \draw[axis] (0,-.96)--(0,2.98) node[left] {$t$};
  \foreach \m in {-1,1}{
   \draw[edge] (3.2*\m,-.96)--(3.2*\m,2.84);
   \draw[limit] (1.87*\m,0)--(1.87*\m,2.84);
   \draw[<->] (1.87*\m,2.41)--node[fill=white,inner sep=1.5pt] {$D$} (3.2*\m,2.41);
   \draw[deep,line width=1.55pt] (1.87*\m,0)--(3.48*\m,0);
   \fill (1.87*\m,0) circle (1.65pt);
   \node[fill=white,inner sep=1pt] at (2.56*\m,.39) {$F_{v_0}$};
  }
  \draw[accent,thick] (-1.82,0)--(1.82,0);
  \node[accent,fill=accent!12,inner sep=1pt] at (.94,1.59) {$t\ge0$};
  \node[below,fill=white,inner sep=1.6pt,yshift=-1pt] at (-3.2,0) {$-h$};
  \node[below,fill=white,inner sep=1.6pt,yshift=-1pt] at (3.2,0) {$h$};
  \node[below left] at (0,0) {$0$};
  \draw[<->] (-1.87,-.73)--node[fill=white,inner sep=2pt] {$J$} (1.87,-.73);
 \end{scope}
\end{tikzpicture}
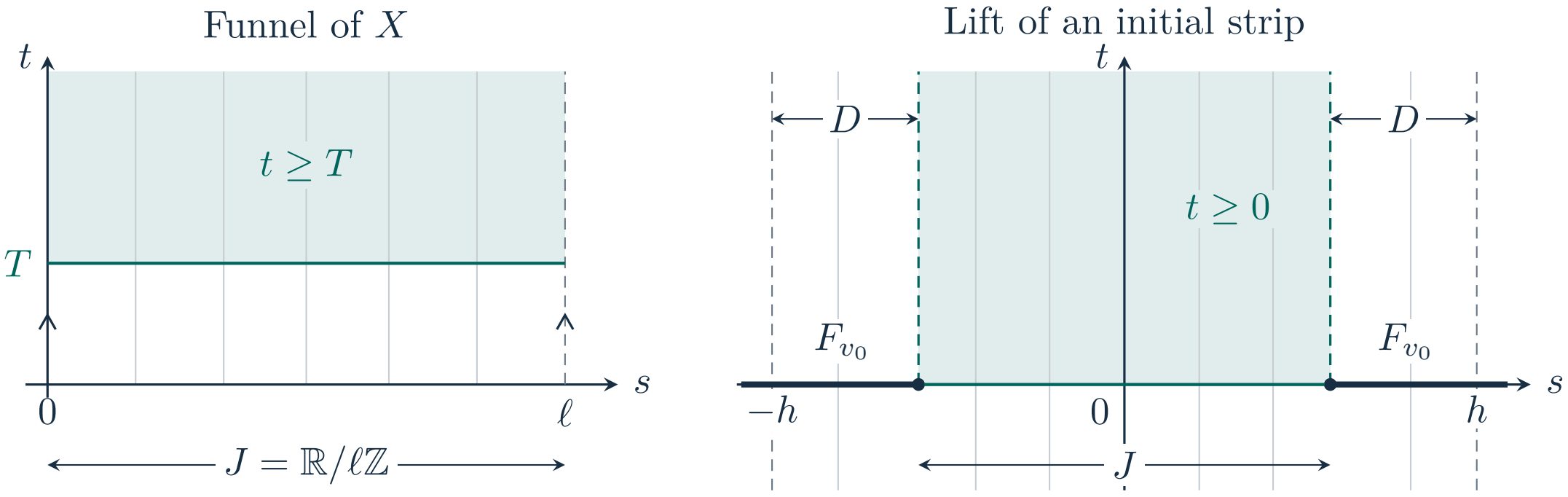
\caption{The shaded regions $I_t\times J$ in Fermi coordinates.}\label{fig:layer-regions}
\end{minipage}\par\medskip

\begin{lem}\label{lem:layer-location}
Fix the distances $T_e$ by \eqref{eq:fixedlayers}. For every choice
of stationary cuts, each layer of the final chamber can be assigned
to a region $B$ in \eqref{eq:layer-regions}. If $\mathcal A_B$ is the union of the layers
assigned to $B$, then
\[
 \mathcal A_B\subset I_t\times J,\qquad
 \sum_B\1_B\le3,\qquad
 \int_{I_t}\1_{\mathcal A_B}(t,s)\dd t\le2\quad(s\in J).
\]
\end{lem}

\begin{proof}
Since $\Gamma_v\subseteq\Gamma_{v_0}$, the convex hulls of their limit
sets satisfy $\widetilde K_v\subseteq\widetilde K_{v_0}\subseteq\widetilde S_0$.
For each port of $v$ choose $L_e$ adjacent to the chosen lift of $v$.
This changes $L_e$ by an element of $\Gamma_{v_0}$. Since $\pi^{-1}F_{v_0}$
and $F_{v_0}$ have the same lifts in $\HH^2$,
\[
 \operatorname{dist}_X(L_e,\pi^{-1}F_{v_0})
 =\operatorname{dist}_{Y_{v_0}}(L_e,F_{v_0}).
\]
Thus \eqref{eq:fixedlayers} gives the same $d_e$ on $X$.

The endpoints of $L_e$ lie in open funnel intervals of $S_0$, so they
miss the initial limit set. By \eqref{eq:port-arcs}, the arc $\mathcal I_e$
lies in one connected component of the complement of the limit set of
$\Gamma_v$. Hence the outward half-plane at $L_e$ lies in a lift of a
final funnel. Every segment from a point $p$ of the layer to $\widetilde K_v$
crosses $L_e$, so the depth of $p$ in this funnel satisfies
\[
 \operatorname{dist}(p,\widetilde K_v)\ge t_e(p)+\operatorname{dist}(L_e,\widetilde K_v).
\]
Since $t_e(p)>T_e$, the layer lies in $[T,\infty)\times J$ of
\eqref{eq:funnel-region} whenever
\[
 T_e+\operatorname{dist}(L_e,\widetilde K_v)\ge T .
\]
We assign it to this funnel in that case and to a lift of an initial
strip otherwise.

Suppose the outward half-plane lies in a funnel lift and $L_e$ is
at distance $d>0$ from its axis. To express $t_e$ in terms of
$t$ and $s$, parametrize the common perpendicular $\gamma$ by arclength
from the axis towards $L_e$. Use its feet $\gamma(0)$ on the axis and
$\gamma(d)$ on $L_e$ as origins. Then $\gamma(u)$ has Fermi coordinates $(u,0)$
about the axis and $(u-d,0)$ about $L_e$. Writing $(t,s)$ and
$(t_e,\sigma)$ for the corresponding coordinates of $p$, we obtain
from \eqref{eq:fermi-distance}
\[
 \begin{aligned}
 \cosh\operatorname{dist}(p,\gamma(u))
 &=\cosh t\cosh u\cosh s-\sinh t\sinh u\\
 &=\cosh t_e\cosh(u-d)\cosh\sigma-\sinh t_e\sinh(u-d).
 \end{aligned}
\]
Differentiating at $u=d$ gives
\begin{equation}\label{eq:side-distance}
 \sinh t_e=\cosh d\sinh t-\sinh d\cosh t\cosh s .
\end{equation}

\step{The case $L_e\cap\widetilde K_{v_0}=\varnothing$}
By connectedness, $\widetilde K_{v_0}$ lies
on the same side as $\widetilde K_v$, so the outward half-plane lies in a lift
of an initial funnel. Since the endpoints of $L_e$ miss the initial
limit set, $L_e$ is at positive distance $d$ from the axis bounding this lift.
By \eqref{eq:side-distance} the normal at $s$ meets the half-plane
$t_e>0$ precisely when $\tanh t>\tanh d\cosh s$ for some $t$,
or equivalently $\cosh s<\coth d$. Thus the closure of the projection of
the half-plane onto the axis is $[-j,j]$ with $\cosh j=\coth d$
(Figure~\ref{fig:projection-axis}).

\begin{figure}[htbp]
\centering
\begin{tikzpicture}[deep,font=\small,>=stealth,
  normal/.style={densely dashed,deep!70,semithick},
  projected/.style={accent,line width=1.8pt}]
 \begin{scope}[scale=.92]
  \pgfmathsetmacro{\rfoot}{sqrt(5)}
  \pgfmathsetmacro{\angfoot}{acos(sqrt(5)/3)}
  \fill[accent!12] (5,0) arc (0:180:2)--cycle;
  \draw[->] (-.32,0)--(5.62,0) node[right] {$\R$};
  \draw[->] (0,0)--(0,5.48) node[left] {$\infty$};
  \draw[projected] (0,1)--(0,5);
  \draw[normal] (0,1) arc (90:0:1);
  \draw[normal] (0,5) arc (90:0:5);
  \draw[thick] (5,0) arc (0:180:2);
  \draw[semithick] (0,\rfoot) arc (90:\angfoot:\rfoot) coordinate (Q);
  \draw[deep!55,thin] (Q) arc (\angfoot:0:\rfoot);
  \begin{scope}[shift={(Q)},rotate=\angfoot]
    \draw[thin] (-.15,0)--(-.15,.15)--(0,.15);
  \end{scope}
  \node at (.92,2.34) {$d$};
  \node at (3.63,2.23) {$L_e$};
  \node[accent] at (3.47,.92) {$t_e>0$};
  \foreach \y/\lab in {1/{-j},\rfoot/{0},5/{j}}{
    \fill[accent] (0,\y) circle (1.65pt);
    \node[left] at (0,\y) {$s=\lab$};
  }
  \fill (Q) circle (1.55pt);
  \foreach \x/\lab in {1/{e^{-j}},5/{e^j}}{
    \fill (\x,0) circle (1.45pt);
    \node[below] at (\x,0) {$\lab$};
  }
  \node[below] at (0,0) {$0$};
 \end{scope}
 \begin{scope}[xshift=9.9cm]
  \def\sidecurve{plot[smooth] coordinates {
   (-2.517,4.542) (-2.489,3.859) (-2.457,3.487) (-2.394,3.063)
   (-2.331,2.802) (-2.205,2.467) (-2.079,2.247) (-1.89,2.018)
   (-1.575,1.773) (-1.26,1.617) (-.945,1.513) (-.63,1.446)
   (-.315,1.408) (0,1.396) (.315,1.408) (.63,1.446) (.945,1.513)
   (1.26,1.617) (1.575,1.773) (1.89,2.018) (2.079,2.247)
   (2.205,2.467) (2.331,2.802) (2.394,3.063) (2.457,3.487)
   (2.489,3.859) (2.517,4.542)}}
  \fill[accent!12] \sidecurve --cycle;
  \draw[->] (-3.12,0)--(3.16,0) node[right] {$s$};
  \draw[->] (0,0)--(0,4.94) node[right] {$t$};
  \draw[projected] (-2.535,0)--(2.535,0);
  \foreach \x in {-2.535,2.535}{
    \draw[normal] (\x,0)--(\x,4.68);
    \fill[accent] (\x,0) circle (1.65pt);
  }
  \draw[thick] \sidecurve;
  \node at (-1.7,1.39) {$L_e$};
  \node[accent] at (1.15,3.22) {$t_e>0$};
  \fill (0,1.396) circle (1.55pt) node[above left] {$d$};
  \node[below] at (0,0) {$0$};
  \node[below] at (-2.535,0) {$-j$};
  \node[below] at (2.535,0) {$j$};
 \end{scope}
\end{tikzpicture}
\caption{The half-plane $t_e>0$ in the $q$-plane (left) and in Fermi
coordinates (right). The common perpendicular has length $d$ and meets
the axis at $s=0$. The dashed normals give the endpoints of the
projection onto the axis.}\label{fig:projection-axis}
\end{figure}
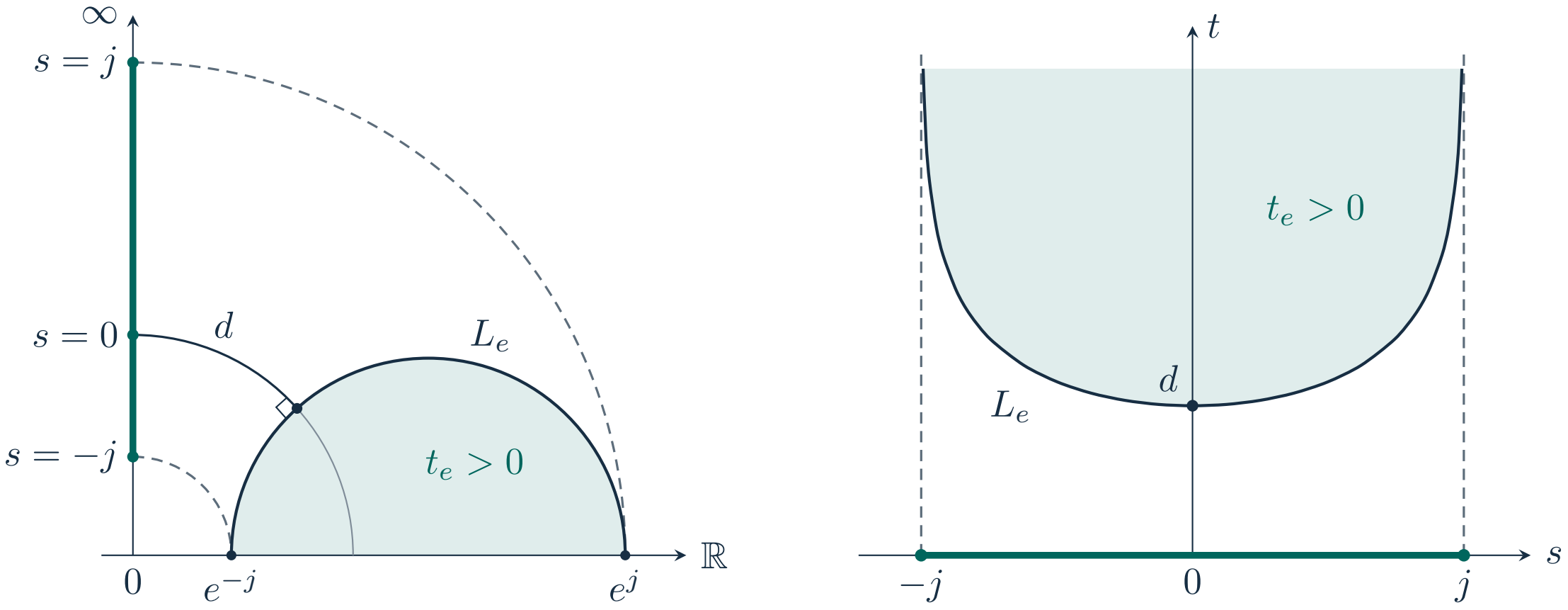

Measure the lifted intervals $J$ from the same origin $\gamma(0)$.
If one of them contains $[-j,j]$, the whole half-plane lies in the
corresponding strip with $t>0$. Otherwise the
interval $[-j,j]$ contains a point $p$ of a lift of $F_{v_0}$, possibly an
endpoint. Taking $t=0$ in \eqref{eq:side-distance} gives
\[
 \sinh\operatorname{dist}(p,L_e)=\sinh d\cosh s(p)\le\cosh d\le\sinh(d+1).
\]
Thus $\operatorname{dist}_{Y_{v_0}}(L_e,F_{v_0})\le d+1$ and
\eqref{eq:fixedlayers} gives $d_e\ge(T-d-1)_+$. Since
$\operatorname{dist}(L_e,\widetilde K_v)\ge
\operatorname{dist}(L_e,\widetilde K_{v_0})=d$,
\[
 T_e+\operatorname{dist}(L_e,\widetilde K_v)\ge3+(T-d-1)_++d\ge T .
\]

\step{The case $L_e\cap\widetilde K_{v_0}\ne\varnothing$}
Since its endpoints miss the
initial limit set, $L_e$ crosses a bounding axis at some $p$.
If $p$ lies on a lift of $F_{v_0}$, then \eqref{eq:fixedlayers} gives
$d_e=T$ and $T_e>T$. Otherwise $p$
lies in a lift of $J$. Measure $s$ on this axis from $p$. The
axis lies in $\widetilde S_0$, so the reverse projection estimate
in \eqref{eq:mutual-projection} gives $\abs s<\tfrac1{10}$ on $L_e$.
By \eqref{eq:strip-region}, the distance along the axis from $p$ to
the corresponding lifted foot is less than $h-D$. Thus for $\abs s<D$
the normal lies in the original strip of half-width $h$. Both ends
of the normal lie in the ideal arcs of initial funnels by the proof of
Lemma~\ref{lem:normal-strips}. Thus the initial limit set is
contained in the ideal boundaries of the two closed half-planes
$s\le-D$ and $s\ge D$. The line $L_e$ misses both and separates
them, since it crosses the axis at $p$. The final limit set is
on just one side of $L_e$, so its hull $\widetilde K_v$ lies in one of these
half-planes. The metric $\dd t^2+\cosh^2t\,\dd s^2$ gives
$\abs{\nabla s}=1/\cosh t\le1$, so
\[
 \operatorname{dist}(L_e,\widetilde K_v)\ge
 \inf_{\widetilde K_v}\abs s-\sup_{L_e}\abs s\ge D-1\ge T .
\]

\step{Overlap and length on each normal}
The final funnels are disjoint. Each initial half-collar gives two
strips, one at each foot of the cut. Strips from different half-collars
are disjoint by Lemma~\ref{lem:normal-strips}. Each initial strip $B'$ is simply
connected, so every connected component of $\pi^{-1}B'$ maps isometrically
onto $B'$. For $\pi p\in B'$ just one of these components contains
$p$. Hence
\[
 \sum_{B'}\sum_{B\in\pi_0(\pi^{-1}B')}
     \1_B(p)=\sum_{B'}\1_{B'}(\pi p)\le2 .
\]
Adding the funnels gives $\sum_B\1_B\le3$.

Each half-plane assigned to a strip lies in a single connected
component and faces outwards from the boundary of the initial core. In a final
funnel, lift a normal ray and all assigned half-planes, including
their translates by the stabilizer of the lifted boundary geodesic.
In either case take $d$ to be the distance from the corresponding axis to $L_e$
and $s=0$ at the foot of their common perpendicular on the axis.
Applying $\partial_t-1$ to \eqref{eq:side-distance} and using
$\cosh t-\sinh t=e^{-t}$ gives
\[
 \cosh t_e\,\partial_t t_e-\sinh t_e
 =e^{-t}(\cosh d+\sinh d\cosh s)>0 .
\]
A normal ray entering a half-plane stays there, since
$\partial_t t_e>\tanh t_e$ for $t_e\ge0$. The half-planes are
disjoint, so the ray meets at most one of them. In its layer
$\partial_t t_e>\tanh 3>\tfrac12$. Thus on a normal meeting the layer at $e$,
\[
 \int_{I_t}\1_{\mathcal A_B}(t,s)\dd t
 \le \int_{T_e}^{T_e+1}(\partial_t t_e)^{-1}\dd t_e\le2 .\qedhere
\]
\end{proof}

\subsection{A common spectral window}\label{sec:window}

To bound the resolvent we first estimate the $L^2$ mass on the layers
in a spectral window about $\tfrac14$. For $B,I_t,J$ in
\eqref{eq:layer-regions}, use $\int_{I_t}\1_{\mathcal A_B}(t,s)\dd t\le2$
from Lemma~\ref{lem:layer-location} and $\dd\mu=\cosh t\,\dd t\dd s$ to get
\begin{equation}\label{eq:layer-mass}
 \int_{\mathcal A_B}\abs f^2\dd\mu
 \le 2\int_J\sup_{t\in I_t}\cosh t\,\abs{f(t,s)}^2\dd s .
\end{equation}

Set
\[
 H=\Delta-\tfrac14,\qquad L^{-1}\le\epsilon\le1,\qquad
 \beta=\tfrac12+\epsilon .
\]
Here $\Delta$ is the nonnegative Laplacian and $\norm{\cdot}_B$
uses hyperbolic area.
We first estimate the supremum for solutions $v\in L^2(B)$ of
\[
 (H+\epsilon^2)v=(\Delta-\beta(1-\beta))v=0 .
\]
We recover $v$ from its boundary value at $t=+\infty$ by
\eqref{eq:angular-recovery} in Lemma~\ref{lem:window-recovery}.
We use this formula to bound the right side of \eqref{eq:layer-mass}
for $v$ in Lemma~\ref{lem:homogeneous-window}, then pass to general $f$
in Lemma~\ref{lem:model-window}.

We return to the coordinate $q=e^{s+i\theta}$ of \rs{further-cuts}.
Since $t=\log\cot(\theta/2)$, we have $\theta=2\arctan e^{-t}$, so
$\theta\downarrow0$ as $t\to+\infty$. In these coordinates
\begin{subequations}
\begin{equation}\label{eq:angular-laplacian}
 \Delta=-\sin^2\theta(\partial_s^2+\partial_\theta^2),\qquad
 \dd\mu=\frac{\dd s\dd\theta}{\sin^2\theta}.
\end{equation}
For the distance $d$ between $(\theta,s)$ and $(\theta',s')$,
substitute $\cosh t=1/\sin\theta$ and $\sinh t=\cot\theta$ into
\eqref{eq:fermi-distance} to get
\begin{equation}\label{eq:angular-distance}
 \cosh d=\frac{\cosh(s-s')-\cos\theta\cos\theta'}
                    {\sin\theta\sin\theta'} .
\end{equation}
\end{subequations}
For the fundamental solution of $H+\epsilon^2=\Delta-\beta(1-\beta)$
on $\HH^2$ we use Marklof~\cite[Proposition~1, (58)]{marklof}.
Take his $\rho=-i\epsilon$, so his eigenvalue is $\tfrac14-\epsilon^2$.
Since his Laplacian is $-\Delta$, we take the negative of his Green function.
With $\mathcal U(d,b)=\cosh d+\sinh d\cosh b$ this gives
\begin{equation}\label{eq:fundamental-window}
 K_\beta(d)=\frac1{2\pi}\int_d^\infty
 \frac{e^{-\epsilon\tau}\dd\tau}{\sqrt{2(\cosh\tau-\cosh d)}}
 =\frac1{4\pi}\int_\R \mathcal U(d,b)^{-\beta}\dd b .
\end{equation}
For the second equality substitute $e^\tau=\mathcal U(d,b)$ for $b\ge0$ and use
$2(\cosh\tau-\cosh d)=e^{-\tau}\sinh^2 d\,\sinh^2 b$ and evenness in $b$.
For $d\ge1$ we have
$\mathcal U\asymp e^d(1+\cosh b)$ and $\abs{\partial_d\mathcal U}\le C\mathcal U$, giving
$\abs{K_\beta}+\abs{K'_\beta}\le Ce^{-\beta d}$.

\begin{samepage}
To recover $v$ without imposing boundary conditions on $B$, we use a
smooth cutoff $\chi$ with uniformly bounded derivatives. We enlarge
$I_t\times J$ in \eqref{eq:layer-regions} to the following ranges of
$s\in E$ and $\theta$.
\begin{subequations}\label{eq:window-cutoffs}
In a funnel we lift $v$ periodically in $s$ and take $\chi=\chi(\theta')$ with
\begin{equation}\label{eq:funnel-cutoff}
 E=J,\quad 0<\theta\le\tfrac\pi6,\qquad
 \chi=1\ (\theta'\le\tfrac\pi4),\quad
 \chi=0\ (\theta'\ge\tfrac\pi3).
\end{equation}
In a strip we take $\chi=\chi(s')$ with
\begin{equation}\label{eq:strip-cutoff}
 E=(-h+1,h-1),\quad 0<\theta\le\tfrac\pi2,\qquad
 \chi=1\ (\abs{s'}\le h-\tfrac12),\quad
 \chi=0\ (\abs{s'}\ge h-\tfrac14).
\end{equation}
\end{subequations}
Write $\partial'$ for differentiation in $\theta'$ in the funnel
and in $s'$ in the strip.
All integrals in $(\theta',s')$ below are over the lift of $B$ to $\HH^2$.
\par\end{samepage}

\begin{lem}\label{lem:window-kernel}
Let $v\in L^2(B)$ satisfy $(H+\epsilon^2)v=0$. For $s\in E$ and
$\theta$ as in \eqref{eq:window-cutoffs},
\begin{equation}\label{eq:radial-cutoff}
 v(\theta,s)=\int(\chi''+2\chi'\partial')K_\beta(d)\,
                     v(\theta',s')\dd s'\dd\theta'.
\end{equation}
On the support of the cutoff derivatives set
\[
 p=s-s',\qquad a=\tan(\tfrac\theta2)=e^{-t},\qquad
 y=2\arctan(a\lambda),\quad -1<\lambda<1.
\]
Then
\begin{equation}\label{eq:shifted-kernel}
 (\sin\theta)^{-\beta}K_\beta(d)
 =\frac{1}{2^{\beta+1}\pi}\int_{-1}^1
 \paren{\frac{1+a^2}{1+a^2\lambda^2}}^\beta
 \paren{\frac{\sin\theta'}{\cosh(p+iy)-\cos\theta'}}^\beta
 (1-\lambda^2)^{\beta-1}\dd\lambda .
\end{equation}
The power is continued from $y=0$. The integrand and its derivatives
of order at most one in each of $s$ and the cutoff variable are
bounded by $C(1-\lambda^2)^{\beta-1}e^{-\abs p/2}$.
\end{lem}

\begin{proof}
By local elliptic regularity $v$ is smooth. Apply \eqref{eq:angular-laplacian}
in the primed variables to $\chi K_\beta$ from \eqref{eq:fundamental-window}
and \eqref{eq:window-cutoffs}. Since $\chi=1$ near $(\theta,s)$,
\[
 (H+\epsilon^2)(\chi K_\beta)
 =\delta_{(\theta,s)}-\sin^2\theta'\,(\chi''+2\chi'\partial')K_\beta .
\]
Testing against $v$ gives zero on the left since $(H+\epsilon^2)v=0$.
The factor $\sin^2\theta'$ cancels the denominator in $\dd\mu$,
giving \eqref{eq:radial-cutoff}.
To justify the test, first cut off $\chi K_\beta$ between $d=A$ and
$d=A+1$ with bounded first and second derivatives. By distributional
duality we can then move $H+\epsilon^2$ onto $v$. The annulus has area
$2\pi(\cosh(A+1)-\cosh A)=O(e^A)$. By Cauchy--Schwarz the extra
terms are bounded by
\[
 Ce^{-\beta A}e^{\frac A2}\norm v_{L^2(\{A<d<A+1\})}
 \le C'e^{-\epsilon A}\norm v_B
 \begin{cases}
 \paren{1+\frac{A+1}{\ell}}^{\frac12}&\text{in a funnel},\\
 1&\text{in a strip}.
 \end{cases}
\]
Here the norm on the annulus is taken on the lift of $B$. The
factor in the funnel counts periods using $\abs{\nabla s'}\le1$.
Let $A\to\infty$ for fixed $\epsilon$ and, in the funnel, fixed $\ell$.
We verify absolute convergence in \eqref{eq:radial-cutoff} using
\eqref{eq:shifted-kernel} at the end of the proof.

We shift the contour in \eqref{eq:fundamental-window} to obtain
\eqref{eq:shifted-kernel}. For a fixed source point on the support of
the cutoff derivatives set
\[
 e^{i\varphi}=
 \frac{\cos\theta\cosh p-\cos\theta'+i\sin\theta\sinh p}
      {\sin\theta\sin\theta'\sinh d}.
\]
This quotient has modulus one by \eqref{eq:angular-distance}, since
\[
 \begin{aligned}
 (\cos\theta\cosh p-\cos\theta')^2+\sin^2\theta\sinh^2p
 &=(\cosh p-\cos\theta\cos\theta')^2-\sin^2\theta\sin^2\theta'\\
 &=\sin^2\theta\sin^2\theta'\sinh^2d .
 \end{aligned}
\]
On the support of the cutoff derivatives, \eqref{eq:strip-cutoff} gives
$\abs p\ge\tfrac12$ in the strip and \eqref{eq:funnel-cutoff} gives
$\theta<\theta'$ in the funnel.
In the latter case the numerator is positive when $p=0$.
Thus we may take $\abs\varphi<\pi$. For $\abs{\Im b}<\pi$,
$\Im \mathcal U=\sinh d\sinh(\Re b)\sin(\Im b)$ vanishes only on the real
or imaginary axis. There $\mathcal U\ge\cosh d-\sinh d=e^{-d}$, so
$\mathcal U^{-\beta}$ with the principal logarithm is holomorphic.
It decays exponentially as
$\abs{\Re b}\to\infty$ between the two lines. Shift $b$ to
$b+i\varphi$ in the last integral of \eqref{eq:fundamental-window}.
With $\lambda=\tanh(\tfrac b2)$, \eqref{eq:angular-distance} gives
\begin{align*}
 &(1-\lambda^2)\sin\theta\sin\theta'
   \big(\cosh d+\sinh d\cosh(b+i\varphi)\big)\\
 ={}&(1-\lambda^2)(\cosh p-\cos\theta\cos\theta')
   +(1+\lambda^2)(\cos\theta\cosh p-\cos\theta')
   +2i\lambda\sin\theta\sinh p\\
 ={}&\frac{2}{1+a^2}
   \big((1-a^2\lambda^2)\cosh p-(1+a^2\lambda^2)\cos\theta'
                   +2ia\lambda\sinh p\big)\\
 ={}&\frac{2(1+a^2\lambda^2)}{1+a^2}
    \big(\cosh(p+2i\arctan(a\lambda))-\cos\theta'\big).
\end{align*}

We continue the power of $\cosh(p+iy)-\cos\theta'$ from $y=0$.
In the funnel, for $\abs y\le\tfrac\pi6$ and
$\tfrac\pi4\le\theta'\le\tfrac\pi3$,
\[
 \Re\big(\cosh(p+iy)-\cos\theta'\big)
 \ge \big(\cos(\tfrac\pi6)-\cos(\tfrac\pi4)\big)\cosh p .
\]
In the strip set $\sigma=\operatorname{sgn}p$. For every real $y$,
\begin{equation}\label{eq:strip-phase}
 \cosh(p+iy)-\cos\theta'
 =\tfrac12e^{\abs p+i\sigma y}
   \prod_\pm(1-e^{-\abs p-i\sigma y\pm i\theta'}).
\end{equation}
The last two factors have real part at least $1-e^{-\frac12}$.
Take their principal logarithms and use $\abs p+i\sigma y$ for
the logarithm of the exponential. For $y=2\arctan(a\lambda)$ these
branches agree with the shifted power by continuity from $\lambda=0$.
Substituting the expression for $\mathcal U(d,b+i\varphi)$ and
$\dd b=\tfrac{2\dd\lambda}{1-\lambda^2}$ in \eqref{eq:fundamental-window}
after the contour shift gives \eqref{eq:shifted-kernel}.
This identity holds near the cutoff support, so we can differentiate
in the source variable after eliminating $\varphi$. In the funnel
$\partial'=\partial_{\theta'}$ with $\theta'$ bounded away from
$0,\pi$. In the strip $\partial'=\partial_{s'}$ and $\abs p\ge\tfrac12$.
In both cases
\[
 \abs{\cosh(p+iy)-\cos\theta'}\ge c\cosh p,\qquad
 \abs{\sinh(p+iy)}+\abs{\cosh(p+iy)}\le 2\cosh p .
\]
Thus the integrand and its $\partial'$ derivative are bounded by
\[
 C(1-\lambda^2)^{\beta-1}e^{-\frac{\abs p}{2}} .
\]
The bound is unchanged after one $s$ derivative.
The weight in $\lambda$ is integrable. In the strip
$e^{-\abs p/2}\in L^2(\R)$. In the funnel, folding the $s'$ integral
onto one period gives the majorant
\[
 k_\ell(p)=\sum_{j\in\Z}e^{-\abs{p+j\ell}/2}.
\]
For fixed $\ell>0$ the series converges uniformly on $[0,\ell]$, so
$k_\ell\in L^2(0,\ell)$. Since $\dd s'\dd\theta'\le\dd\mu$ and
$0<\theta'<\pi$, Cauchy--Schwarz in $(s',\theta')$ gives absolute
convergence in \eqref{eq:radial-cutoff} and justifies differentiation
and the interchange of integrals.
\end{proof}

Set $V(\theta,s)=(\sin\theta)^{-\beta}v(\theta,s)=(\cosh t)^\beta v(t,s)$.
We now recover $V$ from its limit at $\theta=0$.

\begin{lem}\label{lem:window-recovery}
Let $v$ be as in Lemma~\ref{lem:window-kernel}. For $s\in E$ the
following limit exists.
\[
 G(s)=\lim_{\theta\downarrow0}V(\theta,s).
\]
The function $G$ extends holomorphically to $s+iy$ with $s\in E$ and
$\abs y<\tfrac\pi6$ in the funnel or $y\in\R$ in the strip.
For $s,\theta$ as in \eqref{eq:window-cutoffs} and
$a=\tan(\tfrac\theta2)$,
\begin{equation}\label{eq:angular-recovery}
 V(\theta,s)=\int_{-1}^1
 \paren{\frac{1+a^2}{1+a^2\lambda^2}}^\beta
 G\big(s+2i\arctan(a\lambda)\big)
 \frac{(1-\lambda^2)^{\beta-1}\dd\lambda}{\mathrm B(\frac12,\beta)} .
\end{equation}
Throughout these regions, including $\abs y=\tfrac\pi6$ in the funnel,
\begin{equation}\label{eq:boundary-uniform}
 \norm{G(\cdot+iy)}_{L^2(E)}+\norm{G'(\cdot+iy)}_{L^2(E)}\le C\norm v_B .
\end{equation}
On the real axis we have
\begin{equation}\label{eq:boundary-real}
 \norm G_{L^2(E)}\le C\sqrt\epsilon\norm v_B .
\end{equation}
In the strip we also have
\begin{equation}\label{eq:boundary-shift}
 \norm{G(\cdot\pm2\pi i)+G}_{L^2(E)}\le C\epsilon\norm v_B .
\end{equation}
\end{lem}

\begin{proof}
In Lemma~\ref{lem:window-kernel}, multiply \eqref{eq:radial-cutoff}
by $(\sin\theta)^{-\beta}$ and substitute \eqref{eq:shifted-kernel}.
As $\theta\downarrow0$, both $a$ and $y$ tend to zero. The two
factors raised to the power $\beta$ become independent of $\lambda$,
leaving the beta integral
\[
 \int_{-1}^1(1-\lambda^2)^{\beta-1}\dd\lambda
 =\int_0^1 x^{-1/2}(1-x)^{\beta-1}\dd x
 =\mathrm B(\tfrac12,\beta).
\]
By the bound in Lemma~\ref{lem:window-kernel}, dominated convergence gives
\begin{equation}\label{eq:boundary-integral}
 G(s)=\frac{\mathrm B(\tfrac12,\beta)}{2^{\beta+1}\pi}
 \int\left[(\chi''+2\chi'\partial')
 \paren{\frac{\sin\theta'}{\cosh(s-s')-\cos\theta'}}^\beta\right]
 v(\theta',s')\dd s'\dd\theta' .
\end{equation}
For $s+iy$ use the principal logarithm in the funnel and
\eqref{eq:strip-phase} from the proof of Lemma~\ref{lem:window-kernel}
in the strip to continue the kernel in \eqref{eq:boundary-integral}.
Extend the lifted $v$ by zero outside its domain.
By Cauchy--Schwarz in $\theta'$,
\[
 \abs{G(s+iy)}+\abs{G'(s+iy)}
 \le C\int_\R e^{-\frac{\abs{s-s'}}2}
 \left(\int_0^\pi\frac{\abs{v(\theta',s')}^2}{\sin^2\theta'}\dd\theta'\right)^{\frac12}\dd s'.
\]
Young's inequality in $s'$ gives \eqref{eq:boundary-uniform}.
In the funnel the bound is uniform in $\ell$ since the periodized
kernel from the proof of Lemma~\ref{lem:window-kernel} satisfies
\[
 \norm{k_\ell}_{L^1(0,\ell)}
 =\int_0^\ell\sum_{j\in\Z}e^{-\abs{p+j\ell}/2}\dd p
 =\int_\R e^{-\abs p/2}\dd p=4.
\]

For $\theta>0$, use \eqref{eq:shifted-kernel} in \eqref{eq:radial-cutoff}
of Lemma~\ref{lem:window-kernel} and integrate first in $s',\theta'$.
Since $p+iy=(s+iy)-s'$, applying \eqref{eq:boundary-integral} at
$s+iy=s+2i\arctan(a\lambda)$ gives \eqref{eq:angular-recovery}.
For $0<\theta\le\tfrac14$ the factor before $G$ in \eqref{eq:angular-recovery} is $1+O(\theta^2)$
and $\abs{2\arctan(a\lambda)}\le\theta$. Integrating $G'$ along
the vertical segment, averaging in $\lambda$ and using
\eqref{eq:boundary-uniform} gives
\[
 \norm{V(\theta,\cdot)-G}_{L^2(E)}
 \le C\theta^2\norm G_{L^2(E)}
     +C\theta\sup_{\abs y\le\theta}\norm{G'(\cdot+iy)}_{L^2(E)}
 \le C'\theta\norm v_B .
\]

To gain a factor $\sqrt\epsilon$, use
$\abs v^2\dd\mu=(\sin\theta)^{2\epsilon-1}\abs V^2\dd\theta\dd s$.
Since
\[
 \int_0^{\frac14}(\sin\theta)^{2\epsilon-1}\dd\theta\asymp\frac1\epsilon,
 \qquad
 \int_0^{\frac14}\theta^2(\sin\theta)^{2\epsilon-1}\dd\theta\le C,
\]
integrating $\abs G^2\le2\abs V^2+2\abs{V-G}^2$ against this weight gives
\[
 \frac{\norm G_{L^2(E)}^2}{\epsilon}
 \le C\int_0^{\frac14}\big(\norm{V(\theta,\cdot)}_{L^2(E)}^2
          +\theta^2\norm v_B^2\big)(\sin\theta)^{2\epsilon-1}\dd\theta
 \le C'\norm v_B^2 .
\]
This proves \eqref{eq:boundary-real}.

In the strip use \eqref{eq:strip-phase} from the proof of
Lemma~\ref{lem:window-kernel} in \eqref{eq:boundary-integral}.
For $\sigma=\operatorname{sgn}(s-s')$, shifting $s$ by $\pm2\pi i$
multiplies the kernel and its $\partial_{s'}$ derivative by
\[
 e^{\mp2\pi i\sigma\beta}=-e^{\mp2\pi i\sigma\epsilon}=-1+O(\epsilon).
\]
Apply the convolution estimate for \eqref{eq:boundary-uniform} to
$G(s\pm2\pi i)+G(s)$ to obtain \eqref{eq:boundary-shift}.
\end{proof}

\begin{lem}\label{lem:homogeneous-window}
For either choice of $B,I_t,J$ in \eqref{eq:layer-regions} and
$L^{-1}\le\epsilon\le1$, every $L^2(B)$ solution of $(H+\epsilon^2)v=0$
satisfies
\[
 \int_J\sup_{t\in I_t}\cosh t\,\abs{v(t,s)}^2\dd s
 \le C\epsilon\norm v_B^2 .
\]
\end{lem}

\begin{proof}
To use \eqref{eq:angular-recovery} in Lemma~\ref{lem:window-recovery}
we need the factor $\sqrt\epsilon$ also for complex translates of $G$.
We prove
\begin{equation}\label{eq:complex-translate}
 \sup_{\abs \tau\le R_{\mathrm C}}\norm{G(\cdot+\tau)}_{L^2(J)}
 \le C\sqrt\epsilon\norm v_B,\qquad
 R_{\mathrm C}=\begin{cases}\tfrac1\Phi&\text{in a funnel},\\4&\text{in a strip}.\end{cases}
\end{equation}
In the funnel pair $G(\cdot+\tau)$ with a unit vector of $L^2(J)$.
Real translations preserve the norm. Use \eqref{eq:boundary-real} and
\eqref{eq:boundary-uniform} in Lemma~\ref{lem:window-recovery} on
$\Im\tau=0$ and $\Im\tau=\pm\tfrac\pi6$, respectively.
The three-lines theorem gives, for $\abs\tau\le\tfrac1\Phi$,
\[
 \norm{G(\cdot+\tau)}_{L^2(J)}
 \le C(\sqrt\epsilon)^{1-\frac{6\abs{\Im \tau}}{\pi}}\norm v_B
 = C\sqrt\epsilon\,\epsilon^{-\frac{3\abs{\Im \tau}}{\pi}}\norm v_B
 \le C'\sqrt\epsilon\norm v_B,
\]
since $\epsilon\ge L^{-1}$ and $\log L\le\Phi$ by \eqref{eq:shear-cutoff}.

For the strip, substitute $D=3T+2$ from \eqref{eq:layer-scales} into
\eqref{eq:strip-region} to get $J=(-h+3T+2,h-3T-2)$. Thus
$J+x\subset(-h+2,h-2)\subset E$ for $\abs x\le3T$ by \eqref{eq:strip-cutoff}.
By \eqref{eq:boundary-real}
and \eqref{eq:boundary-shift} in Lemma~\ref{lem:window-recovery},
\[
 \norm{G(\cdot+x\pm2\pi i)}_{L^2(J)}
 \le\norm G_{L^2(E)}+\norm{G(\cdot\pm2\pi i)+G}_{L^2(E)}
 \le C\sqrt\epsilon\norm v_B .
\]
This bounds the translates on the horizontal sides of the rectangles
$\abs{\Re \tau}\le3T$, $0\le\pm\Im \tau\le2\pi$. On the vertical
sides \eqref{eq:boundary-uniform} in Lemma~\ref{lem:window-recovery}
gives only $C\norm v_B$. To gain $\sqrt\epsilon$ there as well,
apply the maximum principle to the pairings of
\[
          \exp\big(-\cosh(\tfrac{\tau\mp i\pi}3)\big)\,G(\cdot+\tau)
\]
with unit vectors of $L^2(J)$. The multiplier has modulus at most
one, so the horizontal sides satisfy the desired bound.
On the vertical sides
\[
 \Re\cosh\paren{\frac{\tau\mp i\pi}{3}}
 =\cosh T\cos\paren{\frac{\Im \tau\mp\pi}{3}}
 \ge\frac12\cosh T\ge\frac{e^T}{4}=\Phi .
\]
Thus the multiplier has modulus at most $e^{-\Phi}\le\sqrt\epsilon$
there. The two rectangles cover $\abs \tau\le4$ and the multipliers
are bounded away from zero on this disk. This proves
\eqref{eq:complex-translate}.

We now use Cauchy's formula to take the supremum along each normal.
For $t\in I_t$ we have $\theta\le\tfrac{R_{\mathrm C}}2$, since
$\theta\le2e^{-T}=\tfrac{1}{2\Phi}$ in the funnel and
$\theta\le\tfrac\pi2$ in the strip. Also
\[
 \sqrt{\cosh t}\,\abs v=(\sin\theta)^\epsilon\abs V,\qquad
 \abs{2\arctan(a\lambda)}\le\theta .
\]
In \eqref{eq:angular-recovery} of Lemma~\ref{lem:window-recovery}
the weight before $G$ is bounded by
$2^\beta$ and the measure has mass one. Since $\abs{\tau-iy}\ge\tfrac{R_{\mathrm C}}2$
for $\abs \tau=R_{\mathrm C}$ and $\abs y\le\tfrac{R_{\mathrm C}}2$, Cauchy's formula gives
\[
 \sup_{t\in I_t}\sqrt{\cosh t}\,\abs{v(t,s)}
 \le C\sup_{\abs y\le\tfrac{R_{\mathrm C}}2}\abs{G(s+iy)}
 \le\frac C{\pi R_{\mathrm C}}\int_{\abs \tau=R_{\mathrm C}}\abs{G(s+\tau)}\,\abs{\dd \tau}.
\]
Minkowski's inequality and \eqref{eq:complex-translate} now give
\[
 \norm{\sup_{t\in I_t}\sqrt{\cosh t}\,\abs{v(t,\cdot)}}_{L^2(J)}
 \le\frac C{\pi R_{\mathrm C}}\int_{\abs \tau=R_{\mathrm C}}\norm{G(\cdot+\tau)}_{L^2(J)}\,\abs{\dd \tau}
 \le C'\sqrt\epsilon\norm v_B .\qedhere
\]
\end{proof}

\begin{lem}\label{lem:model-window}
Let $H=\Delta-\tfrac14$ for the nonnegative Laplacian, acting on
$B$ as a differential expression without boundary conditions.
For either choice of $B,I_t,J$ in \eqref{eq:layer-regions}
and $L^{-1}\le\epsilon\le1$, every smooth $f$
with $f,Hf\in L^2(B)$ satisfies
\[
 \int_J\sup_{t\in I_t}\cosh t\,\abs{f(t,s)}^2\dd s
 \le C\big(\epsilon\norm f_B^2+\epsilon^{-3}\norm{Hf}_B^2\big).
\]
The norms use hyperbolic area and $C$ is absolute.
\end{lem}

\begin{proof}
Extend $(H+\epsilon^2)f$ by zero to the complete cylinder in the
funnel case and to $\HH^2$ in the strip case. Denote this extension
by $F$. On the complete surface
\[
 \Delta=-\frac1{\cosh t}\partial_t(\cosh t\,\partial_t)
        -\frac1{\cosh^2t}\partial_s^2 .
\]
Conjugating from hyperbolic area to $\dd t\dd s$ gives
\begin{equation}\label{eq:fermi-conjugation}
 \sqrt{\cosh t}\,H\,\frac1{\sqrt{\cosh t}}
 =-\partial_t^2+\operatorname{sech}^2t\big(\tfrac14-\partial_s^2\big)\ge0 .
\end{equation}
Take $u=(H+\epsilon^2)^{-1}F$ on this surface and $v=f-u$ on $B$.
Then $(H+\epsilon^2)v=0$ on $B$. Pairing $(H+\epsilon^2)u=F$
with $u$ and dropping the nonnegative term with $\operatorname{sech}^2t$
in \eqref{eq:fermi-conjugation} gives
\[
 \norm{\partial_t(\sqrt{\cosh t}\,u)}_{L^2(\dd t\dd s)}^2+
 \epsilon^2\norm u^2\le \norm F\norm u .
\]
Thus $\epsilon^2\norm u\le\norm F$ and
$\epsilon\norm{\partial_t(\sqrt{\cosh t}\,u)}_{L^2(\dd t\dd s)}\le\norm F$.
On almost every normal $\sqrt{\cosh t}\,u$ belongs to $H^1(\R)$
and tends to zero at $-\infty$. Integrating the derivative of
$\cosh t\,\abs u^2$ and applying Cauchy--Schwarz gives
\begin{equation}\label{eq:forced-window}
 \int\sup_t\cosh t\,\abs{u(t,s)}^2\dd s
 \le 2\norm u\norm{\partial_t(\sqrt{\cosh t}\,u)}_{L^2(\dd t\dd s)}
 \le 2\epsilon^{-3}\norm F^2 .
\end{equation}
By the definition of $F$ and $\epsilon^2\norm u\le\norm F$,
\begin{equation}\label{eq:window-data}
 \norm F\le\norm{Hf}_B+\epsilon^2\norm f_B,\qquad
 \norm v_B\le2\norm f_B+\epsilon^{-2}\norm{Hf}_B .
\end{equation}
Since $f=u+v$, use \eqref{eq:forced-window} for $u$ and
Lemma~\ref{lem:homogeneous-window} for $v$. Applying
\eqref{eq:window-data} gives
\[
 \int_J\sup_{t\in I_t}\cosh t\,\abs{f(t,s)}^2\dd s
 \le C\big(\epsilon^{-3}\norm F^2+\epsilon\norm v_B^2\big)
 \le C'\big(\epsilon\norm f_B^2+\epsilon^{-3}\norm{Hf}_B^2\big).\qedhere
\]
\end{proof}

Fix a final chamber $v$ with $k_v>0$ and write $X=Y_v$ as in \eqref{eq:chamber-surface}.
In the notation of Lemma~\ref{lem:layer-location}, the union of the layers
is $\mathcal A=\bigcup_B\mathcal A_B$. Recall that $Pf=\1_{\mathcal A}f$. Set
\[
 H_X=\Delta_X-\tfrac14,\qquad
 \Pi_\epsilon=\1_{[\frac14-\epsilon^2,\frac14+\epsilon^2]}(\Delta_X).
\]

\begin{lem}\label{lem:layer-resolvent}
For every choice of stationary cuts in Proposition~\ref{prop:ports}(\ref{it:ports-matrix})
and every final chamber $v$ with $k_v>0$,
\begin{equation}\label{eq:projected-window}
 \norm{P\Pi_\epsilon P}\le C\epsilon\qquad(\epsilon\ge L^{-1}).
\end{equation}
On $\Gamma_\Omega$ and the two closed rectangles of Figure~\ref{fig:contour},
\begin{equation}\label{eq:resP}
 \norm{P R_X(z)P}_{L^2(X)\to L^2(X)}\le\frac{C}{r}.
\end{equation}
Both bounds are uniform in the initial pair and the choice of stationary cuts.
\end{lem}

\begin{proof}
Since $\Pi_\epsilon=\1_{[-\epsilon^2,\epsilon^2]}(H_X)$,
for $L^{-1}\le\epsilon\le1$ and $f=\Pi_\epsilon f$ we have
$\norm{H_Xf}\le\epsilon^2\norm f$. Also $f$
is smooth by local elliptic regularity. Use Lemma~\ref{lem:model-window}
in \eqref{eq:layer-mass} and sum over $B$. By
$\sum_B\1_B\le3$ in Lemma~\ref{lem:layer-location},
\[
 \begin{aligned}
 \norm{Pf}^2=\int_{\mathcal A}\abs f^2\dd\mu
 &\le2\sum_B\int_J\sup_{t\in I_t}\cosh t\,\abs{f(t,s)}^2\dd s\\
 &\le C\sum_B\big(\epsilon\norm f_B^2+\epsilon^{-3}\norm{H_Xf}_B^2\big)
 \le C'\epsilon\norm f^2 .
 \end{aligned}
\]
Since $P$ and $\Pi_\epsilon$ are orthogonal projections,
\[
 \norm{P\Pi_\epsilon P}
 =\norm{(P\Pi_\epsilon)(P\Pi_\epsilon)^*}
 =\norm{P\Pi_\epsilon}^2\le C\epsilon.
\]
For $\epsilon>1$, \eqref{eq:projected-window} follows from $\norm{\Pi_\epsilon}\le1$.

To prove \eqref{eq:resP}, set $a=z-\tfrac12$ and $s=\abs a$. Then
\[
 R_X(z)=(H_X+a^2)^{-1}.
\]
Let $x$ be the spectral variable of $H_X$. On the two closed
rectangles of Figure~\ref{fig:contour}, $\min(\Re a,\abs{\Im z})\ge r$.
We split the spectrum at $\abs x=2s^2$ since $\abs{a^2}=s^2$.
For $\abs x\le2s^2$ use
$\abs{x+a^2}\ge\abs{\Im(a^2)}=2\Re a\,\abs{\Im z}$.
For $2^js^2<\abs x\le2^{j+1}s^2$ with $j\ge1$ we have
$\abs{x+a^2}\ge\abs x-s^2\ge2^{j-1}s^2$.
By Cauchy--Schwarz in the spectral representation,
\[
 \abs{\langle R_X(z)P f,P g\rangle}
 \le \norm{\abs{H_X+a^2}^{-1/2}P f}\,
      \norm{\abs{H_X+a^2}^{-1/2}P g}.
\]
Thus $\norm{P R_X(z)P}\le\norm{P\abs{H_X+a^2}^{-1}P}$.
For the positive operator on the right we may enlarge each interval
$2^js^2<\abs x\le2^{j+1}s^2$ to $\abs x\le2^{j+1}s^2$ after bounding
the multiplier by $(2^{j-1}s^2)^{-1}$. The corresponding projection is
$\Pi_{2^{(j+1)/2}s}$. Since $s\ge r\ge L^{-1}$ we may use
\eqref{eq:projected-window} with $\epsilon=\sqrt2\,s$ and
$\epsilon=2^{(j+1)/2}s$, respectively. Using $s\le\Re a+\abs{\Im z}$ gives
\[
 \begin{aligned}
 \norm{P R_X(z)P}
 &\le\frac{\norm{P\Pi_{\sqrt{2}\,s}P}}{2\Re a\,\abs{\Im z}}
      +\sum_{j\ge1}\frac{\norm{P\Pi_{2^{(j+1)/2}s}P}}{2^{j-1}s^2}\\
 &\le C\left(\frac{s}{\Re a\,\abs{\Im z}}
                    +\frac1s\sum_{j\ge1}2^{-j/2}\right)
 \le\frac{C'}r .
 \end{aligned}
\]
On the remaining part of $\Gamma_\Omega$, $\Re z=3$ and $\abs{\Im z}<5r$.
Since $\Re(z(1-z))=-6+O(r^2)$ and $\Delta_X\ge0$, we have
$\norm{R_X(z)}\le(6-25r^2)^{-1}$. This proves \eqref{eq:resP}.
\end{proof}

\subsection{Poisson kernels at the two ends of a turn}\label{sec:multi}

Keep $v,X$ and $P$ as in Lemma~\ref{lem:layer-resolvent}.
For $A=B_e\gamma B_f^{-1}$ we recover $h_A$ in \eqref{eq:turn}
from the Poisson kernels at $L_e$ and $\gamma L_f$. We estimate the
sources in Lemma~\ref{lem:weighted-sources} and sum the pairings of
Lemma~\ref{lem:lift-pairing} over $\gamma\in\Gamma_v$ to obtain
\eqref{eq:sourceidentity} in Lemma~\ref{lem:turn-resolvent}.

\begin{figure}[!ht]
\centering
\begin{tikzpicture}[x=1cm,y=1cm,font=\small,deep]
 \fill[deep!5] (-1.95,-.36) rectangle (0,1.95);
 \fill[accent!11] (2.65,-.36) rectangle (5.05,1.95);
 \fill[deep!9] (5.05,-.36) rectangle (7.45,1.95);
 \draw (0,-.45)--(0,2.05) node[above] {$L_e$};
 \draw[thin,accent] (2.65,-.43)--(2.65,1.95);
 \draw[thin,dashed] (5.05,-.43)--(5.05,1.95);
 \draw[thin] (7.45,-.43)--(7.45,1.95);
 \draw[->] (-2.1,-.36)--(10.55,-.36) node[right] {$t_e$};
 \draw[very thick,accent] (-1.85,.18)--(2.65,.18)
   .. controls (3.95,.18) and (3.75,1.32) .. (5.05,1.32)--(10.35,1.32);
 \draw[thick,dashed] (-1.85,.18)--(5.05,.18)
   .. controls (6.35,.18) and (6.15,1.32) .. (7.45,1.32)--(10.35,1.32);
 \node at (-.98,.85) {chamber};
 \node[accent] at (3.85,1.66) {$J_e^{\rm in}$};
 \node at (6.25,1.66) {$J_e^{\rm out}$};
 \node at (1.32,.84) {$W_e^{\rm out}=-P_e$};
 \node at (8.95,.75) {$W_e^{\rm out}=0$};
 \node[below] at (0,-.43) {$0$};
 \node[below] at (2.65,-.43) {$T_e$};
 \node[below] at (5.05,-.43) {$T_e+\frac12$};
 \node[below] at (7.45,-.43) {$T_e+1$};
\end{tikzpicture}
\caption{The cutoffs $\chi_e^{\rm in}$ (solid) and $\chi_e^{\rm out}$
(dashed) rise on successive halves of the layer. On the support of
$J_e^{\rm in}$ we have $W_e^{\rm out}=-P_e$.}\label{fig:sources}
\end{figure}
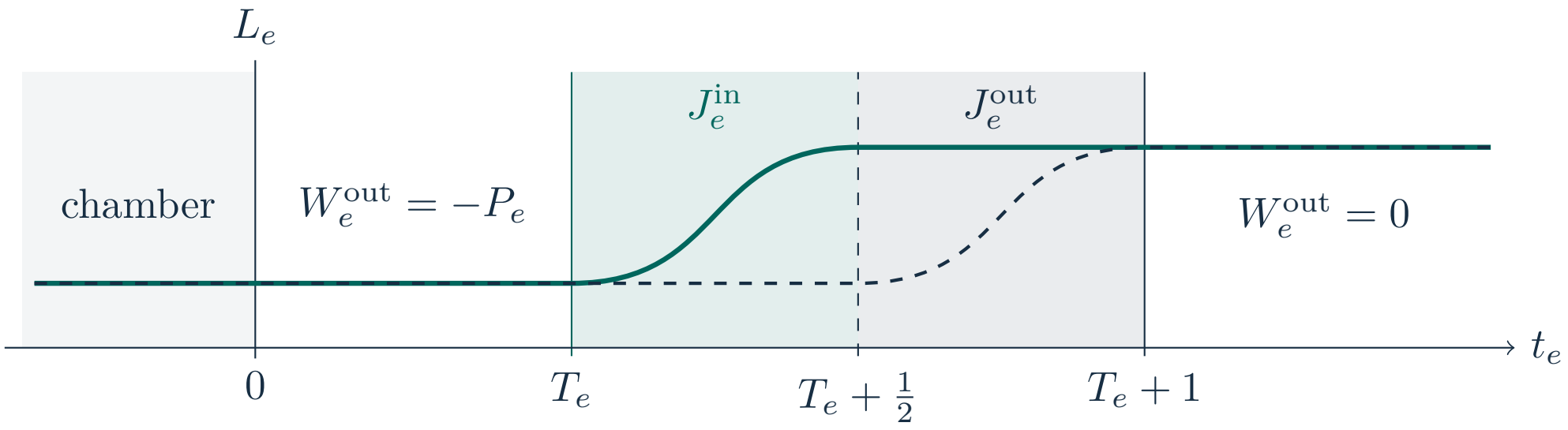

Borthwick~\cite[Proposition~4.2]{borthwick} uses two ordered cutoffs
to express the relative scattering matrix in terms of the resolvent.
Here we place the cutoffs at each port (Figure~\ref{fig:sources})
so that the diagonal entry $\mathcal H_{ee}$ in \eqref{eq:turn-matrix}
excludes only the return to the same lift, corresponding to $\gamma=1$.
Take a smooth nondecreasing function $\chi_0$ equal to zero on
$(-\infty,0]$ and one on $[1,\infty)$. At a lifted port $e$, recall that
$t_e$ is the signed distance to $L_e$, positive into the band.
With $T_e$ from \eqref{eq:fixedlayers}, set
\begin{subequations}
\begin{equation}\label{eq:ordered-cutoffs}
 \chi_e^{\rm in}=\chi_0\big(2(t_e-T_e)\big),\qquad
 \chi_e^{\rm out}=\chi_0\big(2(t_e-T_e)-1\big).
\end{equation}
Write $q_e=B_ep$ in the $e$-frame of \eqref{eq:port-frame} and abbreviate
$t=t_e$ and $w=w_{i(e)}$. Recall that $R_e=e^{w-2}$ and
$\zeta=z(1-z)$. For $\nu\in\{\mathrm{in},\mathrm{out}\}$ and a real
boundary point $x$ with $\abs x<e^2$ in this frame set
\begin{equation}\label{eq:poisson-source}
 P_e(p,x)=\left(\frac{\Im q_e}{(q_e-x)(\bar q_e-x)}\right)^z,\qquad
 W_e^\nu=(\chi_e^\nu-1)P_e,\qquad
 J_e^\nu=[\Delta,\chi_e^\nu]P_e .
\end{equation}
\end{subequations}
Thus $W_e^\nu$ agrees with $-P_e$ on the chamber side and vanishes
near $x$. Its source $J_e^\nu$ is supported where the cutoff varies.

The layers embed disjointly in $X$ by \eqref{eq:port-arcs}. We also write
$J_e^\nu$ for the source on $X$ extended by zero off its layer.
With the weights \eqref{eq:port-weight} and $\rho=r$, set
\begin{equation}\label{eq:source-operators}
 S_\nu(\mathbf x)\mathbf c=\sum_{e\in v} c_e\omega(e)J_e^\nu(x_e),
 \qquad S_\nu(\mathbf x)\colon\ell^2\longrightarrow L^2(X).
\end{equation}
We suppress the dependence on $z$. In \eqref{eq:sourceidentity} of
Lemma~\ref{lem:turn-resolvent} we pair $S_{\rm in}$ and $S_{\rm out}$
through $P R_X(z)P$ using the transpose
$S^t f=\overline{S^*\bar f}$. It depends complex linearly on $S$
and satisfies $\norm{S^t}=\norm S$.

\begin{lem}\label{lem:weighted-sources}
Let $u=\Re z>\tfrac12$ and $\abs x<e^2$. The functions $W_e^\nu,J_e^\nu$
are jointly holomorphic in $z,x$ with values in $L^2(\HH^2)$ and satisfy
\begin{equation}\label{eq:plane-decay}
 \abs{W_e^\nu(p,x)}+\abs{J_e^\nu(p,x)}\le C_Q e^{-u d(B_ep,i)}
 \quad(\abs z\le2\Omega).
\end{equation}
For $z$ in any compact subset $K$ of $\Re z>\tfrac12$,
\eqref{eq:plane-decay} holds with $C_K$ in place of $C_Q$.
The operators $S_\nu(\mathbf x)$ are jointly holomorphic for
$\Re z>\tfrac12$, $\abs{x_e}<e^2$. They satisfy
\begin{equation}\label{eq:layerestimate}
 P S_\nu=S_\nu,\qquad
 \norm{S_\nu(\mathbf x)}_{\ell^2\to L^2(X)}\le C_Q\sqrt r
 \quad(\abs z\le2\Omega).
\end{equation}
\end{lem}

\begin{proof}
For real $x$ the change of coordinates $q_e\mapsto-\tfrac1{q_e-x}$ is
an isometry. Writing $Y$ for the imaginary part in this coordinate,
we have $P_e=Y^z$ and $-Y^2\partial_Y^2 Y^z=z(1-z)Y^z$.
By \eqref{eq:poisson-source},
\begin{equation}\label{eq:plane-source-equation}
 (\Delta-\zeta)P_e=0,\qquad
 (\Delta-\zeta)W_e^\nu=[\Delta,\chi_e^\nu]P_e=J_e^\nu .
\end{equation}
For complex $x$ we need $P_e$ only on $t\le T_e+1$.
On $L_e$ we have $|q_e|=R_e$ and on the chamber side $|q_e|\ge R_e$.
Since $\abs{\nabla\log\abs{q_e}}\le1$ and $w-T_e\to\infty$ uniformly
by \eqref{eq:layer-clearance} in the proof of
Proposition~\ref{prop:ports}(\ref{it:ports-weights}), we get
\[
 \abs{q_e}\ge R_e e^{-\max\{t,0\}}\ge e^{w-T_e-3}\longrightarrow\infty .
\]
We may therefore write
\[
 P_e(p,x)=\left(\frac{\Im q_e}{\abs{q_e}^2}\right)^z
   \left(1-\frac{x}{q_e}\right)^{-z}\left(1-\frac{x}{\bar q_e}\right)^{-z}
\]
using logarithms zero at $x=0$ in the last two factors.
Thus \eqref{eq:plane-source-equation} holds on $t\le T_e+1$ for
$\abs x<e^2$ by holomorphy. We extend
$W_e^\nu,J_e^\nu$ by zero where $\chi_e^\nu=1$.

To prove \eqref{eq:plane-decay} take $\abs z\le2\Omega$.
The two factors involving $x$ are bounded since $\abs{\tfrac{x}{q_e}}=o(1)$ uniformly.
Their logarithmic derivatives are bounded as well, since
\[
 \Im q_e\abs{\frac{\partial}{\partial q_e}\log\paren{1-\frac{x}{q_e}}}
 =\frac{\Im q_e\,|x|}{|q_e|\,|q_e-x|}\le\frac{|x|}{|q_e|-|x|},
\]
and the same bound holds with $\bar q_e$ in place of $q_e$.
The logarithmic gradient of $\tfrac{\Im q_e}{\abs{q_e}^2}=\Im(-\tfrac1{q_e})$
has norm one. Hence on $t\le T_e+1$,
\[
 \abs{P_e}+\abs{\nabla P_e}\le C_Q\left(\frac{\Im q_e}{\abs{q_e}^2}\right)^u
                  \le C'_Q e^{-u d(q_e,i)},
 \qquad 2\cosh d(q_e,i)=\frac{1+\abs{q_e}^2}{\Im q_e}.
\]
For $\chi=\chi_e^\nu$ the product rule in \eqref{eq:poisson-source} gives
\[
 \Delta\chi=-\frac{1}{\cosh t}\partial_t(\cosh t\,\chi')
 =-\chi''-\tanh t\,\chi',\qquad
 J_e^\nu=P_e\Delta\chi-2\chi'\partial_tP_e .
\]
This proves \eqref{eq:plane-decay} since $\chi'$ and $\chi''$ are bounded.
On compact subsets of $\Re z>\tfrac12$ we may let the constant
depend on the subset. Since
\[
 \int_{\HH^2}e^{-2u d(q_e,i)}\dd\mu(q_e)
 =2\pi\int_0^\infty e^{-2u s}\sinh s\dd s
 =\frac{2\pi}{4u^2-1}<\infty ,
\]
both functions are jointly holomorphic in $z,x$ with values in
$L^2(\HH^2)$.

The plane integral above grows as $u\downarrow\tfrac12$. To prove
\eqref{eq:layerestimate} we integrate only over the layer of $e$. Use Fermi
coordinates $(t,s)$ about $L_e$ with $s=0$ at $p_e=B_e^{-1}(iR_e)$.
The imaginary axis in the $e$-frame meets $\abs{q_e}=R_e$ orthogonally
at $iR_e$. Thus $B_e^{-1}i$ has coordinates $(\log R_e,0)=(w-2,0)$.
Since $q_e=B_ep$, applying \eqref{eq:fermi-distance} to $p$ and
$B_e^{-1}i$ gives on the layer
\begin{align*}
 &\cosh d(q_e,i)=\cosh d(p,B_e^{-1}i)\\
 ={}&\cosh(w-2-t)+\cosh(w-2)\cosh t(\cosh s-1)
 \ge c e^{w-t}(1+e^{2t}s^2),
\end{align*}
where we used $\cosh s-1\ge\tfrac12s^2$. Use this lower bound in
\eqref{eq:plane-decay} and substitute $y=e^ts$. Then
\begin{align*}
 &\norm{J_e^\nu(x)}_2^2
 \le C_Q\int_{T_e}^{T_e+1}e^{-2u(w-t)}
         \int_\R\frac{\cosh t}{(1+e^{2t}s^2)^{2u}}\dd s\dd t\\
 \le{}& C_Q\int_{T_e}^{T_e+1}e^{-2u(w-t)}e^{-t}\cosh t\dd t
           \int_\R\frac{\dd y}{1+y^2}
 \le C'_Q e^{-2u(w-T_e)} .
\end{align*}
Since $K(\mathcal E)\ge k_v>0$ by \eqref{eq:rank}, $\rho=r$ by
Proposition~\ref{prop:ports}(\ref{it:ports-matrix}). Substituting
$2\log b_e=T_e-3$ from \eqref{eq:fixedlayers} in \eqref{eq:port-weight}
gives $\omega(e)=\sqrt r\,e^{(w-T_e+3)/2}$. Hence
\[
 \norm{\omega(e)J_e^\nu(x)}_2
 \le C_Q\sqrt r\,e^{(w-T_e+3)/2}e^{-u(w-T_e)}
 \le C'_Q\sqrt r\,e^{-(u-\frac12)(w-T_e)}\le C'_Q\sqrt r,
\]
where the last inequality uses \eqref{eq:layer-clearance}.
The extension by zero from each layer to $X$ preserves the $L^2$ norm.
Thus $S_\nu$ is holomorphic in $z$ and the independent $x_e$.
Since each $J_e^\nu$ is supported in $\mathcal A$, we have
$PS_\nu=S_\nu$. By disjointness of the supports in \eqref{eq:source-operators},
\[
 \norm{S_\nu(\mathbf x)\mathbf c}_2^2
 =\sum_e\abs{c_e}^2\norm{\omega(e)J_e^\nu(x_e)}_2^2
 \le C_Q r\norm{\mathbf c}_{\ell^2}^2. \qedhere
\]
\end{proof}

We next recover a single term of \eqref{eq:turn-matrix}.
For $\gamma\in\Gamma_v$ write
$\widetilde W_f^{\rm out}(p,y)=W_f^{\rm out}(\gamma^{-1}p,y)$
and similarly for $\widetilde P_f$.

\begin{lem}\label{lem:lift-pairing}
Let $e,f\in v$, $\gamma\in\Gamma_v$ and $A=B_e\gamma B_f^{-1}$.
For real $z>1$ and independent real $x,y\in[-4,4]$,
\[
 \int_{\HH^2} J_e^{\rm in}(x)\widetilde W_f^{\rm out}(y)\dd\mu
 =\begin{cases}
    0 & e=f,\ \gamma=1,\\
    \dfrac{2\pi}{\mathrm B(z,\frac12)}h_A(z;x,y)&\text{otherwise}.
  \end{cases}
\]
\end{lem}

\begin{proof}
At $\gamma L_f$ use the frame $\widetilde B_f=B_f\gamma^{-1}$, so
\[
 A=B_e\gamma B_f^{-1}=
 \begin{pmatrix}\alpha&\beta\\ c&d\end{pmatrix},\qquad
 \widetilde B_fp=A^{-1}q_e .
\]
On the support of $J_e^{\rm in}(x)$ we have
$\widetilde W_f^{\rm out}(y)=-\widetilde P_f(y)$.
For distinct lifts this follows from \eqref{eq:port-arcs}.
On the identical lift, \eqref{eq:ordered-cutoffs} gives
$t_e\le T_e+\tfrac12$ on this support, so $\chi_e^{\rm out}=0$.

In the $e$-frame the two boundary points are $x$ and $A(y)$.
Set $D_A=\alpha y+\beta-x(cy+d)$. For distinct lifts, by
\eqref{eq:turn-map}, \eqref{eq:turn} and \eqref{eq:turn-bidisk},
\[
 D_A=(\alpha y+\beta)(1+xM_A(y))>0,\qquad D_A^{-2z}=h_A(z;x,y),
\]
including when $A(y)=\infty$. On the identical lift $A=\Id$ and $D_A=y-x$.
When the points are distinct, $D_A\ne0$ and the isometry
\[
 Z=\operatorname{sgn}(D_A)\frac{q_e-x}{\alpha y+\beta-(cy+d)q_e}
                  =e^{s+i\theta}
\]
sends $x,A(y)$ to $0,\infty$. Its matrix has determinant $\abs{D_A}$,
so
\[
 \frac{\Im Z}{\abs Z^2}
 =\abs{D_A}\frac{\Im q_e}{\abs{q_e-x}^2},\qquad
 \Im Z=\frac{\abs{D_A}\Im q_e}{\abs{\alpha y+\beta-(cy+d)q_e}^2}
      =\abs{D_A}\frac{\Im(A^{-1}q_e)}{\abs{A^{-1}q_e-y}^2}.
\]
Substitution in \eqref{eq:poisson-source} gives
\[
 P_e(p,x)=\abs{D_A}^{-z}e^{-zs}\sin^z\theta,\qquad
 \widetilde P_f(p,y)=\abs{D_A}^{-z}e^{zs}\sin^z\theta .
\]
Write $\chi=\chi_e^{\rm in}$. Use \eqref{eq:angular-laplacian} in
\eqref{eq:poisson-source} with $\partial_sP_e=-zP_e$ and
$\partial_\theta P_e=z\cot\theta\,P_e$ to get
\[
 -\widetilde P_f J_e^{\rm in}\dd\mu
 =P_e\widetilde P_f\big(\chi_{ss}-2z\chi_s+
                \chi_{\theta\theta}+2z\cot\theta\,\chi_\theta\big)\dd s\dd\theta .
\]
Using $P_e\widetilde P_f=\abs{D_A}^{-2z}\sin^{2z}\theta$, we obtain
\[
 \int_{\HH^2} J_e^{\rm in}(x)\widetilde W_f^{\rm out}(y)\dd\mu
 =\abs{D_A}^{-2z}\int_{\R\times(0,\pi)}
   \Big\{\partial_s\big[\sin^{2z}\theta(\chi_s-2z\chi)\big]
        +\partial_\theta\big[\sin^{2z}\theta\,\chi_\theta\big]\Big\}
                \dd s\dd\theta .
\]
The ends of $L_e$ avoid $x,A(y)$, so $s$ is bounded on
$L_e$ and hence on $\operatorname{supp}\nabla\chi$ by
$\abs{\nabla s}\le1$. First integrate over
$\eta<\theta<\pi-\eta$. At either endpoint the angular flux is
bounded by $C(\sin\eta)^{2z-1}$ since
$\abs{\chi_\theta}\le\tfrac C{\sin\theta}$.
Letting $\eta\downarrow0$ leaves only the $s$ boundary terms.
Since $\chi_s$ vanishes at both ends and
$\int_0^\pi\sin^{2z}\theta\dd\theta=\mathrm B(z+\tfrac12,\tfrac12)$,
we obtain
\begin{equation}\label{eq:source-flux}
 \int_{\HH^2} J_e^{\rm in}(x)\widetilde W_f^{\rm out}(y)\dd\mu
 =2z\,\mathrm B(z+\tfrac12,\tfrac12)\abs{D_A}^{-2z}
                  \big(\chi(-\infty)-\chi(+\infty)\big).
\end{equation}

The limits $s\to-\infty$ and $s\to+\infty$ correspond to $x$
and $A(y)$, respectively. Since $x$ lies in the interior of the
outward ideal arc of $L_e$, we have $t_e\to+\infty$ as $s\to-\infty$.
The arc $A([-R_f,R_f])$ containing $A(y)$ is disjoint
from $[-R_e,R_e]$ unless the lifts coincide. Thus
\[
 \chi(-\infty)=1,\qquad
 \chi(-\infty)-\chi(+\infty)=
 \begin{cases}
 0 & e=f,\ \gamma=1,\\
 1 & \text{otherwise}.
 \end{cases}
\]
For the identical lift, \eqref{eq:source-flux} gives zero for $x\ne y$,
and $L^2$ continuity in Lemma~\ref{lem:weighted-sources} gives zero also
for $x=y$. For distinct lifts the coefficient of $h_A$ in \eqref{eq:source-flux} is
\[
 2z\,\mathrm B(z+\tfrac12,\tfrac12)
 =2\sqrt\pi\,\frac{\Gamma(z+\frac12)}{\Gamma(z)}
 =\frac{2\pi}{\mathrm B(z,\frac12)} .
\]

Substitute this coefficient and $D_A^{-2z}=h_A(z;x,y)$ into
\eqref{eq:source-flux} to complete the proof.
\end{proof}

To sum the pairings over $\gamma\in\Gamma_v$ we express
$R_X(z)J_f^{\rm out}$ as a sum over the lifts of $f$.

\begin{lem}\label{lem:turn-resolvent}
For real $z>1$ and $y\in[-4,4]$,
\begin{equation}\label{eq:periodized-source}
 \big(R_X(z)J_f^{\rm out}(y)\big)([p])
 =\sum_{\gamma\in\Gamma_v} W_f^{\rm out}(\gamma^{-1}p,y),
\end{equation}
where the sum of the absolute values belongs to $L^2(X)$.
For $\Re z>1$ and $\abs{x_e},\abs{y_f}<e^2$,
\begin{equation}\label{eq:sourceidentity}
 \big(\mathcal H_{ef}(z;x_e,y_f)\big)_{e,f\in v}
 =\frac{\mathrm B(z,\tfrac12)}{2\pi}\,
 S_{\rm in}(\mathbf x)^t P R_X(z)P S_{\rm out}(\mathbf y).
\end{equation}
The right side gives the joint holomorphic extension to
\[
 z\in\braces{\Re z>\tfrac12}\setminus(\tfrac12,1],\qquad
 \abs{x_e},\abs{y_f}<e^2 .
\]
\end{lem}

\begin{proof}
Take real $z>1$ and $x,y\in[-4,4]$. By \eqref{eq:plane-decay}
in Lemma~\ref{lem:weighted-sources}, $W_f^{\rm out},J_f^{\rm out},J_e^{\rm in}$
belong to $L^1(\HH^2)$. Unfolding gives
\[
 \int_X\sum_{\gamma\in\Gamma_v}\abs{W_f^{\rm out}(\gamma^{-1}p,y)}
        \dd\mu(p)=\norm{W_f^{\rm out}(y)}_{L^1(\HH^2)} .
\]
On each fixed surface the translates of $B_f^{-1}i$ are separated.
By comparison of areas, each annulus $j\le d(p,\gamma B_f^{-1}i)<j+1$
contains at most $C_{X,f}e^j$ of them. On this annulus
$d(B_f\gamma^{-1}p,i)=d(p,\gamma B_f^{-1}i)\ge j$, so each summand
is at most $C_z e^{-zj}$. Hence
\[
 \sum_{\gamma\in\Gamma_v}\abs{W_f^{\rm out}(\gamma^{-1}p,y)}
 \le C_{X,f,z}\sum_{j\ge0}e^{-(z-1)j}<\infty .
\]
Thus the sum of the absolute values belongs to $L^1(X)\cap L^\infty(X)$,
hence to $L^2(X)$. Write
$(\operatorname{Per}_v u)([p])=\sum_{\gamma\in\Gamma_v}u(\gamma^{-1}p)$
for periodization. Apply \eqref{eq:plane-source-equation} from the proof of
Lemma~\ref{lem:weighted-sources} to $W_f^{\rm out}$. Move the Laplacian
onto a compactly supported test function on $X$ and unfold by absolute
convergence. By invariance under isometries the diagram commutes in the
sense of distributions.
\[
\begin{tikzpicture}[baseline=(current bounding box.center),inner sep=2pt]
 \node (a) at (0,0) {$W_f^{\rm out}$};
 \node (b) at (4.5,0) {$J_f^{\rm out}$};
 \node (c) at (0,-1.4) {$\operatorname{Per}_v W_f^{\rm out}$};
 \node (d) at (4.5,-1.4) {$\operatorname{Per}_v J_f^{\rm out}$};
 \draw[->] (a) -- node[above] {$\Delta-\zeta$} (b);
 \draw[->] (a) -- node[left] {$\operatorname{Per}_v$} (c);
 \draw[->] (b) -- node[right] {$\operatorname{Per}_v$} (d);
 \draw[->] (c) -- node[above] {$\Delta_X-\zeta$} (d);
\end{tikzpicture}
\]
The translates of the lifted layer are disjoint. Thus
$\operatorname{Per}_v J_f^{\rm out}$ is the source $J_f^{\rm out}$ on $X$.
The difference $h=\operatorname{Per}_v W_f^{\rm out}-R_X(z)J_f^{\rm out}$
belongs to $L^2(X)$ and satisfies $-\Delta_X h=(-\zeta)h$ in the sense
of distributions. Since $X$ is complete, we can apply
\cite[Lemma~11.6]{grigoryan} with Laplacian $-\Delta_X$ and
$\lambda=-\zeta=z(z-1)>0$ to obtain $h=0$. This proves
\eqref{eq:periodized-source}.

For the $(e,f)$ entry in \eqref{eq:sourceidentity} take $x=x_e$ and
$y=y_f$. Use $P S_\nu=S_\nu$ from \eqref{eq:layerestimate} in
Lemma~\ref{lem:weighted-sources} and expand both operators by \eqref{eq:source-operators}.
\begin{equation}\label{eq:source-pairing}
 (S_{\rm in}(\mathbf x)^t P R_X(z)P S_{\rm out}(\mathbf y))_{ef}
 =\omega(e)\omega(f)\int_X J_e^{\rm in}(x)\,
            R_X(z)J_f^{\rm out}(y)\dd\mu .
\end{equation}
Substitute \eqref{eq:periodized-source} into \eqref{eq:source-pairing}
and unfold $J_e^{\rm in}$ to its chosen lift on $\HH^2$. The absolute
convergence in \eqref{eq:periodized-source} permits integration term
by term. By Lemma~\ref{lem:lift-pairing},
\[
 \begin{aligned}
 \int_X J_e^{\rm in}(x)R_X(z)J_f^{\rm out}(y)\dd\mu
 &=\int_{\HH^2}J_e^{\rm in}(p,x)
       \sum_{\gamma\in\Gamma_v}W_f^{\rm out}(\gamma^{-1}p,y)\dd\mu(p)\\
 &=\sum_{\gamma\in\Gamma_v}\int_{\HH^2}
       J_e^{\rm in}(x)\widetilde W_f^{\rm out}(y)\dd\mu\\
 &=\frac{2\pi}{\mathrm B(z,\tfrac12)}
          \sum_{\gamma\in\Gamma_v}'h_A(z;x,y).
 \end{aligned}
\]
Substitute this integral into \eqref{eq:source-pairing} and multiply by
$\mathrm B(z,\tfrac12)/(2\pi)$. By \eqref{eq:turn-matrix} the result is
$\mathcal H_{ef}(z;x_e,y_f)$. This proves \eqref{eq:sourceidentity}
for real $z>1$ and $x_e,y_f\in[-4,4]$.

On each compact subset $K$ of $\Re z>1$, $\abs{x_e},\abs{y_f}<e^2$,
\eqref{eq:turn-size} bounds each term in \eqref{eq:turn-matrix} by
$C_K a_A^{2\Re z}\le C_K a_A^2$. Thus \eqref{eq:ideal-arcs} gives normal convergence.
Apply the identity theorem first in each $x_e,y_f$ independently,
even for $e=f$, and then in the common variable $z$.
For $\Re z>\tfrac12$ outside $(\tfrac12,1]$, $\zeta=z(1-z)$ avoids
$[0,\infty)$ since $\Im\zeta=(1-2\Re z)\Im z$ and $\zeta<0$ for real $z>1$.
Thus $R_X(z)$ is holomorphic there. By Lemma~\ref{lem:weighted-sources}
so are the source operators, and \eqref{eq:sourceidentity} gives the
stated extension.
\end{proof}

\begin{proof}[Proof of Proposition~\ref{prop:ports}(\ref{it:ports-matrix})]
Since $\rho\le1$, Lemmas~\ref{lem:disk-block} and~\ref{lem:annulus-block}
give both assertions for disks and annuli.
If $k_v>0$, the domain in Lemma~\ref{lem:turn-resolvent} contains a
neighborhood of the required sets. On $\Gamma_\Omega$ and the two
closed rectangles we have $\abs z\le2\Omega$ and
$\abs{\mathrm B(z,\tfrac12)}\le\mathrm B(\tfrac12,\tfrac12)=\pi$.
Use \eqref{eq:layerestimate} in Lemma~\ref{lem:weighted-sources}
and \eqref{eq:resP} in Lemma~\ref{lem:layer-resolvent} to bound the
three factors in \eqref{eq:sourceidentity} in Lemma~\ref{lem:turn-resolvent}.
This gives
\[
 \norm{(\mathcal H_{ef})_{e,f\in v}}
 \le\frac12\norm{S_{\rm in}(\mathbf x)}\norm{P R_X(z)P}\norm{S_{\rm out}(\mathbf y)}
 \le C_Q\sqrt r\,\frac1r\,\sqrt r=C_Q .
\]
Since $\mathcal H_{ef}=0$ for $v(e)\ne v(f)$,
\[
 \norm{(\mathcal H_{ef})_{e,f}}
 =\max_v\norm{(\mathcal H_{ef})_{e,f\in v}}
 \le C_Q\log(2+m). \qedhere
\]
\end{proof}

Thus Proposition~\ref{prop:crossings}(\ref{it:crossings-contour})
applies with $B=C_Q\log(2+m)$ throughout the range
$I\subseteq\mathcal E\subseteq\mathcal E_0$.

\section{Proof of the comparison theorem}\label{sec:signed}

In \rs{shear} we reduced Theorem~\ref{thm:comparison} to
Proposition~\ref{prop:raw}. We now prove this proposition.
Recall that $T(\boldsymbol\xi)$ in
\eqref{eq:spectral-pairing} is given by the signed length sum
\eqref{eq:unprojected} for $\Re\boldsymbol\xi<0$. On each circle
$\boldsymbol\xi=\boldsymbol\sigma'+v\mathbf u$ in \eqref{eq:circle},
our goal is to bound its continuation by
\[
 \abs{T(\boldsymbol\xi)}\le C_Q^M m!\,\Lambda^{Cm}r^{-3m}
 \begin{cases}
 r^{\frac12}&\boldsymbol\sigma'\in\{\pm1\}^b,\\
 1&\text{otherwise},
 \end{cases}
\]
with $M,\Lambda,r$ as in \eqref{eq:contourscales}.

In \eqref{eq:initial-T} fix an initial pair $(S_0,I)$ as in
\eqref{eq:initial-family} and put $a=\abs I$. For a retained
system $\mathcal E\supseteq I$, let $n_i$ count the crossings of $i$ by
$\eta^k$ and set $N=\sum_{i\in \mathcal E}n_i$. For $N>0$ we first bound
the denominators in \eqref{eq:integrated-crossings} of
Proposition~\ref{prop:crossings}(\ref{it:crossings-contour}).

Let $z$ lie on $\mathcal C_r$ or in either closed rectangle of
Figure~\ref{fig:contour}. Then $\Re z\ge\tfrac12+10r$ and either
$\Re z=3$ or $|\Im z|\ge5r$. For a cut joining $\beta_f$ and
$\beta_{f'}$, use \eqref{eq:theta} with $\theta_i=(\xi_f+\xi_{f'})/2$.
For $n_i\ge3$ we have $n_i\Re z-\Re\theta_i\ge\tfrac12$.
For $n_i=1$ use $3-\Re\theta_i\ge1$ on the line $\Re z=3$
and $|\Im(z-\theta_i)|\ge5r-r/2$ elsewhere. Thus
\begin{equation}\label{eq:denom}
 |\theta_i|\ge\frac r4,\qquad |z-\theta_i|\ge4r,\qquad
 2\Re z-\Re\theta_i\ge 18r .
\end{equation}

By Proposition~\ref{prop:crossings}(\ref{it:crossings-trace}), the number
$q$ of visits to chambers of positive rank satisfies
$2q=\sum_{e:\,\rk\Gamma_{v(e)}>0} n_{i(e)}$. For $\rho=r$,
\eqref{eq:denom} gives
\[
 \rho^{-q}\prod_{i\in I}\frac1{\abs{n_i z-\theta_i}}
 \le C^a r^{-a-q}.
\]
To obtain the factor $r^{-3m}$ from this bound alone, we would need
\[
 r^{-a-q}\le r^{-3m}\qquad\Longleftrightarrow\qquad q\le3m-a .
\]
A path can visit the same port arbitrarily often. We first count the
distinct ports at which these visits can occur.

Cutting along $\mathcal E$ increases the Euler characteristic by $\abs{\mathcal E}$.
Since $\chi(S_0)=-m$ and $\chi(v)=1-\rk\Gamma_v$, \eqref{eq:rank} gives
\[
  \#\braces{v:\rk\Gamma_v=0}-K(\mathcal E)
    =\sum_v(1-\rk\Gamma_v)=\abs{\mathcal E}-m .
\]
Each disk has at least three ports. A single incident cut would
be boundary parallel, and two distinct ones would be parallel to
each other. Two ports of the same cut alone would give an annulus
component after gluing. Counting both ports of each cut, we obtain
\begin{equation}\label{eq:positive-ports}
 \#\braces{e:\rk\Gamma_{v(e)}>0}
 \le 2\abs{\mathcal E}-3\paren{\abs{\mathcal E}-m+K(\mathcal E)}
 =3m-\abs{\mathcal E}-3K(\mathcal E).
\end{equation}
In particular $K(\mathcal E)\le m$.

We treat geodesics with no crossings separately in \rs{closed}.
For $N>0$ we use the exponential decay at stationary cuts to control
repeated visits in \rs{returns}. In \rs{global} we combine these two
estimates and integrate over the initial surfaces.

\subsection{Closed geodesics with no crossings}\label{sec:closed}

We first treat the case $N=0$ left out of \eqref{eq:crossing-euler}.
For each final chamber $v$ use its complete surface $Y_v$ from \eqref{eq:chamber-surface}.
For these geodesics, Lemma~\ref{lem:chamber-classes} gives
a length-preserving correspondence of oriented primitive classes
\[
   \braces{\eta\in\mathcal P(S_0):n_i(\eta)=0\text{ for all }i\in \mathcal E}
   \longleftrightarrow\bigsqcup_v\mathcal P(Y_v).
\]
Since $I\subseteq \mathcal E$, Lemma~\ref{lem:shear}(\ref{it:shear-disjoint}) gives
$\ell_\eta(S_{\mathbf X})=\ell_\eta(S_0)$ for all $\mathbf X\ge0$.
For an even function $\varphi$ for which the series converges, write
\begin{equation}\label{eq:chamber-trace}
 \Theta_Y(\varphi)=\sum_{\eta\in\mathcal P(Y)}\sum_{k\ge1}
    \frac{\ell_\eta\,\varphi(k\ell_\eta)}{2\sinh\paren{\frac{k\ell_\eta}{2}}}.
\end{equation}
Recall from \eqref{eq:scaled-fourier} that $f_g(t)=L^{-1}f(t/L)$.
Taking $\varphi=f_g$ in \eqref{eq:chamber-trace} and using \eqref{eq:iterate-weight} gives
\begin{equation}\label{eq:closed-contribution}
 \sum_{\substack{\eta\in\mathcal P(S_{\mathbf X}),\,k\ge1\\
                 n_i(\eta^k)=0\ (i\in \mathcal E)}}
       \frac{w_g(k\ell_\eta)}{k}
 =\sum_v \Theta_{Y_v}(f_g).
\end{equation}
We take absolute values only after summing within each chamber.
Recall that $\mathcal L=1+\log^-\sys(S_0)$ by \eqref{eq:sys-log}.

\begin{lem}\label{lem:closed}
For every initial surface $S_0$ and every system $\mathcal E$ of retained cuts,
\[
 \sum_v\abs{\Theta_{Y_v}(f_g)}
 \ll_Q m\mathcal L+\ell(\partial S_0) .
\]
\end{lem}

Every closed geodesic on $Y_v$ projects to a closed geodesic of
the same length $\ell$ on $S_0$. Thus $1+\log^-\ell\le\mathcal L$.
The plane contributes zero. Let $C_\ell$ be the hyperbolic cylinder
whose unique simple closed geodesic has length $\ell$.
Counting both orientations in \eqref{eq:chamber-trace} and splitting at
$k\ell=1$ gives
\begin{equation}\label{eq:cylinder-trace}
 \Theta_{C_\ell}(\varphi)
 \ll \sup_{v\ge\ell}\abs{\varphi(v)}
 \paren{\sum_{k\ell\le1}\frac1k+\sum_{k\ell>1}\ell e^{-\frac{k\ell}2}}
 \ll (1+\log^-\ell)\sup_{v\ge\ell}\abs{\varphi(v)}.
\end{equation}
Here $\ell\sum_{k\ge1}e^{-k\ell/2}\le\int_0^\infty e^{-v/2}\dd v=2$.
For $\varphi=f_g$, applying \eqref{eq:fdecay} in Lemma~\ref{lem:source}
to \eqref{eq:scaled-fourier} gives $\norm{f_g}_\infty\ll_Q L^{-1}$.

It remains to estimate $\Theta_Y(f_g)$ for $Y=Y_v$ with $k_v>0$.
Let $K_Y$ be the convex core of $Y$. To obtain a bound independent of
the truncation depth, we subtract the contribution of each funnel.
Since a funnel is isometric to half a hyperbolic cylinder, we compare
the trace on the truncated surface with half the trace on each
corresponding cylinder.

Fix $D>0$. Truncate the funnels at depth $D$ to obtain $Y_D$.
On $C_\ell$ let $u$ be signed distance from the axis and $s$ arclength
along it. Write $C_{\ell,D}=\{(u,s)\in C_\ell:|u|\le D\}$.
Impose Dirichlet conditions on the outer circles. Write $N_{Y,D}(\lambda)$
and $N_{C_\ell,D}(\lambda)$ for the eigenvalue counts up to $\lambda$,
including multiplicities. In sums over $\ell$ we count each connected
component of $\partial K_Y$ once, with $\ell$ its length. Set
\begin{equation}\label{eq:count-difference}
 R_{Y,D}(\lambda)=N_{Y,D}(\lambda)-\frac12\sum_\ell N_{C_\ell,D}(\lambda).
\end{equation}
For a smooth even function $\varphi$, set
\begin{subequations}
\begin{equation}\label{eq:wave-transform}
 B_\varphi(\lambda)=\int_\R\varphi(v)
             \cos\paren{v\sqrt{\lambda-\frac14}}\dd v,\qquad \lambda\in\mathbb C,
\end{equation}
\begin{equation}\label{eq:wavekernel}
 k_\varphi(d)=-\frac1{\pi\sqrt2}\int_d^\infty
     \frac{\varphi'(v)}{\sqrt{\cosh v-\cosh d}}\dd v,\qquad d\ge0,
\end{equation}
\end{subequations}
whenever the integrals converge absolutely. At $d=0$ evenness gives
$\varphi'(v)=O(v)$ near zero. For the Gaussian in \eqref{eq:heat-test}
and for $f_g$, both $\varphi$ and $\varphi'$ decay faster than any
exponential, in the latter case by \eqref{eq:scaled-fourier}
and \eqref{eq:fdecay} in Lemma~\ref{lem:source}.

\begin{lem}\label{lem:compact-trace}
Let $Y=Y_v$ with $\operatorname{Area}(K_Y)>0$ and let $D>0$. For every even
$\varphi\in C_c^\infty(\R)$ supported in $[-D/3,D/3]$,
\begin{equation}\label{eq:compact-trace}
 \operatorname{Area}(K_Y)\,k_\varphi(0)+\Theta_Y(\varphi)
   -\frac12\sum_\ell \Theta_{C_\ell}(\varphi)
   =-\int_0^\infty B_\varphi'(\lambda)R_{Y,D}(\lambda)\dd\lambda .
\end{equation}
\end{lem}

\begin{proof}
Take $g=\varphi$ and $h(\rho)=B_\varphi(\frac14+\rho^2)$ in
Marklof's inversion formula~\cite[(69)--(70)]{marklof} to obtain
\eqref{eq:wavekernel}. The multiplier decays rapidly in each horizontal
strip and the plane waves for real $\rho$ grow at most as $e^{d/2}$
from a fixed origin. Thus \cite[Proposition~2]{marklof} applies in
any strip of half-width greater than one. By Plancherel, $k_\varphi$
is the kernel of $B_\varphi(\Delta_{\HH^2})$ for our nonnegative Laplacian.
For the heat traces below, the same inversion formula applies to
\begin{equation}\label{eq:heat-test}
 \varphi_t(v)=\frac{e^{-\frac{v^2}{4t}}}{\sqrt{4\pi t}},
 \qquad B_{\varphi_t}(\lambda)=e^{-t(\lambda-\frac14)} ,\qquad t>0.
\end{equation}

We need the orbital integral for translation by $v$ and, in
Lemma~\ref{lem:chamber-counts}(\ref{it:funnel-count}), for translation followed by
reflection across the axis. By \eqref{eq:fermi-distance}, the
displacement $d$ in the two cases satisfies
\[
 \cosh d=\cosh v+c\sinh^2u,\qquad
 c=\begin{cases}
   \cosh v-1 &\text{for }(u,s)\mapsto(u,s+v),\\
   \cosh v+1 &\text{for }(u,s)\mapsto(-u,s+v).
 \end{cases}
\]
For $c>0$ substitute $y=\sqrt{2c}\sinh u$. Then
$2(\cosh d-1)=2(\cosh v-1)+y^2$, so the Selberg transform
\cite[(86)--(87), (100)]{marklof} gives
\begin{equation}\label{eq:orbital-integrals}
 \int_\R k_\varphi(d)\cosh u\dd u
 =\frac{\varphi(v)}{\sqrt{2c}}=
 \begin{cases}
 \dfrac{\varphi(v)}{2\sinh\paren{\frac{|v|}{2}}}
       &\text{for translation by } v\ne0,\\[4pt]
 \dfrac{\varphi(v)}{2\cosh\paren{\frac v2}}
       &\text{with reflection across the axis}.
 \end{cases}
\end{equation}
We sum the kernel over the group by finite propagation for compactly
supported $\varphi$ and by the covering formula
\cite[Theorem~5.3]{hmw} for the heat kernel.
For a primitive $\eta$ the centralizer of $\eta^k$ is generated by
$\eta$. Thus unfolding this conjugacy class gives, with $v=k\ell_\eta$
in the translation term of \eqref{eq:orbital-integrals},
\[
 \int_0^{\ell_\eta}\int_\R k_\varphi(d)\cosh u\dd u\dd s
 =\frac{\ell_\eta\,\varphi(k\ell_\eta)}{2\sinh\paren{\frac{k\ell_\eta}{2}}}.
\]
Summing over the nonidentity classes gives \eqref{eq:chamber-trace},
as in \cite[Proposition~6]{marklof} for the cylinder. Only finitely many
classes occur for compact support, and the heat kernel is nonnegative.

Now consider the difference
\begin{equation}\label{eq:trace-difference}
 \Tr B_\varphi(\Delta_{Y_D})
 -\frac12\sum_\ell\Tr B_\varphi(\Delta_{C_{\ell,D}}).
\end{equation}
By reflection, half the trace on $C_{\ell,D}$ is the integral of its
diagonal kernel over $0\le u\le D$, with no boundary condition at $u=0$.
Only wave times $\abs v\le\frac D3$ occur in \eqref{eq:wave-transform}.
For $u>\frac D3$ a wave cannot reach the axis, so the diagonal kernels
on the funnel and the corresponding half of the cylinder agree both
before and after truncation. On $K_Y$ and at $u\le\frac D3$ a wave
cannot reach the outer boundary. Thus finite propagation allows us to
remove the truncations in the difference of diagonal kernels in
\eqref{eq:trace-difference}. The identity term
$k_\varphi(0)$ remains only on $K_Y$. The translation term in
\eqref{eq:orbital-integrals} gives
$\Theta_Y(\varphi)-\frac12\sum_\ell \Theta_{C_\ell}(\varphi)$.

For either truncated surface $X$, rapid
decay and Weyl's law give
\[
 \sum_j B_\varphi(\lambda_j(X))
 =-\sum_j\int_{\lambda_j(X)}^\infty B_\varphi'(\lambda)\dd\lambda
 =-\int_0^\infty B_\varphi'(\lambda)\#\{j:\lambda_j(X)\le\lambda\}\dd\lambda .
\]
Substituting in \eqref{eq:trace-difference} and using
\eqref{eq:count-difference} gives \eqref{eq:compact-trace}.
\end{proof}

To bound $R_{Y,D}$ in \eqref{eq:compact-trace}, we cut $Y_D$ along
$\partial K_Y$. Let $N_{K_Y}$ be the Neumann count on $K_Y$. On each
half-cylinder $0\le u\le D$, keep the Dirichlet condition at $u=D$
and denote the counts with Neumann and Dirichlet conditions at $u=0$
by $N^{\rm N}_{\ell,D}$ and $N^{\rm D}_{\ell,D}$, respectively.
Set $E_{\ell,D}=N^{\rm N}_{\ell,D}-N^{\rm D}_{\ell,D}$.
The min--max principle gives $E_{\ell,D}\ge0$. Even and odd reflection
identify the Neumann and Dirichlet eigenspaces on the half-cylinder
with the even and odd eigenspaces on $C_{\ell,D}$, respectively. Thus
\[
 N_{C_\ell,D}=N^{\rm N}_{\ell,D}+N^{\rm D}_{\ell,D}.
\]
Dirichlet--Neumann bracketing along $\partial K_Y$ gives
\[
 \sum_\ell N^{\rm D}_{\ell,D}
 \le N_{Y,D}\le N_{K_Y}+\sum_\ell N^{\rm N}_{\ell,D},
\]
where we dropped the nonnegative Dirichlet count on the core. Therefore
\[
 -\frac12\sum_\ell E_{\ell,D}
 \le R_{Y,D}\le N_{K_Y}+\frac12\sum_\ell E_{\ell,D}.
\]
\begin{equation}\label{eq:waist-count}
 \abs{R_{Y,D}(\lambda)}\le N_{K_Y}(\lambda)+\frac12\sum_\ell E_{\ell,D}(\lambda).
\end{equation}

We estimate $E_{\ell,D}$ by reflection across the axis of the cylinder.
For $N_{K_Y}$ we use the heat trace on the double of $K_Y$.

\begin{lem}\label{lem:chamber-counts}
For each final chamber $v$, write $Y=Y_v$.
\renewcommand{\theenumi}{\roman{enumi}}
\renewcommand{\labelenumi}{\textup{(\theenumi)}}
\setlength{\leftmargini}{2.5em}
\begin{enumerate}
\item\label{it:funnel-count}
For every $\ell,D>0$, $E_{\ell,D}$ vanishes below $\tfrac14$. For $t>0$,
\begin{equation}\label{eq:reflected-heat}
 t\int_0^\infty e^{-tx}E_{\ell,D}(\frac14+x)\dd x
 \ll \frac{1+\ell}{\sqrt t}.
\end{equation}

\item\label{it:core-count}
Summing over the final chambers with $\operatorname{Area}(K_Y)>0$, we have for every $\lambda\ge0$,
\[
 \sum_Y N_{K_Y}(\lambda)\ll (1+\lambda)
          \paren{m\mathcal L+\ell(\partial S_0)} .
\]
\end{enumerate}
\end{lem}

\begin{proof}
For~(\ref{it:funnel-count}), we first show that both half-cylinder spectra
lie in $[\tfrac14,\infty)$. Conjugation by $\sqrt{\cosh u}$ preserves the Dirichlet condition
at either end and the Neumann condition at $u=0$, since the
derivative of the multiplier vanishes there. Thus
\eqref{eq:fermi-conjugation} in the proof of Lemma~\ref{lem:model-window}
gives $\Delta-\tfrac14\ge0$
for both choices at $u=0$. Hence $E_{\ell,D}$ vanishes below $\tfrac14$.
Let $\sigma(u,s)=(-u,s)$ and write $\sigma$ also for its action
on functions by pullback. In the trace with $\sigma$, each even
eigenfunction contributes with sign $+1$ and each odd one with sign $-1$.
For $t>0$, using
$e^{-t(\lambda-\frac14)}=t\int_{\lambda-\frac14}^\infty e^{-tx}\dd x$ gives
\[
 t\int_0^\infty e^{-tx}E_{\ell,D}(\frac14+x)\dd x
 =\Tr\paren{\sigma e^{-t(\Delta_{C_{\ell,D}}-\frac14)}}.
\]
The trace integrates the shifted Dirichlet heat kernel at $(P,\sigma P)$.
We bound it by the complete cylinder kernel and extend the integral
to $C_\ell$ by positivity. The lifts of $\sigma P$ for $P=(u,s)$ are
$(-u,s+j\ell)$, $j\in\Z$. Take $v=j\ell$ and $\varphi=\varphi_t$
from \eqref{eq:heat-test} in the reflection term of \eqref{eq:orbital-integrals}.
Integrating over one period in $s$ and summing over $j$, including $j=0$, gives
\[
 t\int_0^\infty e^{-tx}E_{\ell,D}(\frac14+x)\dd x
 \le\ell\sum_{j\in\Z}\frac{\varphi_t(j\ell)}{2\cosh\paren{\frac{j\ell}{2}}}
 \ll \frac1{\sqrt t}\paren{\ell+\ell\sum_{j\ge1}e^{-\frac{j\ell}2}}
 \ll \frac{1+\ell}{\sqrt t}.
\]

For~(\ref{it:core-count}), we extend the Neumann eigenfunctions on $K_Y$
evenly to the closed double $\widehat K_Y$.
For $\varphi=\varphi_t$, adding the identity contribution to the
translation terms in \eqref{eq:orbital-integrals} gives
\begin{equation}\label{eq:doubled-heat}
 \Tr\paren{e^{-t(\Delta_{\widehat K_Y}-\frac14)}}
 =\operatorname{Area}(\widehat K_Y)\,k_{\varphi_t}(0)
   +\Theta_{\widehat K_Y}(\varphi_t).
\end{equation}
By Gauss--Bonnet and \eqref{eq:positive-ports},
\[
  \sum_Y\operatorname{Area}(\widehat K_Y)=4\pi K(\mathcal E)\le 4\pi m .
\]
For $0<t\le1$, use $\varphi_t'(v)=-\frac{v}{2t}\varphi_t(v)$ and
$2(\cosh v-1)\ge v^2$ in \eqref{eq:wavekernel} to get
\[
 k_{\varphi_t}(0)
 =\frac1{2\pi t}\int_0^\infty\frac{v\varphi_t(v)}{\sqrt{2(\cosh v-1)}}\dd v
 \le\frac1{2\pi t}\int_0^\infty\varphi_t(v)\dd v=\frac1{4\pi t}.
\]
For $v\ge\ell$ and $0<t\le1$ we have $\tfrac{v^2}{4t}\ge2v-4\ge2\ell-4$.
By \eqref{eq:heat-test} and \eqref{eq:cylinder-trace}, both orientations
and all iterates of a primitive geodesic of length $\ell$ on a double
contribute $\ll t^{-\frac12}e^{-2\ell}(1+\log^-\ell)$.
The factor $\log^-\ell$ is bounded except on the central geodesics of
wide collars. For such a collar of half-width $w$, the same radius
calculation as in \eqref{eq:collar-width} gives
\[
 \cosh w\sinh\paren{\frac{\ell}{2}}=\sinh\paren{\frac{1}{10}},\qquad
 \log^-\ell=w+O(1).
\]
By \eqref{eq:primitive-count} the number of primitive geodesics with
$j\le\ell<j+1$ on all the doubles is $\ll me^{j+1}$. Hence
\[
 \sum_Y\Theta_{\widehat K_Y}(\varphi_t)
 \ll \frac1{\sqrt t}\paren{\sum_{j\ge0}me^{j+1}e^{-2j}+\sum w}
 \ll \frac1{\sqrt t}\paren{m+\sum w},
\]
where the last sum runs over the wide collars.
If the central geodesic lies in either closed copy of $K_Y$, then
$\ell\ge\sys(S_0)$, so $w\ll\mathcal L$. Otherwise it meets
$\partial K_Y$ transversely. The boundary segment through an intersection
point crosses the collar from one side to the other and hence has
length at least $2w$. Summing over the $O(m)$ disjoint collars and
using \eqref{eq:core-perimeter} gives
\begin{equation}\label{eq:doubled-widths}
 \sum w\le C m\mathcal L+\frac12\sum_Y\ell(\partial K_Y)
        \ll m\mathcal L+\ell(\partial S_0) .
\end{equation}
Take $t=(1+\lambda)^{-1}$. Each eigenvalue $\mu\le\lambda$ contributes
$e^{-t(\mu-\frac14)}\ge e^{-1}$ to the shifted heat trace. Using the
bounds for $k_{\varphi_t}(0)$ and $\Theta_{\widehat K_Y}(\varphi_t)$ in
\eqref{eq:doubled-heat} gives
\[
 \sum_Y N_{K_Y}(\lambda)
 \le e\sum_Y\Tr\paren{e^{-t(\Delta_{\widehat K_Y}-\frac14)}}
 \ll \frac mt+\frac{m+\sum w}{\sqrt t}.
\]
Use \eqref{eq:doubled-widths} and $t=(1+\lambda)^{-1}$ to finish the proof.
\end{proof}

\begin{proof}[Proof of Lemma~\ref{lem:closed}]
We truncate $f_g$ and use Lemma~\ref{lem:chamber-counts} to bound
\eqref{eq:compact-trace} uniformly in $D$.

\step{\underline{Approximation of $f_g$}}
Fix $g$ and take an even $\chi\in C_c^\infty((-\frac13,\frac13))$
equal to one near zero. We apply Lemma~\ref{lem:compact-trace} to
$\varphi(v)=f_g(v)\chi(\frac vD)$.
For $D$ sufficiently large in terms of $g$ and $Q$, we claim that
\begin{equation}\label{eq:compact-derivative}
 B_\varphi'(\lambda)\ll_Q L^2
       \paren{1+L^2\abs{\lambda-\frac14}}^{-3},
 \qquad \lambda\ge0 .
\end{equation}
Indeed, set
\[
 H_D(s)=\int_\R f(u)\chi\paren{\frac{Lu}{D}}e^{isu}\dd u,\qquad
 H(s)=\check f(s)=Q(-s^2).
\]
By \eqref{eq:fdecay} and Fourier inversion, as $D\to\infty$ we have
$H_D\to H$ in the Schwartz space on $\R$ and with all derivatives
uniformly on compact subsets of $\C$.
For $s=L\sqrt{\lambda-\frac14}$ substitute $v=Lu$ and
$f_g(Lu)=L^{-1}f(u)$ from \eqref{eq:scaled-fourier} in
\eqref{eq:wave-transform}. By evenness,
\[
 B_\varphi(\lambda)=H_D(s),\qquad
 \frac{B_\varphi'(\lambda)}{L^2}=\frac{H_D'(s)}{2s}
 \longrightarrow \frac{H'(s)}{2s}=-Q'(-s^2).
\]
By evenness the quotients extend across zero. For $\lambda\ge0$,
$s\in\R\cup i[0,L/2]$ and $|s|^2=L^2|\lambda-\frac14|$. On the real
axis we use Schwartz convergence and on the fixed imaginary segment
we use compact convergence. Thus the limit is uniform even after
multiplication by $(1+|s|^2)^3$. Since $s^2$ is real there,
the weighted limit is $\ll_Q 1$ by \eqref{eq:test}. This proves
\eqref{eq:compact-derivative} with a constant independent of $g$ and $D$.

\step{\underline{The spectral terms}}
By \eqref{eq:waist-count} and Lemma~\ref{lem:chamber-counts}(\ref{it:funnel-count}),
$E_{\ell,D}$ contributes only for $\lambda\ge\frac14$, so
\[
 \int_0^\infty \abs{B_\varphi' R_{Y,D}}\dd\lambda
 \le \int_0^\infty \abs{B_\varphi'}N_{K_Y}\dd\lambda
 +\frac12\sum_\ell\int_{\frac14}^\infty \abs{B_\varphi'}E_{\ell,D}\dd\lambda .
\]
\begin{subequations}
For the core contribution in Lemma~\ref{lem:chamber-counts}(\ref{it:core-count}),
substitute $y=L^2(\lambda-\frac14)$ in \eqref{eq:compact-derivative} to get
\begin{equation}\label{eq:core-integral}
 \int_0^\infty |B_\varphi'(\lambda)|(1+\lambda)\dd\lambda
 \ll_Q \int_{-\frac{L^2}4}^\infty
       \frac{1+\frac14+\frac{y}{L^2}}{(1+|y|)^3}\dd y
 \ll 1 .
\end{equation}
For the term with $E_{\ell,D}$ we need only $\lambda\ge\frac14$.
Set $x=\lambda-\frac14$ in \eqref{eq:compact-derivative}. To use the
reflected heat trace, write
$2(1+L^2x)^{-3}=\int_0^\infty u^2e^{-u}e^{-uL^2x}\dd u$.
Since $E_{\ell,D}\ge0$, we may interchange the integrals.
Dividing \eqref{eq:reflected-heat} by $t$ and taking $t=uL^2$ gives
\begin{equation}\label{eq:reflection-integral}
 \begin{aligned}
 &L^2\int_0^\infty(1+L^2x)^{-3}E_{\ell,D}(\frac14+x)\dd x
 =\frac{L^2}2\int_0^\infty u^2e^{-u}
          \int_0^\infty e^{-uL^2x}E_{\ell,D}(\frac14+x)\dd x\dd u\\
 \ll{}&(1+\ell)L^2\int_0^\infty u^2e^{-u}(uL^2)^{-\frac32}\dd u
 =\frac{1+\ell}{L}\int_0^\infty\sqrt u\,e^{-u}\dd u .
 \end{aligned}
\end{equation}
\end{subequations}
Summing over $Y$ and applying \eqref{eq:core-integral} to the core counts
and \eqref{eq:reflection-integral} to the funnels, we obtain
\begin{equation}\label{eq:spectral-remainder}
 \sum_Y\int_0^\infty |B_\varphi'(\lambda)R_{Y,D}(\lambda)|\dd\lambda
 \ll_Q m\mathcal L+\ell(\partial S_0)
                   +\frac1L\sum_Y\sum_\ell(1+\ell).
\end{equation}

\step{\underline{The geometric terms}}
The bound \eqref{eq:spectral-remainder} is uniform in $D$, so we need
only pass to the limit on the geometric side of \eqref{eq:compact-trace}.
For fixed surfaces, \eqref{eq:fdecay} and \eqref{eq:primitive-count}
on the compact cores give dominated convergence of the orbital sums.
For the cylinders use \eqref{eq:cylinder-trace}. In \eqref{eq:wavekernel} the term
with $\chi'$ tends to zero since it is supported away from the
origin at distances comparable to $D$. Hence
\begin{equation}\label{eq:area-kernel}
 \lim_{D\to\infty}k_\varphi(0)=k_{f_g}(0),\qquad
 k_{f_g}(0)\ll_Q \frac1{L^3}
           \int_0^\infty\frac{v}{\sqrt{\cosh v-1}}\dd v
 \ll \frac1{L^3},
\end{equation}
since $f_g'(v)=L^{-2}f'(v/L)$ by \eqref{eq:scaled-fourier} and
$f'(v/L)\ll_Q \abs v/L$ by evenness and \eqref{eq:fdecay}
in Lemma~\ref{lem:source}.
Counting the boundary geodesics of the cores and the unique simple
closed geodesic on each cylinder gives $O(m)$ geodesics in all.
For each of them $1+\log^-\ell\le\mathcal L$, and their total length
is at most $\ell(\partial S_0)+6m$ by \eqref{eq:core-perimeter}.
Use \eqref{eq:spectral-remainder} on the right of \eqref{eq:compact-trace}
and \eqref{eq:cylinder-trace} for the cylinder terms on the left.
For the identity term use \eqref{eq:area-kernel} and
$\sum_Y\operatorname{Area}(K_Y)=2\pi K(\mathcal E)$. This gives
\[
 \sum_v\abs{\Theta_{Y_v}(f_g)}
 \ll_Q m\mathcal L+\ell(\partial S_0)
     +\frac{m\mathcal L+\ell(\partial S_0)}L+\frac{K(\mathcal E)}{L^3} .
\]
Use $K(\mathcal E)\le m$ and $\mathcal L\ge1$ to complete the proof.
\end{proof}

\subsection{A bound for repeated visits}\label{sec:returns}

In \eqref{eq:integrated-crossings} we use the decay $e^{-w_i}$ per
stationary crossing to offset the loss $\rho^{-q}$ from repeated visits.
Fix $(S_0,I)$ and take $\mathcal E_0$ as in
Proposition~\ref{prop:ports}(\ref{it:ports-weights}).
Each iterate with $n_i\le2$ on $I$ determines one \emph{original record}
\begin{subequations}
\begin{equation}\label{eq:original-record}
 \mathcal E_0=F\sqcup H,\qquad I\subseteq F,\qquad
 n_i=s_i\in\{0,1,2\}\ (i\in F),\qquad n_i\ge3\ (i\in H).
\end{equation}
Gluing back $H$ leaves at most $p$ ports in chambers of positive rank by
\eqref{eq:positive-ports}, where
\begin{equation}\label{eq:root-rank}
 K=K(F),\qquad p=3m-\abs F-3K .
\end{equation}
\end{subequations}
Each such port occurs at most twice and each visit uses two occurrences.
Thus $q\le p$ after gluing back $H$, but the remaining counts no longer
record the conditions $n_i\ge3$ on $H$. We recover these conditions by
a signed expansion in which we glue back only enough cuts to control
repeated visits.

For $F\subseteq F'\subseteq\mathcal E\subseteq\mathcal E_0$, a
\emph{record} on $\mathcal E=F'\sqcup H'$ prescribes
\begin{equation}\label{eq:current-record}
 n_i=s_i\in\{0,1,2\}\quad(i\in F'),\qquad
 n_i\ge d_i,\quad d_i\in\{1,2,3\}\quad(i\in H'),
\end{equation}
with the original counts on $F$. A cut outside $\mathcal E$ is unrestricted,
whereas $n_i=0$ keeps the cut and forbids crossings.

Let $0<\rho\le1$, put $w'_i=(1-3\delta)w_i$ and choose $\kappa$ so that
\begin{equation}\label{eq:visit-exponent}
 \kappa(1-3\delta)>\frac94,\qquad 3-\kappa>\frac12 .
\end{equation}

\begin{lem}\label{lem:terminal-expansion}
Fix an original record \eqref{eq:original-record}.
\renewcommand{\theenumi}{\roman{enumi}}
\renewcommand{\labelenumi}{\textup{(\theenumi)}}
\setlength{\leftmargini}{2.5em}
\begin{enumerate}
\item\label{it:visit-expansion}
The indicator of the original record admits an expansion
\[
 \prod_{i\in F}\1_{\{n_i=s_i\}}\prod_{i\in H}\1_{\{n_i\ge3\}}
 =\sum_\nu\epsilon_\nu\1_{\{\eta^k\text{ satisfies }\nu\}},
 \qquad \epsilon_\nu\in\{\pm1\},\qquad \#\{\nu\}\le4^{\abs H},
\]
where each $\nu$ is a record of the form \eqref{eq:current-record}.
\item\label{it:visit-bound}
For each term $\nu$ on $\mathcal E_\nu=F_\nu\sqcup H_\nu$ in this expansion
and every cyclic path satisfying $\nu$ with no immediate reversal in a disk,
\begin{equation}\label{eq:visit-bound}
 \rho^{-q}e^{-\mathbf n_H\cdot\mathbf w'_H}
 \le \rho^{-p-\kappa K}e^{-\kappa\abs{\mathbf w'_H}}.
\end{equation}
Here $q$ counts visits to chambers of positive rank for $\mathcal E_\nu$.
In the estimate we extend $\mathbf n$ by zero on $H\setminus\mathcal E_\nu$.
This includes $N=0$ with $q=0$.
\end{enumerate}
\end{lem}

The choice of $\delta$ in \rs{operators} makes \eqref{eq:visit-exponent}
possible. In \rs{global} we reserve $e^{-3\delta w_i}$ per stationary
crossing for the port weights and the summation over counts.
When $\Re\xi_f<\tfrac98$ for all $f$, the two ends of each cut in $H$
contribute at most $\tfrac94 w_i<\kappa w'_i$ to the boundary exponent.
Also
$p+\kappa K=3m-\abs F-(3-\kappa)K$, leaving more than half a power
of $\rho$ per unit of $K$.

To prove \eqref{eq:visit-bound}, put $\tau=\log\frac1\rho$.
Call the segment of a cyclic path between successive turns in chambers
of positive rank a \emph{return}. All intermediate turns are in disks.
If $q>0$ there are $q$ returns, with the whole path as the only return
when $q=1$. A return crossing $i_1,\ldots,i_t$ in $H'$ alone contributes
\[
 \rho^{-1}\prod_{h=1}^t e^{-w'_{i_h}}
 =\exp\Big(\tau-\sum_{h=1}^t w'_{i_h}\Big).
\]
We seek a condition on the cuts alone which ensures that every such
return has total width at least $\tau$.

Let $e,\bar e$ be the ports of a cut $i\in \mathcal E$. Gluing $i$ adds
the ranks of the two fundamental groups if the chambers are distinct.
In a single chamber it increases the rank by one. Thus by \eqref{eq:rank},
\begin{equation}\label{eq:rank-gluing}
 K(\mathcal E\setminus\{i\})-K(\mathcal E)=
 \begin{cases}
 1 & \text{if }\rk\Gamma_{v(e)}>0\text{ and }\rk\Gamma_{v(\bar e)}>0,\\
 0 & \text{otherwise}.
 \end{cases}
\end{equation}
The ranks on the right are taken before gluing $i$. Once both
are positive they stay positive under all other gluings.

Consider an inclusion-minimal $B\subseteq H'$ such that gluing back $B$
increases $K(\mathcal E)$. For every $i\in B$,
\begin{equation}\label{eq:minimal-gluing}
 K(\mathcal E\setminus B)=K(\mathcal E)+1,\qquad K(F'\cup\{i\})=K(F')-1 .
\end{equation}
Indeed, first glue $B\setminus\{i\}$. The diagram records the cuts
that remain when we glue $i$ and $H'\setminus B$ in either order.
\[
\begin{tikzpicture}[baseline=(current bounding box.center),inner sep=2pt]
 \node (a) at (0,0) {$(\mathcal E\setminus B)\cup\{i\}$};
 \node (b) at (5,0) {$\mathcal E\setminus B$};
 \node (c) at (0,-1.3) {$F'\cup\{i\}$};
 \node (d) at (5,-1.3) {$F'$};
 \draw[->] (a) -- node[above] {glue $i$} (b);
 \draw[->] (c) -- node[above] {glue $i$} (d);
 \draw[->] (a) -- node[left] {glue $H'\setminus B$} (c);
 \draw[->] (b) -- node[right] {glue $H'\setminus B$} (d);
\end{tikzpicture}
\]
By minimality of $B$, gluing $B\setminus\{i\}$ leaves $K(\mathcal E)$ unchanged.
By \eqref{eq:rank-gluing}, gluing $i$ in the top row raises $K(\mathcal E)$ by one,
so both ports of $i$ lie in chambers of positive rank. This persists
after gluing $H'\setminus B$. Applying \eqref{eq:rank-gluing} to the
bottom row gives the second equality in \eqref{eq:minimal-gluing}.

\begin{figure}[ht]\centering
\begin{tikzpicture}[x=1cm,y=1cm,font=\small,thick,deep]
   \node[circle,draw,fill=accent!8,minimum size=8.5mm] (A) at (0,0) {$A$};
   \node[circle,draw,fill=accent!8,minimum size=8.5mm] (B) at (9,0) {$B$};
   \fill (2.8,0) circle (2pt) (6.2,0) circle (2pt);
   \draw[accent,very thick] (A)--node[above] {$a$}(2.8,0)
        to[bend left=33] node[midway,above] {$b$} (6.2,0)
        --node[above] {$c$}(B);
   \draw (2.8,0) to[bend right=33] node[midway,below] {$d$} (6.2,0);
   \node[below left] at (2.8,-.08) {disk};
   \node[below right] at (6.2,-.08) {disk};
\end{tikzpicture}
\caption{Two minimal sets $\{a,b,c\}$ and $\{a,d,c\}$. The vertices
$A,B$ represent annuli. The two interior vertices represent disks.}
\label{fig:returns}
\end{figure}
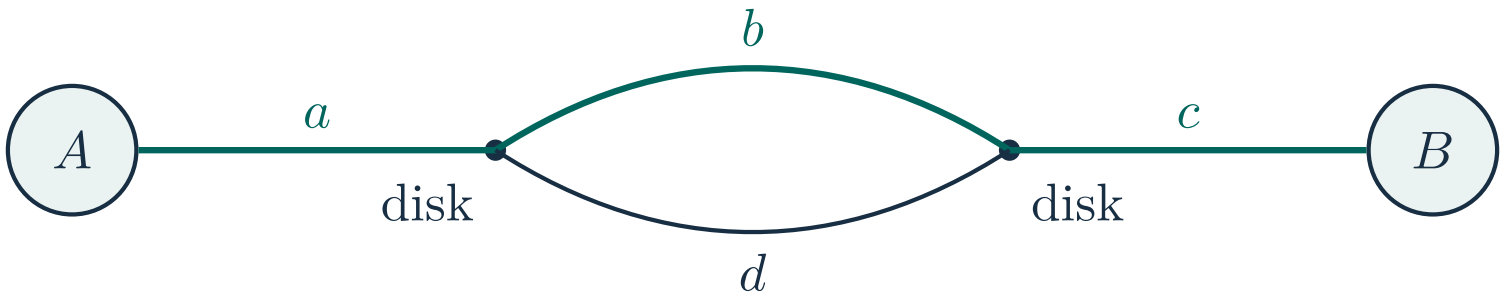

In Figure~\ref{fig:returns}, gluing $a,b,c$ joins the two annuli,
whereas gluing any proper subset leaves $K(\mathcal E)$ unchanged.
Replacing $b$ by $d$ gives a second minimal set.

Every return using only $H'$ and having no immediate reversal in a disk
contains such a set $B$.
If its endpoints are distinct chambers of positive rank, glue the cuts
of a simple path between them in order. The last gluing increases
$K(\mathcal E)$ by \eqref{eq:rank-gluing}. If the endpoints coincide,
the return contains a cycle, since a nonempty closed walk in a tree
would reverse immediately in an intermediate disk. Glue a spanning tree
of the subgraph traced by the return. The resulting chamber has positive
rank, so gluing any remaining edge increases the sum in \eqref{eq:rank}.
In either case we may take a minimal subset of the cuts just glued.

We must retain enough of the decay $e^{-\mathbf n_H\cdot\mathbf w'_H}$
to integrate the boundary weight in \rs{global}. We therefore choose
smaller widths $\widetilde w_i$ that still give at least $\tau$ on
each return using only $H'$, with their sum controlled by the change in $K$.
Here $\abs{\mathbf w'_B}=\sum_{i\in B}w_i'$ counts each cut only once.

\begin{lem}\label{lem:width}
Let $\mathcal E=F'\sqcup H'$ and suppose that
\begin{equation}\label{eq:terminal-condition}
 K(\mathcal E\setminus B)>K(\mathcal E)
 \quad\Longrightarrow\quad \abs{\mathbf w'_B}\ge\tau
 \qquad(B\subseteq H').
\end{equation}
There exist $0\le\widetilde w_i\le w'_i$ on $H'$ such that
\begin{equation}\label{eq:width-sum}
 \abs{\widetilde{\mathbf w}_{H'}}
 \le\big(K(F')-K(\mathcal E)\big)\tau
\end{equation}
and $\sum_{h=1}^t\widetilde w_{i_h}\ge\tau$ for every return crossing
only cuts $i_1,\ldots,i_t$ in $H'$ with no immediate reversal in a disk.
\end{lem}

\begin{proof}
Minimize $\abs{\widetilde{\mathbf w}_{H'}}$ subject to
\[
 0\le\widetilde w_i\le w'_i\quad(i\in H'),\qquad
 \abs{\widetilde{\mathbf w}_B}\ge\tau
 \quad\text{for every minimal }B\subseteq H'.
\]
The second condition gives the required bound on each return.
The feasible set is compact and contains $\mathbf w'_{H'}$ by
\eqref{eq:terminal-condition}. At a minimum, each $i$ with $\widetilde w_i>0$
belongs to a minimal $B$ with $\abs{\widetilde{\mathbf w}_B}=\tau$,
since otherwise we could decrease $\widetilde w_i$.

Choose a cover of $\{i:\widetilde w_i>0\}$ by the smallest possible
number of such sets $B_1,\ldots,B_t$. Each $B_j$ contains a cut
$i_j$ belonging to no other chosen set. Glue back all of $H'$ except
$i_1,\ldots,i_t$, then glue these cuts one at a time. When we glue
$i_j$, every other cut of $B_j$ has already been glued. By
\eqref{eq:minimal-gluing} and the persistence of positive rank,
each of these $t$ gluings increases the sum in \eqref{eq:rank} by one.
Thus
\[
 \abs{\widetilde{\mathbf w}_{H'}}
 \le\sum_{j=1}^t\abs{\widetilde{\mathbf w}_{B_j}}
 =t\tau\le\big(K(F')-K(\mathcal E)\big)\tau .\qedhere
\]
\end{proof}

If \eqref{eq:terminal-condition} fails, we expand the crossing conditions
on a minimal set of width less than $\tau$. Each step reduces
$K(F')-K(\mathcal E)$ by one. This will bound both the number of steps
and the loss of decay on $H$.

\begin{proof}[Proof of Lemma~\ref{lem:terminal-expansion}]
We construct the expansion in~(\ref{it:visit-expansion}) and then prove
\eqref{eq:visit-bound} for each term.

\step{\underline{The signed expansion}}
Fix an order on the cuts and on their subsets. Start with the original
record \eqref{eq:original-record}. At each step take the
first minimal $B\subseteq H'$ with $\abs{\mathbf w'_B}<\tau$.
If there is none, \eqref{eq:terminal-condition} holds since every set
increasing $K(\mathcal E)$ contains a minimal one. We stop on this branch.
Otherwise write the indicator of the lower bounds on $B$ as one
minus the indicator that at least one fails. To count each failure
once, test $n_i\ne s$ for $i\in B$, $0\le s<d_i$, in increasing
order of $s$ and then of $i$. At the first failure $(s,i)$ we have
$n_i=s$. For $j\in B\setminus\{i\}$ the tests already passed require exactly
\[
 n_j\ge d'_j,\qquad
 d'_j=\min(d_j,s+1)\quad(j<i),\qquad
 d'_j=\min(d_j,s)\quad(j>i).
\]
Indeed, among the tests at $s$ only those for $j<i$ have been made.
Thus
\begin{equation}\label{eq:failure}
 \prod_{i\in B}\1_{\{n_i\ge d_i\}}
 =1-\sum_{i\in B}\sum_{s=0}^{d_i-1}
    \1_{\{n_i=s\}}\prod_{j\in B\setminus\{i\}}\1_{\{n_j\ge d'_j\}} .
\end{equation}

All conditions outside $B$ are unchanged. The term $1$ in \eqref{eq:failure} glues
$B$ and raises $K(\mathcal E)$ by one. A failure adds $i$ to $F'$ with exact
count $s$ and glues only those $j$ with $d'_j=0$.
This is a proper subset of $B$, so $K(\mathcal E)$ is unchanged and $K(F')$
drops by one by \eqref{eq:minimal-gluing}. In either case the
nonnegative integer $K(F')-K(\mathcal E)$ drops by one, so the expansion terminates.

\step{\underline{The number of terms}}
Label each cut of $H$ by its final exact count $0,1,2$. Leave the
label blank if the cut was glued back or still has a lower bound.
We recover the branch from these labels. The current record determines
$B$. If all labels on $B$ are blank, we took the constant term.
Otherwise the first failure $(s,i)$ is the largest labeled pair on $B$.
Indeed, lower bounds never increase, so for any later failure $(t,j)$
with $j\in B$ we have
\[
 j<i\ \Longrightarrow\ t<d'_j\le s+1,\qquad
 j>i\ \Longrightarrow\ t<d'_j\le s .
\]
Thus $t<s$ or $t=s$ and $j<i$, so $(t,j)<(s,i)$. There are at most
$4^{\abs H}$ labelings, proving~(\ref{it:visit-expansion}).

\step{\underline{The bound for repeated visits}}
For~(\ref{it:visit-bound}), fix a terminal record $\mathcal E=F'\sqcup H'$.
We first bound $(q-p)\tau-\mathbf n_H\cdot\mathbf w'_H$ in terms of
this record and then show that the bound never increases along the branch.

Split the path at its $q$ turns in chambers of positive rank.
In each return meeting $F'$, take the departure port of the first
crossing of $F'$ and the arrival port of the last. These give two
distinct occurrences even for a single crossing, and no occurrence
is used twice. Gluing back $H'$ puts both ports in chambers of positive
rank, since the segments before and after these crossings use only $H'$.

After we also glue back $F'\setminus F$, the selected ports of $F$
still lie in chambers of positive rank. By \eqref{eq:positive-ports}
there are at most $p$ such ports, each used at most twice.
The cuts of $F'\setminus F$ supply at most $2\abs{\mathbf s_{F'\setminus F}}$
further occurrences. Thus at most $p+\abs{\mathbf s_{F'\setminus F}}$
returns meet $F'$. For the other returns use the widths from
Lemma~\ref{lem:width}. Each has width at least $\tau$ and the returns
use disjoint crossing occurrences, so
\[
 q\tau\le\big(p+\abs{\mathbf s_{F'\setminus F}}\big)\tau
         +\mathbf n_{H'}\cdot\widetilde{\mathbf w}_{H'} .
\]
This also holds for $q=0$, including $N=0$.
For $i\in H'$ we have $n_i\ge d_i$ and $0\le\widetilde w_i\le w'_i$, so
\[
 n_i\widetilde w_i
 =\min\{d_i,\kappa\}\widetilde w_i+\big(n_i-\min\{d_i,\kappa\}\big)\widetilde w_i
 \le\kappa\widetilde w_i+\big(n_i-\min\{d_i,\kappa\}\big)w'_i .
\]
The extension by zero gives
\[
 \mathbf n_H\cdot\mathbf w'_H
 =\mathbf n_{H'}\cdot\mathbf w'_{H'}+\sum_{i\in F'\setminus F}s_iw'_i .
\]
Summing the preceding estimate over $H'$, subtracting the full width
$\mathbf n_H\cdot\mathbf w'_H$ from the bound on $q\tau$ and using
\eqref{eq:width-sum}, we obtain
\begin{equation}\label{eq:visit-A}
 \begin{aligned}
 &(q-p)\tau-\mathbf n_H\cdot\mathbf w'_H
 \le\sum_{i\in F'\setminus F}s_i(\tau-w'_i)
       +\kappa\abs{\widetilde{\mathbf w}_{H'}}
       -\sum_{i\in H'}\min\{d_i,\kappa\}w'_i\\
 \le{}&\kappa\big(K(F')-K(\mathcal E)\big)\tau
       +\sum_{i\in F'\setminus F}s_i(\tau-w'_i)
       -\sum_{i\in H'}\min\{d_i,\kappa\}w'_i .
 \end{aligned}
\end{equation}
Denote the last expression by $A$. It is defined for every record.

At each step $K(F')-K(\mathcal E)$ decreases by one. For a failure
$(s,i)$, the new exact count contributes $s(\tau-w'_i)$.
For $j\in B\setminus\{i\}$, the new contribution to the last sum in
\eqref{eq:visit-A} vanishes if $j$ is glued back, since then $d'_j=0$.
As $s\le2<\kappa$,
\[
 d'_j\ge\min\{d_j,s\}\qquad\Longrightarrow\qquad
 \min\{d_j,\kappa\}-\min\{d'_j,\kappa\}\le\kappa-s .
\]
Thus the change in $A$ satisfies
\[
 \begin{aligned}
 &\Delta A=-\kappa\tau+s(\tau-w'_i)+\min\{d_i,\kappa\}w'_i
 +\sum_{j\in B\setminus\{i\}}
   \big(\min\{d_j,\kappa\}-\min\{d'_j,\kappa\}\big)w'_j\\
 \le{}&(\kappa-s)\big(\abs{\mathbf w'_B}-\tau\big)\le0 .
 \end{aligned}
\]
For the constant term we glue back all of $B$, so
\[
 \Delta A=-\kappa\tau+\sum_{j\in B}\min\{d_j,\kappa\}w'_j
 \le\kappa(\abs{\mathbf w'_B}-\tau)\le0 .
\]

Apply \eqref{eq:visit-A} at the terminal record. Since $\Delta A\le0$
at each step and the original record has $F'=F$, $H'=H$ and
$d_i=3>\kappa$ on $H$, we obtain
\[
 \begin{aligned}
 (q-p)\tau-\mathbf n_H\cdot\mathbf w'_H
 &\le A_{\mathrm{terminal}}\le A_{\mathrm{initial}}\\
 &=\kappa\big(K-K(\mathcal E_0)\big)\tau-\kappa\abs{\mathbf w'_H}
 \le\kappa K\tau-\kappa\abs{\mathbf w'_H}.
 \end{aligned}
\]
Exponentiating gives \eqref{eq:visit-bound}.
\end{proof}

\subsection{Integration over the initial surfaces}\label{sec:global}

To prove Proposition~\ref{prop:raw}, we insert the expansion of Lemma~\ref{lem:terminal-expansion} into
\eqref{eq:initial-T}. For each term we separate the geodesics with no crossings
from those to which Proposition~\ref{prop:crossings} applies. We first justify this
representation and then estimate each term uniformly on \eqref{eq:circle}.

Fix an initial pair $(S_0,I)$ and suppress it in the notation.
Only iterates with $n_i\le2$ on $I$ can contribute to \eqref{eq:grouped-weight}.
For these iterates $I$ is admissible and we may test both restrictions
on $S_0$ by Lemma~\ref{lem:admissible}(\ref{it:admissible-invariance}).
We show that the original record \eqref{eq:original-record} determines both tests.
Indeed, by \eqref{eq:inactive} and Proposition~\ref{prop:ports}(\ref{it:ports-weights}),
every cut in an admissible extension of $I$ belongs to $\mathcal E_0$.
It lies in $F$ since it is crossed at most twice. Conversely, the
crossing condition in \eqref{eq:active} holds on all of $F$. Hence
\[
 I=\Act_{S_0}(\eta^k)
 \quad\Longleftrightarrow\quad
 \max_{i\in\mathcal E}q_i^{\mathcal E}(S_0)>e^{-2U}
 \quad\text{for every } I\subsetneq\mathcal E\subseteq F .
\]
Once this holds, $\eta^k\notin\mathcal D(S_0)$ excludes precisely the
case $a=3m$ with all $s_i=2$ on $I$ by
Lemma~\ref{lem:admissible}(\ref{it:admissible-largest}).
Keep the records passing both tests. By \eqref{eq:inactive} we may
also discard any record with $w_i\ge U+4$ for some $i\in F\setminus I$.
Thus every retained record satisfies
\begin{equation}\label{eq:record-widths}
 \{i\notin I:w_i\ge U+4\}\subseteq H\subseteq\{i\notin I:w_i\ge W\}.
\end{equation}

Before expanding a retained record, choose $\rho$ for all its terms.
For $F\subseteq\mathcal E\subseteq\mathcal E_0$, gluing back
$\mathcal E\setminus F$ gives $K(\mathcal E)\le K(F)=K$ by
\eqref{eq:rank-gluing}. Thus Proposition~\ref{prop:ports}(\ref{it:ports-matrix})
allows us to take
\begin{equation}\label{eq:visit-parameters}
 \rho=\begin{cases}
     \max\braces{r,\frac1{1+\mathcal L}} & K=0,\\
     r & K>0 .
 \end{cases}
\end{equation}

Use the marking to order the cuts and their subsets measurably in each chart.
Applying
Lemma~\ref{lem:terminal-expansion}(\ref{it:visit-expansion}) to the
retained records gives, for every $\eta^k$,
\begin{equation}\label{eq:record-expansion}
 \1_{\{I=\Act_{S_0}(\eta^k),\ \eta^k\notin\mathcal D(S_0)\}}
    =\sum_\nu\epsilon_\nu\1_{\{\eta^k\text{ satisfies }\nu\}} .
\end{equation}
Here $\nu$ indexes the resulting terms, with signs $\epsilon_\nu=\pm1$.
The tests on the left are made before gluing. An individual term may
include iterates failing the tests, which cancel in the signed sum.
By \eqref{eq:failure} the signed sum is independent of the chosen order.

Fix one such $\nu$, keeping $F,H,p,K,\rho$ from its original record.
Only crossings of the retained cuts count towards $N$.
For $N>0$ we sum the transforms \eqref{eq:crossing-integral} over the
allowed counts on $\mathcal E_\nu$ and write
\begin{equation}\label{eq:terminal-series}
 \mathcal G_\nu(\boldsymbol\xi,z)
 =\sum_{\substack{|\mathbf n|>0\\ n_i=s_i\ (i\in F_\nu)\\ n_i\ge d_i\ (i\in H_\nu)}}
    \mathcal G_{\mathbf n}(\boldsymbol\xi,z).
\end{equation}
The contribution with $N=0$, after removing $E_{\boldsymbol\xi}(\mathbf x^0)$,
is zero unless $H_\nu=\varnothing$ and $s_i=0$ on $F_\nu$.
In this case the lengths are independent of $\mathbf X$ by
Lemma~\ref{lem:shear}(\ref{it:shear-disjoint}). For $\Re\boldsymbol\xi<0$,
\eqref{eq:closed-contribution} and \eqref{eq:shear-weight} give
\begin{equation}\label{eq:terminal-zero}
 T_{\nu,0}(\boldsymbol\xi)
 =\paren{\int_{\R_+^I}e^{\boldsymbol\theta_I\cdot\mathbf X_I}\dd\mathbf X_I}
   \sum_v\Theta_{Y_v}(f_g)
 =\paren{\prod_{i\in I}\frac{-1}{\theta_i}}\sum_v\Theta_{Y_v}(f_g),
\end{equation}
where $v$ runs over the chambers for $\mathcal E_\nu$. The product gives
its continuation to $\theta_i\ne0$ on $I$. Set $T_{\nu,0}=0$ for all
other records. Including the boundary weight, we put
\begin{equation}\label{eq:record-integral}
 T_\nu(\boldsymbol\xi)
 =E_{\boldsymbol\xi}(\mathbf x^0)\paren{
 T_{\nu,0}(\boldsymbol\xi)+\frac1{2\pi i}\int_{\Gamma_\infty}
 M_g\paren{z-\frac12}\mathcal G_\nu(\boldsymbol\xi,z)\dd z}.
\end{equation}

We first sum over the crossing numbers in \eqref{eq:terminal-series}.
On $\Gamma_\infty$ suppose $\Re\boldsymbol\xi<\tfrac54$ and
$\theta_i\ne0$ on $I$. On the two closed rectangles of
Figure~\ref{fig:contour} take $\boldsymbol\xi$ on \eqref{eq:circle}.
In both cases, for each realized $\mathbf n$ with $N>0$,
\[
 \abs{\mathcal G_{\mathbf n}(\boldsymbol\xi,z)}
 \le C_Q^m\rho^{-q}
 \prod_{i\in\mathcal E_\nu}\paren{C_Q\log(2+m)e^{-w_i}b_{i,-}b_{i,+}}^{n_i}
 \prod_{i\in I}\paren{1+\frac1{\abs{s_i z-\theta_i}}}.
\]
Indeed, on $\Gamma_\infty$ use \eqref{eq:euler-positive} with
$\frac{6m}{N}\le6m$. Only the cuts with $s_i=0$ contribute denominators
there. On the rectangles use \eqref{eq:integrated-crossings} with
$B=C_Q\log(2+m)$ by Proposition~\ref{prop:ports}(\ref{it:ports-matrix}).

For $i\in\mathcal E_\nu\setminus I$, Proposition~\ref{prop:ports}(\ref{it:ports-weights})
and $w_i\ge W=C_*\log\Lambda$ give
\[
 C_Q\log(2+m)e^{-w_i}b_{i,-}b_{i,+}
 \le C_Q\Lambda e^{-\delta w_i}e^{-w_i'}
 \le\frac12 e^{-w_i'},
\]
since $\delta C_*>3$. We may drop these factors on $F\setminus I$.
On $H$ extend $\mathbf n$ by zero on the cuts glued back.
Only the counts on $H_\nu$ vary, so \eqref{eq:visit-bound} in
Lemma~\ref{lem:terminal-expansion}(\ref{it:visit-bound}) gives
\[
 \sum_{\mathbf n}\rho^{-q}2^{-\abs{\mathbf n_H}}e^{-\mathbf n_H\cdot\mathbf w'_H}
 \le \rho^{-p-\kappa K}e^{-\kappa\abs{\mathbf w'_H}}
       \prod_{i\in H_\nu}\sum_{n_i\ge d_i}2^{-n_i}
 \le \rho^{-p-\kappa K}e^{-\kappa\abs{\mathbf w'_H}},
\]
where the sum is over the realized counts in \eqref{eq:terminal-series}
and $d_i\ge1$ on $H_\nu$. Keeping the factors on $I$ and using
$\abs{\mathbf s_I}\le2a$, we obtain
\begin{equation}\label{eq:terminal-sum}
 \sum_{\mathbf n}\abs{\mathcal G_{\mathbf n}(\boldsymbol\xi,z)}
 \le C_Q^m\Lambda^{Cm}\rho^{-p-\kappa K}
 e^{-\kappa\abs{\mathbf w'_H}-\mathbf s_I\cdot\mathbf w_I}
 \mathbf b_I^{\mathbf s_I}\prod_{i\in I}\paren{1+\frac1{\abs{s_i z-\theta_i}}}.
\end{equation}
For $N=0$ we have $q=0$ and $\mathbf n_H=0$. Thus
$1\le\rho^{-p-\kappa K}e^{-\kappa\abs{\mathbf w'_H}}$ by
\eqref{eq:visit-bound}, and Lemma~\ref{lem:closed} in \eqref{eq:terminal-zero} gives
\begin{equation}\label{eq:zero-bound}
 \abs{T_{\nu,0}(\boldsymbol\xi)}
 \ll_Q\paren{m\mathcal L+\ell(\partial S_0)}
 \rho^{-p-\kappa K}e^{-\kappa\abs{\mathbf w'_H}}
 \prod_{i\in I}\frac1{\abs{\theta_i}}.
\end{equation}

To integrate over the initial surfaces we need decay in $P_*$.
At $v_i=2U$ on $I$, \eqref{eq:box} gives $x_{f,*}\ge0$ and
$\sum_f x_{f,*}=\ell(\partial S_0)-4aU=P_*$. Hence for
$\Re\boldsymbol\xi<\tfrac98$,
\[
 \log\abs{E_{\boldsymbol\xi}(\mathbf x^0)}
 =\frac12\sum_f x_{f,*}\Re\xi_f+2U\sum_{i\in I}\Re\theta_i
 \le\frac9{16}P_*+2U\sum_{i\in I}\Re\theta_i .
\]
In \eqref{eq:pminus} the cuts of width less than $W$ contribute $O(mW)$,
and those of width at least $W$ outside $\mathcal E_0$ have total width
$E_{\rm omit}$. Thus
\[
 P_*=4\abs{\mathbf w_H}+4\abs{\mathbf w_{F\setminus I}}+O(mW+E_{\rm omit}),
 \qquad \abs{\mathbf w_{F\setminus I}}\le(U+4)(\abs F-a)
\]
by \eqref{eq:record-widths}. Choose $c>0$ with
$\tfrac94+4c\le\kappa(1-3\delta)$ by \eqref{eq:visit-exponent}. Then
\[
 \paren{\frac9{16}+c}P_*-\kappa\abs{\mathbf w'_H}
 \le C\paren{U(\abs F-a)+mW+E_{\rm omit}}.
\]
Since $s_i\le2$ and $b_e\ge1$, \eqref{eq:layer-price} gives
\[
 E_{\rm omit}+\log\paren{\mathbf b_I^{\mathbf s_I}}
 \le E_{\rm omit}+2\sum_{i\in I}\log(b_{i,-}b_{i,+})
 \ll m\log\Lambda+K(I)\Phi\Lambda^{-4}.
\]
Combining these estimates and using $\abs{w_i-U}\le4$ on $I$ by
\eqref{eq:inactive}, we get
\begin{equation}\label{eq:combined-exponent}
 \abs{E_{\boldsymbol\xi}(\mathbf x^0)}
 e^{-\kappa\abs{\mathbf w'_H}-\mathbf s_I\cdot\mathbf w_I}
 \mathbf b_I^{\mathbf s_I}
 \le\Lambda^{Cm}e^{-cP_*+CU(\abs F-a)+CK(I)\Phi\Lambda^{-4}}
 \prod_{i\in I}e^{U(2\Re\theta_i-s_i)}.
\end{equation}

\begin{lem}\label{lem:terminal-integral}
For $\Re\xi_f<\tfrac98$ and $\xi_f+\xi_{f'}\ne0$ for all $1\le f,f'\le b$,
\[
 T(\boldsymbol\xi)=\int\sum_\nu\epsilon_\nu T_\nu(\boldsymbol\xi)\dd\mu(S_0,I)
\]
with locally uniform absolute convergence. On \eqref{eq:circle} we may
replace $\Gamma_\Omega$ in \eqref{eq:record-integral} by $\mathcal C_r$.
\end{lem}

\begin{proof}
We first establish the identity for $\Re\boldsymbol\xi<0$ and then
extend it by analytic continuation.

\step{\underline{Absolute convergence}}
Apply \eqref{eq:record-expansion} and
\eqref{eq:shear-weight} to the inner integral in \eqref{eq:initial-T}.
The terms with $N=0$ give \eqref{eq:terminal-zero}. For $N>0$ use
\eqref{eq:crossing-euler} for each $\mathbf n$. Integration in $\mathbf X$
then gives \eqref{eq:crossing-integral}, and summation in $\mathbf n$
gives \eqref{eq:terminal-series}.

To justify these interchanges, recall that $w_g(t)\ll_{Q,g}e^{-3t}$
by \eqref{eq:weight-fixed}. For $N>0$ we have $t=k\ell_\eta\ge4N$
by \eqref{eq:crossing-length}, so \eqref{eq:omegacut} gives
\[
 \int_{\Gamma_\infty}\abs{M_g\paren{z-\frac12}}
       \frac{e^{-3t}}{1-e^{-t}}\,\abs{\dd z}\ll_{Q,g} e^{-3t}.
\]
For each $I$ there are at most $C^m$ terms. Dropping their crossing
restrictions gives the same majorant for every marking, so we may
apply Lemma~\ref{lem:initial-pairs} to it. Each surface $S$ has at
most $2^{3m}$ choices of $I$. Since
$\abs{E_{\boldsymbol\xi}(\mathbf x(S))}\le e^{-c\ell(\partial S)}$
with $c=\frac12\min_f(-\Re\xi_f)>0$ here, \eqref{eq:absolute-series}
bounds the sum of absolute integrals by
\[
 C_{Q,g} C^m\int e^{-c\ell(\partial S)}
 \sum_{\substack{\eta\in\mathcal P(S)\\ k\ge1}}\frac{e^{-3k\ell_\eta}}{k}\dWP_{h,b}(\mathbf x,S)
 \ll_{Q,g} (C')^m m\int e^{-c\ell(\partial S)}\mathcal L(S)\dWP_{h,b}(\mathbf x,S),
\]
which is finite by \eqref{eq:surface-moment}.

\step{\underline{Analytic continuation}}
We continue the identity in $\boldsymbol\xi$ for fixed $g$.
On compact subsets of the stated region, the denominators in
\eqref{eq:terminal-sum} on $\Gamma_\infty$ and in \eqref{eq:zero-bound}
are bounded away from zero. Also $\rho\ge r$ and
$p+\kappa K=3m-\abs F-(3-\kappa)K\le3m$. Since $K(I)\le m$ and
$\abs F\le3m$, the right side of \eqref{eq:combined-exponent} is
$\ll_g e^{-cP_*}$. This applies also to \eqref{eq:zero-bound} since
$\mathbf s_I=0$ whenever $T_{\nu,0}\ne0$. Since $M_g(z-\tfrac12)$
is integrable on $\Gamma_\infty$, the sum of absolute values is bounded
on each compact set by a constant times
\[
 e^{-cP_*}\paren{1+m\mathcal L+\ell(\partial S_0)}
 \ll_g e^{-\frac c2 P_*}\mathcal L^2,
 \qquad \ell(\partial S_0)=P_*+4aU .
\]
This is integrable by \eqref{eq:initial-moment}. Hence
\eqref{eq:terminal-zero} and Proposition~\ref{prop:crossings}(\ref{it:crossings-euler})
give holomorphy of the integral. The conditions with $f=f'$ exclude
the poles of $T$ by Proposition~\ref{prop:project}. The region is
connected since its intersection with the complex line through any two
of its points is convex with finitely many points removed.
The identity therefore extends throughout the region.

\step{\underline{Contour deformation}}
By \eqref{eq:theta}, all circles in \eqref{eq:circle} lie in this region.
On both closed rectangles the geometric majorant for \eqref{eq:terminal-sum}
is uniform by \eqref{eq:denom}. We may thus deform $\Gamma_\Omega$
term by term using Proposition~\ref{prop:crossings}(\ref{it:crossings-contour}),
leaving the tails unchanged.
\end{proof}

Fix $\boldsymbol\xi=\boldsymbol\sigma'+v\mathbf u$ on \eqref{eq:circle}.
For $i\in I$ joining $\beta_f$ to $\beta_{f'}$, \eqref{eq:theta} gives
\[
 s_i z-\theta_i=s_i\paren{z-\frac12}
   +\frac{s_i-\sigma'_f-\sigma'_{f'}}2-\frac v2(u_f+u_{f'}).
\]
Near $z=\tfrac12$ the denominator can be small only if
$s_i=\sigma'_f+\sigma'_{f'}$. In this case we call $i$ \emph{matched}.
The same equality makes $2\Re\theta_i-s_i=O(r)$ in \eqref{eq:combined-exponent}.
Let $a_{\rm m}$ be the number of matched cuts in $I$.

\begin{lem}\label{lem:single-record}
For each term $\nu$ in \eqref{eq:record-expansion} and
$\boldsymbol\xi$ on \eqref{eq:circle},
\begin{equation}\label{eq:single-record}
 \abs{T_\nu(\boldsymbol\xi)}
 \le C_Q^M\Lambda^{Cm}r^{-3m}e^{-cP_*}
 \paren{1+m\mathcal L+\ell(\partial S_0)}
 r^{\frac{\abs F-a_{\rm m}+K}{2}}\paren{\frac r\rho}^p .
\end{equation}
\end{lem}

\begin{proof}
On $\mathcal C_r$ with $\Re z<\tfrac34$, we claim that
\[
 e^{U(2\Re\theta_i-s_i)}\paren{1+\frac1{\abs{s_i z-\theta_i}}}
 \ll\begin{cases}
 r^{-1}&i\text{ matched},\\
 e^{CU}&i\text{ unmatched}.
 \end{cases}
\]
For a matched cut use \eqref{eq:denom} and $rU=o(1)$ by
\eqref{eq:shear-cutoff} and \eqref{eq:contourscales}.
For an unmatched cut use $s_i\le 2s_i\Re z\le\frac32s_i$.
The sum $\sigma'_f+\sigma'_{f'}$ is an integer at most two, so it can
exceed $s_i$ only if $s_i\le1$. Thus
\[
 \sigma'_f+\sigma'_{f'}>s_i\Rightarrow \sigma'_f+\sigma'_{f'}-2s_i\Re z
 \ge\frac{2-s_i}{2}\ge\frac12,\quad
 \sigma'_f+\sigma'_{f'}<s_i\Rightarrow 2s_i\Re z-\sigma'_f-\sigma'_{f'}\ge1 .
\]
Thus \eqref{eq:theta} gives $\abs{s_i z-\theta_i}\ge\tfrac14-\tfrac r2$
and $2\Re\theta_i-s_i\le2+r$. This proves the claim.
For $N=0$ all $s_i$ on $I$ vanish, so the same bound applies to
$\frac{e^{2U\Re\theta_i}}{\abs{\theta_i}}$ when combining
\eqref{eq:zero-bound} with \eqref{eq:combined-exponent}.

On the rest of $\mathcal C_r$ and on the tails of $\Gamma_\infty$
we have $\abs{s_i z-\theta_i}\ge\tfrac r4$ by \eqref{eq:denom} and
the fact that $\Re z=3$ on the tails. The product over $I$
is then at most $C^m e^{CU(a-a_{\rm m})}r^{-a}$.
The decay of $M_g$ absorbs the extra powers of $r^{-1}$. Indeed,
$M=(Lr)^\alpha$ with $\alpha=\tfrac83$, so
\[
 (a-a_{\rm m})\log\frac1r
 \le3L^\alpha r^\alpha\log\frac1r=o(L^\alpha).
\]
By \eqref{eq:moment} and \eqref{eq:omegacut}, integrating the product
against $\abs{M_g(z-\tfrac12)}\abs{\dd z}$ on the deformed contour gives at most
\[
 C^m e^{CU(a-a_{\rm m})}
 \paren{C_Q^M r^{-a_{\rm m}}+C_Q r^{-a}e^{-c_Q L^\alpha}}
 \le (C'_Q)^M e^{CU(a-a_{\rm m})}r^{-a_{\rm m}}.
\]
Using \eqref{eq:terminal-sum}, \eqref{eq:zero-bound} and
\eqref{eq:combined-exponent} in \eqref{eq:record-integral}, we obtain
\[
 \abs{T_\nu(\boldsymbol\xi)}
 \le C_Q^M\Lambda^{Cm}r^{-a_{\rm m}}\rho^{-p-\kappa K}
 e^{-cP_*+CU(\abs F-a_{\rm m})+CK(I)\Phi\Lambda^{-4}}
 \paren{1+m\mathcal L+\ell(\partial S_0)}.
\]

By \eqref{eq:visit-parameters}, $\rho=r$ when $K>0$, so $\rho^{-\kappa K}=r^{-\kappa K}$.
Substituting $p=3m-\abs F-3K$ from \eqref{eq:root-rank} gives
\begin{equation}\label{eq:terminal-powers}
 r^{-a_{\rm m}}\rho^{-p-\kappa K}
 =r^{-a_{\rm m}-p-\kappa K}\paren{\frac r\rho}^p
 =r^{-3m+\abs F-a_{\rm m}+(3-\kappa)K}\paren{\frac r\rho}^p .
\end{equation}
By \eqref{eq:rank-gluing}, gluing back each cut of $F\setminus I$
increases $K(\mathcal E)$ by at most one.
Thus $K(I)\le K+\abs F-a\le K+\abs F-a_{\rm m}$.
To absorb the exponential factor, write
\[
 \Phi=2+\log\frac1r+\frac1\alpha\log M\le\log\frac1r+C\Lambda,
 \qquad \log\Phi\le\log(C\Lambda)+\log\paren{1+\log\frac1r}.
\]
Since $U=B_0\log\Phi$ and $\Lambda\to\infty$, applying
$\log(1+x)\le\epsilon x+C_\epsilon$ at $x=\log\frac1r$ gives,
for any fixed $\epsilon>0$ and all sufficiently large $g$,
\[
 C\paren{U+\Phi\Lambda^{-4}}
 \le\epsilon\log\frac1r+C_\epsilon\log\Lambda .
\]
Take $\epsilon<\min\{\tfrac12,\tfrac52-\kappa\}$ by \eqref{eq:visit-exponent}.
Since $\abs F-a_{\rm m}+K=O(m)$, we get
\[
 r^{\abs F-a_{\rm m}+(3-\kappa)K}
 e^{CU(\abs F-a_{\rm m})+CK(I)\Phi\Lambda^{-4}}
 \le\Lambda^{Cm}r^{(1-\epsilon)(\abs F-a_{\rm m})+(3-\kappa-\epsilon)K}
 \le\Lambda^{Cm}r^{\frac{\abs F-a_{\rm m}+K}{2}} .
\]
Together with \eqref{eq:terminal-powers} this proves \eqref{eq:single-record}.
\end{proof}

\begin{proof}[Proof of Proposition~\ref{prop:raw}]
By Lemmas~\ref{lem:terminal-integral} and~\ref{lem:single-record},
it remains to sum \eqref{eq:single-record} and integrate over $(S_0,I)$.
If $\abs F>a_{\rm m}$ or $K>0$, the last two factors in \eqref{eq:single-record} give at most
$r^{\frac12}$ since $\rho\ge r$. If $\abs F=a_{\rm m}$, $K=0$ and $p>0$,
\eqref{eq:visit-parameters} gives
\[
 \paren{\frac r\rho}^p\le\frac r\rho=\min\{1,(1+\mathcal L)r\}.
\]

Suppose now that every $\sigma'_f$ is nonzero. It remains to
exclude $\abs F=a_{\rm m}$ and $K=p=0$. By \eqref{eq:root-rank},
\[
 3m=p+\abs F+3K=a_{\rm m}\le\abs I\le\abs F\le\abs{\mathcal E_0}\le3m .
\]
Thus $I=F=\mathcal E_0$ and every cut is matched. Since $H=\varnothing$,
the original record was never expanded. It therefore suffices to
consider an iterate $\eta^k$ realizing this record.

The $3m$ cuts divide $S_0$ into hexagons. In each hexagon label the
three boundary sides by their boundary components $f_1,f_2,f_3$,
allowing repeated labels. Let $c_t$ count turns between the two
ports adjacent to side $t$, in either direction. For a boundary
geodesic we count each traversal of the side once.
Let $e$ be the port between sides $t$ and $t'$, $1\le t<t'\le3$.
Each crossing of the cut $i(e)$ uses $e$ once, and a turn in a disk
cannot reverse immediately. Since all cuts are matched,
\[
 c_t+c_{t'}=n_{i(e)}=s_{i(e)}=\sigma'_{f_t}+\sigma'_{f_{t'}}.
\]
For instance,
\[
 2c_1=(c_1+c_2)+(c_1+c_3)-(c_2+c_3)=2\sigma'_{f_1}.
\]
Thus $\sigma'_{f_t}=c_t\ge0$ for each side. Every boundary component
occurs, so all signs are positive and every cut is crossed twice.
By Lemma~\ref{lem:admissible}(\ref{it:admissible-largest}), such a
path belongs to $\mathcal D(S_0)$, contrary to the second test in
\eqref{eq:record-expansion}.

For each nonzero term $\nu$, the last two factors in \eqref{eq:single-record} satisfy
\[
 r^{\frac{\abs F-a_{\rm m}+K}{2}}\paren{\frac r\rho}^p
 \le\begin{cases}
 (1+\mathcal L)r^{\frac12}&\boldsymbol\sigma'\in\{\pm1\}^b,\\
 1&\text{otherwise}.
 \end{cases}
\]
By \eqref{eq:pminus} in Lemma~\ref{lem:initial-moments} and
$a\le3m$, $\mathcal L\ge1$, $U\ll\Lambda$, we have
\[
 1+m\mathcal L+\ell(\partial S_0)
 =1+m\mathcal L+P_*+4aU\ll m\Lambda\mathcal L(1+P_*).
\]
Using $(1+P_*)e^{-cP_*}\ll_c e^{-\frac c2 P_*}$ and
\eqref{eq:initial-moment} in Lemma~\ref{lem:initial-moments}, we get
\begin{equation}\label{eq:terminal-moment}
 \int e^{-cP_*}(1+\mathcal L)
            \paren{1+m\mathcal L+\ell(\partial S_0)}\dd\mu
 \ll m\Lambda\int e^{-\frac c2 P_*}\mathcal L^2\dd\mu
 \le C^m m!\Lambda .
\end{equation}
There are at most $3^a4^{3m-a}$ original records and at most $4^{3m-a}$
terms per record by Lemma~\ref{lem:terminal-expansion}(\ref{it:visit-expansion}).
Summing \eqref{eq:single-record} for each $(S_0,I)$ and then integrating
by \eqref{eq:terminal-moment}, we obtain
\[
 \abs{T(\boldsymbol\xi)}
 \le C_Q^M C^m m!\,\Lambda^{Cm+1} r^{-3m}
 \begin{cases}
 r^{\frac12} & \boldsymbol\sigma'\in\{\pm1\}^b,\\
 1 & \text{otherwise}.
 \end{cases}
\]
Increase $C_Q$ and $C$, using $1\le m<M$, to complete the proof.
\end{proof}

\makeatletter
\def\toclevel@section{0}
\makeatother
\addtocontents{toc}{\protect\addvspace{.65\baselineskip}}

\raggedbottom
\bibliographystyle{ramanujan}
\bibliography{references}

@article{all,
  label         = {All24},
  author        = {Allegretti, D. G. L.},
  title         = {Stability conditions and {Teichm{\"u}ller} space},
  journal       = {Math. Ann.},
  volume        = {390},
  year          = {2024},
  pages         = {3827--3890},
  doi           = {10.1007/s00208-024-02852-6}
}

@misc{amI,
  label         = {AM23},
  author        = {Anantharaman, N. and Monk, L.},
  title         = {{Friedman--Ramanujan} functions in random hyperbolic geometry and application to spectral gaps {I}},
  year          = {2023},
  archivePrefix = {arXiv},
  eprint        = {2304.02678},
  url           = {https://arxiv.org/abs/2304.02678}
}

@misc{am,
  label         = {AM25},
  author        = {Anantharaman, N. and Monk, L.},
  title         = {{Friedman--Ramanujan} functions in random hyperbolic geometry and application to spectral gaps {II}},
  year          = {2025},
  archivePrefix = {arXiv},
  eprint        = {2502.12268},
  url           = {https://arxiv.org/abs/2502.12268}
}

@article{bc,
  label         = {BC11},
  author        = {Bernardi, O. and Chapuy, G.},
  title         = {Counting unicellular maps on non-orientable surfaces},
  journal       = {Adv. Appl. Math.},
  volume        = {47},
  number        = {2},
  year          = {2011},
  pages         = {259--275},
  doi           = {10.1016/j.aam.2010.09.001}
}

@article{bl,
  label         = {BL07},
  author        = {Bonahon, F. and Liu, X.},
  title         = {Representations of the quantum {Teichm{\"u}ller} space and invariants of surface diffeomorphisms},
  journal       = {Geom. Topol.},
  volume        = {11},
  year          = {2007},
  pages         = {889--937},
  doi           = {10.2140/gt.2007.11.889}
}

@article{borthwick,
  label         = {Bor12},
  author        = {Borthwick, D.},
  title         = {Sharp geometric upper bounds on resonances for surfaces with hyperbolic ends},
  journal       = {Anal. PDE},
  volume        = {5},
  number        = {3},
  year          = {2012},
  pages         = {513--552},
  doi           = {10.2140/apde.2012.5.513}
}

@article{broisepaulin,
  label         = {BP07},
  author        = {Broise-Alamichel, A. and Paulin, F.},
  title         = {Sur le codage du flot g{\'e}od{\'e}sique dans un arbre},
  journal       = {Ann. Fac. Sci. Toulouse Math. (6)},
  volume        = {16},
  number        = {3},
  year          = {2007},
  pages         = {477--527},
  doi           = {10.5802/afst.1157}
}

@book{buser,
  label         = {Bus10},
  author        = {Buser, P.},
  title         = {Geometry and spectra of compact {Riemann} surfaces},
  series        = {Modern Birkh{\"a}user Classics},
  publisher     = {Birkh{\"a}user},
  address       = {Boston, MA},
  year          = {2010},
  doi           = {10.1007/978-0-8176-4992-0}
}

@article{chapuy,
  label         = {Cha11},
  author        = {Chapuy, G.},
  title         = {A new combinatorial identity for unicellular maps, via a direct bijective approach},
  journal       = {Adv. Appl. Math.},
  volume        = {47},
  number        = {4},
  year          = {2011},
  pages         = {874--893},
  doi           = {10.1016/j.aam.2011.04.004}
}

@phdthesis{chaubetthesis,
  label         = {Cha22},
  author        = {Chaubet, Y.},
  title         = {Sur quelques applications g{\'e}om{\'e}triques de la th{\'e}orie spectrale des flots hyperboliques},
  school        = {Universit{\'e} Paris-Saclay},
  year          = {2022},
  url           = {https://www.imo.universite-paris-saclay.fr/~yann.chaubet/files/these.pdf}
}

@article{chaubet,
  label         = {Cha24},
  author        = {Chaubet, Y.},
  title         = {Closed geodesics with prescribed intersection numbers},
  journal       = {Geom. Topol.},
  volume        = {28},
  number        = {2},
  year          = {2024},
  pages         = {701--758},
  doi           = {10.2140/gt.2024.28.701}
}

@misc{fock,
  label         = {Fo97},
  author        = {Fock, V. V.},
  title         = {Dual {Teichm{\"u}ller} spaces},
  year          = {1997},
  archivePrefix = {arXiv},
  eprint        = {dg-ga/9702018},
  url           = {https://arxiv.org/abs/dg-ga/9702018}
}

@article{fg,
  label         = {FG06},
  author        = {Fock, V. and Goncharov, A.},
  title         = {Moduli spaces of local systems and higher {Teichm{\"u}ller} theory},
  journal       = {Publ. Math. Inst. Hautes {\'E}tudes Sci.},
  volume        = {103},
  year          = {2006},
  pages         = {1--211},
  doi           = {10.1007/s10240-006-0039-4}
}

@book{grigoryan,
  label         = {Gri09},
  author        = {Grigor'yan, A.},
  title         = {Heat kernel and analysis on manifolds},
  series        = {AMS/IP Studies in Advanced Mathematics},
  volume        = {47},
  publisher     = {American Mathematical Society and International Press},
  year          = {2009},
  doi           = {10.1090/amsip/047}
}

@misc{gt,
  label         = {GT26},
  author        = {Gatignol, M. and Thomas, J.},
  title         = {Lengths of closed geodesics on random non-compact hyperbolic surfaces},
  year          = {2026},
  archivePrefix = {arXiv},
  eprint        = {2610.41002},
  url           = {https://arxiv.org/abs/2610.41002}
}

@misc{six,
  label         = {HHMTWZ26},
  author        = {He, Y. and Hide, W. and Macera, D. and Thomas, J. and Wu, Y. and Zhang, H.},
  title         = {Nearly optimal spectral gaps for random hyperbolic surfaces with not many cusps},
  year          = {2026},
  archivePrefix = {arXiv},
  eprint        = {2612.03584},
  url           = {https://arxiv.org/abs/2612.03584}
}

@misc{problem,
  label         = {HMT25},
  author        = {Hide, W. and Macera, D. and Thomas, J.},
  title         = {Spectral gap with polynomial rate for {Weil--Petersson} random surfaces},
  year          = {2025},
  archivePrefix = {arXiv},
  eprint        = {2508.14874v2},
  url           = {https://arxiv.org/abs/2508.14874v2}
}

@article{hmw,
  label         = {HMW19},
  author        = {Hua, B. and M{\"u}nch, F. and Wojciechowski, R. K.},
  title         = {Coverings and the heat equation on graphs: stochastic incompleteness, the {Feller} property and uniform transience},
  journal       = {Trans. Amer. Math. Soc.},
  volume        = {372},
  number        = {7},
  year          = {2019},
  pages         = {5123--5151},
  doi           = {10.1090/tran/7856}
}

@misc{hmy,
  label         = {HMY24},
  author        = {Huang, J. and McKenzie, T. and Yau, H.-T.},
  title         = {{Ramanujan} property and edge universality of random regular graphs},
  year          = {2024},
  archivePrefix = {arXiv},
  eprint        = {2412.20263},
  url           = {https://arxiv.org/abs/2412.20263}
}

@misc{hswx,
  label         = {HSWX23},
  author        = {He, Y. and Shen, Y. and Wu, Y. and Xue, Y.},
  title         = {Non-simple systoles on random hyperbolic surfaces for large genus},
  year          = {2023},
  archivePrefix = {arXiv},
  eprint        = {2308.16447},
  url           = {https://arxiv.org/abs/2308.16447}
}

@misc{hwx,
  label         = {HWX26},
  author        = {He, Y. and Wu, Y. and Xue, Y.},
  title         = {Uniform spectral gaps for random hyperbolic surfaces with not many cusps},
  year          = {2026},
  archivePrefix = {arXiv},
  eprint        = {2602.08352},
  url           = {https://arxiv.org/abs/2602.08352}
}

@article{lw,
  label         = {LW24},
  author        = {Lipnowski, M. and Wright, A.},
  title         = {Towards optimal spectral gaps in large genus},
  journal       = {Ann. Probab.},
  volume        = {52},
  number        = {2},
  year          = {2024},
  pages         = {545--575},
  doi           = {10.1214/23-AOP1657}
}

@article{lx,
  label         = {LX09},
  author        = {Liu, K. and Xu, H.},
  title         = {Recursion formulae of higher {Weil--Petersson} volumes},
  journal       = {Int. Math. Res. Not. IMRN},
  volume        = {2009},
  number        = {5},
  year          = {2009},
  pages         = {835--859},
  doi           = {10.1093/imrn/rnn148}
}

@article{mpvh,
  label         = {MPvH25},
  author        = {Magee, M. and Puder, D. and van Handel, R.},
  title         = {Strong convergence of uniformly random permutation representations of surface groups},
  journal       = {J. Amer. Math. Soc.},
  doi           = {10.1090/jams/1096},
  note          = {To appear},
  archivePrefix = {arXiv},
  eprint        = {2504.08988},
  url           = {https://arxiv.org/abs/2504.08988}
}

@incollection{marklof,
  label         = {Mar11},
  author        = {Marklof, J.},
  title         = {{Selberg}'s trace formula: an introduction},
  booktitle     = {Hyperbolic Geometry and Applications in Quantum Chaos and Cosmology},
  publisher     = {Cambridge University Press},
  year          = {2011},
  pages         = {83--120},
  doi           = {10.1017/CBO9781139108782.003},
  note          = {In Part~II we use the numbering of arXiv:math/0407288v2}
}

@article{mir,
  label         = {Mir07a},
  author        = {Mirzakhani, M.},
  title         = {Simple geodesics and {Weil--Petersson} volumes of moduli spaces of bordered {Riemann} surfaces},
  journal       = {Invent. Math.},
  volume        = {167},
  year          = {2007},
  pages         = {179--222},
  doi           = {10.1007/s00222-006-0013-2}
}

@article{mirvol,
  label         = {Mir07b},
  author        = {Mirzakhani, M.},
  title         = {{Weil--Petersson} volumes and intersection theory on the moduli space of curves},
  journal       = {J. Amer. Math. Soc.},
  volume        = {20},
  year          = {2007},
  pages         = {1--23},
  doi           = {10.1090/S0894-0347-06-00526-1}
}

@article{mirgrowth,
  label         = {Mir13},
  author        = {Mirzakhani, M.},
  title         = {Growth of {Weil--Petersson} volumes and random hyperbolic surfaces of large genus},
  journal       = {J. Differential Geom.},
  volume        = {94},
  number        = {2},
  year          = {2013},
  pages         = {267--300},
  doi           = {10.4310/jdg/1367438650}
}

@article{mz,
  label         = {MZ15},
  author        = {Mirzakhani, M. and Zograf, P.},
  title         = {Towards large genus asymptotics of intersection numbers on moduli spaces of curves},
  journal       = {Geom. Funct. Anal.},
  volume        = {25},
  number        = {4},
  year          = {2015},
  pages         = {1258--1289},
  doi           = {10.1007/s00039-015-0336-5}
}

@article{mondello,
  label         = {Mon09},
  author        = {Mondello, G.},
  title         = {Triangulated {Riemann} surfaces with boundary and the {Weil--Petersson} {Poisson} structure},
  journal       = {J. Differential Geom.},
  volume        = {81},
  number        = {2},
  year          = {2009},
  pages         = {391--436},
  doi           = {10.4310/jdg/1231856265}
}

@incollection{dlmf,
  label         = {NIST10},
  author        = {Olver, F. W. J.},
  title         = {{Airy} and related functions},
  booktitle     = {{NIST} Digital Library of Mathematical Functions},
  chapter       = {9},
  year          = {2010},
  url           = {https://dlmf.nist.gov/9}
}

@article{nwx,
  label         = {NWX23},
  author        = {Nie, X. and Wu, Y. and Xue, Y.},
  title         = {Large genus asymptotics for lengths of separating closed geodesics on random surfaces},
  journal       = {J. Topol.},
  volume        = {16},
  number        = {1},
  year          = {2023},
  pages         = {106--175},
  doi           = {10.1112/topo.12276}
}

@article{pwx,
  label         = {PWX22},
  author        = {Parlier, H. and Wu, Y. and Xue, Y.},
  title         = {The simple separating systole for hyperbolic surfaces of large genus},
  journal       = {J. Inst. Math. Jussieu},
  volume        = {21},
  number        = {6},
  year          = {2022},
  pages         = {2205--2214},
  doi           = {10.1017/S1474748021000190}
}

@article{selberg,
  label         = {Sel56},
  author        = {Selberg, A.},
  title         = {Harmonic analysis and discontinuous groups in weakly symmetric {Riemannian} spaces with applications to {Dirichlet} series},
  journal       = {J. Indian Math. Soc. (N.S.)},
  volume        = {20},
  year          = {1956},
  pages         = {47--87}
}

@article{st,
  label         = {ST25},
  author        = {Sonnleitner, M. and Th{\"a}le, C.},
  title         = {A note on critical intersections of classical and {Schatten} $p$-balls},
  journal       = {Random Matrices Theory Appl.},
  volume        = {14},
  year          = {2025},
  pages         = {2550006},
  doi           = {10.1142/S2010326325500066}
}

@article{talbott,
  label         = {Tal26},
  author        = {Talbott, H.},
  title         = {Dynamical zeta functions and resonance chains for infinite-area hyperbolic surfaces with large funnel widths},
  journal       = {J. Mod. Dyn.},
  volume        = {22},
  year          = {2026},
  pages         = {787--821},
  doi           = {10.3934/jmd.2026020}
}

@article{twedge,
  label         = {TW05},
  author        = {Tracy, C. A. and Widom, H.},
  title         = {Matrix kernels for the {Gaussian} orthogonal and symplectic ensembles},
  journal       = {Ann. Inst. Fourier (Grenoble)},
  volume        = {55},
  year          = {2005},
  pages         = {2197--2207},
  doi           = {10.5802/aif.2158}
}

@article{wl,
  label         = {WL72},
  author        = {Walsh, T. R. S. and Lehman, A. B.},
  title         = {Counting rooted maps by genus. {I}},
  journal       = {J. Combin. Theory Ser. B},
  volume        = {13},
  year          = {1972},
  pages         = {192--218},
  doi           = {10.1016/0095-8956(72)90056-1}
}

@article{weich,
  label         = {Wei15},
  author        = {Weich, T.},
  title         = {Resonance chains and geometric limits on {Schottky} surfaces},
  journal       = {Comm. Math. Phys.},
  volume        = {337},
  number        = {2},
  year          = {2015},
  pages         = {727--765},
  doi           = {10.1007/s00220-015-2359-z}
}

@article{wxtrace,
  label         = {WX22},
  author        = {Wu, Y. and Xue, Y.},
  title         = {Random hyperbolic surfaces of large genus have first eigenvalues greater than $3/16-\epsilon$},
  journal       = {Geom. Funct. Anal.},
  volume        = {32},
  number        = {2},
  year          = {2022},
  pages         = {340--410},
  doi           = {10.1007/s00039-022-00595-7}
}

@misc{shenwubelyi,
  label         = {SW25},
  author        = {Shen, Y. and Wu, Y.},
  title         = {Nearly optimal spectral gaps for random {Belyi} surfaces},
  year          = {2025},
  eprint        = {2511.02517},
  archivePrefix = {arXiv},
  primaryClass  = {math.SP},
  url           = {https://arxiv.org/abs/2511.02517}
}

\end{document}